\documentclass[11pt]{amsart}
\usepackage{amsmath, amssymb, amscd, mathrsfs, url, pinlabel,setspace,hyperref,verbatim}
\usepackage[margin=1.25in,marginparwidth=1in,centering,letterpaper,dvips]{geometry}
\usepackage{color,dcpic,latexsym,graphicx,epstopdf,comment}
\usepackage[all]{xy}
\usepackage{tikz,pgfplots}
\usepackage{tikz-cd,circuitikz}
\usepackage{enumitem,upquote,tabularx,textcomp,setspace,color}
\usepackage{makecell}
\usepackage{caption} 
\usepackage{todonotes}
\xyoption{rotate}

\newtheorem*{rep@theorem}{\rep@title}
\newcommand{\newreptheorem}[2]{%
\newenvironment{rep#1}[1]{%
 \def\rep@title{#2 \ref{##1}}%
 \begin{rep@theorem}}%
 {\end{rep@theorem}}}
\makeatother

\newtheorem {theorem}{Theorem}
\newreptheorem{theorem}{Theorem}
\newtheorem {lemma}[theorem]{Lemma}
\newtheorem {proposition}[theorem]{Proposition}
\newtheorem {corollary}[theorem]{Corollary}

\numberwithin{equation}{section}
\numberwithin{theorem}{section}

\theoremstyle{definition}
\newtheorem{definition}[theorem]{Definition}
\newtheorem{construction}[theorem]{Construction}
\newtheorem{data}[theorem]{Data}
\newtheorem{notation}[theorem]{Notation}

\newtheorem{remark}[theorem]{Remark}

\newtheorem{example}[theorem]{Example}
\newtheorem*{ack}{Acknowledgement}
\newtheorem*{org}{Organization}

\newlist{pcases}{enumerate}{1}
\setlist[pcases]{
  label=\bf{Case~\arabic*:}\protect\thiscase.~,
  ref=\arabic*,
  align=left,
  labelsep=0pt,
  leftmargin=0pt,
  labelwidth=0pt,
  parsep=0pt
}
\newcommand{\case}[1][]{%
  \if\relax\detokenize{#1}\relax
    \def\thiscase{}%
  \else
    \def\thiscase{~#1}%
  \fi
  \item
}

\newcommand{\odd}{\mathrm{odd}}
\newcommand{\ci}{\circ}
\newcommand{\st}{\star}
\newcommand{\stp}{{\star}^{\prime}}
\newcommand{\bu}{\bullet}

\newcommand{\Z}{\mathbb{Z}}
\newcommand{\f}{{\mathrm{f}}}

\newcommand{\N}{\mathbb{N}}
\newcommand{\R}{\mathbb{R}}
\newcommand{\C}{\mathbb{C}}
\newcommand{\Ct}{\mathbb{C}^\times}

\newcommand{\bH}{\mathbb{H}}

\newcommand{\bX}{\mathbb{X}}
\newcommand{\bfP}{\mathbf{P}}

\newcommand{\rN}{\mathrm{N}_\bullet}
\newcommand{\sut}{\mathrm{sut}}

\newcommand{\wSn}{\widetilde{\mathbb{S}}^n}
\newcommand{\Sn}{\mathbb{S}^n}

\newcommand{\F}{\mathbb{F}}
\newcommand{\Q}{\mathbb{Q}}
\newcommand{\E}{\mathbb{E}}

\newcommand{\spinc}{\operatorname{Spin}^c}

\newcommand{\bD}{\mathbb{D}}

\newcommand{\bfa}{\boldsymbol{a}}

\newcommand{\bY}{\mathbb{Y}}
\newcommand{\bW}{\mathbb{W}}

\newcommand{\cA}{\mathcal{A}}
\newcommand{\cB}{\mathcal{B}}

\newcommand{\cD}{\mathcal{D}}
\newcommand{\sQ}{\mathscr{Q}}

\newcommand{\sX}{\mathscr{X}}

\newcommand{\sD}{\mathscr{D}}

\newcommand{\sR}{\mathscr{R}}

\newcommand{\cE}{\mathcal{E}}

\newcommand{\cF}{\mathcal{F}}
\newcommand{\cG}{\mathcal{G}}
\newcommand{\cH}{\mathcal{H}}

\newcommand{\cK}{\mathcal{K}}

\newcommand{\cP}{\mathcal{P}}

\newcommand{\cR}{\mathcal{R}}
\newcommand{\cS}{\mathcal{S}}

\newcommand{\bG}{\mathbb{G}}
\newcommand{\bT}{\mathbb{T}}
\newcommand{\bK}{\mathbb{K}}
\newcommand{\cT}{\mathcal{T}}

\newcommand{\fG}{\mathfrak{G}}

\newcommand{\fX}{\mathfrak{X}}

\newcommand{\fS}{\mathfrak{S}}

\newcommand{\fs}{\mathfrak{s}}
\newcommand{\ft}{\mathfrak{t}}
\newcommand{\fn}{\mathfrak{n}}

\newcommand{\D}{\mathsf{D}}

\newcommand{\T}{\mathbb{T}}

\newcommand{\ovv}[1]{{\overline{\overline{#1}}}}
\newcommand{\ov}[1]{{\overline{#1}}}
\newcommand{\un}[1]{{\underline{#1}}}

\newcommand{\wti}[1]{{\widetilde{#1}}}
\newcommand{\what}[1]{{\widehat{#1}}}

\newcommand{\cU}{\mathcal{U}}

\newcommand{\SHI}{\underline{\mathbf{SHI}}}
\newcommand{\KHI}{\underline{\mathbf{KHI}}}
\newcommand\hfk{\mathit{HFK}}
\newcommand\hfkhat{\what{\hfk}}
\newcommand\hfkp{\hfk^+}
\newcommand\hfkminus{\hfk^-}
\newcommand\hfkinfty{\hfk^\infty}
\newcommand\SFH{\mathit{SFH}}
\newcommand\SFC{\mathit{SFC}}
\newcommand\SHM{\mathit{SHM}}
\newcommand\KHM{\mathit{KHM}}
\newcommand\iSHI{\mathit{SHI}}
\newcommand\iKHI{\mathit{KHI}}

\DeclareFontFamily{U}{mathx}{\hyphenchar\font45}
\DeclareFontShape{U}{mathx}{m}{n}{
      <5> <6> <7> <8> <9> <10>
      <10.95> <12> <14.4> <17.28> <20.74> <24.88>
      mathx10
      }{}
\DeclareSymbolFont{mathx}{U}{mathx}{m}{n}
\DeclareFontSubstitution{U}{mathx}{m}{n}
\DeclareMathAccent{\widecheck}{0}{mathx}{"71}
\newcommand{\HMto}{\widecheck{\mathit{HM}}}

\newcommand{\inr}{\operatorname{int}}
\newcommand{\img}{\operatorname{Im}}
\newcommand{\HMfrom}{\what{\mathit{HM}}}
\newcommand{\HMtilde}{\widetilde{\mathit{HM}}}
\newcommand{\HMbar}{\overline{\mathit{HM}}}
\newcommand{\hfhat}{\what{\mathit{HF}}}
\newcommand{\hfp}{\mathit{HF}^+}
\newcommand{\hfinfty}{\mathit{HF}^\infty}
\newcommand{\hfminus}{\mathit{HF}^-}
\newcommand{\iCD}{\mathit{CD}}
\newcommand{\gr}{{\operatorname{gr}}}
\newcommand{\id}{\operatorname{id}}

\newcommand{\cone}{\operatorname{Cone}}

\newcommand{\pt}{\mathrm{pt}}

\newcommand{\bs}{\backslash}

\newcommand{\bfS}{\mathbf{S}}

\newcommand{\bfR}{\mathbf{R}}

\newcommand{\Fun}{\mathsf{Fun}}
\newcommand{\End}{\mathsf{End}}

\DeclareMathOperator{\Tcofib}{tot.cofib}

\DeclareMathOperator{\Per}{Per}

\DeclareMathOperator{\Mix}{Mix}
\DeclareMathOperator{\Comp}{Comp}

\DeclareMathOperator{\Hom}{Hom}

\newcommand{\bbox}{\Box}
\newcommand{\tbox}{\widetilde{\Box}}
\newcommand{\habox}{\widehat{\Box}}

\newcommand{\tRect}{\mathrm{tRect}}

\usetikzlibrary{calc,intersections,cd,fit}
\tikzset{every picture/.style=thick}
\tikzset{link/.style = { white, double = black, line width = 1.75pt, double distance = 1.25pt, looseness=1.75 }}
\tikzset{crossing/.style = {draw, circle, dotted, minimum size=0.5cm, inner sep=0, outer sep=0}}
\pgfplotsset{compat=1.12}

\usepackage{extarrows}
\usepackage{mathabx}
\usepackage{amsbsy}
\usepackage{appendix}
\usepackage{float}
\usepackage{subfigure}
\usepackage[numbers,sort&compress]{natbib}
\usepackage{amsthm}
\usepackage{geometry}
\usepackage{fancyhdr}
\usepackage{overpic}
\usepackage{mathrsfs}
\usepackage{colonequals}
\usepackage{microtype}
\usepackage{diagbox}
\usepackage{tabularx}

\newcommand{\bpf}{\begin{proof}}
\newcommand{\epf}{\end{proof}}
\newcommand{\bthm}{\begin{theorem}}
\newcommand{\ethm}{\end{theorem}}
\newcommand{\bprop}{\begin{proposition}}
\newcommand{\eprop}{\end{proposition}}
\newcommand{\bcor}{\begin{corollary}}
\newcommand{\ecor}{\end{corollary}}
\newcommand{\blem}{\begin{lemma}}
\newcommand{\elem}{\end{lemma}}
\newcommand{\bdefn}{\begin{definition}}
\newcommand{\edefn}{\end{definition}}
\newcommand{\bcons}{\begin{construction}}
\newcommand{\econs}{\end{construction}}
\newcommand{\bdata}{\begin{data}}
\newcommand{\edata}{\end{data}}
\newcommand{\bexmp}{\begin{example}}
\newcommand{\eexmp}{\end{example}}
\newcommand{\brem}{\begin{remark}}
\newcommand{\erem}{\end{remark}}
\newcommand{\bnot}{\begin{notation}}
\newcommand{\enot}{\end{notation}}
\newcommand{\benu}{\begin{enumerate}}
\newcommand{\benum}{\begin{enumerate}[leftmargin=*]}
\newcommand{\eenu}{\end{enumerate}}
\newcommand{\beq}{\begin{equation}}
\newcommand{\eeq}{\end{equation}}

\newcommand{\al}{\alpha}
\newcommand{\be}{\beta}
\newcommand{\ga}{\gamma}

\newcommand{\la}{\lambda}

\newcommand{\de}{\delta}
\newcommand{\dep}{\delta^{\prime}}

\newcommand{\ep}{\epsilon}
\newcommand{\epp}{{\epsilon^{\prime}}}

\newcommand{\pa}{\partial}
\newcommand{\ot}{\otimes}

\newcommand{\p}{\prime}

\newcommand{\bfx}{\mathbf{x}}

\newcommand{\bfy}{{\mathbf{y}}}
\newcommand{\bfz}{{\mathbf{z}}}
\newcommand{\bfw}{{\mathbf{w}}}

\newcommand{\aand}{\ \text{and}\ }
\newcommand{\with}{\ \text{with}\ }
\newcommand{\rmif}{\ \text{if}\ }
\newcommand{\rmfor}{\ \text{for}\ }

\newcommand{\otherwise}{\ \text{otherwise}}
\newcommand{\xra}{\xrightarrow}
\newcommand{\ra}{\rightarrow}

\definecolor{lygreen}{HTML}{016646}
\title{A spectral sequence from knot Floer homology to instanton knot homology}
\author{John A. Baldwin}
\address{Department of Mathematics \\Boston College}
\email{john.baldwin@bc.edu}

\author{Zhenkun Li}
\address{Academy of Mathematics and Systems Science\\Chinese Academy of Sciences}
\email{zhenkun@amss.ac.cn}

\author{Steven Sivek}
\address{Department of Mathematics\\Imperial College London}
\email{s.sivek@imperial.ac.uk}

\author{Fan Ye}
\address{School of Mathematical Sciences\\Peking University}
\email{flyye@math.pku.edu.cn}

\makeatletter

\begin{document}
\renewcommand\arraystretch{2}

\begin{abstract}
Floer theories in low-dimensional topology arise from diverse sources while sharing analogous properties. Kronheimer and Mrowka conjectured that various Floer homologies for balanced sutured manifolds $(M,\gamma)$ are isomorphic, with the cases of closed $3$-manifolds $Y$ and knots $K\subset Y$ arising as special instances. In this paper, we construct a spectral sequence from the stabilized knot Floer homology $\widehat{\mathit{HFK}}(S^3,K;\mathbb{C})\otimes W^{n}$ to the stabilized instanton knot homology $\mathit{KHI}(S^3,K;\mathbb{C})\otimes W^{n}$, where $W$ is a fixed $2$-dimensional vector space and $n$ is a sufficiently large integer. We also propose a tentative approach to proving the collapse of this spectral sequence, with the aim of addressing Kronheimer and Mrowka's conjecture in the special case of knots in $S^3$.

The construction of the spectral sequence arises from a general framework applicable to all balanced sutured manifolds $(M,\gamma)$ satisfying $H_2(M;\mathbb{Z})=0$, together with a fixed compatible Heegaard diagram $\mathcal{H}$. We define a differential $\partial_{I,\mathcal{H}}$ on the sutured Heegaard Floer complex $\SFC(\mathcal{H})$ whose homology is isomorphic to the sutured instanton homology $\mathit{SHI}(M,\gamma)$. This strengthens the dimension inequality $\dim \mathit{SHI}(M,\gamma)\le \dim \SFC(\mathcal{H})$ established in previous work by the first, second, and last authors. Furthermore, we compare $\partial_{I,\mathcal{H}}$ with the existing Heegaard Floer differential $\partial_{\mathit{SFC},\mathcal{H}}$ on $\mathit{SFC}(\mathcal{H})$, with particular attention to the cases where $\mathcal{H}$ is either a nice diagram or a grid diagram $\mathbb{G}$ of $K\subset S^3$. We resolve the coefficient issue for the differential by generalizing sign assignments on grid diagrams to units in $\mathcal{C}$. The spectral sequence is induced by the filtration associated with the Maslov grading.
\end{abstract}

\maketitle
\tableofcontents

\section*{Preface}

This is an extremely rough draft of work that we started in 2022, and that originated in the paper \cite{BLY2020}.  We've since given many talks on it, and at this point the mathematical work is complete, but the writing is not yet complete: we believe that human-written papers should be held to a high standard of exposition, and this will still take some time, but we wanted to make the ideas publically available in the meantime.  No generative AI has been used in this project.

\section{Introduction}

Floer homology has supplied several of the most effective tools in low-dimensional topology. Instanton Floer homology, originating in Floer's use of the Yang--Mills equations, was first defined for homology $3$-spheres and subsequently extended to broader classes of closed, oriented $3$-manifolds \cite{floer1988instanton,floer1990knot,donaldson2002floer}. Its Seiberg--Witten counterpart is monopole Floer homology, developed by Kronheimer and Mrowka \cite{kronheimer2007monopoles}; Ozsv\'ath and Szab\'o constructed Heegaard Floer homology by means of holomorphic curves \cite{ozsvath2004holomorphic}; and embedded contact homology is defined by Hutchings \cite{ECH} from Reeb dynamics and pseudoholomorphic curves in symplectizations. Each theory admits variants for knots and for balanced sutured manifolds. Here a balanced sutured manifold $(M,\ga)$ consists of a compact $3$-manifold $M$ with nonempty boundary and a collection of curves $\ga$ on the boundary satisfying some balanced sutured condition; see Definition \ref{defn: balanced sutured manifold}. The versions relevant here are summarized below; we omit equivariant refinements such as involutive Heegaard Floer homology \cite{involutive} and $\mathrm{Pin}(2)$ monopole Floer homology \cite{pin2monopole}.

\begin{center}
	\begin{tabular}{ | c | c| c | c |}
		\hline
		                 & $Y$ & $(Y,K)$ & $(M,\ga)$ \\
		\hline
		Instanton Floer  & \makecell{$I^\omega$ \cite{floer1988instanton,donaldson2002floer}                                                       \\ $I^\sharp$ \cite{kronheimer2011khovanov,kronheimer2011knot}}  & \makecell{$\iKHI$ \cite{kronheimer2010knots}\\ $\iKHI^-$ \cite{li2019direct} \\ $I^\natural$, $I^\sharp$ \cite{kronheimer2011khovanov}} & $\iSHI$ \cite{kronheimer2010knots}\\
		\hline
		Monopole Floer   & \makecell{$\HMto$, $\HMfrom$, $\HMbar$, $\HMtilde$                                           \\ \cite{kronheimer2007monopoles,Bloom2011link}} & \makecell{$\KHM$ \cite{kronheimer2010knots}\\ $\KHM^-$ \cite{li2019direct}} & $\SHM$ \cite{kronheimer2010knots}\\
		\hline
		Heegaard Floer   & \makecell{$\hfp$, $\hfminus$, $\hfinfty$, $\hfhat$                                                                   \\ \cite{ozsvath2004holomorphic}} & \makecell{$\hfkp$, $\hfkminus$\\ $\hfkinfty$, $\hfkhat$\\ \cite{ozsvath2004holomorphicknot,Rasmussen2003}} & $\SFH$ \cite{juhasz2006holomorphic}\\
		\hline
		Embedded contact & $\mathit{ECH}$, $\what{\mathit{ECH}}$ \cite{ECH}                                             & \makecell{$\what{\mathit{ECK}}$ \cite{SECH}\\$\mathit{ECK}$ \cite{Spano2017ECHAlex}} & $\mathit{SECH}$ \cite{SECH} \\
		\hline
	\end{tabular}
\end{center}

These theories have yielded results of markedly different kinds. Instanton homology was central to the proof of Property~P \cite{kronheimer04su2}; monopole Floer homology resolved the characterizing-slope problem for the unknot \cite{kronheimer2007monopolesandlens}; knot Floer homology detects the Seifert genus and fibredness of knots \cite{OSzGenus,ghiggini2008knot,ni2007knot}; and embedded contact homology provides sharp obstructions to symplectic embeddings \cite{Hutchings11capacities}. Their constructions retain different geometric features: instanton homology is closely tied to $SU(2)$ representations of fundamental groups, monopole Floer homology is adapted to geometric techniques, Heegaard Floer homology is often amenable to computation, and embedded contact homology directly records contact and symplectic dynamics. Comparison results therefore transfer information between theories whose respective strengths are complementary; see, for example, \cite{Hutchings09Weinstein,Hutchings2011ArnoldI,Hutchings2013ArnoldII,baldwin21t25,niyi21t25,BLSY21}.

With the customary choices of coefficients and flavors, the equivalences established by Kutluhan--Lee--Taubes \cite{kutluhan2010hf}, Colin--Ghiggini--Honda \cite{colin2011equivalence}, Taubes \cite{taubes2010ech1}, and many others \cite{lekili2013heegaard, Baldwin2020,SECHiso}, may be organized as
\begin{equation}\label{eq: iso 1}
\HMto\cong\hfp\cong\mathit{ECH},~ \HMtilde\cong\hfhat\cong\widehat{\mathit{ECH}},~ \widehat{HM}\cong\hfminus,~ \HMbar\cong\hfinfty \quad\text{for }Y,
\end{equation}
and
\begin{equation}\label{eq: iso 2}
\KHM\cong\hfkhat\cong\widehat{\mathit{ECK}} \quad\text{for }(Y,K),~ \SHM\cong\SFH\cong\mathit{SECH} \quad\text{for }(M,\ga);
\end{equation}
The hat and knot versions are naturally recovered by the sutured theories. Indeed, if $Y(1)=Y\setminus\operatorname{int}B^3$ and $\delta$ is a single oriented suture on $\partial Y(1)$, then
\begin{equation}\label{eq: defn of HM tilde}
\HMtilde(Y)=\SHM(Y(1),\delta).
\end{equation}
Likewise, if $M(K)=Y\setminus\operatorname{int}N(K)$ and $m_K$ is an oriented meridian of $K$, then
\begin{equation}\label{eq: defn of KHM}
\KHM(Y,K)=\SHM(M(K),m_K\cup(-m_K)).
\end{equation}

No general comparison with instanton Floer homology is presently known, except the computational results \cite{Scaduto2015instanton,lidman2020framed,alfieri2020framed,baldwin2019lspace,baldwin2022concordance2, LY2022integral1,LY2022integral2}. Kronheimer and Mrowka conjectured \cite[Conjecture 7.24]{kronheimer2010knots} that, over $\C$,
\begin{equation}\label{eq: iso instanton}
I^\sharp(Y)\cong\hfhat(Y;\C),~ \iKHI(Y,K)\cong\hfkhat(Y,K;\C),~ \iSHI(M,\ga)\cong\SFH(M,\ga;\C).
\end{equation}
As above, the first two isomorphisms are instances of the third. It is also worth noting that these isomorphisms may not hold with other coefficients, such as $\F_2$ \cite{bhat2023newtriangle,LY2025torsion}. 

The purpose of this paper is to approach \eqref{eq: iso instanton} at the chain level: under the homological hypothesis $H_2(M;\Z)=0$, from a compatible Heegaard diagram of $(M,\ga)$, we construct a differential on the chain complex $\SFC(M,\ga)$ of $\SFH(M,\ga)$ whose homology is $\iSHI(M,\ga)$ and compare its first-order term in Maslov grading with the holomorphic-disk differential on $\SFC(M,\ga)$. We explain the result in more detail as follows.

Given a balanced sutured manifold $(M,\ga)$, let\begin{equation}\label{eq: balanced sutured diagram}
    \cH = \big(\Sigma,\alpha = \{\alpha_1,\ldots,\alpha_r\},\beta = \{\beta_1,\ldots,\beta_r\}\big)
\end{equation}
be a \emph{compatible Heegaard diagram} of $(M,\ga)$ in the sense of \cite[Definition 2.11]{juhasz2006holomorphic}. That is, the manifold $M$ is obtained from $\Sigma\times I$ by attaching $2$-handles along $\al\times\{0\}$ and $\be\times \{1\}$, and $\ga$ is chosen to be $\partial \Sigma \times \{1/2\}$. We will refer $r$ as the \emph{size} of $\cH$.
Set
\[
\T_\alpha=\alpha_1\times\cdots\times\alpha_r,~ \T_\beta=\beta_1\times\cdots\times\beta_r\subset\operatorname{Sym}^r(\Sigma),
\]
and let
\begin{equation}\label{eq: generators}
\bfS(\cH)=\T_\alpha\cap\T_\beta
\end{equation}
be the set of generators of $\SFC(\cH)$. Writing $\pa_{\SFC,\cH}$ for the holomorphic-disk differential, we have
\[
\SFH(M,\ga)=H_*(\SFC(\cH),\pa_{\SFC,\cH}).
\]
The complex decomposes according to relative spin$^c$ structures on $(M,\ga)$. After orienting the attaching curves, the local intersection signs define a relative $\Z/2$-grading; the differential preserves the spin$^c$ decomposition and has odd parity. On each spin$^c$ summand this grading lifts to a relative Maslov grading by $\Z/2k$ for some $k\in \N$, and $\pa_{\SFC,\cH}$ has degree $-1$.

A compatible diagram is \emph{nice} if every component of $\Sigma\setminus(\alpha\cup\beta)$ disjoint from $\partial\Sigma$ is a bigon or a rectangle \cite[Definition 6.1]{juhasz2008floer}; this notion originates in the work of Sarkar--Wang \cite[Definition 3.1]{SW2010nice}. For a nice diagram, $\pa_{\SFC,\cH}$ over $\F_2$ is computed combinatorially by counting empty embedded bigons and rectangles.

The starting point for the present work is the following theorem of the first, second, and last authors \cite{BLY2020}; we recall its construction in \S \ref{Generators by disk decomposition}.
\bthm[{\cite[Theorem~1.1]{BLY2020}}]\label{thm: BLY result}
For every admissible Heegaard diagram $\cH$ compatible with $(M,\ga)$, we have
\[
\dim \iSHI(M,\ga)\leq |\bfS(\cH)|.
\]
\ethm

Our first main theorem promotes this generator bound to a chain-complex description of $\iSHI(M,\ga)$ and identifies the leading part of the new differential on a nice diagram.
\bthm\label{thm: main nice diagram}
Let $(M,\ga)$ be a balanced sutured manifold with $H_2(M;\Z)=0$, and let $\cH=(\Sigma,\alpha,\beta)$ be a compatible Heegaard diagram. There is a differential $\pa_{I,\cH}$ on the complex vector space $\SFC(\cH;\C)$ such that
\begin{equation}\label{eq: differential I homology}
H_*(\SFC(\cH;\C),\pa_{I,\cH})\cong\iSHI(M,\ga).
\end{equation}
The differential $\pa_{I,\cH}$ preserves the spin$^c$ decomposition and shift the relative $\Z/2$-grading.

If $\cH$ is nice, then, for some $N\geq 0$ depending on $\cH$,
\begin{equation}\label{eq: decomposition odd maslov main}
\pa_{I,\cH}=\sum_{i=0}^{N}\pa_{2i+1},
\end{equation}
where $\pa_{2i+1}$ lowers the Maslov grading by $2i+1$. Moreover, for all $\bfx,\bfy\in\bfS(\cH)$,
\begin{equation}\label{eq: diff if and only if}
\langle\pa_1\bfx,\bfy\rangle\neq 0\quad\Longleftrightarrow\quad \langle\pa_{\SFC,\cH}\bfx,\bfy\rangle\neq 0.
\end{equation}
\ethm
\bpf
Combine Construction~\ref{cons: Heegaard diagram} with Theorems~\ref{thm: restriction nice diagram} and~\ref{thm: d1 differential nice}; the combinatorial description of $\pa_{\SFC,\cH}$ is given by \cite[Theorems~3.3 and~3.4]{SW2010nice}.
\epf
\brem
The hypothesis $H_2(M;\Z)=0$ is used in the following three ways. 
\benum
\item Every compatible diagram is automatically admissible (cf.\ \cite[Corollary 3.2]{juhasz2006holomorphic}.)
\item The Maslov grading on each spin$^c$ summand is relative $\Z$-valued, rather than taking values in $\Z/2k$ for $k\in \N_+$ (cf.\ \cite[\S 8]{juhasz2006holomorphic}). 
\item Poincar\'e duality gives $H^1(M,\partial M;\Z)=0$; applied to each connected component, the cohomology exact sequence of the pair shows that its boundary is connected. Together with balancedness, this implies that $(M,\ga)$ is strongly balanced (cf.\ Definition \ref{defn: balanced sutured manifold}).
\eenu
\erem
The construction is not specific to instanton homology. The same argument in monopole Floer theory, now over $\F_2$, gives
\[
\dim\SHM(M,\ga;\F_2)\le \dim\SFH(M,\ga;\F_2)
\]
when $H_2(M;\Z)=0$. Although this inequality follows from \eqref{eq: iso 2}, the present proof does not depend on the analytic comparison underlying that isomorphism.

The result \eqref{eq: diff if and only if} does not by itself identify the homology of $\pa_1$: over $\C$, different nonzero coefficients on the same component of the differential can produce nonisomorphic homology groups. For compatible Heegaard diagrams arising from grid diagrams, sign assignments resolve this ambiguity.
\bthm\label{thm: main grid diagram}
In the setting of Theorem~\ref{thm: main nice diagram}, suppose
\[
\cH=(T^2\setminus\operatorname{int}N(O\cup X),\alpha,\beta)
\]
is obtained from a grid diagram $\bG=(T^2,\alpha,\beta,O,X)$ of a knot $K\subset S^3$ (cf.\ \cite[Definition 3.1.1]{OSS2015grid}), where
\[
r=|\alpha|=|\beta|=|O|=|X|>2.
\]
Then
\begin{equation}\label{eq: iso up to scalar}
H_*(\SFC(\cH;\C),\pa_1)\cong\wti{GH}(\bG;\C),
\end{equation}
where $\wti{GH}(\bG;\C)$ denotes the tilde version of grid homology (cf.\ \cite[Definitions 4.4.1 and 15.1.2]{OSS2015grid}).
\ethm
\bpf
This follows from Construction \ref{cons: grid diagram} and Theorems \ref{thm: restriction grid diagram}, \ref{thm: d1 differential grid}, and \ref{thm: homology of the first diff}.
\epf
\brem
The restriction to knots is essential to the present argument. The sign-assignment method of \cite{MOST2007grid} extends to an $l$-component link $L\subset S^3$, but
\[
H_2(S^3\setminus L;\Z)\cong\Z^{l-1}
\]
for $l>1$, so Theorem \ref{thm: main nice diagram} does not apply. For a general nice diagram, resolving the coefficient ambiguity in \eqref{eq: diff if and only if} is likewise expected to require the sign assignments of Ozsv\'ath--Stipsicz--Szab\'o \cite{OSS2014sign}. The assumption $r>2$ is only technical: no grid diagram with $r=1$ satisfies the convention that the $O$- and $X$-markings occupy distinct regions, while every size-two grid diagram represents the unknot and can be checked directly.
\erem

The Maslov decomposition of $\pa_{I,\cH}$ induces a filtration on the chain complex. Combining its associated spectral sequence with Theorem \ref{thm: main grid diagram} gives the main result this paper. Write
\begin{equation}\label{eq: W}
W=\C_{(0,0)}\oplus\C_{(-1,-1)},
\end{equation}
where the two subscripts record the relative $\Z/2$-grading and the Alexander grading, respectively, and write $W^{\otimes n}$ for its $n$-fold tensor power.
\bthm\label{thm: HFK no less than KHI}
Let $K\subset S^3$ be a knot. For every sufficiently large integer $n$, there is a spectral sequence
\begin{equation}\label{eq: main spectral sequence}
\hfkhat(S^3,K;\C)\otimes W^{\otimes n}\Longrightarrow\iKHI(S^3,K;\C)\otimes W^{\otimes n}.
\end{equation}
Here the orientation system for $\hfkhat$ is the one specified in \cite{AE15,Eftehkary2021sign}. The spectral sequence preserves the Alexander grading and its differentials have odd relative Maslov parity. In particular,
\begin{equation}\label{eq: main dim eq}
\dim \hfkhat(S^3,K;\F_2)\geq\dim \hfkhat(S^3,K;\C)\geq\dim \iKHI(S^3,K;\C).
\end{equation}
\ethm
\bpf
Choose a grid diagram $\bG$ of size $r$ and let $\cH$ be the associated Heegaard diagram. The comparison between grid homology and knot Floer homology gives
\begin{equation}\label{eq: multiple of two}
\wti{GH}(\bG;\C)\cong\hfkhat(S^3,K;\C)\otimes W^{\otimes(r-1)};
\end{equation}
see \cite[Theorem~3.10]{Sarkar2011sign}, \cite[Proposition~9.2]{juhasz2010polytope}, and \cite[Theorem~4.6.15]{OSS2015grid}. For a knot there is a unique weak equivalence class of sign assignments. Equivalently, one may combine \cite[Theorem~1.1]{Eftehkary2021sign} with \cite[Lemma~2.8]{Sarkar2011sign} and check that the true and false sign assignments of \cite[Remark~2.1]{Eftehkary2021sign} lie in the same weak equivalence class. On the instanton side, \cite[Lemma~3.2 and Proposition~3.5]{kronheimer2010instanton} give
\begin{equation}\label{eq: multiple of two KHI}
\iSHI(M,\ga)\cong\iKHI(S^3,K)\otimes W^{\otimes(r-1)}.
\end{equation}
By Theorems~\ref{thm: main nice diagram} and~\ref{thm: main grid diagram}, the Maslov grading filters $(\SFC(\cH;\C),\pa_{I,\cH})$, and its first nontrivial page is
\[
H_*(\SFC(\cH;\C),\pa_1)\cong\wti{GH}(\bG;\C).
\]
Equations~\eqref{eq: multiple of two} and~\eqref{eq: multiple of two KHI} yield \eqref{eq: main spectral sequence} with $n=r-1$; arbitrary sufficiently large $n$ are obtained by grid stabilization. The spin$^c$ decomposition is the Alexander grading up to an overall shift, so the grading assertions follow from Theorem~\ref{thm: main nice diagram}. Finally, the first inequality in \eqref{eq: main dim eq} follows from the universal coefficient theorem, and the second follows by comparing the dimensions of the pages in the spectral sequence.
\epf

Because $W$ has two nonzero Alexander-graded summands, Theorem~\ref{thm: HFK no less than KHI} gives a total-rank inequality but does not immediately give an inequality in each Alexander grading. Nevertheless, the theorem is sharp whenever the mod-$2$ knot Floer homology has the smallest rank permitted by its graded Euler characteristic. In particular, we have the following corollary.
\bcor
Let $K\subset S^3$ be a knot satisfying
\[
\dim \hfkhat(S^3,K;\F_2)=\|\Delta_K(t)\|,
\]
where $\|\Delta_K(t)\|$ is the sum of the absolute values of the coefficients of the Alexander polynomial. Equivalently, each Alexander-graded summand of $\hfkhat(S^3,K;\F_2)$ is supported in a single relative $\Z/2$-grading. This condition holds, for example, for Heegaard Floer L-space knots and quasi-alternating knots. Then the spectral sequence in Theorem \ref{thm: HFK no less than KHI} collapses.
\ecor
\bpf
The graded Euler-characteristic formula for instanton knot homology \cite[Theorem~1.1]{kronheimer2010knots} (see also \cite{Lim2009}) and \eqref{eq: main dim eq} give
\[
\|\Delta_K(t)\|=\dim \hfkhat(S^3,K;\F_2)\geq\dim \iKHI(S^3,K;\C)\geq\|\Delta_K(t)\|.
\]
Thus every inequality is an equality, and the source and target of \eqref{eq: main spectral sequence} have the same total dimension. Hence all higher differentials vanish.
\epf

Two natural extensions remain for future study. The first is a minus-version spectral sequence
\[
\hfkminus(S^3,K)\Longrightarrow\KHI^-(S^3,K),
\]
in the setting of \cite{ozsvath2004holomorphicknot,li2019direct}; see also Remark \ref{rem: KHI minus}. Together with \cite{baldwin2019lspace,LY2021large}, such a refinement would imply that Heegaard Floer L-space knots are also instanton L-space knots. The second is described in \S \ref{sec: Further direction}, which discusses a possible approach to showing the collapse result for \eqref{eq: main spectral sequence}:
\[
\hfkhat(S^3,K)\cong\iKHI(S^3,K)
\]
for every knot $K\subset S^3$. Together with the study on the minus version and the surgery formula \cite{LY2022integral1,LY2022integral2}, we would ultimately obtain
\[
\hfhat(S_r^3(K))\cong I^\sharp(S_r^3(K))
\]
over the complex field $\C$ for any surgery slope $r\in\Q$.
\begin{notation}\label{not: set}
We use the following convention throughout the paper.
\benum
    \item For $n\in\Z_+$, we write $\un{n}=\{1,\ldots,n\}$.
    \item Given any symbol $x\in\{0,1,2,+\}$, we write $\vec{x}=(x,\ldots,x)$.
    \item Let $I=[0,1]$ denote the interval. For a submanifold $X\subset Y$, let $N(X)$ be the regular neighborhood of $X$ in $Y$.
    \item All sutured instanton homology groups and all instanton chain complexes in this paper are taken over $\C$. We write $\dim$ when the field is clear from context, which is either $\C$ or $\F_2=\Z/2$.
\eenu
\end{notation}

\begin{org}
This paper is organized into three parts. Part \ref{part: overview} provides an overview of the proofs of the main theorems and reduces them to several key results. Part \ref{part: Construction of the differential} and Part \ref{part: Computation of the differential} present the construction and computation of the differential for the main theorems, respectively, corresponding to \S \ref{sec: Construction of the differential} and \S \ref{sec: Compuatation of the differential} in Part \ref{part: overview}. At the beginning of each part, we also provide an outline of its organization to guide the reader through the structure and contents presented therein.
\end{org}

\begin{ack}
The authors thank Peter Kronheimer, Tom Mrowka, Ian Zemke, Ciprian Manolescu, and Sucharit Sarkar for helpful conversations. The last author was partially supported by Simons Collaboration Grant \#271133 from Peter Kronheimer and is also grateful to Yi Liu for the invitation to BICMR, Peking University, during the preparation of this paper.
\end{ack}

\part{Overview}\label{part: overview}
In this part, we provide an overview of the paper and highlight the main ideas. We reduce the proofs of the main theorems to several key results that will be established in the subsequent parts of the paper.

\S \ref{sec: Preliminary results} compiles results from other sources regarding sutured instanton homology $\iSHI$ and reviews the proof of Theorem \ref{thm: BLY result} from \cite{BLY2020}. In the latter, we introduce basic notation that will be crucially used later in the paper.

\S \ref{sec: Construction of the differential} sketches the construction of the differential in the main theorems, while \S \ref{sec: Compuatation of the differential} sketches the computation of the differential. The section titles correspond to those of the corresponding parts of the paper, where detailed proofs of the key results are provided.

\S \ref{sec: Further direction} outlines a tentative strategy aimed at showing that the spectral sequence in Theorem \ref{thm: main grid diagram} collapses, which would imply that
\[
\hfkhat(S^3, K; \mathbb{C})\cong \iKHI(S^3, K).
\]

\section{Preliminary results}\label{sec: Preliminary results}
In this section, we collect preliminary results that are either established in the literature or well-known to experts. We provide brief proofs of some of these results, in particular Theorem \ref{thm: BLY result}.
\subsection{Review of two sutured homologies}\label{subsec: Review of sutured instanton homology}
In this subsection, we collect properties of sutured instanton homology $\iSHI$ and sutured (Heegaard) Floer homology $\SFH$, assuming that the reader is familiar with their definitions: $\iSHI$ via closures and $\SFH$ via Heegaard diagrams. For further details on the constructions underlying $\iSHI$, we refer the reader to \S \ref{subsec: review about closures} and \cite[\S 4.1]{TY2026infinity}.

\bdefn[{\cite[Definition 2.2]{juhasz2006holomorphic}, \cite[Definition 3.5]{juhasz2008floer}}]\label{defn: balanced sutured manifold}
A \emph{balanced sutured manifold} $(M, \gamma)$ consists of a possibly disconnected, oriented, compact 3-manifold $M$ with non-empty boundary, together with a closed, oriented 1-submanifold $\gamma$ of $\partial M$. We fix an annular neighborhood
\[ A(\gamma) \cong [-1, 1] \times \gamma \]
of $\gamma \subset \partial M$ and let
\[ R(\gamma) = \partial M \setminus \operatorname{int}(A(\gamma)). \]
We require these to satisfy the following properties:
\begin{enumerate}
    \item Neither $M$ nor $R(\gamma)$ has a closed component.
    \item If $\partial A(\gamma) = -\partial R(\gamma)$ is oriented in the same way as $\gamma$, then the components of $R(\gamma)$ must admit a \emph{canonical orientation}, whose induced orientation on $\partial R(\gamma)$ agrees with the given one.
    \item We write $R(\gamma) = R_+(\gamma) \sqcup R_-(\gamma)$, where $R_+(\gamma)$ consists of the connected components of $R(\gamma)$ whose canonical orientation coincides with the orientation induced on $\partial M$ from $M$.  Then $\chi(R_+(\gamma)) = \chi(R_-(\gamma))$. \label{i: balanced condition}
\end{enumerate}
The condition $\chi(R_+(\gamma)) = \chi(R_-(\gamma))$ is what makes $(M,\gamma)$ balanced. If in fact we have \[ \chi(R_+(\gamma) \cap F) = \chi(R_-(\gamma) \cap F) \] for every component $F \subset \partial M$, then $(M, \gamma)$ is termed \emph{strongly balanced}.
\edefn

\brem
In this paper, we generally regard $R_\pm(\gamma)$ as subsurfaces of $\partial M$ whose union is the entire boundary $\partial M$ and whose intersection is $\gamma$. With this convention, we have
\[ \partial R_+(\gamma) = -\partial R_-(\gamma) = \gamma. \]
We will not further discuss this distinction.
\erem
We first consider the naturality results for $\iSHI$ and $\SFH$. We review the construction of closures for $\iSHI$ in \S \ref{subsec: review about closures}.
\begin{notation}[{\cite[Notation 4.4]{TY2026infinity}}]\label{not: SHI}
    From \cite[Theorem 1.18 and Definition 9.18]{BS2015naturality}, we denote by $\SHI(M,\ga)$ the projectively transitive system of $\mathbb{Z}/2$-graded, finitely generated $\mathbb{C}$-modules $SHI(\sD)$ associated to all marked odd closures $\sD$, which is referred to as the \emph{twisted version of sutured instanton homology}. Note that there is no canonical absolute $\mathbb{Z}/2$-grading; only a relative $\mathbb{Z}/2$-grading is defined, as discussed in \cite[\S 2.6]{kronheimer2010instanton}.

Typically, the notation $\iSHI(M,\ga)$ refers to the isomorphism class of the $\mathbb{Z}/2$-graded $\mathbb{C}$-modules $\iSHI(\sD)$ over all odd closures and marked odd closures $\sD$. Although the associated bundle sets may differ, the corresponding modules are still isomorphic. In this paper, however, whenever we write $\iSHI(M,\ga)$, we fix a marked odd closure and suppress it from the notation. Thus, $\iSHI(M,\ga)$ denotes an actual $\mathbb{C}$-module, and linear maps between such modules are well-defined rather than defined only up to multiplication by units in $\mathbb{C}$. Moreover, $\iSHI(M,\ga)$ carries a $\mathbb{Z}/2$-grading.

Finally, there is an isomorphism preserving the relative $\mathbb{Z}/2$-gradings,
\[
\SHI(M,\ga)\cong \iSHI(M,\ga).
\]
Furthermore, all equalities and maps involving $\SHI$ induce corresponding ones involving $\iSHI$ that are well-defined up to multiplication by units in $\mathbb{C}$.

\end{notation}
\begin{notation}
The naturality of $\SFH(M,\ga)$ over $\mathbb{Z}$ was established by Abouzaid--Manolescu \cite{AM2025sign} by considering strongly admissible Heegaard diagrams $\cH$ compatible with $(M,\ga)$ with homological coupled Spin structure; see also \cite{Juhasz2012,Gartner2023naturality} for weaker versions of this result. Namely, $\SFH$ is a transitive system of Maslov-graded $\mathbb{Z}$-modules. It can also be regarded as an actual Maslov-graded module by taking the colimit of this transitive system. Indeed, the naturality result also holds on the chain-level and we write $\SFC$ for the chain complex of $\SFH$. By the universal coefficient theorem, we can also consider it over an arbitrary coefficient ring.
\end{notation}
Then we provide basic properties of $\iSHI$ and $\SFH$.
\blem\label{lem: disjoint union}
Suppose that $(M,\ga)$ is the disjoint union of two balanced sutured manifolds $(M_i,\ga_i)$ for $i=1,2$. Then $(M,\ga)$ is itself a balanced sutured manifold by Definition \ref{defn: balanced sutured manifold}, and we have\begin{equation}\label{eq: disjoint union}
    \iSHI(M,\ga)\cong \iSHI(M_1,\ga_1)\ot \iSHI(M_2,\ga_2).
\end{equation}The same result holds for $\SFH$ with coefficients in any field. Moreover, the isomorphism \eqref{eq: disjoint union} is compatible with the cobordism maps if we instead work with $\SHI(M,\ga)$.
\elem
\bpf
The isomorphism for $\iSHI$ is the instanton analogue of \cite[Proposition 6.5]{kronheimer2010knots}. The proof there shows that the closures defining the left- and right-hand sides of \eqref{eq: disjoint union} are related by excision cobordisms. Therefore, the isomorphism is compatible with the cobordism maps. The isomorphism for $\SFH$ follows from standard facts about Heegaard diagrams and the K\"{u}nneth formula.
\epf

\blem[{\cite[Lemma 3.4]{BLY2020} and \cite[Proposition 9.18]{juhasz2006holomorphic}}]\label{lem: not taut}
Suppose $(M,\ga)$ is a balanced sutured manifold. If $R_\pm(\ga)$ is either compressible or not Thurston norm-minimizing in $H_2(M,\ga;\Z)$, then both $\iSHI(M,\ga)$ and $\SFH(M,\ga)$ vanish.
\elem

\brem\label{rem: irreducible}
From \cite[Definition 9.17]{juhasz2006holomorphic}, we say that $(M,\ga)$ is \emph{taut} if $M$ is irreducible and $R_\pm(\ga)$ are incompressible and Thurston-norm minimizing. By \cite[Theorem 1.4]{juhasz2008floer} and \cite[Theorem 7.12]{kronheimer2010knots}, tautness implies the nonvanishing of both $\SFH$ and $\iSHI$, although we do not need these results in this paper. If $M$ is reducible, then since $\pa M\neq \varnothing$, we can write $M=Y\# M^\p$, where $Y$ is a closed $3$-manifold and $\ga$ is a suture on $\pa M^\p$. We can then apply the connected sum formula
\[
\iSHI(Y\# M^\p,\ga)\cong \iSHI(Y\bs \inr B^3,S^1)\otimes \iSHI(M^\p,\ga)
\]
from \cite[Remark 1.6]{li2018contact}, whose proof relies on Lemma \ref{lem: S2 times I} below, and apply the relevant vanishing or nonvanishing results to $(M^\p,\ga)$. Here we use the fact that \[\iSHI(Y\bs \inr B^3,S^1)\cong I^\sharp(Y)\neq 0\]for any irreducible $Y$, from \cite[Proposition 2.1]{DS25instanton} applied to the admissible pair $(Y\#T^3,w)$ where $w$ is dual to an $S^1$ factor in the $T^3$ summand.
\erem
\brem\label{rem: compressible surface}
For a balanced sutured manifold $(M,\ga)$, if $(\pa M,\ga)$ is not $(S^2,S^1)$ and some component $\ga_0 \subset \ga$ bounds a disk $D_0 \subset \pa M$, then $D_0$ provides a compressing disk for either $R_+(\ga)$ or $R_-(\ga)$, and so both $\iSHI(M,\ga)$ and $ \SFH(M,\ga)$ vanish by Lemma \ref{lem: not taut}.  This applies, for example, when $\pa M\cong S^2$ and $\ga$ has more than one component.
\erem
\blem\label{lem: SHI balls}
Suppose that $(M,\ga)$ is a disjoint union of sutured $3$-balls. Then $\iSHI(M,\ga)\neq 0$ if and only if $\ga$ is connected on each component of $\pa M$. The same statement holds for $\SFH(M,\ga)$ with coefficients in any coefficient ring $\bK$.
\elem
\bpf
We first assume that $M$ is connected. Since $(B^3,S^1)$ is a product sutured manifold as in \cite[Example 2.5]{juhasz2006holomorphic}, it follows from the definition of $\iSHI$ (see \cite[Remark after Definition 7.10]{kronheimer2010knots}) that $\iSHI(B^3,S^1)\cong \mathbb{C}$. On the other hand, if $M\cong B^3$ and $\gamma$ is disconnected, then $\iSHI(M,\ga)=0$ by Lemma \ref{lem: not taut} and Remark \ref{rem: compressible surface}. The general case, where $M$ may be disconnected, then follows immediately from Lemma \ref{lem: disjoint union}.

For $\SFH$, the result follows from \cite[Proposition 9.4]{juhasz2006holomorphic} on product sutured manifolds, together with Lemmas \ref{lem: disjoint union} and \ref{lem: not taut} and Remark \ref{rem: compressible surface}.
\epf
\blem[]\label{lem: S2 times I}
We have $\dim \iSHI(S^2\times I,S^1\times \partial I)=2$.
\elem
\bpf
This is a special case of \cite[Lemma 4.14]{BS2016instanton} with $k=0,n=2$. See also \cite[Formula (17)]{BS2016instanton}.
\epf

Next we focus on the surface grading of $\SHI(M,\ga)$, which was first introduced by Kronheimer--Mrowka in \cite[\S 7]{kronheimer2010knots} and \cite[\S 2.5]{kronheimer2010instanton}. The independence of the auxiliary choices involved in its construction was established by Li \cite{li2019direct} and Ghosh--Li \cite{li2019decomposition}. See also Wang \cite[\S 4.2.4]{wang2020cosmetic} for alternative proofs. For now we recall the inputs for the surface grading and its key properties; we will review the topological construction of the surface grading in \S \ref{subsec: review about closures}.

\bdefn[{\cite[Definition 2.26]{li2019decomposition}}]\label{defn: admissible surface}
Suppose $(M,\ga)$ is a balanced sutured manifold. A surface $S\subset (M,\ga)$ is called \emph{(strongly) admissible} if \benum
    \item it is a properly embedded, oriented surface in generic position;
    \item it is possibly disconnected and can have closed components, as long as these closed components are not spheres;
    \item each component of $\pa S$ intersects $\ga$ nontrivially and transversely;
    \item and the integer \begin{equation}\label{eq: c(S)}
        c(S)=\frac{1}{2}|\pa S\cap \ga|-\chi(S)
    \end{equation}is even, where $|\pa S\cap \ga|$ is the geometric intersection number.\label{i:c(S) is even}
\eenu 
If the last condition is dropped, then we say $S$ is \emph{weakly admissible}. Note that all components of a weakly admissible surface are also weakly admissible.
\edefn
\brem\label{rem: admissible}
We add the condition about sphere components simply because many results in \cite[\S 4.3.4]{wang2020cosmetic} need that assumption. We use condition \eqref{i:c(S) is even} as a technical assumption for the construction of the grading in sutured instanton theory, where it is needed to extend the surface $S$ to a closure of $(M,\ga)$. We will also construct gradings for weakly admissible surfaces by stabilizations and renormalizations.
\erem

The relevant properties of surface grading are in the following lemma, where we rescale the original grading from \cite{li2019decomposition} by a factor of $2$ for convenience, so that it can eventually be related to the eigenvalues of the $\mu$-operators in instanton homology.

\blem[{\cite[Proposition 4.7]{TY2026infinity}}]\label{lem: grading properties SHI}
Suppose $(M,\ga)$ is a balanced sutured manifold, and suppose $S$ is a weakly admissible surface as in Definition \ref{defn: admissible surface}. Then there exists a grading on $\SHI(M,\ga)$ indexed by $\la\in\Z$, called the \emph{$S$-grading} or the surface grading, satisfying the following properties. \benum
    \item\label{g1} The grading is supported in $c(S)+2\Z$, where $c(S)$ is the quantity \eqref{eq: c(S)}. In particular, the grading associated to an admissible surface is supported in $2\Z$. Multiple weakly admissible surfaces induce a multi-grading.
    \item\label{g2} Let the minus sign denote a manifold with orientation reversed. Then we have
    \begin{align*}
    \SHI(M,\ga,-S,\la)&=\SHI(M,\ga,S,-\la), \\
    \SHI(M,-\ga,S,\la)&\cong \SHI(M,\ga,S,-\la), \\
    \SHI(-M,\ga,S,\la)&\cong \Hom(\SHI(M,\ga,S,\la),\C),
    \end{align*}
    where the isomorphisms are canonical and homogenous with respect to the relative $\Z/2$-gradings.
    \item\label{g3} If $(M,\ga)$ is strongly balanced and if $S'$ is another weakly admissible surface with \[[S',\pa S']=[S,\pa S]\in H_2(M,\pa M;\Z),\]then they define the same relative grading. More precisely, we have\[\SHI(M,\ga,S',\la)=\SHI(M,\ga,S,\la+r(S',t)-r(S,t)),\]where $r(S,t)$ is the rotation number from \cite[Definition 3.8]{juhasz2008floer}.  This rotation number depends on some choice of trivialization $t$, but the difference $r(S',t)-r(S,t)$ does not.
    
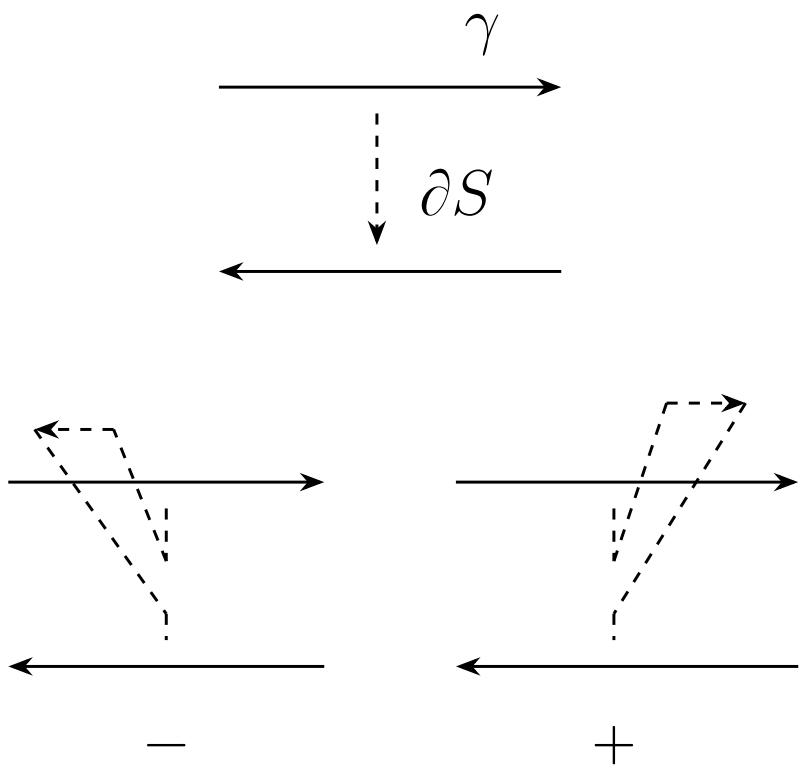
\begin{figure}[htbp]
\centering
\resizebox{0.35\textwidth}{!}{%
\begin{circuitikz}
\tikzstyle{every node}=[font=\LARGE]
\draw [->, >=Stealth] (6.5,12.5) -- (9.75,12.5);
\draw [->, >=Stealth] (9.75,10.75) -- (6.5,10.75);
\draw [->, >=Stealth, dashed] (8,12.25) -- (8,11);
\draw [->, >=Stealth] (4.5,8.75) -- (7.5,8.75);
\draw [->, >=Stealth] (7.5,7) -- (4.5,7);
\draw [->, >=Stealth] (8.75,8.75) -- (12,8.75);
\draw [->, >=Stealth] (12,7) -- (8.75,7);
\draw [->, >=Stealth, dashed] (10.75,9.5) -- (11.5,9.5);
\draw [dashed] (6,8.5) -- (6,8);
\draw [->, >=Stealth, dashed] (5.5,9.25) -- (4.75,9.25);
\draw [dashed] (4.75,9.25) -- (6,7.5);
\draw [dashed] (6,7.5) -- (6,7.25);
\draw [dashed] (10.25,8.5) -- (10.25,8);
\draw [dashed] (10.25,8) -- (10.75,9.5);
\draw [dashed] (11.5,9.5) -- (10.25,7.5);
\draw [dashed] (10.25,7.5) -- (10.25,7.25);
\node [font=\LARGE] at (8.75,11.5) {$\partial S$};
\node [font=\LARGE] at (6,6.25) {$-$};
\node [font=\LARGE] at (10.25,6.25) {$+$};
\node [font=\LARGE] at (9,13) {$\ga$};
\draw [dashed] (6,8) -- (5.5,9.25);
\end{circuitikz}
}%
\caption{The positive ($+$) and negative ($-$) stabilizations of the surface $S$ near the dashed boundary $\partial S$.\label{fig:stabilization}}
\end{figure}

    For any balanced $(M, \ga)$, which may or may not be strongly balanced, suppose $S'$ is obtained from $S$ by $p_+$ many positive stabilizations and $p_-$ many negative stabilizations (cf.\ \cite[Definition 3.1]{li2019direct} and Figure \ref{fig:stabilization}). Then $S'$ is still weakly admissible and we have \[\SHI(M,\ga,S',\la) = \SHI(M,\ga,S,\la-p_++p_-).\]
    \item\label{g4} If $S$ has multiple components $\{S_q\}_{q\in\un{p}}$ for $p\in\Z_+$, then we have \[\SHI(M,\ga,S,\la)=\bigoplus_{\substack{\vec{\la}=(\la_1,\ldots,\la_p)\in\Z^p\\\la=\sum_{q=1}^p\la_q}}\SHI(M,\ga,\{S_{q}\}_{q\in\un{p}},\vec{\la}).\]
    \item\label{g5} 
    If $|\la|>c(S)$, then $\SHI(M,\ga,S,i)=0$.
    \item\label{g6} If $S$ has no closed components and defines a sutured manifold decomposition \[(M,\ga)\overset{S}{\rightsquigarrow}(M',\ga'),\] then
\[
\SHI(M,\ga,S,c(S))\cong\SHI(M',\ga').
\]
\eenu
\elem
Finally, we consider the analogous surface grading on $\SFC(\cH)$ following \cite[Definition 3.8]{juhasz2008floer} and \cite[Definition 4.7]{LY2021enhanced}.

\bcons[Surface grading]\label{cons: surface grading}
Suppose $(M,\ga)$ is a strongly balanced sutured manifold with a metric on $M$. Let $v_0$ be a vector field on $\pa M$ that points out along $R_+(\ga)$ and in along $R_-(\gamma)$, and is tangent to $\partial M$ along $\ga$. Let $v_{0}^\perp$ be the oriented $2$-plane field on $\pa M$ perpendicular to $v_{0}$, using the orientation and the metric on $M$. From \cite[Proposition 3.4]{juhasz2006holomorphic} and the strongly balanced condition, we know $v_{0}^\perp$ can be trivialized. Let $t$ be a trivialization of $v_{0}^\perp$. 

Given a weak admissible surface $S$ in $(M,\ga)$ as in Definition \ref{defn: admissible surface} and $\fs\in\spinc(M,\ga)$, we define the relative Euler class $c_1(\fs,t)\in H^2(M,\pa M;\Z)$ and the rotation number $r(S,t)$ from \cite[Definitions 3.7 and 3.8]{juhasz2008floer}. Then for $\la\in\Z$, we define\begin{equation}\label{eq: grading}
\SFC(M,\ga,S,\la)=\bigoplus_{\substack{\fs\in \spinc(M,\ga)\\-r(S,t)-\langle c_1(\fs,t),[S,\pa S]\rangle =\la}}\SFC(M,\ga,\fs),
\end{equation}which is independent of $t$ by the proof of \cite[Lemma 3.10]{juhasz2008floer}. 
\econs
\blem[{\cite[Propositions 4.9 and 4.10]{LY2021enhanced}}]\label{lem: grading properties SFC}
Suppose that $(M,\ga)$ is a strongly balanced sutured manifold, and let $S$ be a weakly admissible surface. Then the grading constructed in Construction \ref{cons: surface grading} satisfies the properties in Lemma \ref{lem: grading properties SHI} after replacing $\SHI$ with $\SFC$.
\elem
\bpf
Note that from \cite[Lemma 3.9 (1)]{juhasz2008floer} (the second case in the lemma does not happen due to the third condition in the definition of a weakly admissible surface), our $c(S)$ relates to $c(S,t)$ in \cite[Definition 3.8]{juhasz2008floer} by \[c(S)=-c(S,t)-r(S,t).\]

Property \eqref{g1} follows from \cite[Lemma 3.13]{juhasz2010polytope},\begin{equation}\label{eq: chern factor 2}
    c_1(\fs_1,t)-c_1(\fs_2,t)=2(\fs_1-\fs_2),
\end{equation} and the nontriviality in the $\la=c(S)$ grading from \cite[Lemmas 3.10 and 5.5]{juhasz2008floer}.

The first identification of Property \eqref{g2} follows from the facts that \[r(-S,t)=-r(S,t)\aand [-S,\pa(-S)]=-[S,\pa S]\in H_1(M,\pa M;\Z).\]The two isomorphisms follow from the fact that if $(\Sigma,\al,\be)$ is a balanced diagram of $(M,\ga)$, then $(-\Sigma,\be,\al)$ and $(\Sigma,\al,\be)$ are balanced diagrams of $(M,-\ga)$ and $(-M,\ga)$, respectively (cf.\ \cite[Propositions 3.7 and 3.9]{ozsvath2004holomorphicknot} for the knot case).

Property \eqref{g3} follows directly from the definition, and the case of stabilizations follows from \cite[Proposition 4.10]{LY2021enhanced}. 

Property \eqref{g4} follows from the fact that the relative Euler class and the rotation number are both additive on components. 

Property \eqref{g5} follows from the adjunction inequality from \cite[Theorem 2]{juhasz2010polytope} and from property \eqref{g2}. 

Property \eqref{g6} follows from \cite[Lemmas 3.10 and 5.5]{juhasz2008floer}.
\epf
\subsection{Generators by disk decomposition}\label{Generators by disk decomposition}
In this subsection, we review some details from the proof of Theorem \ref{thm: BLY result} in \cite[\S 3]{BLY2020}, with slight modifications adapted to our purposes. The notation introduced in this subsection will be used throughout the paper, particularly the integers $k$ and $l$.

Suppose that $(\un{M},\un{\ga})$ is a balanced sutured manifold with a compatible Heegaard diagram $\un{\cH}=(\un{\Sigma},\al,\be)$ as in \eqref{eq: balanced sutured diagram}. (Here $\un{M}$ and $\un{\ga}$ are underlined because we reserve $(M,\ga)$ below for the sutured manifold obtained after a surface decomposition.) At this stage, we do not need to assume that $H_2(\un{M};\mathbb{Z})=0$ or that $\un{\cH}$ is admissible; these assumptions will be imposed later.

Let $\{\cD_i\}_{i\in\un{k}}$ be the closures of the components of $\un{\Sigma}\backslash(\al\cup\be)$ that are disjoint from $\partial \un{\Sigma}$, where $k$ is the number of such components and $\un{k}=\{1,\ldots,k\}$ as in Notation \ref{not: set}. We refer to these $\cD_i$ as \emph{regions}, and choose a basepoint $p_i$ in the interior of each $\cD_i$.

We now choose two collections of properly embedded arcs on $\un{\Sigma} \setminus (\alpha \cup \beta \cup N(\{p_i\}_{i\in\un{k}}))$,
\begin{itemize}
\item $\{\de_i\}_{i\in\un{h}}$, with endpoints on $\partial\un{\Sigma}$; and
\item $\{\de_i'\}_{i\in\un{h'}}$, with endpoints on $\partial N(\{p_i\}_{i\in\un{k}})$;
\end{itemize}
such that
\begin{equation}\label{eq: deformation retracts}
    \un{\Sigma}\bs\left(\{p_i\}_{i\in\un{k}}\cup\{\de_i\}_{i\in\un{h}}\cup \{\de_i'\}_{i\in\un{h}'}\right)
\end{equation}
deformation retracts onto $\al\cup\be$. Define
\begin{equation}\label{eq: define M ga}
    \Sigma=\un{\Sigma}\bs\{\de_i\}_{i\in\un{h}}\aand\cH=(\Sigma,\al,\be),
\end{equation}
and let $(M,\ga)$ be the balanced sutured manifold determined by $\cH$ as in \cite[Definition 2.8]{juhasz2006holomorphic}. We also use $\{p_i\}_{i\in\un{k}}$ and $\{\delta'_i\}_{i\in\un{h'}}$ to denote the images of the $p_i$ and $\delta'_i$ on $\Sigma$.

Since each $\de_i\times I\subset\un{\Sigma}\times I\subset \un{M}$ is homeomorphic to a disk and its boundary intersects $\un{\ga}$ transversely at two points on $\partial\un{M}$, it is a \emph{product disk}. We know that $(M,\ga)$ is obtained from $(\un{M},\un{\ga})$ by a sequence of product disk decompositions
\begin{equation} \label{eq:initial disk decomposition}
(\un{M},\un{\ga})\overset{\Delta}{\leadsto}(M,\ga)
\end{equation}
along $\Delta=\{\de_i\times I\}_{i\in\un{h}}$. Conversely, $(\un{M},\un{\ga})$ can be recovered from $(M,\ga)$ by attaching contact $1$-handles as in \cite[Figure 1]{JZ2018contact}. From Lemma \ref{lem: grading properties SHI} \eqref{g1}\eqref{g5}\eqref{g6} and Lemma \ref{lem: grading properties SFC}, we have
\begin{equation}\label{eq: 1 handle id}
    \iSHI(M,\ga)\cong \iSHI(\un{M},\un{\ga})\aand \SFC(M,\ga)\cong \SFC(\un{M},\un{\ga}).
\end{equation}
Here we note that product disks satisfy $c=0$ in \eqref{eq: c(S)}. Therefore, it suffices to focus on $(M,\ga)$. We also note that $\un{\cH}$ is a nice diagram if and only if $\cH$ is a nice diagram, and that $H_2(\un{M};\mathbb{Z})=0$ if and only if $H_2(M;\mathbb{Z})=0$.

We now construct a tangle
\[
T=T_1\cup\cdots\cup T_k\subset M,
\]
where the $i$-th component is given by $T_i=p_i\times I\subset \Sigma\times I$ for each $i\in\un{k}$. Each component $T_i$ has one endpoint on $R_+(\ga)$ and the other on $R_-(\ga)$, so $T$ is a \emph{vertical tangle} in the sense of \cite[Definition 1.1]{xie2019tangle}. Orient $T_i$ from $R_+(\ga)$ to $R_-(\ga)$ and denote by $m_i$ the oriented meridian of $T_i$. Define
\begin{equation}\label{eq: M T}
    (M_T,\ga_T)=\big(M\bs \inr N(T),\ga\cup\bigcup_{i=1}^km_i\big),\quad
    \Sigma_T=\Sigma\bs\bigcup_{i=1}^kN(p_i),
\end{equation}
and observe that $(\Sigma_T,\al,\be)$ is a compatible Heegaard diagram for $(M_T,\ga_T)$.

Let $(M_T',\gamma_T')$ be obtained from $(M_T,\gamma_T)$ by decomposition along the product disks $\Delta' = \{\delta_i'\times I\}_{i\in\un{h'}}$. From a similar argument as in \eqref{eq: 1 handle id}, we have
\begin{equation}\label{eq: 1 handle id 2}
    \iSHI(M_T',\ga_T')\cong \iSHI(M_T,\ga_T)\aand \SFC(M_T',\ga_T')\cong \SFC(M_T,\ga_T).
\end{equation}
Morever, the triple
\[ \left(\Sigma_T' = \Sigma_T \setminus \bigcup_{i=1}^{h'} N(\delta_i'), \alpha,\beta\right) \]
is a compatible Heegaard diagram for $(M_T',\ga_T')$, and $\Sigma_T'$ now deformation retracts onto $\alpha \cup \beta$.

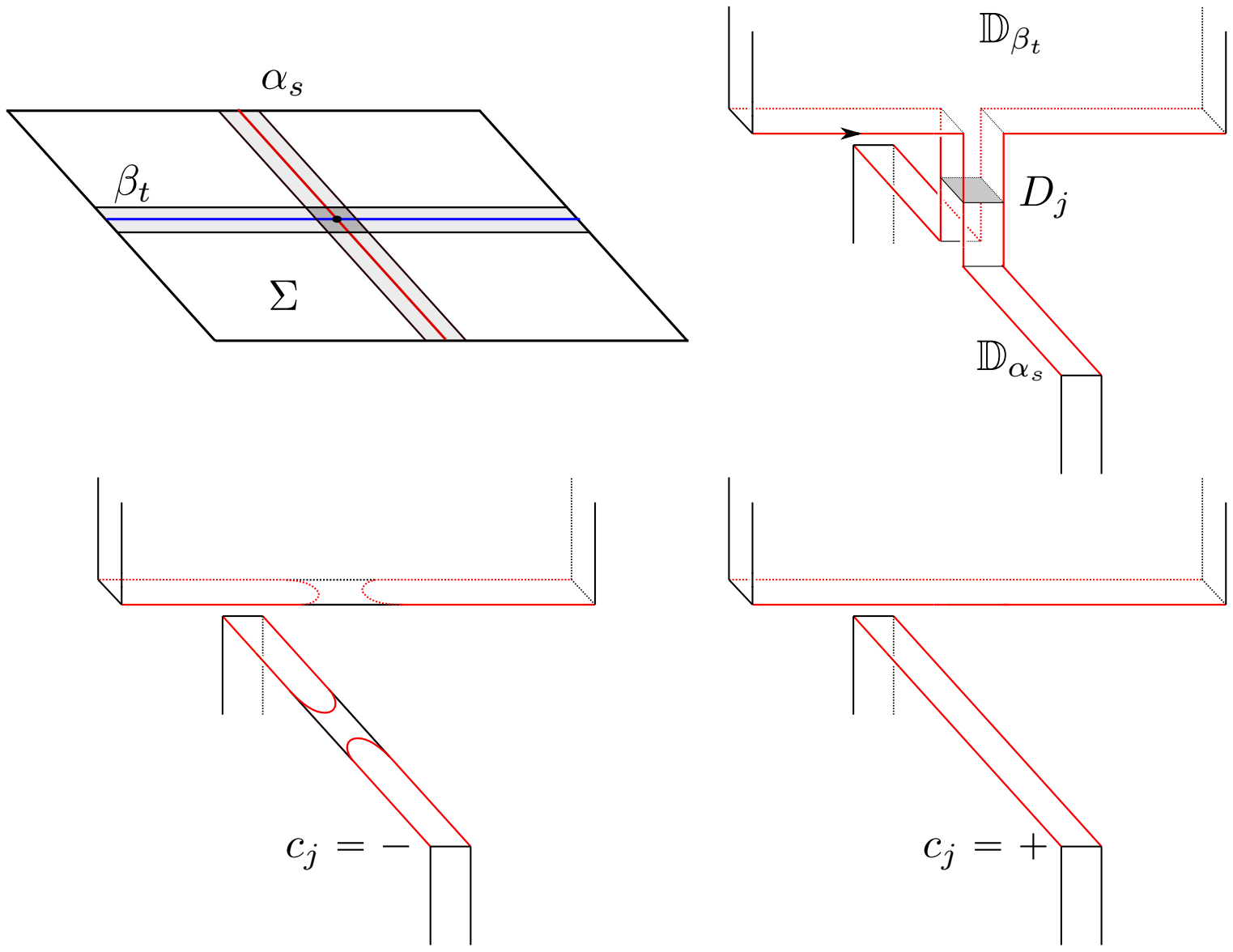
\begin{figure}[htbp]
\labellist
\small \hair 2pt
\pinlabel $\alpha_s$ at 85 265
\pinlabel $\beta_t$ at 39 234
\pinlabel $\Sigma$ at 85 200
\pinlabel $\bD_{\beta_t}$ at 308 280
\pinlabel $\bD_{\alpha_s}$ at 308 180
\pinlabel $D_j$ at 318 230
\pinlabel $c_j=-$ at 105 30
\pinlabel $c_j=+$ at 300 30
\endlabellist
\centering
\includegraphics[width=10cm]{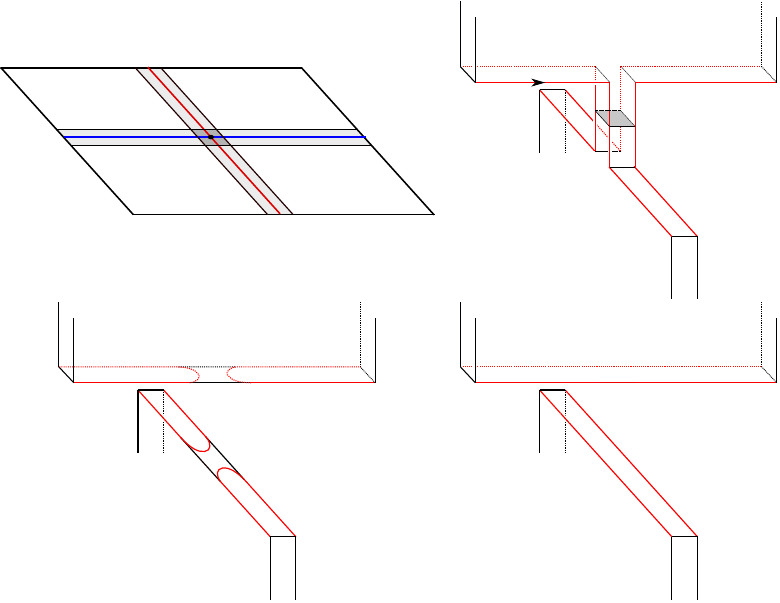}
\caption{Top left, an intersection point $q_j\in\alpha_s\cap\beta_t$. Top right, the $2$-handles $\bD_{\alpha_s}$ and $\bD_{\beta_t}$ glued together by a $1$-handle with cocore $D_j$, where the suture $\ga_T$ is shown in red and the disk surface $D_j$ is shown in gray, with its oriented normal pointing upward. Bottom left, the result of decomposing along $-D_j$. Bottom right, the result of decomposing along $D_j$.}
\label{fig:tubes}
\end{figure}

Let $\{q_j\}_{j\in\un{l}}$ denote the intersection points between $\alpha$ and $\beta$. As illustrated in the top half of Figure \ref{fig:tubes}, for each $q_j$ there exists a properly embedded oriented disk $D_j$ in $M_T'$ intersecting $\ga_T$ at four points. We call the collection $\{D_j\}_{j\in\un{l}}$ \emph{disk surfaces}. Let $r=|\al|=|\be|$. The deformation retraction in \eqref{eq: deformation retracts} implies that $M_T'$ is obtained from a collection
\[
\{\bD_{\alpha_s}\}_{s\in\un{r}}\cup\{\bD_{\beta_t}\}_{t\in\un{r}}
\]
of $2r$ distinct $3$-balls, corresponding to $2$-handles of $M_T'$, by attaching $l$ $1$-handles with cocores $\{D_j\}_{j\in\un{l}}$. Hence $M_T'$ is a handlebody, and
\[
H_2(M_T',\partial M_T';\mathbb{Z})\cong H^1(M_T';\mathbb{Z})
\]
is a free abelian group. Moreover, the disk surfaces generate $H_2(M_T',\partial M_T';\mathbb{Z})$, although they need not be linearly independent in homology.

\begin{remark} \label{disk surfaces in M_T}
The disk surfaces $D_j \subset M'_T$ also correspond to properly embedded disks in $M_T$, since the decomposition
\[ (M_T,\gamma_T) \overset{\Delta'}{\leadsto} (M'_T,\gamma'_T) \]
takes place away from a neighborhood of the $D_j$.  We will therefore also use $\{D_j\}_{j\in\un{l}}$ to refer to these disks inside $M_T$.
\end{remark}

From Lemma \ref{lem: grading properties SHI} \eqref{g1}\eqref{g5}, the multi-grading on $\iSHI(M_T',\ga_T')$ associated to the collection $\{D_j\}_{j\in\un{l}}$ is supported entirely in gradings
\[
\vec{c}=(c_1,\ldots,c_l)\in\{-1,1\}^l.
\]
Accordingly, we write
\begin{equation}\label{eq: disk decomp}
    \iSHI(M_T',\ga_T')=\bigoplus_{\vec{c}\in\{-1,1\}^l}\iSHI(M_T',\ga_T',\vec{c}).
\end{equation}
Moreover, by Lemma \ref{lem: grading properties SHI} \eqref{g2}\eqref{g6}, each summand $\iSHI(M_T',\ga_T',\vec{c})$ is isomorphic to the $\iSHI$ of a disjoint union of sutured $3$-balls obtained by decomposing $(M_T',\ga_T')$ along the oriented disks $\{c_j\cdot D_j\}_{j\in\un{l}}$, where the signs $c_j$ specify the orientations, as shown in the bottom half of Figure \ref{fig:tubes}. By Lemma \ref{lem: SHI balls}, each summand is isomorphic to either $\mathbb{C}$ or $0$, depending on whether all $3$-balls in the corresponding decomposition have connected sutures.

The proof of \cite[Proposition 3.1]{BLY2020} shows that the $1$-dimensional summands are naturally indexed by the set $\bfS(\cH)$ of generators of $\SFC(\cH)$ in \eqref{eq: generators}. For $\bfx\in\bfS(\cH)$, let $e_\bfx$ be an arbitrary generator of the corresponding $1$-dimensional summand of $\iSHI(M_T',\ga_T')$. Together with \eqref{eq: 1 handle id 2}, we then obtain an identification
\begin{equation}\label{eq: BLY identification}
    \iSHI(M_T,\ga_T)\cong\iSHI(M_T',\ga_T')\cong\mathbb{C}\langle\{e_\bfx\}_{\bfx\in\bfS(\cH)}\rangle,
\end{equation}
in which $\iSHI(M_T,\gamma_T)$ has a basis of elements that are uniquely identified by their multi-gradings $\vec{c} \in \{-1,1\}^l$ in \eqref{eq: disk decomp}, corresponding to the nonzero summands $\iSHI(M_T',\gamma_T',\vec{c})$.

Theorem \ref{thm: BLY result} is subsequently proved in \cite{BLY2020} by showing that, when $\cH$ is admissible,
\[
\dim \iSHI(M_T',\ga_T')\geq \dim \iSHI(M,\ga).
\]
We do not need this result in the present paper. In the case $H_2(M;\mathbb{Z})=0$, our Theorem \ref{thm: main nice diagram} provides a substantially stronger statement than Theorem \ref{thm: BLY result}.

\section{Construction of the differential}\label{sec: Construction of the differential}
From now on, we fix a balanced sutured manifold $(M,\ga)$ satisfying $H_2(M;\mathbb{Z})=0$, together with a compatible Heegaard diagram $\cH=(\Sigma,\al,\be)$ for $(M,\ga)$ as in \eqref{eq: balanced sutured diagram}. In this section, we do not need to assume that $\cH$ is a nice diagram. Using $\cH$, we construct the vertical tangles $\{T_i\}_{i\in\un{k}}$, with union $T=\bigcup_{i=1}^kT_i$, the sutured manifold $(M_T,\ga_T)$, and the disk surfaces $\{D_j\}_{j\in\un{l}}$, as described in \S\ref{Generators by disk decomposition}. We will replace $(M,\gamma)$ with the result of decomposing along the product disks $\Delta = \{\delta_i \times I\}_{i\in\un{h}}$, as in \eqref{eq:initial disk decomposition}, so that the regions of $\Sigma \setminus (\alpha \cup \beta)$ adjacent to $\partial\Sigma$ retract onto a neighborhood of $\alpha \cup \beta$.

The goal of this section is to explain the construction of a differential $\partial_{I,\cH}$ on $\iSHI(M_T,\ga_T)$ as asserted in Theorem \ref{thm: main nice diagram} such that
\begin{equation}\label{eq: main diff}
H_*(\iSHI(M_T,\ga_T),\partial_{I,\cH})\cong \iSHI(M,\ga).
\end{equation}
This can be viewed as a generalization of the construction of \cite[\S 3.4]{LY2021large}, which produces a spectral sequence of the form
\[
\iKHI(Y,K)\Longrightarrow I^\sharp(Y)
\]
for a rationally null-homologous knot $K$ in a closed $3$-manifold $Y$.  The construction of this spectral sequence involves sutures $\ga_n$ for various $n\in\mathbb{Z}$ on $\partial(Y\backslash\inr N(K))$, where the integer $n$ denotes the slope of the suture with respect to certain fixed coordinates, or equivalently, the amount of twisting along a fixed curve.

In this paper, by contrast, we adopt an alternative approach that only involves two sutures with (possibly very large) consecutive slopes $n$ and $n+1$. This approach is more readily generalized to tangles with multiple components via iterated mapping cones, and it also provides greater flexibility for incorporating formal variables into the construction, as in \cite[\S 13]{GZ2021}.

Recalling Notation \ref{not: SHI}, we initially work with $\SHI$ and suppress the technical issues arising from the choice of closures. We then pass to $\iSHI$ when addressing issues related to specific choices of closures. The complete construction involves several technical subtleties concerning special closures and surface multi-gradings on iterated mapping cones, which will be treated carefully in Part \ref{part: Construction of the differential}.

\subsection{One tangle component}\label{subsec: One tangle component}
We first consider the case $k=1$ and $T=T_1$. Following the construction in \cite[\S 3.1]{LY2021enhanced} (see also \cite[\S 3.2]{LY2020}), let $p_{1,+}\in R_+(\ga)$ and $p_{1,-}\in R_-(\ga)$ be the endpoints of $T_1=p_1\times I\subset\Sigma\times I$. Choose an \emph{arbitrary} arc $\zeta_{1,+}\subset R_+(\ga)$ connecting $p_{1,+}$ to $\ga$. Such an arc exists because the maps
\begin{equation}\label{eq: subjective pi 0}
    \pi_0(\partial\Sigma)\to \pi_0(\Sigma\setminus\al) \aand \pi_0(\partial\Sigma)\to \pi_0(\Sigma\setminus\be)
\end{equation}
are both surjective by \cite[Proposition 2.9]{juhasz2006holomorphic}.

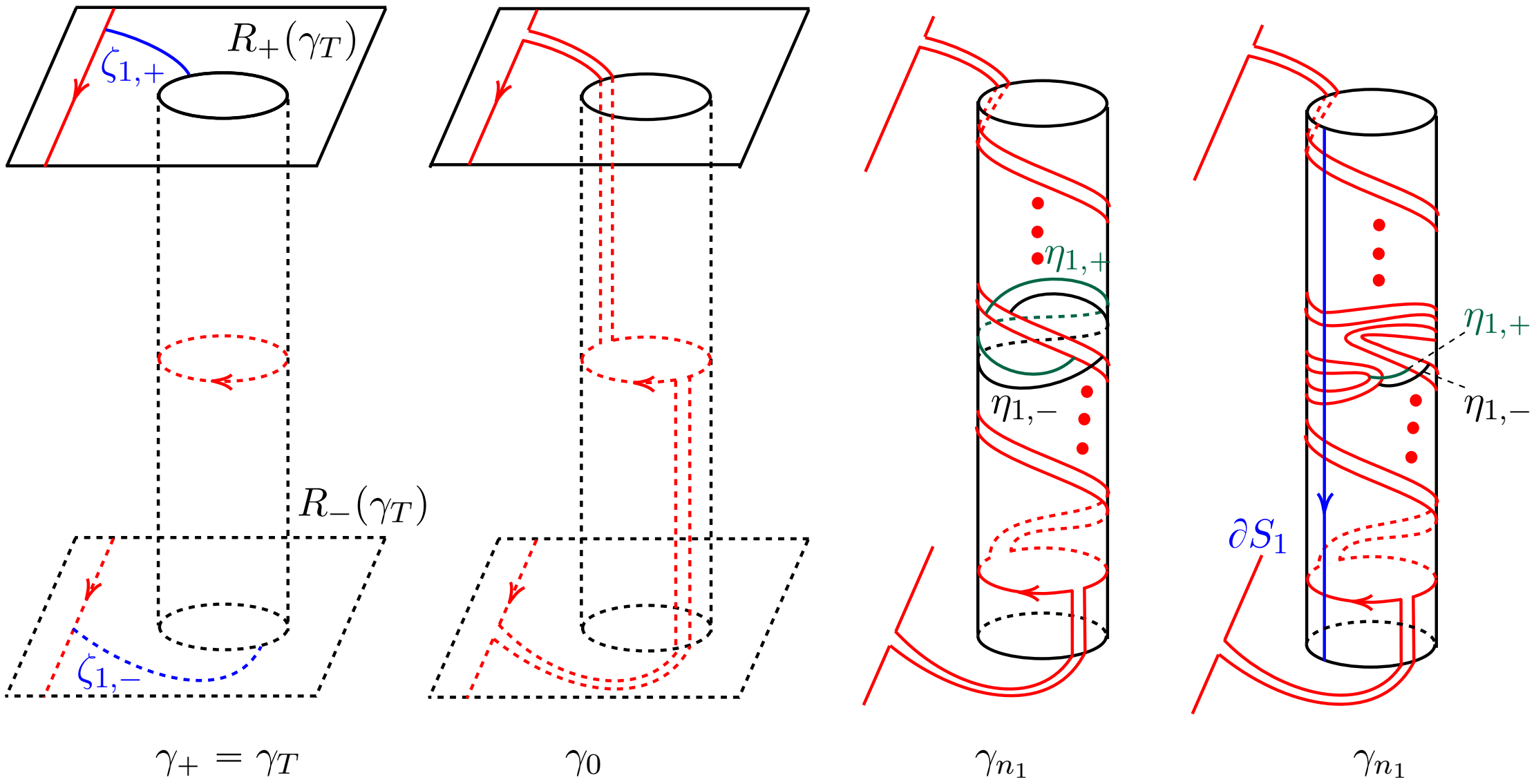
\begin{figure}[htbp]
\centering
\begin{overpic}[width=0.99\textwidth]{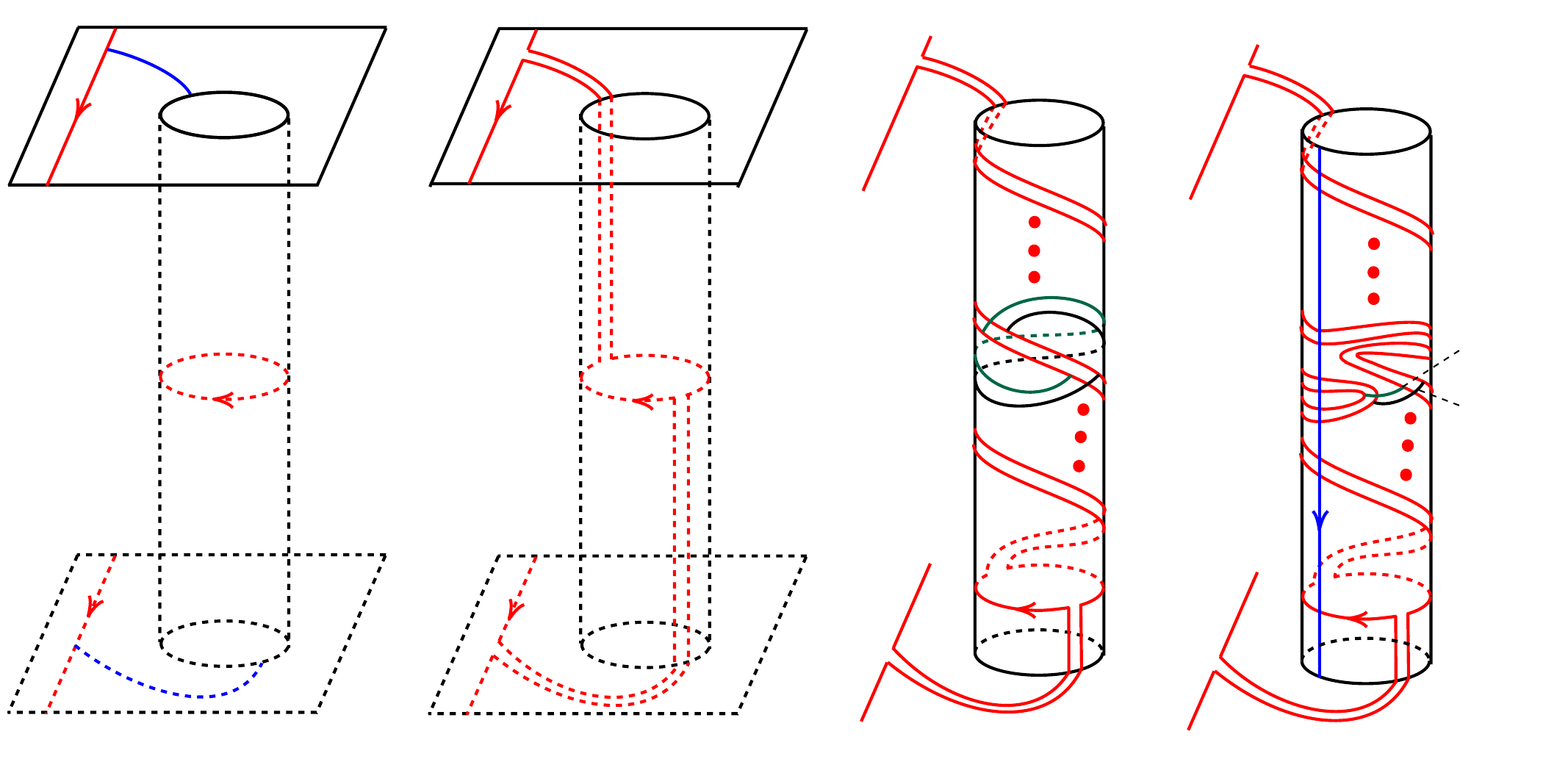}
    
    \put(14.5,45.5){$R_{+}(\ga_T)$}
    \put(19,16){$R_{-}(\ga_T)$}

    \put(6.5,44){\color{blue}$\zeta_{1,+}$}
    \put(5,5.5){\color{blue}$\zeta_{1,-}$}
    
    \put(10,0){$\ga_+=\ga_T$}
    \put(36,0){$\ga_0$}
    \put(62,0){$\ga_{n_1}$}
    \put(86,0){$\ga_{n_1}$}
    
    \put(78,14){\color{blue}$\partial S_{1}$}
    
    \put(66.4,32){\color{lygreen}$\eta_{1,+}$}
    \put(63,22.5){$\eta_{1,-}$}
    
     \put(93,28){\color{lygreen}$\eta_{1,+}$}
    \put(93,22.5){$\eta_{1,-}$}
\end{overpic}
\caption{The arcs $\zeta_{1,+}$ and $\zeta_{1,-}$ (left), the sutures $\ga_+$, $\ga_0$, and $\ga_{n_1}$ (in each picture), and the bypass arcs $\eta_{1,+}$ and $\eta_{1,-}$ (right). We note that the sutures and bypass arcs in the two rightmost pictures agree up to isotopy.}\label{fig: the new Ga_0}
\end{figure}

The arc $\zeta_{1,+}$ induces an arc on $R_+(\ga_T)$ connecting the meridian $m_1$ of $T_1$ to $\ga$, where the portion of the induced arc on $\partial N(T_1)$ is parallel to $T_1$. We continue to denote this induced arc by $\zeta_{1,+}$ for simplicity. Similarly, choose an arc $\zeta_{1,-}\subset R_-(\ga_T)$ connecting $m_1$ to $\ga$. Let $\ga_0$ be obtained from $\ga_T$ by performing band sum operations along $\zeta_{1,+}$ and $\zeta_{1,-}$. Then let $\ga_{n_1}$ be obtained from $\ga_0$ by adding $n_1$ full twists along $m_1$. This construction is illustrated in Figure \ref{fig: the new Ga_0}.

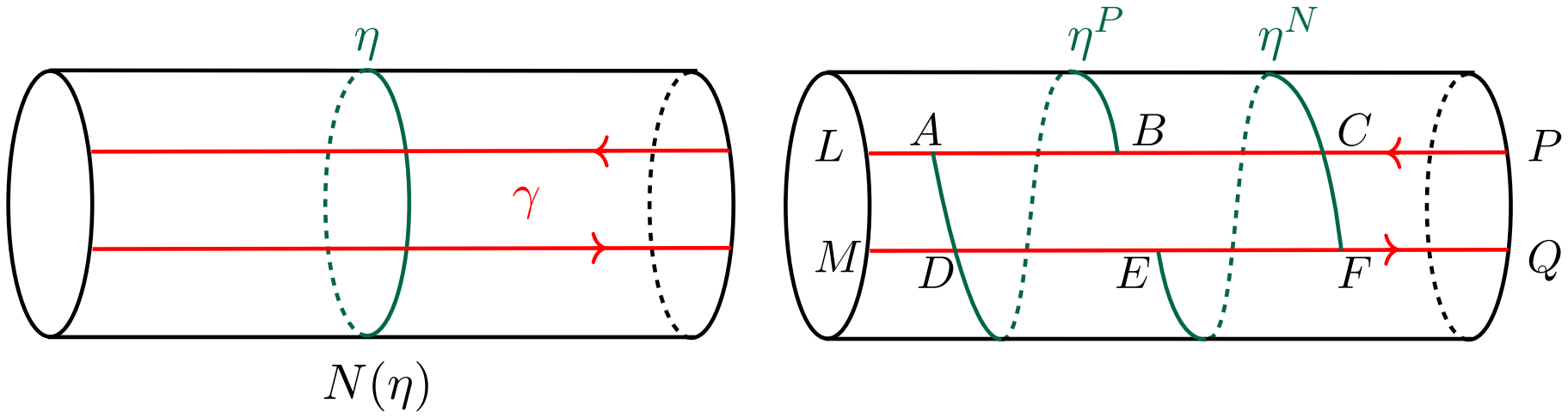
\begin{figure}[htbp]
\begin{overpic}[width=0.8\textwidth]{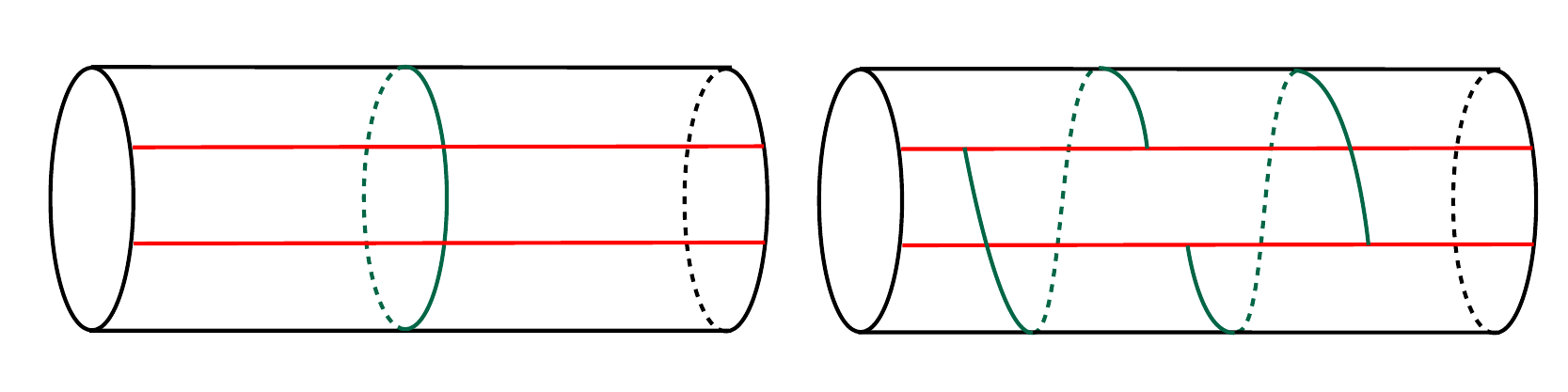}		
	\put(23,0) {$N(\eta)$}
	\put(25,22) {\color{lygreen}$\eta$}
	\put(35,12) {\color{red}$\gamma$}
	
	\put(70,22) {\color{lygreen}$\eta^P$}
	\put(82,22) {\color{lygreen}$\eta^N$}
	
	\put(60,16) {\small $A$}
	\put(74,16) {\small $B$}
	\put(87,16) {\small $C$}
	
	\put(60.5,7) {\small $D$}
	\put(73,7) {\small $E$}
	\put(87,7) {\small $F$}
	
	\put(54,15) {\small $L$}
	\put(54,8) {\small $M$}
	\put(99,15) {\small $P$}
	\put(99,8) {\small $Q$}

    \put(40,14.6) {\begin{tikzpicture} \draw[red,->] (0,0) -- ++(-0.1,0); \end{tikzpicture}}
    \put(40,8.5) {\begin{tikzpicture} \draw[red,->] (0,0) -- ++(0.1,0); \end{tikzpicture}}
    \put(90,14.5) {\begin{tikzpicture} \draw[red,->] (0,0) -- ++(-0.1,0); \end{tikzpicture}}
    \put(90,8.4) {\begin{tikzpicture} \draw[red,->] (0,0) -- ++(0.1,0); \end{tikzpicture}}
    
\end{overpic}
\caption{The curve $\eta$ and the associated two bypass arcs $\eta_+$ and $\eta_-$.}\label{fig: meridian}
\end{figure}

There are two natural choices of bypass arcs on $\ga_{n_1}$ corresponding to $\eta=m_1$ in Figure \ref{fig: meridian}, which are denoted by $\eta_{1,+}$ and $\eta_{1,-}$, respectively. By \cite[Theorem 1.21]{BS2022khovanov} (see also \cite[Theorem 1.4]{TY2026infinity}), a bypass arc on $(M,\ga)$ induces a bypass exact triangle whose first term is $\SHI(-M,-\ga)$, where the minus signs indicate the opposite orientations. To eliminate these minus signs, we regard $\eta_{1,\pm}$ as bypass arcs in $(-M_T,-\ga_{n_1})$. The resulting bypass exact triangle then starts with
\[
\SHI(-(-M_T),-(-\ga_{n_1}))=\SHI(M_T,\ga_{n_1}),
\]
and the next two terms are the sutured instanton homology groups associated to the modifications $\ga_0$ and $\ga_1$ in Figure \ref{fig:bypass}, respectively.

\newcommand{\BypassChords}[3]{%
  \foreach \a/\b in {0/180,60/120,-60/-120}{%
    \draw
      ({#1+\BypassRadius*cos(#3+\a)},
       {#2+\BypassRadius*sin(#3+\a)})
      --
      ({#1+\BypassRadius*cos(#3+\b)},
       {#2+\BypassRadius*sin(#3+\b)});
  }%
}

\begin{figure}[htbp]
\centering
\resizebox{0.35\textwidth}{!}{%
\begin{tikzpicture}[
  line width=0.8pt,
  line cap=butt,
  line join=round,
  every node/.style={font=\LARGE}]

\def\BypassRadius{1.75}

\draw[dashed] (11,14) circle[radius=\BypassRadius];
\draw[dashed] (8.25,9.75) circle[radius=\BypassRadius];
\draw[dashed] (13.75,9.75) circle[radius=\BypassRadius];

\draw[dashed]
  ({11-\BypassRadius*cos(30)},14)
  --
  ({11+\BypassRadius*cos(30)},14);

\BypassChords{11}{14}{90}
\BypassChords{8.25}{9.75}{-45}
\BypassChords{13.75}{9.75}{45}

\node at (11.5,13.5) {$\eta_\pm$};
\node at (8,7.25) {$\ga_0$};
\node at (13.75,7.25) {$\ga_1$};
\node at (11,11.5) {$\ga$};

\end{tikzpicture}%
}%
\caption{The neighborhood of the dashed bypass arc $\eta_\pm$ and the two
modifications $\ga_0$ and $\ga_1$ of the suture. We assume the orientation
of $\partial M$ points out of the page.}
\label{fig:bypass}
\end{figure}
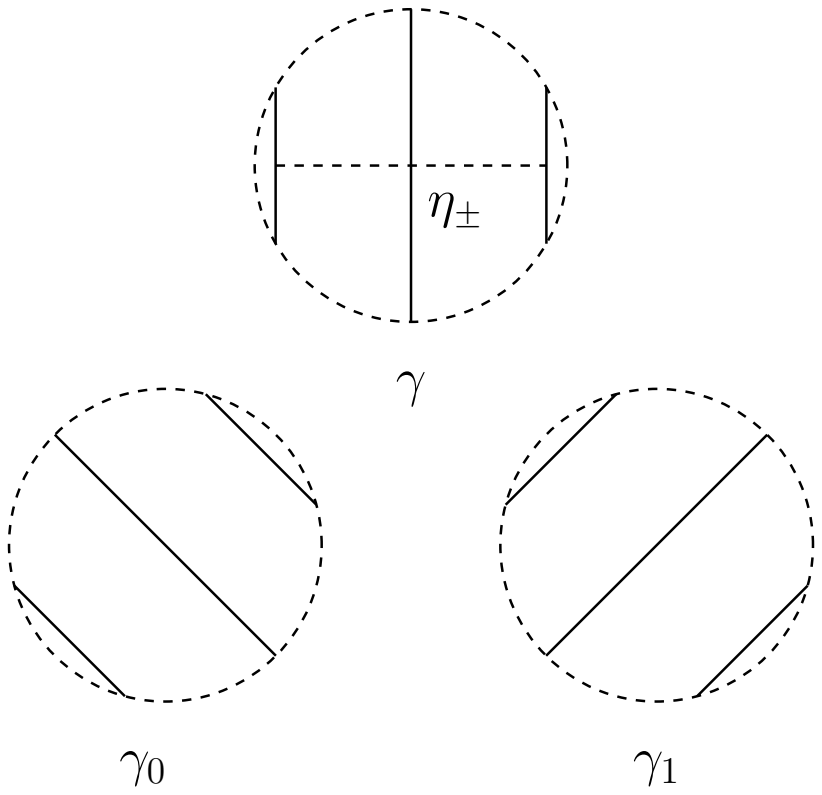

\begin{figure}[htbp]
\centering
\begin{overpic}[width=0.99\textwidth]{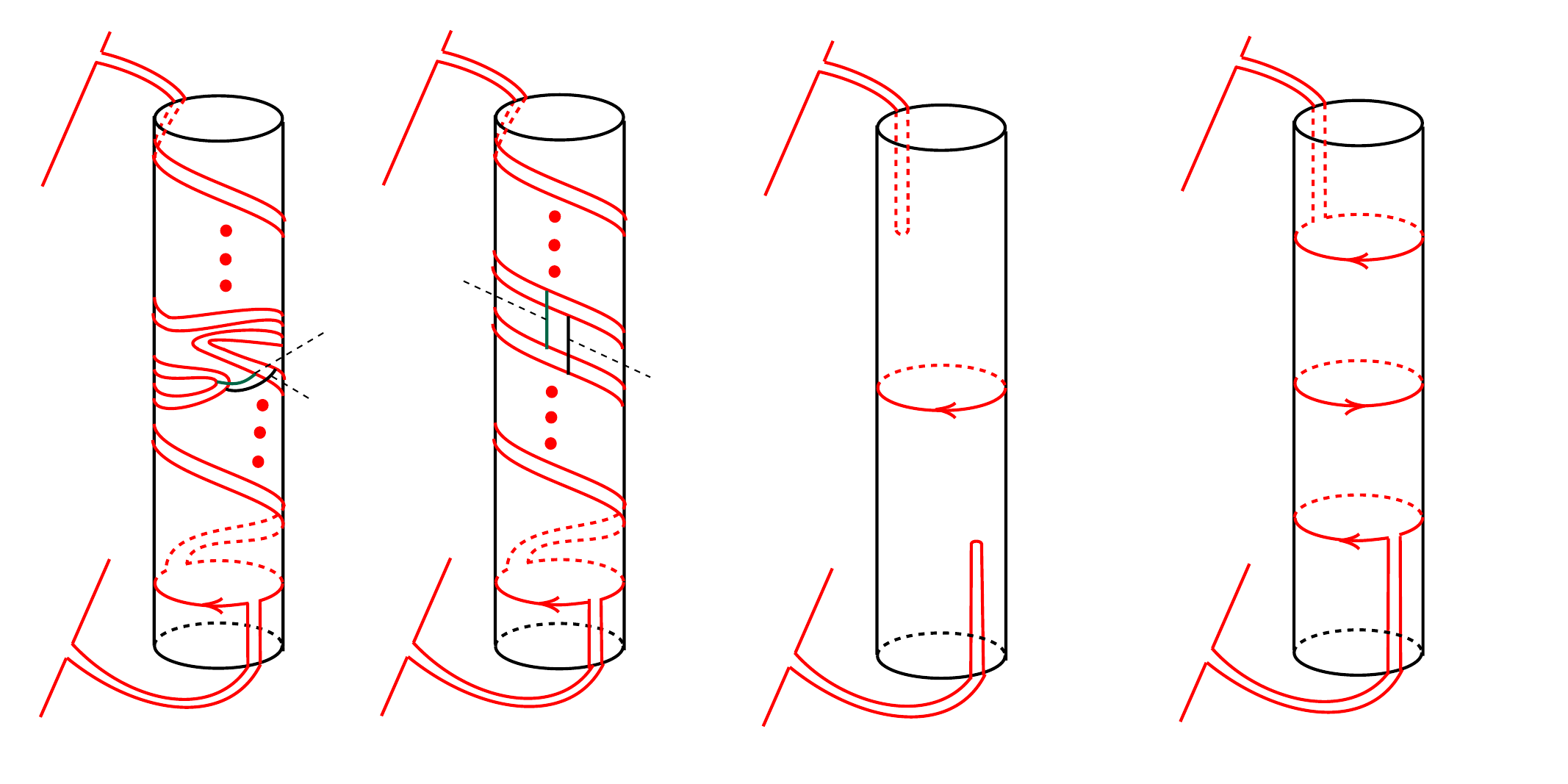}
    \put(20,25){$\eta_{1,-}$}
    \put(20,30){\color{lygreen}$\eta_{1,+}$}
    
    \put(43,25){$\eta_{1,-}^\prime$}
    \put(25,32){\color{lygreen}$\eta_{1,+}^\prime$}
    \put(12,0){$\ga_{n_1}$}
    \put(33,0){$\ga_{n_1+1}$}
    \put(59,0){$\ga_{+}$}
    \put(86,0){$\ga_{-}$}
    
\end{overpic}
\caption{The bypass arcs and the sutures appearing in the bypass exact triangles}\label{fig: the new Ga_n with 2-handle attached}
\end{figure}
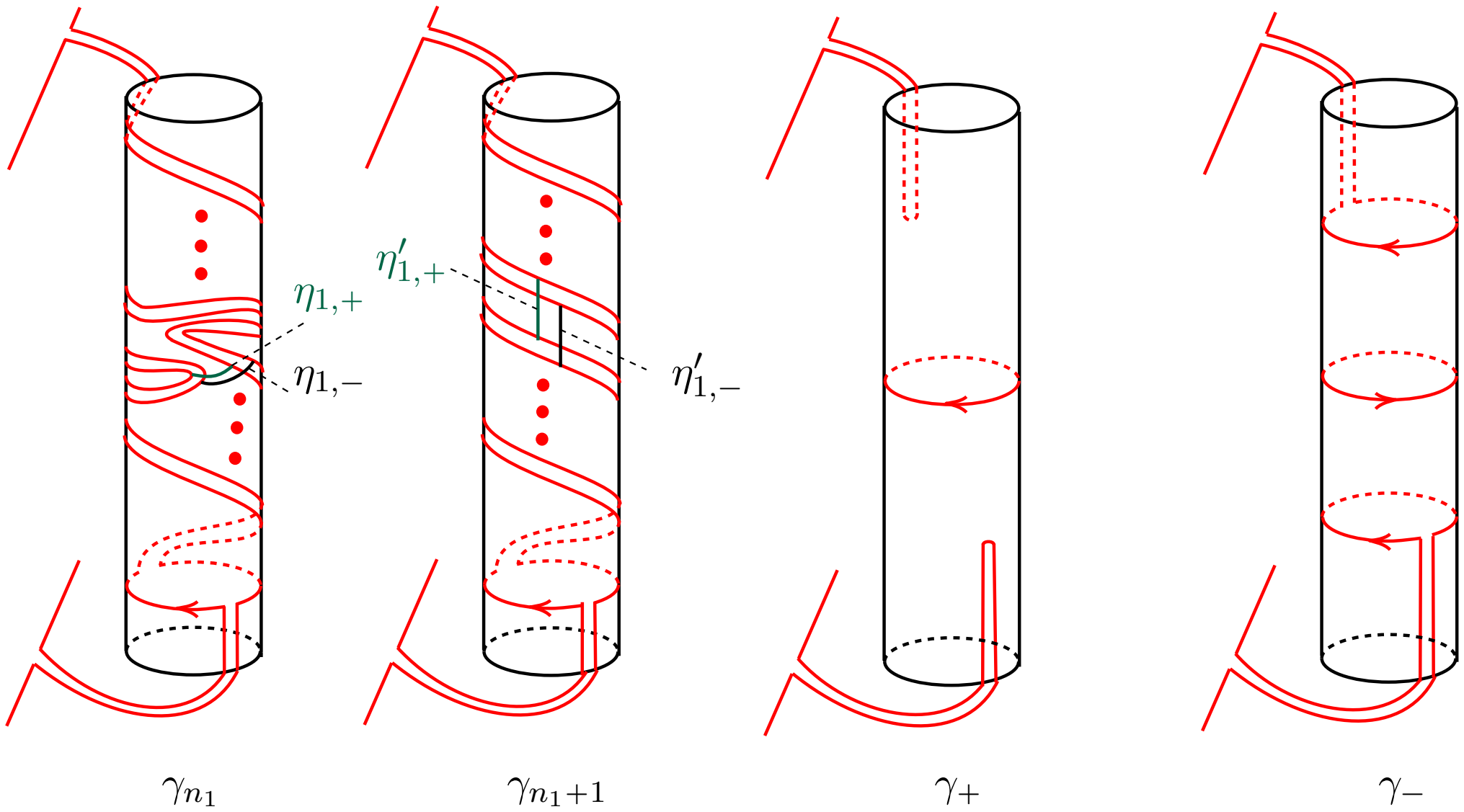

Checking the effect of each bypass attachment on the sutures as in Figure \ref{fig: the new Ga_n with 2-handle attached}, we obtain a pair of exact triangles
\[\xymatrix{\SHI(M_T,\ga_{n_1}) \ar[rr]^{\psi_+}&& \SHI(M_T,\ga_{n_1+1})\ar[dl]\\
& \SHI(M_T,\ga_+=\ga_T)\ar[ul]&} \]
and
\[ \xymatrix{\SHI(M_T,\ga_{n_1}) \ar[rr]^{\psi_-}&& \SHI(M_T,\ga_{n_1+1})\ar[dl]\\
& \SHI(M_T,\ga_-)\ar[ul]&} \]
where each $\psi_\pm$ corresponds to the bypass $\eta_{1,\pm}$.
\brem\label{rem: switch signs}
The signs of the bypass arcs and the twisting used in the construction of $\ga_{n_1}$ differ from those in \cite[\S 3.1]{LY2021enhanced}. This choice is made to eliminate the minus signs in the bypass exact triangle. Moreover, it ensures that the signs of the grading shifts of the bypass maps (discussed below) are compatible with the signs of the bypass arcs. More explicitly, a positive bypass shifts the grading upward, while a negative bypass shifts the grading downward.
\erem
\brem
The bypasses are attached along $\eta_{1,+}$ and $\eta_{1,-}$ from the exterior of the 3-manifold $M_T$, although the perspective in Figures \ref{fig: the new Ga_0} and \ref{fig: the new Ga_n with 2-handle attached} is from the interior of the manifold. Since we start with sutured manifolds with the opposite orientations, the bypass attachments modify the sutures in the opposite direction from what the reader might expect.
\erem

The assumption \[0=H_2(M;\Z)\cong H^1(M,\pa M;\Z)\cong \Hom(H_1(M,\pa M;\Z),\Z)\]implies that the tangle $T_1$ is rationally null-homologous. Then there is a weakly admissible surface $S_1\subset (M_T,\ga_T)$ such that $\pa S_1$ consists of copies of $T_1$ and some other arcs in $\pa M$, viewed here as a subset of $\partial M_T$, such that the algebraic intersection number
\begin{equation} \label{a1 intersection number}
a_1=\pa S_1\cdot m_1
\end{equation}
is strictly positive. We view $S_1$ as an analogue of a rational Seifert surface for $T_1$, and call it a \emph{tangle Seifert surface} for $T_1$.

\begin{figure}[htbp]
\begin{overpic}[width=0.8\textwidth]{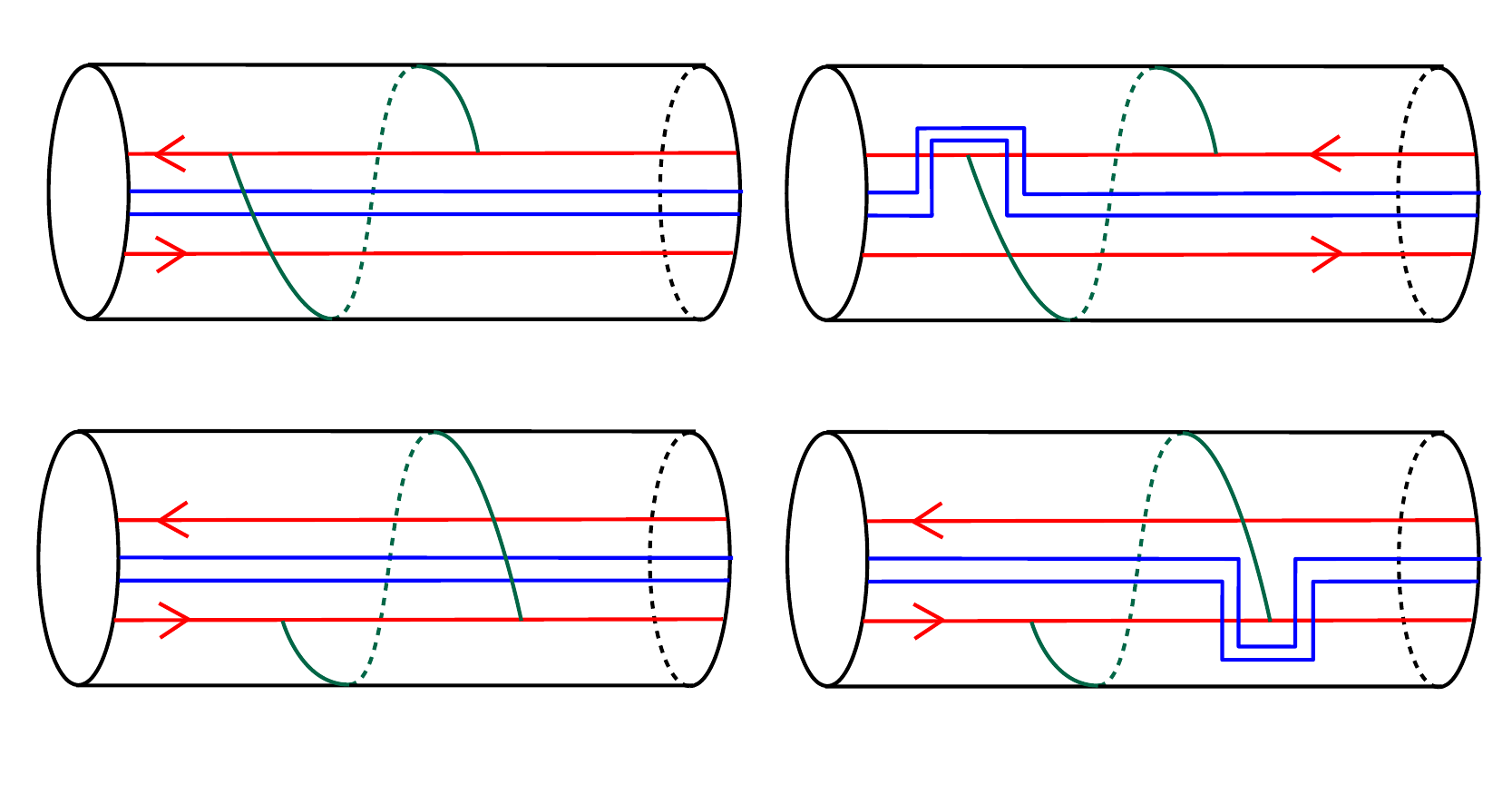}		
	\put(33,21) {\color{lygreen}$\eta_{1,-}$}
	\put(32,45) {\color{lygreen}$\eta_{1,+}$}
	\put(68,45) {\color{blue}$S_1^+$}
	\put(88,9) {\color{blue}$S_1^-$}
\end{overpic}
\caption{Top left: The surface $S_1$ (blue) and the bypass arc $\eta_{1,+}$ (green). Top right: the stabilization $S_1^+$. Bottom left: The bypass arc $\eta_{1,-}$. Bottom right: the stabilization $S_1^+$.}\label{fig: S^P and S^N}
\end{figure}
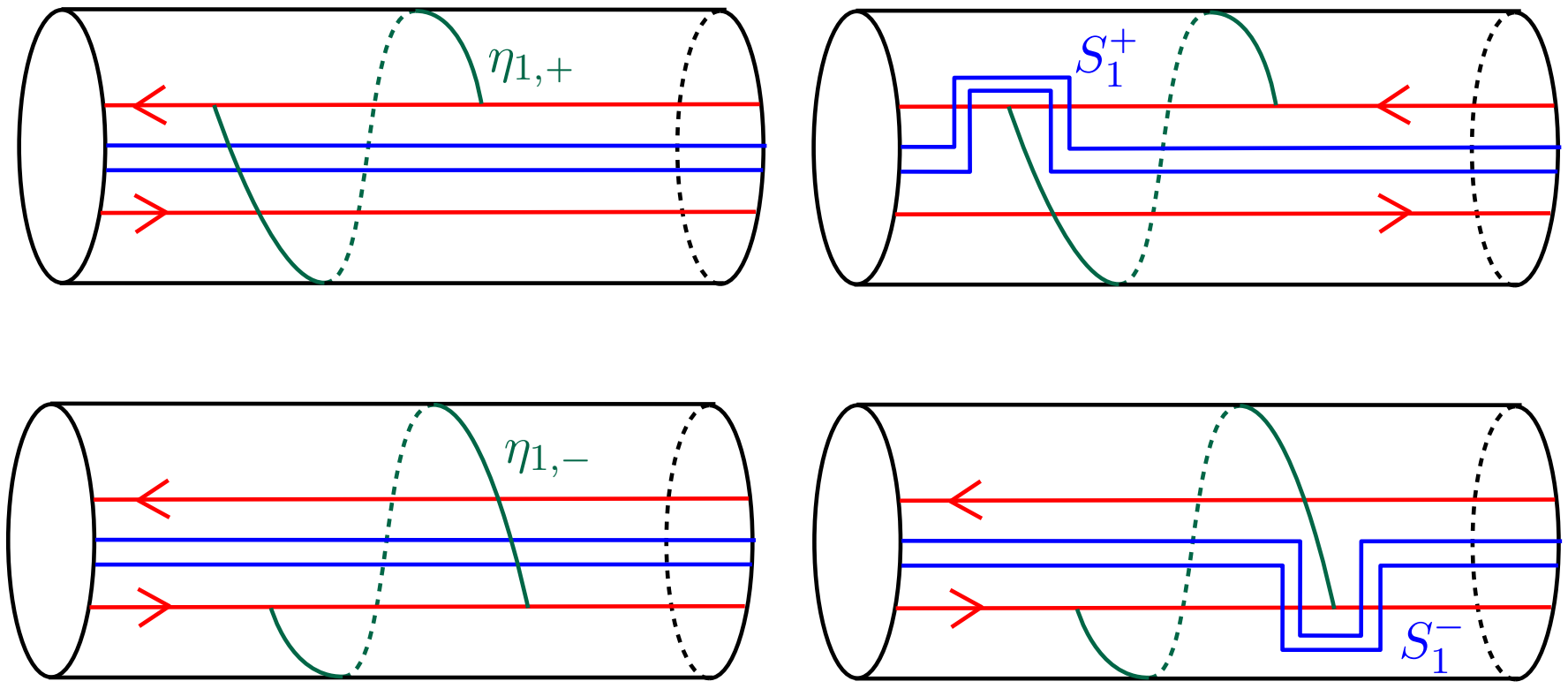

After some number of positive and negative stabilizations as in Figure \ref{fig: S^P and S^N}, the surface $S_1$ gives rise to two surfaces $S_1^+$ and $S_1^-$, such that each $S_1^\pm$ is disjoint from the corresponding bypass arc $\eta_{1,\pm}$, and the $S_1^\pm$ become isotopic surfaces after bypass attachments along the respective $\eta_{1,\pm}$.

This disjointness implies, by \cite[Lemma 2.6]{BS2022khovanov}, that the bypass maps $\psi_\pm$ preserve the respective $S_1^\pm$-gradings from Lemma \ref{lem: grading properties SHI}. By Lemma \ref{lem: grading properties SHI} \eqref{g3}, both bypass maps are homogeneous with respect to the $S_1$-grading, and their grading difference is exactly $2a_1$, where $a_1 > 0$ is the intersection number from \eqref{a1 intersection number} and the factor of $2$ arises from our rescaling of the grading. From now on, we use $S_1^+$ to define the renormalized surface grading, so that $\psi_+$ preserves the grading, and $\psi_-$ lowers the grading by $2a_1$.

\brem\label{rem: disk grading}
Since the disk surfaces $\{D_j\}_{j\in\un{l}}$ in \S \ref{Generators by disk decomposition} generate $H_2(M_T,\pa M_T;\Z)$, Lemma \ref{lem: grading properties SHI} \eqref{g2}\eqref{g3}\eqref{g4} implies that the $S_1$-grading can also be obtained as a linear combination of the components of the $\{D_j\}_{j\in\un{l}}$-multi-grading. We refer to the latter multi-grading as the \emph{disk multi-grading}.
\erem

\brem\label{rem: bundle data}
Note that the bypass exact triangle is ultimately a special case of Floer's surgery exact triangle (cf.\ \cite[Theorem 1]{donaldson95triangle} and \cite[Theorem 2.1]{Scaduto2015instanton}), applied to certain closures of balanced sutured manifolds. The surgery exact triangle is proved using the triangle detection lemma, which in fact yields a stronger statement: it provides quasi-isomorphisms in both directions between one term of the triangle and the mapping cone of the other two. Moreover, the quasi-isomorphisms are explicitly constructed by maps associated to cobordisms and cobordisms with $1$-family of metrics.  This stronger result can be iterated in the context of link surgeries to produce a hypercube chain complex; see the introduction of \cite{TY2026infinity} for more details.

In the proof of the bypass exact triangle \cite[\S 4, (16)--(19)]{BS2022khovanov} (see also \cite[\S 8]{LY2025dimension}), it is necessary to choose certain \emph{special} closures of balanced sutured manifolds at the three vertices of the triangle. This choice allows the extra bundle sets on the 3-manifolds and the 4-dimensional cobordisms, which arise in the proof of the instanton surgery exact triangle, to be canceled. 


The full proof uses the naturality result from \cite{BS2015naturality} to relate different choices of closures. Since we are concerned with the maps $\psi_\pm$ between $\iSHI(M_T, \gamma_{n_1})$ and $\iSHI(M_T, \gamma_{n_1+1})$, it is sufficient to allow extra bundle sets in the other two maps in the bypass exact triangles. In this case, the bypass exact triangles become surgery exact triangles in the special closures; equivalently, the bypass maps are realized as surgery cobordism maps. This modification is crucial for handling the iterated mapping cone associated with link surgeries.

\erem

From Remark \ref{rem: bundle data} and Notation \ref{not: SHI}, by fixing certain special closures of balanced sutured manifolds, we consider $\iSHI$ instead of $\SHI$ and obtain the following quasi-isomorphismsm. We only need the one for $\psi_+$.
\begin{equation}\label{eq: cone of psi}
    \iSHI(M_T,\ga_\pm)\cong \cone \big(\iSHI(M_T,\ga_{n_1})\xra{\psi_\pm} \iSHI(M_T,\ga_{n_1+1})\big)
\end{equation}


On the other hand, from \cite[Lemma 3.21]{LY2020} (see also \cite[Lemma 3.6]{LY2021enhanced}), there is also an exact triangle via surgery on the meridian $m_1$ of $T_1$, of the form
\[\xymatrix@C=-1.5pc{\SHI(M_T,\ga_{n_1}) \ar[rr]^-{H_{m_1}}&& \SHI(M_T,\ga_{n_1+1})\ar[dl]\\
& \SHI(M, \ga),\ar[ul]&}
\] where $H_{m_1}$ is the cobordism map induced by $(-1)$-surgery on $m_1$. There are similar issues about bundle sets as in Remark \ref{rem: bundle data}. Instead of choosing special closures, we will ultimately use Lemma \ref{lem: extra bundle} to neglect the extra bundle sets via the twisted version of $\iSHI$. We ignore this issue in this section for simplicity. Similar to \eqref{eq: cone of psi}, we also obtain an explicit quasi-isomorphism with explicit inverse\begin{equation}\label{eq: cone of H}
    \iSHI(M,\ga)\cong \cone\big(\iSHI(M,\ga_{n_1})\xra{H_{m_1}}\iSHI(M,\ga_{n_1+1}\big).
\end{equation}

From \cite[Proposition 4.1]{LY2022integral1}, there are nonzero constants $c_\pm\in\Ct$ such that \begin{equation}\label{eq: -1 decomp}
    H_{m_1}=c_+\psi_++c_-\psi_-.
\end{equation}From \cite[Lemma 3.22]{LY2020}, when $n_1$ is large enough, we know $H_{m_1}$ is injective. Since $\psi_+$ and $\psi_-$ shift the $S_1$-grading differently, an algebraic lemma \cite[Lemma 2.24]{LY2022integral1} says that the mapping cone of $H_{m_1}$ is quasi-isomorphic to the mapping cone of
\begin{equation}\label{eq: defn D}
    D=\psi_++\psi_-.
\end{equation}
%
%
Hence, when $n_1$ is sufficiently large and certain special closures are fixed, we obtain a short exact sequence: 


\[\begin{tikzcd}[
  /tikz/execute at end picture={
    \draw[line width=0.5pt,->] (A0) -- (A1);
    \draw[line width=0.5pt,->] (A2) -- (A3);
  }]
|[alias=A0]| 0 & 
|[alias=A1]| \iSHI(M_T,\ga_{n_1}) \ar[r,"D"] &
|[alias=A2]| \iSHI(M_T,\ga_{n_1+1}) &
|[alias=A3]| \iSHI(M,\ga) \ar[r] & 0
\end{tikzcd}\]
%
%
In particular, the third arrow gives a quasi-isomorphism
\begin{equation}\label{eq: quasi iso D}
    \cone(D)\cong\iSHI(M,\ga).
\end{equation}

\brem\label{rem: higher decomposition}
The replacement of $H_{m_1}$ by $D$ stems from the fact that a decomposition analogous to (\ref{eq: -1 decomp}) for the higher face maps in the iterated mapping cone of link surgeries \cite[\S 6]{Scaduto2015instanton} (see also \cite{Bloom2011link} for the monopole case) has not yet been established. The construction of $D$ is more formal and therefore can be generalized to the iterated mapping cone.
\erem

With the above construction, we will construct the differential on $\iSHI(M_T,\ga_T)$ that computes $\iSHI(M,\ga)$ using the following important result from homological algebra.

\blem[{Homological perturbation lemma \cite{HomologicalPerturbation}}]\label{lem: homological perturbation lemma}
Let $(C,d^+)$ be a chain complex over a commutative ring $\bK$ with identity, and let $d^-:C\to C$ be an endomorphism. Suppose the following conditions hold.
\benum
    \item\label{con1} We have a pair of quasi-isomorphisms
    \[ \begin{tikzcd}[column sep=huge] (H_*(C,d^+),0) \ar[r,shift left=3pt,"i"] & (C,d^+) \ar[l,shift left=3pt,"p"] \end{tikzcd} \]
    between $(C,d^+)$ and its homology $H_*(C,d^+)$ with trivial differential.
    \item\label{con2} There is a chain homotopy $h:C\to C$ between $\id_C$ and $i\circ p$, satisfying $i\circ p-\id_C = d^+\circ h + h\circ d^+$, which we call a \emph{perturbation homotopy}.
    \item\label{con3} The sum $d^++d^-$ is a differential, i.e., $(d^++d^-)^2=0$.
    \item\label{con4} $d^-\circ h$ is \emph{locally nilpotent}: for any $x\in C$, there is some $N=N(x) \in \Z_+$ such that $(d^-\circ h)^N(x)=0$.
\eenu
Then there is a differential $d^-_\bu$ on $H_*(C,d^+)$ and explicit maps $i_\bu,p_\bu,h_\bu$, satisfying Conditions \eqref{con1} and \eqref{con2} as above, that give quasi-isomorphisms between $(C,d^++d^-)$ and $(H_*(C,d^+),d^-_\bu)$. More explicitly, we write
\[ A=(\id_C-d^-\circ h)^{-1}\circ d^-=\left(\sum_{n=0}^\infty (d^-\circ h)^n\right)\circ d^- \]
as an endomorphism $C\to C$.  Then the map
\[ d^-_\bu = p\circ A\circ i \]
is a differential on $H_*(C,d^+)$, and if we let
\begin{align*}
    i_\bu &= i+h\circ A\circ i, \\
    p_\bu&=p+p\circ A\circ h, \\
    h_\bu&=h+h\circ A\circ h
\end{align*}
then $i_\bu$ and $p_\bu$ are chain maps and quasi-isomorphisms
    \[ \begin{tikzcd}[column sep=huge] (H_*(C,d^+),d^-_\bu) \ar[r,shift left=3pt,"i_\bu"] & (C,d^++d^-) \ar[l,shift left=3pt,"p_\bu"], \end{tikzcd} \]
and $h_\bu$ is a chain homotopy between $\id_C$ and $i_\bu\circ p_\bu$.
\elem
\brem
There are various versions and generalizations of the homological perturbation lemma, as discussed in \cite{HomologicalPerturbation} and its references. We have stated a simplified version applicable to this paper, rather than the most generalized form; in particular one could replace $(H_*(C,d^+),0)$ with some other complex having nonzero differential, but we do not need to do so here.

The condition of local nilpotency is employed solely to ensure that $\sum_{n=0}^\infty (d^-\circ h)^n$ is well-defined, thereby ensuring that $(\id_C- d^-\circ h)$ is invertible. In fact, the invertibility condition alone is sufficient for the conclusions of Lemma \ref{lem: homological perturbation lemma}.
\erem

It is worth mentioning that the cancellation lemmas in \cite[Lemma 5.1]{Rasmussen2003}, \cite[\S 2.1]{BHL2019cancel}, and \cite[Lemma A.7.1]{OSS2015grid} follow from the homological perturbation lemma. More explicitly:
\blem[Cancellation lemma] \label{lem: cancellation lemma}
Let $(C,d^+)$ be a chain complex and $d^-: C \to C$ an endomorphism satisfying conditions \eqref{con1}, \eqref{con2}, \eqref{con3} of Lemma~\ref{lem: homological perturbation lemma} as well as
\begin{enumerate}[label={(\arabic*$'$)}]
    \setcounter{enumi}{3}
    \item $C$ admits a bounded-below filtration \[ \cF_b \subset \cF_{b+1} \subset \cF_{b+2} \subset \dots, \] and the maps $d^+$, $i$, $p$, and $h$ preserve the filtration, while $d^-$ decreases it.
\end{enumerate}
Then the conclusion of Lemma~\ref{lem: homological perturbation lemma} still applies, so we have an explicit filtration-lowering differential $d^-_\bu$ on $H_*(C,d^+)$ and explicit quasi-isomorphisms
\[ (C,d^+ + d^-) \cong (H_*(C,d^+), d^-_\bu). \]
\elem
\begin{proof}
    Since the filtration is bounded below, the composition $d^-\circ h$ is locally nilpotent and so the remaining condition \eqref{con4} of Lemma \ref{lem: homological perturbation lemma} is still satisfied.
\end{proof}

We will use this filtration version of Lemma \ref{lem: homological perturbation lemma} in this subsection and \S\ref{subsec: Two tangle components}--\ref{subsec: general case}, and the locally nilpotent version in \S \ref{subsec: Formal variables for the grid diagram}.

\brem\label{rem: cancellation lemma}
Compared to the original cancellation lemma in \cite{Rasmussen2003,OSS2015grid,BHL2019cancel}, the homological perturbation lemma offers several advantages:
\benum
\item It applies over any base ring $\bK$, allowing us to consider both $\bK=\C$ and $\bK=\C[\{U_p\}_{p\in\un{r}}]$;
\item It does not require any assumption on a filtration of the chain complex $(C,d^+)$;
\item It provides explicit formulas for $d^-_\bu$, $i_\bu$, $p_\bu$, and $h_\bu$, which allow us to easily compare the corresponding maps in the cases $\bK=\C$ and $\bK=\C[\{U_p\}_{p\in\un{r}}]$.
\eenu
\erem
%

Note that a chain complex over a field is always quasi-isomorphic to its homology with trivial differential. In our renormalization of the $S_1$-grading, we know that $\psi_+$ preserves the grading and $\psi_-$ decreases the grading by $2a_1>0$. 

Since $\cone(D)$ is finite-dimensional over $\bK=\C$, only finitely many $S_1$-grading summands are nontrivial. Suppose that $h$ is a perturbation homotopy as in Lemma \ref{lem: homological perturbation lemma} for $(C,d^+)=\cone(\psi_+)$, and that it preserves the $S_1$-grading. Such a chain homotopy always exists because we take coefficients in a field. Hence by Lemma \ref{lem: cancellation lemma} and \eqref{eq: quasi iso D}, the map $\psi_-$ induces a differential $\psi_{-,\bu}$ on $H_*(\cone(\psi_+))$ with
\begin{equation}\label{eq: after cancel}
    H_*\big(H_*(\cone(\psi_+)),\psi_{-,\bu}\big)\cong H_*\big(\cone(\psi_++\psi_-)\big).
\end{equation}

\brem
The map $\psi_-$ is also an anti-chain map on $\cone(\psi_+)$, so it induces a map $(\psi_-)_*$ on the homology. However, this map is distinct from $\psi_{-,\bu}$. This distinction is reason why we use a subscript $\bu$ instead of $*$ in our application of Lemma \ref{lem: homological perturbation lemma}.
\erem
Finally, we use the quasi-isomorphisms from \eqref{eq: cone of psi} and \eqref{eq: quasi iso D} to obtain the differential $\partial_{I,\cH}$ on $\iSHI(M_T,\ga_T)$ from $\psi_{-,\bu}$ such that
\begin{align*}
H_*(\iSHI(M_T,\ga_T),\pa_{I,\cH}) &\cong H_*\big(H_*(\cone(\psi_+)),\psi_{-,\bu}\big) \\&\cong H_*\big(\cone(\psi_++\psi_-)\big)
\\&\cong \iSHI(M,\ga).
\end{align*}

\subsection{Two tangle components}\label{subsec: Two tangle components}
We next consider the case $k=2$, with $T=T_1\cup T_2$. 


For each $i=1,2$, let $p_{i,\pm}$ be the endpoints of $T_i$ on $R_\pm(\ga)$. We choose disjoint arcs $\zeta_{i,\pm}\subset R_\pm(\ga)$ connecting $p_{i,\pm}$ to $\ga$. This is again possible by \eqref{eq: subjective pi 0}. These arcs $\zeta_{i,\pm}$ induce arcs on $R_\pm(\ga_T)$ as in \S \ref{subsec: One tangle component}, along which we perform band sum operations to obtain $\ga_{0,0}$. Let $\ga_{n_1,n_2}$ be obtained from $\ga_{0,0}$ by twisting $n_1$ times along the meridian $m_1$ and $n_2$ times along the meridian $m_2$.

Following Figures \ref{fig: the new Ga_0} and \ref{fig: the new Ga_n with 2-handle attached}, for each pair
\[
(n_1,n_2)\in \big(\mathbb{Z}\cup\{+,-\}\big)^2,
\]
let $\ga_{n_1,n_2}$ be the suture on $M_T$ defined as above, except that we use the meridional suture $m_i$ when $n_i=+$ and the suture shown in the last subfigure of Figure \ref{fig: the new Ga_n with 2-handle attached} when $n_i=-$. In particular, we have
\[
\ga_{+,+}=\ga_T.
\]
For simplicity, we write
\[
\iSHI(\ga_{n_1,n_2})=\iSHI(M_T,\ga_{n_1,n_2})
\]
and implicitly fix certain special closures as in Remark \ref{rem: bundle data}.


From \cite[Theorem 1.4]{TY2026infinity}, we obtain a quasi-isomorphism from $\iSHI(\ga_{+,+})$ to the following $2$-dimensional hypercube complex, which we denote by $(C,D^+)$.
\begin{equation} \label{eq: k=2 (C,D+)}
\begin{gathered}
    \xymatrix@C=3pc@R=2pc{ \iSHI(\ga_{n_1,n_2+1})\ar[r]^{\psi_{+,1}}& \iSHI(\ga_{n_1+1,n_2+1})\\
    \iSHI(\ga_{n_1,n_2})\ar[r]_{\psi_{+,0}}\ar[u]^{\psi_{0,+}}\ar[ur]|-{\psi_{+,+}}& \iSHI(\ga_{n_1+1,n_2})\ar[u]_{\psi_{1,+}}}
\end{gathered}
\end{equation}
The edge maps $\psi_{+,1}$, $\psi_{+,0}$, $\psi_{1,+}$, and $\psi_{0,+}$ are the natural positive bypass maps, each induced by a surgery cobordism along some curve in the closure. The two compositions
\[
(\psi_{1,+})\ci(\psi_{+,0}) \quad\text{and}\quad (\psi_{+,1})\ci(\psi_{0,+})
\]
represent two different decompositions of the same cobordism from the closure of $(M_T,\ga_{n_1,n_2})$ to the closure of $(M_T,\ga_{n_1+1,n_2+1})$. Hence, they commute up to suitable choices of signs; see \cite[Remark 7.7]{Ye2026infty} for more discussion on the sign choices on the hypercube complex. The diagonal map $\psi_{++}$ is defined using a $1$-parameter family of metrics on the composed cobordism. To pass from the chain level to the homology level, we implicitly use the fact that a chain complex over a field is quasi-isomorphic to its homology. See also the explicit construction of the homological perturbation lemma for hypercubes in \cite[Lemma 2.11]{HHSZ22perturb} and \cite[Lemma 3.3]{Josh2023trefoil}.

Similar to the construction of $D$ in (\ref{eq: defn D}) for $k=1$, we define a complex $(C,D)$ by 
\begin{equation} \label{eq: k=2 (C,D) complex}
\begin{gathered}
\xymatrix@C=5pc@R=2pc{ \iSHI(\ga_{n_1,n_2+1})\ar[r]^{D_{(0,1),(1,1)}}& \iSHI(\ga_{n_1+1,n_2+1})\\
 \iSHI(\ga_{n_1,n_2})\ar[r]_{D_{(0,0),(1,0)}}\ar[u]^{D_{(0,0),(0,1)}}\ar[ur]|-{D_{(0,0),(1,1)}}& \iSHI(\ga_{n_1+1,n_2})\ar[u]_{D_{(1,0),(1,1)}}}
\end{gathered}
\end{equation}
where the edge maps are sums of positive and negative bypass maps
\begin{equation}\label{eq: D1-D4}
    \begin{aligned}
        D_{(0,0),(1,0)} &= \psi_{+,0} + \psi_{-,0}, &
        D_{(0,1),(1,1)} &= \psi_{+,1} + \psi_{-,1} \\
        D_{(0,0),(0,1)} &= \psi_{0,+} + \psi_{0,-}, &
        D_{(1,0),(1,1)} &= \psi_{1,+} + \psi_{1,-},
    \end{aligned}
\end{equation}
 and the diagonal map is given by \begin{equation}\label{eq: D5}
    D_{(0,0),(1,1)} = \psi_{+,+} + \psi_{+,-} + \psi_{-,+} + \psi_{-,-}.
\end{equation} We have mentioned the construction of the diagonal component $\psi_{+,+}$. The other diagonal components are defined similarly. For example, the map $\psi_{-,+}$ is induced by the chain homotopy between the two chain-level compositions corresponding to \[(\psi_{1,+})\ci (\psi_{-,0})\aand (\psi_{-,1})\ci(\psi_{0,+}).\]

The construction of $D$ implies
that it is also a differential. Note from \eqref{eq: k=2 (C,D+)} that \[D^+=\sum_{v \in \{+,0,1\}^2}\psi_v.\]
\begin{notation}
    We declare a bypass map $\psi_v$ to be zero if $v$ has no component equal to $+$ or $-$, since such $v$ do not correspond to actual bypasses.  Thus in the above sum, the terms $\psi_{0,0}$, $\psi_{0,1}$, $\psi_{1,0}$, and $\psi_{1,1}$ are all zero by convention.
\end{notation}

Similar to the $k=1$ case, the assumption $H_2(M;\Z)=0$ implies that there are weakly admissible surfaces $S_i\subset M_T$ for $i=1,2$ with boundary $\partial S_i$ consisting of parallel copies of $T_i$ and some other arcs in $\partial M$. Furthermore, we can arrange the positivity of the algebraic intersection number
\[ a_i = \pa S_i\cdot m_i > 0 \]
for each $i \in \{1,2\}$, and we can also arrange that
\[ \pa S_i\cap m_j=\varnothing \]
for each $i\neq j\in\{1,2\}$. 

In the actual construction in Part \ref{part: Construction of the differential}, we will show that the complex $(C,D)$ admits a renormalized $(S_1,S_2)$-multi-grading such that all maps in $D^+$ preserve the multi-grading, while the other maps decrease at least one component of the multi-grading without increasing the remaining component. Hence, we write
\begin{equation} \label{eq: D decompose into plus minus}
D=D^++D^-,
\end{equation}
where $D^-$ is the sum of the other maps. Again, we apply Lemma \ref{lem: cancellation lemma}, using the filtration induced by the sum of the tangle multi-grading, to see that, similar to \eqref{eq: after cancel}, the map $D^-$ induces a differential
\begin{equation}\label{eq: D bullet}
\partial_{I,\cH}=D^-_\bu \text{ on }H_*(C,D^+)\cong \iSHI(M_T,\ga_{+,+})=\iSHI(M_T,\ga_T),
\end{equation}
whose homology is isomorphic to
\[
H_*(C,D^++D^-)=H_*(C,D).
\]
Finally, we aim to show that
\begin{equation}\label{eq: iso of C D}
    H_*(C,D)\cong \iSHI(M,\ga)
\end{equation}

By Remark \ref{rem: higher decomposition}, even though $n_1$ and $n_2$ are large enough, the isomorphism does not follow directly from the decomposition (\ref{eq: -1 decomp}) and the iterated mapping cone for $(-1)$-surgeries on the meridians $m_1$ and $m_2$. We describe more details as follows.


We consider the following diagram, whose columns and rows in this diagram are portions of the exact sequences associated with sums of positive and negative bypass maps, as in the $k=1$ case:
\begin{equation} \label{eq: k=2 big diagram}
\begin{gathered}
\xymatrix@C=3pc@R=2pc{0\ar[r]&\iSHI(M_{T_1},\ga_{n_1})\ar[r]^{D_{T_1}}&\iSHI(M_{T_1},\ga_{n_1+1})\ar@[brown]@{>>}[r]& \iSHI(M,\ga)\\
& \iSHI(M_T,\ga_{n_1,n_2+1})\ar@[brown]@{>>}[u] \ar[r]\save [].[r].[dr]*[F.]\frm{}\restore&  \iSHI(M_T,\ga_{n_1+1,n_2+1})\ar@[brown]@{>>}[u]&\\
& \iSHI(M_T,\ga_{n_1,n_2}) \ar[u]\ar[r]&  \iSHI(M_T,\ga_{n_1+1,n_2})\ar[u]&\\
&0\ar[u]&0\ar[u]&}
\end{gathered}
\end{equation}
The maps in the middle dotted box are the edge maps in $D$, i.e., the horizontal and vertical arrows in \eqref{eq: k=2 (C,D) complex}, and we write
\[D^\p = D_{(0,0),(1,0)} + D_{(0,1),(1,1)} + D_{(0,0),(0,1)} + D_{(1,0),(1,1)}\]
for their sum. It is still a differential because the edge maps on the homology commute up to sign without chain homotopies.

For $n_1$ large, following \S \ref{subsec: One tangle component}, the brown map in the upper right of \eqref{eq: k=2 big diagram} is surjective and defines a quasi-isomorphism
\begin{equation} \label{eq: k=2 cone DT1 to Mga}
    \cone(D_{T_1})\to \iSHI(M,\ga).
\end{equation}
Having fixed a sufficiently large value of $n_1$, we choose $n_2$ to be sufficiently large as well (indeed, we will eventually show that the condition ``$n_2$ is large enough'' is independent of $n_1$, though we do not need this fact). Then the two vertical brown arrows in \eqref{eq: k=2 big diagram} are surjective and define a quasi-isomorphism. \begin{equation}\label{eq: subtle iso}
    (C,D^\p)\to \cone(D_{T_1}).
\end{equation}
Note that the quasi-isomorphism (\ref{eq: subtle iso}) only makes sense when we study special closures of all involved balanced sutured manifolds and modify the constant $c_\pm$ in (\ref{eq: -1 decomp}) carefully. After doing that in Part \ref{part: Construction of the differential}, we compose the quasi-isomorphisms \eqref{eq: k=2 cone DT1 to Mga} and \eqref{eq: subtle iso} to obtain a quasi-isomorphism
\[(C,D^\p)\to  \iSHI(M,\ga).\]

At this point it remains to show that
\begin{equation}\label{eq: spectral sequence D}
    H_*(C,D^\p)\cong H_*(C,D).
\end{equation}
The cube filtration on $(C,D)$ (cf.\ \cite[Definition 7.5]{Ye2026infty} and \cite[Construction 3.28]{TY2026infinity}) gives rise to a spectral sequence
\[
H_*(C,D^\p)\implies H_*(C,D),
\]
and we claim that this spectral sequence collapses. This will establish \eqref{eq: spectral sequence D}.

Indeed, to compute the homology with respect to $D^\p$, we take the vertical filtration and apply the cancellation lemma, Lemma \ref{lem: cancellation lemma}. We first cancel the vertical edge maps $D_{(0,0),(0,1)}$ and $D_{(1,0),(1,1)}$ in $D^\p$, which are injective.
This implies that the resulting chain complex is supported at the vertices on the top edge of the rectangle. Under the quasi-isomorphism \eqref{eq: subtle iso}, the induced differential in the top edge after cancellation coincides with the map $D_{T_1}$, which is also injective. Thus, when we further cancel the induced differential in the top edge, the result $H_*(C,D^\p)$ is supported in the upper right vertex of the rectangle. Hence in the spectral sequence \eqref{eq: spectral sequence D}, there is no room for differentials in the higher pages, proving the desired collapse result and hence the isomorphism \eqref{eq: iso of C D}.

\subsection{The general case}\label{subsec: general case}Next, we explain the general form of the differential $\pa_{I,\cH}$ in \eqref{eq: main diff}. For any $k$-tuple
\[
\vec{n}=(n_1,\ldots,n_k)\in(\mathbb{Z}\cup\{+,-\})^k,
\]
we define a suture $\ga_{\vec{n}}\subset\partial M_T$ as follows. When restricted to the annulus $N(m_i)\subset\partial M_T$, it consists of a pair of oppositely oriented cocores that wind $n_i$ times around the meridian direction of $m_i$ if $n_i\in\mathbb{Z}$.

The construction of the sutures $\ga_{\vec{n}}$ is analogous to the previous cases $k=1$ and $k=2$. We first choose disjoint arcs $\zeta_{i,\pm}$ connecting the endpoints $p_{i,\pm}$ of $T_i$ on $R_\pm(\ga)$ to the suture $\ga$, and then use the induced arcs on $R_\pm(\ga_T)$ to construct $\ga_{\vec{0}}$ by performing band sums along these arcs. Recall that $\vec{0}=(0,\ldots,0)$, as in Notation \ref{not: set}. We then construct $\ga_{\vec{n}}$ from $\ga_{\vec{0}}$ by performing $n_i$ twists along $m_i$ for each $i\in\un{k}$ with $n_i\in\mathbb{Z}$. For $n_i\in\{+,-\}$, the modification is as depicted in the first and last two subfigures of Figure \ref{fig: the new Ga_n with 2-handle attached}. We note that
\[
\ga_{\vec{+}}=\ga_T,
\]
where, again, $\vec{+}=(+,\ldots,+)$ as in Notation \ref{not: set}.

We define a hypercube complex $(C,D)$ by
\begin{equation*}
    C = \bigoplus_{\epsilon\in\{0,1\}^k}  \iSHI(M_T,\ga_{\vec{n}+\epsilon}),~ 
    D = \sum_{\substack{\epsilon,\epsilon^\p\in\{0,1\}^k \epsilon<\epsilon^\p}} D_{\epsilon,\epsilon^\p},
\end{equation*} 
where
\begin{equation} \label{eq: general D epsilon, epsilon'}
    D_{\epsilon,\epsilon^\p}: \iSHI(M_T,\ga_{\vec{n}+\epsilon}) \to  \iSHI(M_T,\ga_{\vec{n}+\epsilon^\p})
\end{equation}
is defined as follows. If $\epsilon^\p$ is obtained from $\epsilon=(\epsilon_1,\dots,\epsilon_k)$ by replacing $0$ with $1$ in exactly $l$ coordinates, at indices $i_1,\ldots,i_l\in\un{k}$, then $D_{\epsilon,\epsilon^\p}$ is a sum of maps of the form \[D_{\epsilon,\epsilon^\p} = \sum_v \psi_v,\] where this sum is taken over all $2^l$ vectors
\[v=(v_1,\ldots,v_k) \in\{+,-,0,1\}^k \]
of the form
\[ v_j = \begin{cases} +\text{ or }-, & j \in \{i_1,\dots,i_l\} \\ \epsilon_j & \text{otherwise}. \end{cases} \]
In other words, we sum over all $v$ obtained from $\epsilon$ by replacing $0$ with either $+$ or $-$ in the entries at positions $i_1,\ldots,i_l$. An alternative way to write this is the mixed construction in \cite[Equation (2.16)]{TY2026infinity}.
 
For example, there are two such vectors $v$ when  $l=1$, obtained  by replacing  the $i_1$-th coordinate of $\epsilon$ with $+$ or $-$, and the corresponding edge maps $\psi_v$ are the  positive and negative bypass maps \[ \iSHI(M_T,\ga_{\vec{n}+\epsilon}) \to  \iSHI(M_T,\ga_{\vec{n}+\epsilon^\p}),\] respectively. 

Let $D_{\epsilon,\epsilon^\p}^+$ be the sum of those components  $\psi_v$ of $D_{\epsilon,\epsilon^\p}$ for which $v\in\{+,0,1\}^k$, and define $D$ and $D^-$ by
\[
    D^+ = \sum_{\epsilon<\epsilon^\p\in\{0,1\}^k} D^+_{\epsilon,\epsilon^\p}, ~D = D^++D^-.
\]
Following Remark \ref{rem: bundle data}, each of the constituent bypass maps in the definition of $D^+$ can be realized as a surgery cobordism map on a suitable special closure, and $D^+$ is the differential on the corresponding iterated mapping cone. This implies that $D^+$ is a differential. We can then apply the same argument, replacing some of the positive bypass maps with negative ones, to deduce that $D$ is a differential as well. Again by \cite[Theorem 1.4]{TY2026infinity}, we obtain a quasi-isomorphism\[(C,D^+)\cong \iSHI(M_T,\ga_{\vec{+}}=\ga_T).\]

The assumption $H_2(M;\Z)=0$ again implies the existence of weakly admissible surfaces $\{S_i\}_{i\in\un{k}}$ in $M_T$ with
\begin{equation} \label{eq: partial S_i cdot m_j}
\partial S_i\cdot m_j=a_i\cdot \delta_{i,j}\ge 0,
\end{equation}
where the $a_i$ are positive integers and $\delta_{i,j}$ is the Kronecker delta. We call the $S_i$ \emph{tangle Seifert surfaces}. We will show that these surfaces induce a $\{S_i\}_{i\in\un{k}}$-multi-grading on $(C,D)$, called the \emph{tangle multi-grading}, such that, after renormalization by stabilizations, $D^+$ is the component of $D$ that preserves the tangle multi-grading, while all other components of $D$ decrease at least one component of the multi-grading and do not increase any of the others.

\brem\label{rem: disk grading for cube}
Following the same idea as in Remark \ref{rem: disk grading}, we will also construct the disk multi-grading on $(C,D)$ associated with the disk surfaces $\{D_j\}_{j\in\un{l}}$ from \S\ref{Generators by disk decomposition}, and show that the quasi-isomorphisms preserve both the tangle and disk multi-gradings. For the same reason as in Remark \ref{rem: disk grading}, the tangle multi-grading on $\iSHI(M_T,\ga_T)$ can be recovered as linear combinations of the components of the disk multi-grading.
\erem

As before, we apply Lemma \ref{lem: cancellation lemma}, using the filtration induced by the sum of the tangle multi-grading, to obtain a differential \[\pa_{I,\cH}=D^-_\bu\text{ on }H_*(C,D^+)\cong \iSHI(M_T,\gamma_T)\] as in \eqref{eq: D bullet} with \[H_*(\iSHI(M_T,\ga_T),\pa_{I,\cH})\cong H_*(C,D)\]

We fix some $\vec{n}\in \Z^k$ such that $n_1$ is large enough, $n_{2}$ large enough with respect to $n_1$, and so on---in fact, we will eventually see from the proof of Proposition \ref{prop: surgery cube H support} that the condition ``$n_l$ is large enough'' can be made to be independent of $n_{l^\p}$ for $l^\p<l$. Following the proof in the case $k=2$, while taking more care to deal with special closures as in Remark \ref{rem: bundle data}, we can eventually show that \begin{equation*}\label{eqn:homologyC}H_*(C,D) \cong  \iSHI(M,\ga).\end{equation*}  


\subsection{Formal variables for grid diagrams}\label{subsec: Formal variables for the grid diagram}
In the preceding subsections, we used the assumption $H_2(M;\Z)=0$ to guarantee that $[T_i]=0\in H_1(M,\pa M;\Q)$, and hence to find the weakly admissible surfaces $\{S_i\}_{i\in\un{k}}$. These surfaces ensure the existence of the tangle multi-grading, and then we can apply Lemma \ref{lem: homological perturbation lemma} or Lemma~\ref{lem: cancellation lemma} to construct the differentials= $\partial_{I,\cH}=D^-_\bu$=.

In this subsection, we discuss how to relax the assumption $H_2(M;\Z)=0$ while still applying Lemma \ref{lem: homological perturbation lemma} through the introduction of formal variables. This construction, inspired by Ghosh--Zemke's free model for $\KHI^-$ \cite[\S 13]{GZ2021}, is important in the proof of Theorem \ref{thm: main grid diagram}. We therefore focus primarily on the setup of grid diagrams. However, the construction generalizes straightforwardly to any multi-pointed Heegaard diagram of a knot $K$ in a closed $3$-manifold $Y$, and even to other settings where the manifold $M$ and tangle $T$ satisfy suitable homological conditions.

Let $\bG=(T^2,\al,\be,O,X)$ be a grid diagram of a knot $K\subset S^3$ with
\[
|\al|=|\be|=|O|=|X|=r>2.
\]
Let $(\ov{M},\ov{\ga})$ be the balanced sutured manifold associated to the Heegaard diagram
\[
\ov{\cH}=(T^2\backslash N(X),\al,\be).
\]
We use the overline notation for $\ov{M}$, $\ov{\ga}$, and $\ov{\cH}$ to distinguish them from the sutured manifold $(M,\ga)$ in Theorem \ref{thm: main grid diagram}, which is defined by the Heegaard diagram
\[
\cH=(T^2\bs \inr N(O\cup X),\al,\be).
\]
Since
\[
\ov{M}\cong S^3\setminus\bigcup_{i=1}^r B_i^3,
\]
we have
\[
H_2(\ov{M};\Z)\cong \Z^{r-1}\neq 0.
\]

Let $\cD_i$ be the closures of the components of $T^2\backslash(\al\cup\be)$ that contain neither an $O$ nor an $X$. We choose a basepoint $p_i$ in the interior of each $\cD_i$, which induces a tangle component $T_i=p_i\times I$ in both $\ov{M}$ and $M$. Note that there are
\[
k=r^2-2r
\]
such components. We also define $T_{k+j}=O_j\times I$ for $j\in\un{r}$, and set
\begin{align*}
T&=\bigcup_{i=1}^k T_i, &
\ov{T}&=\bigcup_{i=1}^{k+r} T_i.
\end{align*}
Note that \eqref{eq: M T} gives a natural identification
\[
\ov{M}_{\ov{T}}\cong M_T.
\]
\begin{notation}\label{not: double use n}
    We write $\fn=k+r$ for simplicity. Note that it should not be confused with the subscripts $n_i$ appearing in the suture $\ga_{\vec{n}}$ below.
\end{notation}

For each tangle component $T_i$ of $\ov{T}$, we construct arcs
\[
\zeta_{i,\pm}\subset R_\pm(\ov{\ga})
\]
connecting $p_i$ or $O_j$ to the meridian of the $X$-basepoint in the same row (for $\zeta_{i,-}$) or column (for $\zeta_{i,+}$). Note that we do not include the various $X_i\times I$ as tangle components, since neighborhoods of these have already been removed in the construction of the sutured manifold $(\ov{M},\ov{\ga})$ with nonempty sutures.

With these choices of $\{\zeta_{i,\pm}\}_{i\in\un{\fn}}$, we construct each suture
\[
\ga_{\vec{n}},\qquad \vec{n}\in(\Z\cup\{+,-\})^{\fn}
\]
on $\pa\ov{M}_{\ov{T}}=\pa M_T$ as before. We also construct disk surfaces
\[
\{D_i\}_{i\in\un{l}}
\]
as in \S \ref{Generators by disk decomposition} from the intersection points $\al_s\cap\be_t$, for $s,t\in\un{r}$. Note that $l=r^2$, since $|\al_s\cap\be_t|=1$ for every $s$ and $t$.

We can also construct tangle Seifert surfaces $S_i$ for $T_i$ with $i\in\un{k}$. However, the boundary $\partial S_i$ may contain parallel copies of $O_j\times I$ for $j\in\un{r}$. Hence the bypass maps corresponding to $O_j$ will also shift the tangle multi-grading. Moreover, a Seifert surface for the knot $K$ induces a weakly admissible surface $S_K$ in $M_T$, whose boundary $\partial S_K$ consists of one copy of $O_j\times I$ and one copy of $X_j\times I$ for each $j\in\un{r}$, together with several copies of the meridians $m_i$ of $T_i$ for $i\in\un{k}$. We choose the orientation of $S_K$ such that
\[
\partial S_K\cdot m_{O_j}=-\partial S_K\cdot m_{X_j}=1
\]
for $j\in\un{r}$. We call $S_K$ the \emph{Seifert surface} of $K$ in $M_T$ and call the associated $S_K$-grading the \emph{Alexander grading}.

To apply the homological perturbation lemma (Lemma \ref{lem: homological perturbation lemma}), we introduce formal variables $\{U_j\}_{j\in\un{r}}$ and the coefficient ring
\begin{equation}\label{eq: coefficient ring R}
    \cR=\cR_r=\C[\{U_j\}_{j\in\un{r}}].
\end{equation}
After renormalization by stabilizations, we can assume that the positive bypass map corresponding to $O_j$ preserves the tangle multi-grading, while the negative bypass map corresponding to $O_j$ shifts the tangle multi-grading and the Alexander grading by
\begin{align}\label{eq: defn f p}
    \vec{f}_j &= (f_{j,1},\ldots,f_{j,k},f_{j,k+1})\in \Z^k\times\Z, &
    f_{j,i}&=-2\cdot(\pa S_i\cdot m_{O_j}),
\end{align}
where we declare that $S_{k+1}=S_K$. Note that $f_{j,k+1}=-2$ for every $j\in\un{r}$.

We now construct a chain complex $(C_U,D_U)$ over $\cR$. First, we define
\[
C_U=\bigoplus_{\epsilon\in\{0,1\}^{\fn}}
\iSHI(M_T,\ga_{\vec{n}+\epsilon})\ot_\C\cR,
\]
and extend the tangle multi-grading and the Alexander grading to $C_U$ by setting
\begin{equation}\label{eq: deg of U}
 \operatorname{gr}U_j=-\vec{f}_j\in\Z^k\times\Z,
\end{equation}
which cancels the grading shift in \eqref{eq: defn f p}.  
%
%
Then we define the differential $D_U:C_U\to C_U$ to be a sum of the form
\[
D_U=\sum_{\substack{\epsilon,\epsilon^\p\in\{0,1\}^{\fn}\\ \epsilon<\epsilon^\p}}
D_{\epsilon,\epsilon^\p,U},
\]
whose components are maps
\[
D_{\epsilon,\epsilon^\p,U}:
\iSHI(M_T,\ga_{\vec{n}+\epsilon})\ot_\C\cR
\to
\iSHI(M_T,\ga_{\vec{n}+\epsilon^\p})\ot_\C\cR
\]
defined analogously to \eqref{eq: general D epsilon, epsilon'} as follows. If $\epsilon^\p$ is obtained from $\epsilon$ by replacing $0$ by $1$ in coordinates $i_1,\ldots,i_l\in\un{\fn}$, then $D_{\epsilon,\epsilon^\p,U}$ is a sum of maps of the form
\[
D_{\epsilon,\epsilon^\p,U}=\sum_v U_v\cdot\psi_v,
\]
where this sum is taken over all $2^l$ vectors
\[
v=(v_1,\ldots,v_{\fn})\in\{+,-,0,1\}^{\fn}
\]
of the form
\[
v_j=
\begin{cases}
+\text{ or }-,&j\in\{i_1,\dots,i_l\},\\
\epsilon_j,&\text{otherwise},
\end{cases}
\]
and where we take
\[
U_v=\prod_{\substack{j\in\un{\fn}\\v_j=-}}U_j.
\]
In other words, we sum over all $v$ obtained from $\epsilon$ by replacing $0$ with either $+$ or $-$ in the entries $i_1,\ldots,i_l$, and we multiply by $U_{i_j}$ whenever we replace $0$ with $-$ in the $i_j$-th entry.

For example, when $l=1$, there are two such vectors $v$, obtained by replacing the $i_1$-th coordinate of $\epsilon$ with either $+$ or $-$, and the corresponding edge map is
\[
D_{\epsilon,\epsilon',U}=\psi_++U_{i_1}\cdot\psi_-.
\]

Let $D_{\epsilon,\epsilon^\p,U}^+$ be the sum of those components $\psi_v$ of $D_{\epsilon,\epsilon^\p,U}$ for which $v\in\{+,0,1\}^{\fn}$, and define $D^+_U$ and $D^-_U$ by
\begin{align*}
    D^+_{U} &= \sum_{\epsilon<\epsilon^\p\in\{0,1\}^{\fn}} D^+_{\epsilon,\epsilon^\p,U}, &
    D_U &= D^+_U+D^-_U.
\end{align*}
Again, both $D_U$ and $D_U^+$ are differentials by construction. Since the formal variables $U_j$ do not appear as coefficients in $D_U^+$, we know that
\begin{equation}\label{eq: tensor U variable}
    (C_U,D_U^+)=(C,D^+)\ot_\C\cR
\end{equation}
for the chain complex $(C,D^+)$ over $\C$ constructed as in \S \ref{subsec: general case}. Hence $(C_U,D_U^+)$ is also quasi-isomorphic to its homology $H_*(C_U,D_U^+)$, viewed as a complex with trivial differential. To apply Lemma \ref{lem: homological perturbation lemma}, it suffices to show that $D^-_U\circ h$ is locally nilpotent for any chain homotopy $h$ with the following properties:
\benum
\item It is a perturbation homotopy in the sense of Lemma \ref{lem: homological perturbation lemma}, where we take the complex $(C,d^+)$ in that lemma to be $(C_U,D_U^+)$;
\item It is $\cR$-equivariant;
\item It preserves the tangle multi-grading and the Alexander grading.
\eenu
Such a chain homotopy always exists due to (\ref{eq: tensor U variable}).

Note that by construction, we know that $D^-_U$ is $\cR$-equivariant, shifts the tangle multi-grading nonpositively, and preserves the Alexander grading. Moreover, if a component of $D^-_U$ preserves the tangle multi-grading, then it must contain nontrivial formal variables $U_j$; each $U_j$ factor has Alexander grading $2$.

We fix a $\C$-basis $\{x_u\}_{u\in\un{w}}$ of $C$ such that each element is homogeneous with respect to the tangle multi-grading and the Alexander grading. Since $D^-_U\circ h$ is $\cR$-equivariant, we only need to prove the local nilpotency for each fixed element $x_u$. When $N\in\Z_+$ is large enough, we know that $(D^-_U\circ h)^N(x_u)$ is a linear combination of elements of the form
\[\left(\prod_{j=1}^rU^{o_j}\right)\cdot x_v\]for $o_j\in \N$ such that either at least one of the tangle multi-grading components of $x_v$ is very small, or the sum $\sum o_j$ is very large and then $x_v$ must have very small Alexander grading.  In either case, each of these elements must be zero, because $C$ is nonzero in only finitely many tangle multi-gradings and in only finitely many Alexander gradings.  This establishes that $D_U^- \circ h$ is locally nilpotent, as desired.

Now we can apply Lemma \ref{lem: homological perturbation lemma}, and we obtain a differential
\[ \pa_{I,\bG}=D^-_{U,\bu}\text{ on } H_*(C_U, D^+_U) \cong \iSHI(M_T,\ga_T)\ot\cR\]
as in \eqref{eq: D bullet}.
\brem
We can set the formal variables $U_j$ to $0$, which recovers the differential $\pa_{I,\cH}$ without formal variables from \S \ref{subsec: general case}, provided that we carefully work with special closures as discussed in Remark \ref{rem: bundle data}. We cannot set the $U_j$ to $1$, since they have nontrivial tangle multi-gradings, as indicated by \eqref{eq: deg of U}. However, it is worth noting that we only use \eqref{eq: deg of U} to simplify the proof that $D^-_U\circ h$ is locally nilpotent. Indeed, in \S \ref{subsec: cross region}, we allow some formal variables to be set to $1$ in certain disk multi-grading summands, because in that setting we can prove local nilpotency without appealing to \eqref{eq: deg of U}.
\erem
\brem\label{rem: KHI minus}
We do not aim to compute the homology of $(\iSHI(M_T,\gamma_T)\ot\cP, \pa_{I,\bG})$, but will instead merely use the existence of such an extension of $\pa_{I,\cH}$ later.  However, we expect that the homology is related to the minus version of instanton knot homology $\KHI^-(S^3,K)$ defined by the second author in \cite{li2019direct}.
\erem

\section{Compuatation of the differential}\label{sec: Compuatation of the differential}

In this section, we focus on the properties of the differential $\partial_{I,\cH}$ in Theorem \ref{thm: main nice diagram}. We suppose $(M,\ga)$ is a balanced sutured manifold and $\cH$ is a Heegaard diagram compatible with $(M,\ga)$, potentially obtained after some product disk decompositions as in \S \ref{Generators by disk decomposition}. Moreover, we assume that $H_2(M;\Z)=0$, so that we have the construction of $\partial_{I,\cH}$ from \S \ref{subsec: One tangle component}--\ref{subsec: general case}.

We will use definitions from Heegaard Floer theory without introducing them. More details will be provided in \S \ref{sec: Restrictions from nice and grid diagrams}.

From \cite[Theorem 3.3]{SW2010nice}, a positive domain of Maslov index one in a nice diagram must be either an embedded empty bigon or an embedded empty square, which we will respectively call a \emph{bigon} and a \emph{rectangle} for simplicity. From \cite[Theorem 3.4]{SW2010nice}, the coefficient of such a domain in $\pa_{\SFC,\cH}$ is $\pm 1$. These results are stated for Heegaard diagrams of \emph{closed} 3-manifolds, but the corresponding statement for balanced sutured manifolds is \cite[Theorem 7.4]{juhasz2008floer}.

We recall the identification of $\iSHI(M_T,\gamma_T)$ with $\C\langle \{e_\bfx\}_{\bfx\in \bfS(\cH)}\rangle$ from \eqref{eq: BLY identification}.  Using this identification, if we could show that the coefficient
\[\langle \partial_{I,\cH}(e_\bfx),e_\bfy\rangle\]
also counts the (signed) number of positive Maslov index one domains from $\bfx$ to $\bfy$, then this together with \eqref{eq: main diff} would mean that \[\iSHI(M,\ga)\cong \SFH(M,\ga;\C).\]
Unfortunately, the best results we can prove in this direction are Theorems \ref{thm: main nice diagram} and \ref{thm: main grid diagram}, whose proofs will be sketched in this subsection.

\subsection{Restrictions from Heegaard and grid diagrams}\label{subsec: Restrictions on the differential}

To compare the differential $\partial_{I,\cH}$ in (\ref{eq: main diff}) with the differential $\partial_{\SFC,\cH}$, we first show that the behavior of $\partial_{I,\cH}$ is constrained to resemble that of $\partial_{\SFC}$. Subsequently, we demonstrate how it interacts with the positive Maslov index-$1$ domains in the following subsection.

Recall from \S \ref{sec: Construction of the differential} that on the complex $(C,D)$ over $\C$, there are disk and tangle multi-gradings associated with stabilizations of disk surfaces $\{D_j\}_{j\in\un{l}}$ and tangle Seifert surfaces $\{S_i\}_{i\in\un{k}}$, respectively, such that $D^+$ is grading-preserving and the grading shifts of components in $D^-$ depend on the algebraic intersection numbers with the meridians $\{m_i\}_{i\in\un{k}}$. Through the quasi-isomorphism, these coincide with the disk and tangle multi-gradings on $\iSHI(M_T,\ga_T)$.

For grid diagrams, the complex $(C_U,D_U)$ over $\cR=\C[\{U_p\}_{p\in\un{r}}]$ also admits an Alexander grading associated with the Seifert surface $S_K$ of $K$ in $M_T$.  From Remarks \ref{rem: disk grading} and \ref{rem: disk grading for cube}, the tangle multi-grading and the Alexander grading on $\iSHI(M_T,\ga_T)$ are obtained from linear combinations of the disk multi-grading.

The decomposition \eqref{eq: disk decomp} and the discussion after it tell us that any two generators $e_\bfx$ and $e_\bfy$ for $\bfx,\bfy\in\bfS(\cH)$ are supported in different disk multi-gradings. Hence to obtain the coefficient
\[\langle \pa_{I,\cH}(e_\bfx),e_\bfy\rangle,\]
it suffices to restrict to the disk multi-gradings \begin{equation}\label{eq: vec c}
    \vec{c}(\bfx)\aand\vec{c}(\bfy)
\end{equation}
associated to $e_\bfx$ and $e_\bfy$, respectively. Note that technically these multi-gradings are not necessarily in $\{-1,1\}^l$, but rather in
\[\prod_{j=1}^l\{p_j-1,p_j+1\}\]
for some integers $p_j\in\Z$, since we have renormalized the disk multi-grading by stabilizing the disks $D_j$.

We know from Lemma \ref{lem: grading properties SFC} that analogous gradings exist in $\SFH$, so we apply the same terminology and results to $\SFH$. There is also an identification
\[ \SFH(M_T,\ga_T)\cong \C\langle \{e_\bfx\}_{\bfx\in \bfS(\cH)}\rangle, \]
analogous to \eqref{eq: BLY identification} but with $\SFH$ in place of $\SHI$; see \cite[Remark 3.2]{BLY2020}. Similarly, any two generators lie in different disk multi-gradings, which coincide with the disk multi-gradings in \eqref{eq: vec c} for $\SHI$. Also, from \cite[Theorem 1.2]{LY2021} we have an equality 
\begin{equation}\label{eq: chi gr equal}
    \chi_{\mathrm{gr}}(\SHI(M_T,\ga_T))=\chi_{\mathrm{gr}}(\SFH(M_T,\ga_T))
\end{equation}
of graded Euler characteristics as elements of
\[ \Z[H_1(M_T;\Z)]/ {{\pm}H_1(M_T;\Z)}, \]
and this implies that the relative $\Z/2$-grading on $\{e_\bfx\}$ coincides with that of $\{\bfx\}$ in $\SFH(M_T,\ga_T)$, which is obtained from the intersection $\bT_\al\cap \bT_\be$. 

\brem
The equality \eqref{eq: chi gr equal} uses the fact that $H_1(M_T;\Z)$ is free, via \cite{LY2021}. However, even if $H_1(M_T;\Z)$ has torsion, we can replace \eqref{eq: chi gr equal} by an equality of \emph{enhanced} Euler characteristics, which is \cite[Theorem 1.1]{LY2021enhanced}.
\erem

Since $H_2(M_T,\pa M_T;\Z)$ is free and generated (though possibly not freely) by the disk surfaces $\{D_j\}_{j\in\un{l}}$, we will show in \S \ref{subsec: grading in SFH} that the spin$^c$ decomposition of $\SFH(M_T,\ga_T)$ is captured by the disk multi-grading. More precisely, there is an embedding\begin{equation}\label{eq: embedding D}
        \Xi_D: \spinc(M_T,\ga_T)\rightarrow \Z^{l}
\end{equation}
such that \begin{equation}\label{eq: difference xi}
    \Xi_D(\wti{\fs}_1)-\Xi_D(\wti{\fs}_2)=\big(\langle 2(\wti{\fs}_1-\wti{\fs}_2),[D_j,\pa D_j]\rangle\big)_{j\in\un{l}},
\end{equation}
where the factor of $2$ comes from our normalization in Construction \ref{cons: surface grading}.

In particular, we will see in Lemma~\ref{lem: spinc same extension} that any two $\wti{\fs}_1, \wti{\fs}_2 \in \spinc(M_T,\ga_T)$ induce the same $\spinc$ structure $\fs\in\spinc(M,\ga)$ if and only if the difference (\ref{eq: difference xi}) is a linear combination of the pairings
\begin{equation}\label{eq: pairing m}
 \left(2\cdot \langle \mathit{PD}([m_i]),[D_j,\pa D_j]\rangle\right)_{j\in\un{l}}= \left(-2\cdot(\pa D_j\cdot m_i)\right)_{j\in\un{l}}
\end{equation}
for all $i\in \un{k}$.  Since the negative bypass map corresponding to $T_i$ shifts the disk multi-grading exactly by \eqref{eq: pairing m} (cf.\ \eqref{eq: defn f p}), we deduce that the differential $\pa_{I,\cH}$ preserves the $\spinc(M,\ga)$ decomposition of the generating set $\bfS(\cH)$. Note that the above argument does not use the fact that $\cH$ is nice, so we can apply it to any Heegaard diagram $\cH$.

At the same time, we will prove that $\pa_{I,\cH}$ shifts the parity of the relative $\Z/2$-grading, by showing that the positive and negative bypass maps have the same $\Z/2$-grading shifts. This will finish the proof of the first paragraph of Theorem \ref{thm: main nice diagram}, asserting that the differential
\[ \partial_{I,\cH}: \SFC(\cH;\C) \to \SFC(\cH;\C) \]
preserves the spin$^c$ decomposition on $\SFC(\cH;\C)$ and shifts the relative $\Z/2$-grading by $1$.

The Heegaard diagram $\cH$ has no periodic domains, by \cite[Corollary 3.12]{juhasz2006holomorphic} and the assumption that $H_2(M;\Z)=0$.  Then given any two generators $\bfx,\bfy \in \bfS(\cH)$ with the same $\spinc$ structure on $(M,\ga)$, we apply \cite[Corollary 4.8 and Proposition 4.9]{juhasz2006holomorphic}, and the first paragraph in the proof of \cite[Lemma 3.14]{juhasz2006holomorphic}, to see that there is a unique domain $\cD$ in $\cH$ from $\bfx$ to $\bfy$.

We will show that the coefficient of the domain $\cD$ on the region $\cD_i$ is exactly the coefficient in the linear combination \eqref{eq: pairing m} for the meridian $m_i$. Recall that for $i\in\un{k}$, the tangle Seifert surface $S_i$ satisfies
\[ \pa S_i\cdot m_j=a_i\cdot \delta_{i,j}\ge 0 \]
as in \eqref{eq: partial S_i cdot m_j}. Then we can show that the difference of the tangle multi-gradings of $\bfx$ and $\bfy$ corresponds to the coefficients of the meridians.

Since the differential $\pa_{I,\cH}$ shifts the tangle multi-grading nonpositively and decreases at least one multi-grading, the domain $\cD$ must be a nontrivial positive domain. Moreover, the $\Z/2$-grading shift of $\pa_{I,\cH}$ implies that the Maslov index of the domain must be odd.

In the case that $\cH$ is nice, by the index formula in \cite[Proposition 7.3]{juhasz2008floer} (originally from Lipshitz \cite[Corollary 4.3]{Lipshitz2006cylindrical}), the domain $\cD$ has positive Maslov index. Then the Maslov grading difference $\gr(\bfx,\bfy)$, which we already know to be odd, is also positive.  This finishes the proof of the decomposition
\[ \pa_{I,\cH}=\sum_{i=0}^N\pa_{2i+1} \]
of \eqref{eq: decomposition odd maslov main}, where each term $\pa_{2i+1}$ decreases the Maslov grading on $\SFC(\cH;\C)$ by $2i+1$.  The only point which needs further elaboration is the existence of the upper limit of summation $N$, but this follows from the fact that only finitely many Maslov grading summands are nontrivial.

\subsection{Computation of the first differential}\label{subsec: Computation of the first differential}

In this subsection, we sketch the proof of Theorem~\ref{thm: d1 differential nice}, which will assert that in a nice diagram $\cH$, if there exists a positive domain $\cD$ from $\bfx$ to $\bfy$ with $\mu(\cD)=1$, then the coefficient \[\langle \pa_1 e_\bfx,e_\bfy\rangle\] of the differential $\pa_1$ in \eqref{eq: decomposition odd maslov main} is nonzero.

From the discussion of the disk multi-grading in \S \ref{subsec: Restrictions on the differential} (in particular around \eqref{eq: vec c}), it suffices to show that \begin{equation}\label{eq: restriction of differential}
    H_*\left(\iSHI(M_T,\ga_T,\vec{c}(\bfx))\oplus \iSHI(M_T,\ga_T,\vec{c}(\bfy)),\pa_{1,\bfx,\bfy}\right)=0,
\end{equation}
where $\pa_{1,\bfx,\bfy}$ is the restriction of $\pa_1$ to the corresponding multi-grading summands. Note that $\pa_{1,\bfx,\bfy}$ is indeed a differential, of the form
\[ \iSHI(M_T,\ga_T,\vec{c}(\bfx)) \xrightarrow{\partial_{1,\bfx,\bfy}} \iSHI(M_T,\ga_T,\vec{c}(\bfy)), \]
because $\pa_1$ decreases the Maslov grading by $1$ and so \[\langle \pa_1\bfx,\bfx\rangle=\langle \pa_1\bfy,\bfx\rangle=\langle \pa_1\bfy,\bfy\rangle=0.\]

Suppose $T_\cD\subset T$ consists of all tangle components whose basepoints are not in $\cD$, and let
\begin{equation}\label{eq: M D}
    (M_{\cD},\ga_{\cD})=(M_{T_\cD},\ga_{T_\cD}).
\end{equation}
Let $(M_T^\p,\ga_T^\p)$ and $(M_\cD^\p,\ga_\cD^\p)$ be obtained from $(M_T,\ga_T)$ and $(M_\cD,\ga_\cD)$, respectively, by decomposing along all disk surfaces disjoint from $\cD$.  Here the orientations on each disk are determined by the corresponding components of the multi-grading $\vec{c}(\bfx)$, or equivalently by $\vec{c}(\bfy)$, since away from $\cD$ the intersection points of $\bfx$ and $\bfy$ are the same; specifically, we recall that each component of the multi-grading takes values in $\{p_j\pm1\}$ for some integer $p_j$, and the sign of the ``$\pm1$'' dictates the orientation of the disk.  For intersection points that are disjoint from $\cD$, this sign will be $-1$ when these lie in $\bfx$ or equivalently in $\bfy$, and $+1$ otherwise, as indicated by Figure~\ref{fig:tubes}.

Since intersection points in $\bfx\cap\bfy$ are all disjoint from $\cD$, for any generator $e_\bfz$ that might arise by further decomposing $(M_T^\p,\ga_T^\p)$ along the remaining disk surfaces, the corresponding generator $\bfz\in\bfS(\cH)$ must contain $\bfx\cap \bfy$.  From the nice diagram assumption, we know $\cD$ is either an (embedded empty) bigon or rectangle. In both cases, we can show there are only two choices for the remaining intersection points in $\bfz$, and these choices result in $\bfx$ and $\bfy$. As a result, we have\[\dim \iSHI(M_T^\p,\ga_T^\p)=2,\]
because $\iSHI(M_T^\p,\ga_T^\p)$ is generated freely by these intersection points, as per the discussion in \S\ref{Generators by disk decomposition}.

On the other hand, we can define a differential
\begin{equation}\label{eq: pa about domain}
    \pa_{I,\cH,\cD}=D^-_{\cD,\bu}: \iSHI(M_T,\ga_T) \to \iSHI(M_T,\ga_T)
\end{equation}
as follows.  We write $D = D^+ + D^-$ as in \eqref{eq: D decompose into plus minus}, we let $D^-_{\cD}: C \to C$ be the sum of the components of $D^-$ that relate to tangles with basepoints in $\cD$, and we apply Lemma~\ref{lem: homological perturbation lemma} to produce the differential $D^-_{\cD,\bu}$ on $H_*(C,D^+)$.  This gives us the differential $\partial_{I,\cH,\cD}$, whose restriction is ultimately identified with the differential $\partial_{1,\bfx,\bfy}$ from \eqref{eq: restriction of differential}.  Similar to the isomorphism
\[H_*(C,D)\cong \iSHI(M,\ga)\]
of \eqref{eq: iso of C D}, we know that the homology \eqref{eq: restriction of differential} is isomorphic to $\iSHI(M_\cD^\p,\ga_\cD^\p)$. It is zero by model calculations for the bigon and the rectangle, basically because of Lemma \ref{lem: not taut} and Remark \ref{rem: compressible surface}, which finishes the proof of Theorem \ref{thm: main nice diagram}.


\subsection{Independence of the coefficients}\label{subsec: Independence of the coefficients}
We aim to prove Theorem \ref{thm: main grid diagram} by generalizing the usual $\{\pm1\}$-valued sign assignments on grid diagrams to let them take values in $\C^\times$. Originally, the grid homology for a grid diagram was defined over $\Z/2$ \cite[Chapter 4]{OSS2015grid}, and then sign assignments on rectangles were used in \cite[Chapter 15]{OSS2015grid} to lift the construction to $\Z$.

Various definitions of sign assignments have appeared in previous references, differing primarily in two aspects. The first aspect concerns the rules that a sign assignment must satisfy. These rules include the \emph{square rule} (Sq), \emph{horizontal rule} (Hor), and \emph{vertical rule} (Ver), all of which are defined in Definition \ref{defn: unit assignment}. The second aspect is the question of which rectangles are assigned signs: the answer could be either all rectangles, or only the empty ones. Table \ref{tab: sign} provides a list of some references adhering to these definitions. The references \cite{Sarkar2011sign, OSS2014sign} specifically address sign assignments for nice diagrams.  Other related references on combinatorial Heegaard Floer homology include \cite{LMW2008cob, MOS2009knot, SW2010nice, Sarkar2011tau, OSS2011U2, OSS2012nice, Sarkar2012shell, Manolescu2013grid, MOT2020grid, Eftehkary2021sign}.

\begin{table}[htbp]
\caption{References for sign assignments, grouped by conventions\label{tab: sign}}
\begin{tabular}{l||l|l}
 & Only (Sq) & (Sq), (Hor), and (Ver)   \\
 \hline\hline
All rectangles &  & \cite[Chapter 15]{OSS2015grid}, \\&&\cite{Gallais2008sign}, \cite[\S 4.2]{OSS2014sign}   \\
\hline
Empty rectangles & \cite[\S 3]{Sarkar2011sign} & \cite[\S 4.1]{MOST2007grid}\\ 
\end{tabular}
\end{table}

In this paper, we will modify the strategy in \cite[\S 4.1]{MOST2007grid} to prove that any choices of the coefficients in the differential $\pa_1$ provide isomorphic chain complexes. This will imply in particular that the homology of $\pa_1$ is isomorphic to the homology of $\pa_{\SFH}$. Beyond the model calculation for the bigon and rectangle as in \S \ref{subsec: Computation of the first differential}, we also need a model calculation for cross regions, which verifies the square rule (Sq). This is based on Lemma \ref{lem: S2 times I}; more details will be provided in \S \ref{subsec: cross region}.

\section{Further direction: proving the isomorphism}\label{sec: Further direction}

In this section, we consider all positive domains rather than just empty rectangles in a grid diagram. Let $\bG=(T^2,\al,\be,O,X)$ be a fixed grid diagram of size $r$. Since we work over a torus, we can always place an $X$-basepoint on the top right region of $\bG$. We call this basepoint $X_r$. Furthermore, we assume that the grid diagram represents an oriented knot, and the indices of the $O$ and $X$ marks are chosen so that if we travel along the knot according to this orientation, then we meet \[O_1,X_1,O_2,X_2,\ldots,O_r,X_r\] in precisely this order.

We define some sets of positive domains by
\begin{align*}
\sD^+_0 &= \{\text{positive domains }\cD \mid X_r(\cD)=0\} \\
\sD^+_{O,X} &= \{\text{positive domains }\cD \mid O_j(\cD)=X_j(\cD)=0\text{ for all }j\in \un{r}\},
\end{align*}
where $O_j(\cD)$ and $X_j(\cD)$ denote the multiplicities of the corresponding basepoints in the domain $\cD$. Moreover, we define\[\sD^+_{0,\odd}\subset \sD^+_0 \aand\sD^+_{O,X,\odd}\subset \sD^+_{O,X}\]
to be the subsets consisting of domains with odd Maslov indices; and given $\bfx,\bfy\in\bfS(\bG)$, we write
\[\sD^+_0(\bfx,\bfy) \subset \sD^+_0 \aand\sD^+_{O,X}(\bfx,\bfy) \subset \sD^+_{O,X} \]
for the positive domains from $\bfx$ to $\bfy$, and likewise for $\sD^+_{0,\odd}(\bfx,\bfy)$ and $\sD^+_{O,X,\odd}(\bfx,\bfy)$.

We define a ring $\sR$ with a distinguished element $\sQ$ by
\begin{equation}\label{eq: Q}
\begin{aligned}
    \sR &= \C[U_1,\ldots,U_r,V_1,\ldots,V_{r-1}], \\
    \sQ &= \left.\left(\sum_{i\in \Z/r}U_iV_i-\sum_{i\in\Z/r}V_iU_{i+1}\right)\right|_{V_r=0} \in \sR.
    \end{aligned}
\end{equation}Note that the sum in the definition of $\sQ$ appears as the curvature term in the master complex of Heegaard knot Floer homology studied in \cite{zemke2019link,dowlin2018sln}. We will write $\SFC(\bG;\C)$ and $\SFC(\bG;\sR)$ for the module generated by elements in $\bfS(\bG)$ over $\C$ and $\sR$, respectively.

\bdefn\label{defn: basefree assignment}
A \emph{basepoint-free assignment} for $\bG$ is a map $\cS:\sD^+_{O,X,\odd}\to \C$ such that\begin{equation}\label{eq: complex}
\begin{aligned}
    &\pa^{\cS}:\SFC(\bG;\C)\to \SFC(\bG;\C)\\&\pa^{\cS}\bfx=\sum_{\bfy\in\bfS(\bG)} \left(\sum_{\cD\in \sD^+_{O,X,\odd}(\bfx,\bfy)}\cS(\cD)\right)\cdot \bfy
\end{aligned}
\end{equation}
is a differential, i.e., such that
\[\pa^{\cS}\ci \pa^{\cS}=0.\] 

Similarly, an \emph{$X_r$-free assignment} for $\bG$ is a map $\wti{\cS}:\sD^+_{0,\odd}\to \C$ such that the map \begin{equation}\label{eq: complex 2}
\begin{aligned}
    &\pa^{\wti{\cS}}:\SFC(\bG;\sR)\to \SFC(\bG;\sR)\\
    &\pa^{\wti{\cS}}\bfx=\sum_{\bfy\in\bfS(\bG)} \left(\sum_{\cD\in \sD^+_{0,\odd}(\bfx,\bfy)}\wti{\cS}(\cD)\cdot U^{O_1(\cD)}_1\cdots U^{O_r(\cD)}_{\vphantom{1}r}\cdot V^{X_1(\cD)}_1\cdots V^{X_{r-1}(\cD)}_{r-1}\right) \cdot \bfy
\end{aligned}
\end{equation}
satisfies \[\pa^{\wti{\cS}}\ci \pa^{\wti{\cS}}=\sQ\cdot \id,\]
where $\sR$ and $\sQ$ are defined in \eqref{eq: Q}. 

Those assignments are said to be \emph{compatible} with a sign assignment $\cU$ (as in Definition \ref{defn: unit assignment}) if they take the same values on their domains. If we are given such assignments $\cS$ or $\wti{\cS}$, we will write $\pa=\pa^{\cS}$ and $\wti{\pa}=\pa^{\wti{\cS}}$ for short.
\edefn

\brem\label{rem: matrix factorization}
In Definition \ref{defn: basefree assignment}, note that $(\SFC(\bG;\sR),\pa^{\wti{\cS}})$ is not a chain complex but a \emph{curved complex} or \emph{matrix factorization} \cite{KR08matrix,zemke2019link}, where $\sQ$ is called the \emph{curvature}. The definitions of chain maps and chain homotopies still work as in the chain complex case if we restrict our attention to curved complexes of the same curvature.
\erem
Given a basepoint-free assignment $\cS$, the associated chain complex \eqref{eq: complex} has a filtration induced by the Maslov grading $\gr$ of generators (see \S \ref{subsec: Maslov grading}, and \eqref{eq: maslov grading} in particular; and Definition \ref{defn: a grading on generators} for the specific case of grid diagrams). Hence we can write
\begin{equation} \label{eq: maslov components of partial}
    \pa=\sum_{i=0}^N\pa_{2i+1}
\end{equation}
where
\[ \pa_{2i+1}\bfx=\sum_{\substack{\bfy\in\bfS(\bG)\\\gr(\bfx,\bfy)=2i+1}} \left(\sum_{\cD\in\sD^+_{O,X,\odd}} \cS(\cD)\right)\cdot \bfy.\]
Examining the relation $\pa\ci \pa=0$ in each Maslov grading yields an infinite sequence of relations
\begin{equation}\label{eq: pa equations}
\begin{aligned}
    \pa_1\ci \pa_1 &= 0, \\
    \pa_3\ci \pa_1+\pa_1\ci\pa_3 &= 0, \\
    \pa_5\ci \pa_1+\pa_3\ci\pa_3+\pa_1\ci \pa_5 &= 0,
\end{aligned}
\end{equation}
and so on.

For an $X_n$-free assignment $\wti{\cS}$, we extend the definition of Maslov grading to $\SFC(\bG;\sR)$ by setting 
\begin{equation}\label{eq: extension of maslov}
\begin{aligned}
\gr(U_i)&=0 \text{ for all }i\in\un{r}, \\
\gr(V_j)&=-2 \text{ for all }j\in\un{r-1}.
\end{aligned}
\end{equation}
Then $\wti{\pa}$ also decreases the filtration induced by the Maslov grading. We write \[\wti{\pa}=\sum_{i\ge 0}\wti{\pa}_{2i+1}=\wti{\pa}_{1}+\wti{\pa}_{3}+\wti{\pa}_5+\cdots.\]
analogously to \eqref{eq: maslov components of partial}, but note that there might be infinitely many nonzero terms $\wti{\pa}_{2i+1}$ because $\SFC(\bG;\sR)$ is not finitely generated over $\C$.

Since $\wti{\pa}\ci \wti{\pa}=\sQ\cdot \id$, we have \begin{equation}\label{eq: term}
    \langle \wti{\pa}\ci \wti{\pa}\bfx,\ U_1^{k_1}\cdots U_r^{k_r}\cdot V_1^{l_1}\cdots V_{r-1}^{l_{r-1}}\bfy\rangle=0
\end{equation}
for any exponents $k_i,l_j\in\N$, unless $\bfx=\bfy$ and the given coefficient of $\bfy$ appears as a monomial of $\sQ$. From the description of periodic domains in \cite[Equation (4), Lemmas 3.10 and 3.11]{ozsvath2008multivariable}
(we set $\bfw=X$ and $\bfz=O$), for fixed $\bfx,\bfy$ and $\{k_i\}_{i\in\un{r}},\{l_j\}_{j\in\un{r-1}}$, there exists a unique domain $\cD$ (not necessarily positive) from $\bfx$ to $\bfy$ with multiplicities $O_i(\cD)=k_i$ and $X_j(\cD)=l_j$ for $i\in\un{r}$ and $j\in\un{r-1}$, and with $X_r(\cD)=0$
(since $\wti\pa$ only counts domains in $\sD^+_{0,\odd}$). Then any two domains that contribute to $\wti{\pa}\ci\wti{\pa}$ in \eqref{eq: term} must concatenate to $\cD$. Note that the terms in $\sQ$ correspond to horizontal and vertical annuli, which each have Maslov index two, so we have
\begin{equation}\label{eq: ti pa equations}
\begin{aligned}
    \wti{\pa}_1\ci \wti{\pa}_1 &= \sQ\cdot \id, \\
    \wti{\pa}_3\ci \wti{\pa}_1+\wti{\pa}_1\ci\wti{\pa}_3 &= 0, \\
    \wti{\pa}_5\ci \wti{\pa}_1+\wti{\pa}_3\ci\wti{\pa}_3+\wti{\pa}_1\ci \wti{\pa}_5 &= 0,
\end{aligned}
\end{equation}
and so on.

In the rest of this section, we will use work of Manolescu--Sarkar \cite[\S 3]{MS2021homotopy} to prove the following theorem.

\bthm\label{thm: extension thm 2}
Suppose $\cS$ is a basepoint-free assignment for $\bG$. If it extends to an $X_r$-free assignment $\wti{\cS}$ that is compatible with a sign assignment $\cU$, then the chain complexes \[(\SFC(\bG;\C), \pa)\aand (\SFC(\bG;\C), \pa_1)\]
are chain homotopy equivalent.
\ethm
\brem
The differential $\partial_{I,\cH}$ for the grid diagram $\bG$ in Theorem \ref{thm: main grid diagram} yields a basepoint-free assignment. However, the differential $\partial_{I,\bG}$ from \S \ref{subsec: Formal variables for the grid diagram}, even considering the results of \S \ref{subsec: Independence of the coefficients} and \S \ref{sec: Independence of the coefficients}, does not yield an $X_n$-free assignment. This is because coefficients are constructed only for positive domains that are disjoint from $X_j$ for \emph{all} $j \in \un{r}$. To achieve an extension to an $X_r$-free assignment, we will need to construct an analogue of the master complex, as in \cite{zemke2019link, dowlin2018sln}, using sutured instanton theory.
\erem
To prove Theorem \ref{thm: extension thm 2}, we first recall the construction from \cite[\S 3]{MS2021homotopy}. Note that our $\sD^+_0$ is denoted by $\sD^+$ in \cite{MS2021homotopy}.  Following \cite[Definition (G-14)]{MS2021homotopy}, we also let $
\sR(\bfx,\bfy) \subset \sD^+_0(\bfx,\bfy)$ denote the subset of domains with Maslov index 1, which are necessarily rectangles (hence the notation).

\bdefn[{\cite[Definition 3.1]{MS2021homotopy}}]
Given a grid diagram $\bG$ and a sign assignment $\cU$, the \emph{complex of positive domains} $\iCD_*=\iCD_*(\bG)$ is freely generated over $\Z$ by elements of $\sD^+_0$, with the homological grading given by the Maslov index. We define a map $\delta:\iCD_k\to \iCD_{k-1}$ on each generator $\cD\in \sD^+_0(\bfx,\bfy)$ by
\begin{multline} \label{eq: CD differential}
    \qquad\delta(\cD)=\sum_{\substack{(R,E)\in\sR (\bfx,\bfw)\times\sD^+_0(\bfw,\bfy)\\R*E=\cD}}\cU(R)\cdot E \\
    +(-1)^k\sum_{\substack{(E,R)\in\sD^+_0(\bfx,\bfw)\times \sR (\bfw,\bfy)\\E*R=\cD}}\cU(R)\cdot E.\qquad
\end{multline}
\edefn

\bprop[{\cite[Lemma 3.2 and Proposition 3.4]{MS2021homotopy}}]\label{prop: homology of CD}
The map $\delta$ of \eqref{eq: CD differential} is a differential, i.e.\ $\delta\ci\delta=0$. Moreover, the homology $H_*(\iCD_*,\delta)$ is supported in degree zero, generated by the trivial domain for some generator $\bfx$.
\eprop
\brem
The proof of Proposition \ref{prop: homology of CD} is technical and hard to generalize to other contexts, such as for positive domains covering $X_r$ or positive domains avoiding all $O$- and $X$-marks.  (See \cite{YT2024grid} for one generalization.) The authors of \cite{MS2021homotopy} have informed us that in some concrete examples, the homology in other cases is in fact not supported in degree zero.
\erem

\bpf[Proof of Theorem \ref{thm: extension thm 2}]
From the definition of $\iCD_*$, an $X_r$-free coefficient $\wti{\cS}$ is a cochain in \[\iCD^*=\Hom(\iCD_*,\C)\]
whose components in even degree are zero.  We write
\[\wti{\cS}=\sum_{i\ge 0} \wti{\cS}^{2i+1}, \qquad \wti{\cS}^{2i+1}\in \iCD^{2i+1}=\operatorname{Hom}(\iCD_{2i+1},\C).\]
The induced differential $\delta^\dagger$ on the cochain complex satisfies
\begin{multline}\label{eq: cocycle}
   \qquad
   \begin{aligned}
       \delta^\dagger(\wti{\cS})(\cD) &= \wti{\cS}(\delta (\cD))\\
       &=\sum_{\substack{(R,E)\in\sR (\bfx,\bfw)\times\sD^+_0(\bfw,\bfy)\\R*E=\cD}}\cU(R)\cdot \wti{\cS}(E)
    \end{aligned} \\
       \qquad\qquad\qquad+(-1)^{k}\sum_{\substack{(E,R)\in\sD^+_0(\bfx,\bfw)\times \sR (\bfw,\bfy)\\E*R=\cD}}\cU(R)\cdot \wti{\cS}(E)
    \qquad
\end{multline}
for $\cD\in \sD^+_0(\bfx,\bfy)$ with $\mu(\cD)=k$. Note that when \eqref{eq: cocycle} is nontrivial, then $k$ is always even (the regions $R$ and $E$ have Maslov indices $1$ and odd, respectively), so $(-1)^k=1$. By assumption, we know that $\wti{S}$ is compatible with the sign assignment $\cU$. Hence $\cU(R)=\wti{\cS}(R)$ in \eqref{eq: cocycle}.

We modify $(\SFC(\bG;\sR),\wti{\pa})$ by induction on the Maslov index and show it is chain homotopy equivalent to $(\SFC(\bG;\sR),\wti{\pa}_1)$ as curved complexes (see Remark \ref{rem: matrix factorization}). Suppose $n\ge 1$ is the minimal number such that $\wti{\cS}^{2n+1}\neq 0$. We will show that \[(\SFC(\bG;\sR),\wti{\pa})\aand (\SFC(\bG;\sR),\wti{\pa}^\p)\]
chain are homotopy equivalent, where \[\wti{\pa}^\p=\wti{\pa}_1^\p+\sum_{i\ge n+1}\wti{\pa}^\p_{2i+1}\]for the decomposition with respect to the Maslov grading with $\wti{\pa}^\p_1=\wti{\pa}_1$.

For the base case, suppose that $\wti{\cS}^3\neq 0$. The second equation
\begin{equation} \label{eq: ti pa 3 chain map}
\wti{\pa}_3\ci \wti{\pa}_1+\wti{\pa}_1\ci\wti{\pa}_3 = 0
\end{equation}
in \eqref{eq: ti pa equations} implies that $\wti{\cS}^3$ is a cocycle. More explicitly, following the discussion after \eqref{eq: term}, any domain $\cD\in \iCD_4$ from $\bfx$ to $\bfy$ is uniquely determined by the generators $\bfx,\bfy$ and the exponents $\{k_i\}_{i\in\un{r}}$ and $\{l_j\}_{j\in\un{r-1}}$. Then the coefficients $\langle \wti{\pa}_3\ci \wti{\pa}_1(\bfx),\bfy\rangle$ and $\langle \wti{\pa}_1\ci \wti{\pa}_3(\bfx),\bfy\rangle$ in \eqref{eq: term} are exactly the first and the second sums appearing on the right side of \eqref{eq: cocycle}, so we have
\[ \delta^{\dagger}\wti{\cS}^3(\cD) = \left\langle (\wti{\pa}_3\circ\wti{\pa}_1 + \wti{\pa}_1\circ\wti{\pa}_3)(\bfx), \bfy \right\rangle = 0 \]
as claimed.
%
%
Now Proposition \ref{prop: homology of CD} and the universal coefficient theorem tell us that the cohomology $H^3(\iCD;\C)$ vanishes, so we deduce that $\wti{\cS}^3$ is also a coboundary $\delta^{\dagger} (\cT^2)$ for some $\cT^2\in \operatorname{Hom}(\iCD_2,\C)$.

We define a map $h_2:\SFC(\bG,\sR)\to \SFC(\bG,\sR)$ by
\begin{equation}\label{eq: h2}
    h_2(\bfx)=\sum_{\bfy\in\bfS(\bG)} \left(\sum_{\substack{\cD\in \sD^+_{0}(\bfx,\bfy)\\\mu(\cD)=2}}\cT^2(\cD) \right)\cdot \bfy.
\end{equation}Then $\wti{\cS}^3=\delta^{\dagger} (\cT^2)$ implies that
\begin{equation}
    \wti{\pa}_3=h_2\ci \wti{\pa}_1+(-1)^3\wti{\pa}_1\ci h_2=\wti{\pa}_1(h_2).
\end{equation}
Hence $(\SFC(\bG;\sR),\wti{\pa}_1)$ is chain homotopy equivalent to $(\SFC(\bG;\sR),\wti{\pa}_1+\wti{\pa}_2)$ via $h_1$. 

On the other hand, we know \[(\SFC(\bG;\sR),\wti{\pa})\aand (\SFC(\bG;\sR),\wti{\pa}^\p=\wti{\pa}+\wti{\pa}(h_2)),\]are homotopy equivalent, with $\wti{\pa}^\p_1=\wti{\pa}_1$ and $\wti{\pa}^\p_3=0$. This finishes the base case $n=1$.

For general $n\ge 2$, we can assume $\wti{\pa}_{2i+1}=0$ for $i\in\un{n-1}$ by assumption. From  \eqref{eq: ti pa equations}, we have \[\wti{\pa}_{2n+1}\ci \wti{\pa}_1+\wti{\pa}_1\ci \wti{\pa}_{2n+1}=0.\] Then similarly $\cS^{2n+1}$ is a cocycle and the vanishing of $H^{2n+1}(CD;\C)$ implies \[\wti{\cS}^{2n+1}=\delta^{\dagger}(\cT^{2n})\text{ for some }\cT^{2n}\in \operatorname{Hom}(CD_{2n},\C).\]Then we construct $h_{2n}$ similar to $h_2$ in \eqref{eq: h2} and show that \[(\SFC(\bG;\sR),\wti{\pa})\aand (\SFC(\bG;\sR),\wti{\pa}+\wti{\pa}(h_{2n}))\]are homotopy equivalent, where the latter one is the desired matrix factorization.

Finally, we restrict all chain homotopy equivalences to $U_j=V_j=0$ for all $j\in\un{r}$ (i.e., we apply $-\ot_{\sR}\C$ to all constructions, where all formal variables in $\sR$ act trivially on $\C$). This provides the desired chain homotopy equivalence \[(\SFC(\bG;\C), \pa) \simeq (\SFC(\bG;\C), \pa_1). \qedhere\]
\epf

\part{Construction of the differential}\label{part: Construction of the differential}

In this part, we carry out the construction of the differential $\pa_{I,\cH}$ that was sketched in \S \ref{sec: Construction of the differential}. We focus on a more general setup with only homological assumptions on the balanced sutured manifold $(M,\ga)$ and the vertical tangle $T$. The specialization of the cases from Heegaard diagrams $\cH$ (especially nice and grid diagrams) will be considered in Part \ref{part: Computation of the differential}.

\S \ref{subsec: Construction of closures} provides the topological construction of special closures that will be used in the bypass exact triangles, and the tangle and disk multi-gradings, as mentioned in Remarks \ref{rem: bundle data} and \ref{rem: disk grading for cube}. 

\S \ref{sec: mixed hypercube} provides the construction of (mixed) cube complexes of positive and negative bypass maps, which relies on the topological construction in \S \ref{subsec: Construction of closures}.

\S \ref{sec: Grading and homology} provides the concrete constructions of the complex $(C,D)$ mentioned in \S \ref{subsec: general case}, and of the complex $(C_U,D_U)$ mentioned in \S \ref{subsec: Formal variables for the grid diagram}. Moreover, it includes the proof of the isomorphism $H_*(C,D)\cong \iSHI(M,\ga)$ as in \eqref{eq: iso of C D}, following the sketch in \S \ref{subsec: Two tangle components}. Indeed, we prove a stronger result which will also be used in the model calculations of the bigon, rectangle, and cross regions mentioned in \S \ref{subsec: Computation of the first differential}--\ref{subsec: Independence of the coefficients}; see also \S \ref{sec: computations of the first differential}.

\section{Special closures}\label{subsec: Construction of closures}
The aim of this section is to construct special closures of balanced sutured manifolds and excision cobordisms between these closures, which will allow us to construct all of the necessary properties, such as the surgery cube, surface grading, and homological $\Z/2$-grading, that are required in order to construct the differential $\partial_{I,\cH}$.  We refer to Notation \ref{not: SHI} throughout.

\subsection{Review of closures}\label{subsec: review about closures}
We first sketch the construction of (marked odd) closures, as in \cite[\S 4.1]{kronheimer2010knots}, \cite[\S 2 and \S 9.1]{BS2015naturality}, and \cite[\S 3.1]{li2019direct}.

Let $(M,\gamma)$ be a balanced sutured manifold. We take a connected, compact, oriented surface $T$ such that $\partial T$ is identified with $\gamma$ and $T$ has large enough genus. Such $T$ is called an \emph{auxiliary surface}. We glue $[-1,1]\times T$ to $M$ along a neighborhood of $\gamma$ in $\partial M$ to obtain a manifold 
\[
\wti{M} = M\cup [-1,1]\times T,
\]
called a \emph{pre-closure} of $(M,\ga)$.  The boundary $\partial \wti{M}$ consists of two connected components:
\[
\partial \wti{M} = R_+\sqcup R_-, \qquad R_{\pm} = R_{\pm}(\gamma) \cup \{\pm 1\}\times T.
\]
Note that the requirement that $(M,\ga)$ be balanced, which was condition \eqref{i: balanced condition} of Definition~\ref{defn: balanced sutured manifold}, implies that $g(R_+)=g(R_-)$.

We pick a point $p\in T$ and a diffeomorphism
\[h:R_+\to R_-\]
that preserves the canonical orientation and sends $\{+1\}\times p$ to $\{-1\}\times p$. We call $h$ a \emph{gluing map} or a \emph{gluing diffeomorphism}. Define
\begin{align*}
  Y &= \wti{M}/h, \\
  R &= (R_+\sqcup R_-)/h \subset Y, \\
  \al &=([-1,1]\times p)/h,
\end{align*}
and let $\be\subset R\subset Y$ be a homologically essential, possibly disconnected, embedded curve. (Note that $|\al\cap R|=1$ by construction, and that this intersection is transverse.)

\bdefn
Given the above data, we call the tuple
\begin{equation}\label{eq: marked odd closure}
    \sD=(Y,R,\omega=\al\cup\be)
\end{equation}
a \emph{(marked odd) closure} of $(M,\ga)$.  It contains the \emph{distinguished surface} $R$, its \emph{genus} is the genus $g(R)$ of the distinguished surface, and the multicurve $\omega$ is called the \emph{bundle set} of $\sD$.
\edefn

If we wish to introduce an additional $1$-cycle $\lambda\subset M$ into the bundle set, in order to define $\SHI(M,\ga)_\lambda$ and $\iSHI(M,\ga)_\lambda$ as in Notation \ref{not: SHI}, then we instead take $\omega=\al\cup \be\cup \lambda$ in the closure $\sD$. 

\brem
Sometimes we will also describe $Y$ or $(Y,\omega)$ as a closure of $(M,\ga)$, when $R$ and $\omega$ are clear from context.  Other sources in the literature occasionally refer to the tuple $(Y,R,\al)$ as an \emph{odd closure} of $(M,\ga)$, but we will not use this notion here. 
\erem

For each 
marked odd closure $\sD$ of $(M,\ga)$, the instanton Floer homology $I(Y,\omega)$, taken with coefficients in $\C$, admits a pair of commuting operators $(\mu(\pt), \mu(R))$.  We define
\begin{equation}\label{eq: SHI of closure}
    \iSHI(\sD)=I(Y,\omega)_{(2,2g(R)-2)}
\end{equation}
to be the simultaneous generalized $(2,2g(R)-2)$-eigenspace of these operators. Note that the isomorphism class of $I(Y,\omega)$ only depends on the homology class $[\omega]\in H_1(Y;\Z/2)$.  Given any two closures $\sD$ and $\sD^\p$, there is a canonical isomorphism \begin{equation}\label{eq: canonical isomorphism}
    \Psi_{\sD,\sD^\p}:\iSHI(\sD)\xra{\cong} \iSHI(\sD),
\end{equation}
constructed in \cite[\S 9]{BS2015naturality}, that is well-defined up to multiplication by a unit in $\C$. 

We will focus on the special case where $\sD$ and $\sD^\p$ have the same genus $g=g(R)=g(R^\p)$ (equivalently, the same auxiliary surface) and the same bundle set.

In this case, the difference of the closures is entirely captured by the different choices of gluing maps $h$ and $h^\p$ for $\sD$ and $\sD^\p$, respectively. 

In \cite[\S3.2]{kronheimer2010knots}, Kronheimer and Mrowka constructed an ``excision cobordism'' of the form
\begin{equation}\label{eq: excision cob general}
    X:Y\sqcup Y_{\varphi}\to Y^\p,
\end{equation}
where $\varphi=h^\p\ci h^{-1}: R_\varphi \to R_\varphi$ is a diffeomorphism of the surface $R_\varphi \cong R$, and where
 $Y_{\varphi}=R_{\varphi}\times_{\varphi} S^1$ is the mapping torus of $\varphi$.
The cobordism $X$ is defined to realize the excision operation that cuts each of $Y \sqcup Y_{\varphi}$ open along parallel copies of $R$ and $R_{\varphi}$ and reglues in a different way, replacing the gluing map $h$ with the map $h'$. 

We let the bundle set $\omega_\varphi$ on $Y_\varphi$ be the circle $\al_\varphi$ defined as the suspension of $p$. The construction of the excision cobordism also implies that there is a $2$-submanifold $\nu_X\subset X$ that forms a cobordism of bundle sets from $\omega\sqcup \omega_\varphi$ to $\omega^\p$. 

If the closures at hand have the same genus but different bundle sets, contrary to our initial assumption, then we can instead take $\omega_\varphi$ to be the union of $\al_\varphi$ and a homologically essential, possibly disconnected, embedded curve $\be_\varphi\subset R_\varphi\subset Y_\varphi$. We will still use $\nu_X$ to denote the resulting cobordism of bundle sets.

Suppose we have chosen some preferred points $\pt_\varphi\in Y_\varphi$ and $\pt^\p\in Y^\p$. Then $X$ contains some corresponding cobordisms between distinguished submanifolds, of the form
\begin{equation}\label{eq: cobordism of pt and R}
\begin{aligned}
    \bfP&: \pt \to \pt^\p, & &&
    \bfP_\varphi&:\pt_\varphi \to \pt^\p, \\
    \bfR&: R \to R^\p, & &&
    \bfR_\varphi&:R_\varphi \to R^\p.
\end{aligned}
\end{equation}
Now \cite[Proposition 7.8]{kronheimer2010knots} tells us that
\begin{equation}\label{eq: standard C}
    I(Y_\varphi,\omega_\varphi)_{(2,2g-2)}\cong \C,
\end{equation}
where the subscripts indicate the eigenvalues of the operators $(\mu(\pt_\varphi),\mu(R_\varphi))$, and the notation on the left refers to the corresponding simultaneous eigenspace of their action on $I(Y_\varphi,\omega_\varphi)$.  By fixing a concrete unit in \eqref{eq: standard C}, the cobordism map
\[ I(X,\nu_X): I(Y,\omega)\ot I(Y_\varphi,\omega_\varphi)\to I(Y^\p,\omega^\p), \]
taken with $\C$ coefficients, descends to a map
\begin{equation} \label{eq: SHI canonical isomorphism}
\iSHI(\sD)\xra{\cong}\iSHI(\sD)\ot I(Y_\varphi,\omega_\varphi)_{(2,2g-2)}\to \iSHI(\sD^\p),
\end{equation}
because the cobordisms in \eqref{eq: cobordism of pt and R} imply that the associated $\mu$ operators are intertwined with $I(X,\nu_X)$. The restriction of $I(X,\nu_X)$ to these eigenspaces is an isomorphism \cite[Theorem~7.7]{kronheimer2010knots}, and in fact \cite[Proposition 3.8]{li2019direct}, says that \eqref{eq: SHI canonical isomorphism} is equivalent to the canonical isomorphism $\Psi_{\sD,\sD^\p}$ from \eqref{eq: canonical isomorphism}.  The map \eqref{eq: SHI canonical isomorphism} is well-defined on the nose, rather than just up to a unit, because we have fixed the cobordism and the unit.

\brem\label{rem: almost complex}
Note that a cobordism map on instanton Floer homology is only well-defined up to sign (see, e.g., \cite[\S 4.1]{kronheimer2011khovanov}). To pin down the sign, one can either choose
\begin{enumerate}
    \item a homology orientation on the cobordism, when the source and the target of the cobordism are both connected;
    \item or an almost complex structure for the general case, as in \cite[\S 5.1]{kronheimer2011khovanov}.
\end{enumerate}
Since the excision cobordism has disconnected incoming end, we use the second option.  The relevant constructions for instanton Floer homology, (family) cobordism maps, and $\mu$ operators are summarized in \cite[\S 3]{TY2026infinity}; all results from instanton theory in this paper implicitly depend on the choices of almost complex structures, but we omit them from our notation. 

For an excision cobordism, we assume the oriented surfaces $R$ and $R_\varphi$ are both almost complex submanifolds of $\R\times (Y\sqcup Y_\varphi)$, as in \cite[\S 5.3]{kronheimer2011khovanov}, that give rise to an induced almost complex structure on the excision cobordism.  By contrast, on a $2$-handle cobordism obtained as the trace of surgery on a framed knot, one can construct the almost complex structure from an overtwisted contact structure, as in \cite[Construction 5.3]{TY2026infinity}.
\erem

The following lemma will be used in \S \ref{subsec: surgery cube} to get rid of the extra bundle set, which makes use of the twisted version of $\SHI$ or $\iSHI$, i.e., the existence of the curve $\be \subset R$ in the closure data $\sD$ from \eqref{eq: marked odd closure}.
\blem\label{lem: extra bundle}
Let $(M,\gamma)$ be a balanced sutured manifold and $\lambda\subset\partial M$ a $1$-cycle. Then
\[\SHI(M,\gamma)_\lambda \cong \SHI(M,\gamma).\]
\elem
\bpf
Suppose first that $\lambda\subset R_+(\gamma)\cup R_-(\gamma)$. Then $\lambda$ can be regarded as part of the data $\be$ as in \eqref{eq: marked odd closure}, and the lemma follows from the fact that $\SHI(M,\ga)$ is independent of the closures. Indeed, the identification is induced by an excision cobordism with $\varphi=\id$, and with curve $\be_\varphi=\lambda$ as part of the bundle set $\omega_\varphi$ on $Y_\varphi$.

Now we consider the case $\lambda\cap\gamma\neq\varnothing$, which we will reduce to the above case.  We can attach a set of $1$-handles to $(M,\gamma)$ to produce a balanced sutured manifold $(M^\p,\gamma^\p)$ with connected suture $\gamma^\p$. When the genus of the auxiliary surface is large enough, attaching $1$-handles leads to exactly the same pre-closure $\widetilde{M}$. Hence we have
\begin{align*}
    \SHI(M,\ga)_\lambda &\cong \SHI(M^\p,\ga^\p)_{\lambda}, &
    \SHI(M,\ga) &\cong \SHI(M^\p,\ga^\p),
\end{align*}
as in \cite[\S3.2]{BS2016instanton}, and so it suffices to consider $(M^\p,\ga^\p)$.

We know that $[\gamma^\p]=0$ in $H_1(\partial M^\p)$, since $\gamma^\p$ is the oriented boundary of $R_+(\gamma')$.  Since $\gamma^\p$ is connected, we can modify $\lambda$ to $\lambda^\p$ such that $[\lambda] = [\lambda^\p]\in H_1(\partial M^\p;\Z/2)$ and $\lambda^\p\cap \gamma =\varnothing$.
Indeed, there is a cobordism of bundle sets from $\lambda$ to $\lambda^\p$ and vice versa. Since the isomorphism class of $I(Y,\omega)$ only depends on $[\omega]\in H_1(Y;\Z/2)$, we have
\[\SHI(M^\p,\ga^\p)_{\lambda} \cong \SHI(M^\p,\ga^\p)_{\lambda^\p},\]
induced by the cobordism of bundle sets. Finally, the first case above implies that
\[\SHI(M^\p,\ga^\p)_{\lambda^\p} \cong \SHI(M^\p,\ga^\p). \qedhere \]
\epf

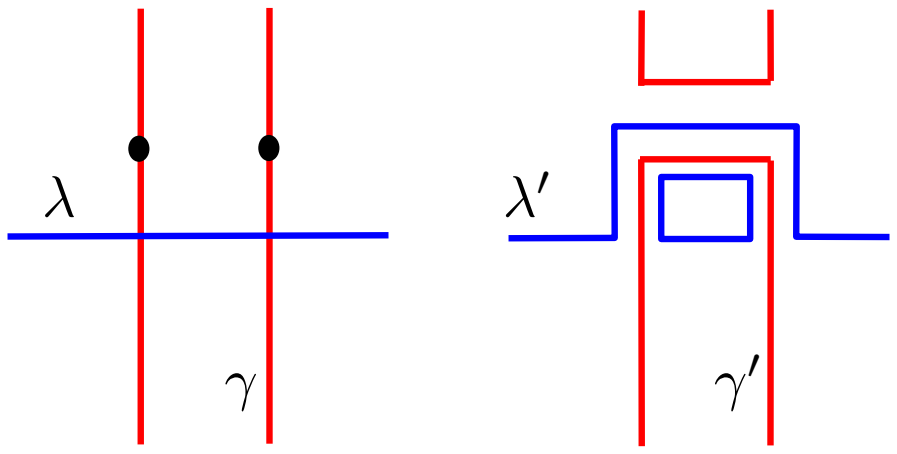
\begin{figure}[htbp]
	\centering
	\begin{overpic}[width=2.5in]{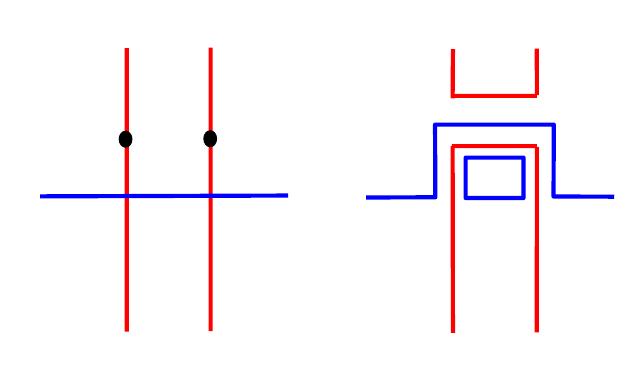}
		\put(10,29) {$\lambda$}
		\put(29,10) {$\gamma$}
		
		\put(80,10) {$\gamma^\p$}
		\put(58,29) {$\lambda^\p$}
	\end{overpic}
	\caption{Left: The red curve $\gamma$ intersects the blue curve $\lambda$, and we are about to attach a $1$-handle with feet along the two dots. Right: after attaching the $1$-handle, the suture changes to $\gamma^\p$ and hence we can replace $\lambda$ with $\lambda^\p$, reducing the number of intersection points accordingly.\label{fig:modify 1-cycle}}
\end{figure}

\brem\label{rem: modify 1 cycle local}
In the case that the $1$-cycle is a curve $\lambda\subset \partial M$ intersecting the suture $\gamma$ twice, we can perform the modification on $\lambda$ locally as in Figure \ref{fig:modify 1-cycle}.
\erem

We now sketch the topological construction of the surface grading that was promised in Lemma~\ref{lem: grading properties SHI}. Suppose $S$ is a weakly admissible surface in $(M,\ga)$, as in Definition \ref{defn: admissible surface}. After possibly stabilizing $S$ as in Figure \ref{fig:stabilization}, we can assume that $S$ is admissible. We take a collection of pairwise disjoint, properly embedded, simple arcs \begin{equation}\label{eq: collection of arcs}
    \cA = \{\al_i\}_{i\in\un{n}}, \qquad n = \frac{1}{2} |\partial S\cap \gamma|
    \end{equation}on the auxiliary surface $T$, such that the following hold.
\makeatletter
\newcommand{\mylabel}[2]{(#2)\def\@currentlabel{#2}\label{#1}}
\makeatother
\begin{itemize}
	\item [\mylabel{A1}{A1}] The homology classes of the arcs in $\cA$ in $H_1(T,\partial T;\Q)$ are linearly independent.
    \item [\mylabel{A2}{A2}] For any $i\in\un{n}$, we have $\partial \al_i\subset \partial S\cap \gamma$ and $\al_i\cap \be=\varnothing$.
	\item [\mylabel{A3}{A3}] We extend $S$ to a surface
    \[ \wti{S}_{\cA} = S\cup \left([-1,1]\times\bigcup_{i=1}^n\al_i\right), \]
    and then we require that the gluing map $h: R_+ \to R_-$ for the closure $\sD$ must satisfy
    \[ h(\partial \wti{S}_\cA \cap R_+) = \partial \wti{S}_\cA \cap R_-. \]
    We call such a gluing diffeomorphism $h$ \emph{compatible} with $\cA$.
\end{itemize}

We refer to the pair $(\cA,h)$ as \emph{(strong) arc data} for $S$. Note that Condition \ref{A1} ensures the existence of a map $h$ as in Condition \ref{A3}. Later in \S \ref{subsec: Changing the condition (A1)}--\ref{subsec: grading for multiple surfaces}, we will replace Condition \ref{A1} with a weaker condition \ref{A4} that still ensures the existence of $h$ as in Condition \ref{A3}, while being more flexible for when we have multiple admissible surfaces. We will use the term \emph{weak arc data} for a pair $(\cA,h)$ that satisfies the modified conditions.

If we have a closure $\sD$ whose gluing map $h$ is compatible with $\cA$, then the image
\[ \ov{S}_{\cA,h}=\wti{S}_{\cA}/h\subset Y \]
defines a closed surface in $Y$.  The surface grading associated to $S$ in Lemma \ref{lem: grading properties SHI} is defined by the eigendecomposition of the operator $\mu(\ov{S}_{\cA,h})$, as it commutes with both $\mu(\pt)$ and $\mu(R)$. 

Suppose $\sD$ and $\sD^\p$ are two closures that only differ by the gluing maps $h$ and $h^\p$, each of which is compatible with $\cA$. Then in the corresponding excision cobordism $X$ from \eqref{eq: excision cob general}, there is a collection of tori $T_\varphi$ in $Y_\varphi$ that intersects each slice $\{t\}\times R_\varphi$ at a collection of disjoint simple closed curves, called the \emph{vertical tori}.  Moreover, there is a cobordism of surfaces \begin{equation}\label{eq: surface in excision}
    \bfS: \ov{S}_{\cA,h}\sqcup T_\varphi\to \ov{S}_{\cA,h^\p}
\end{equation}
in $X$ that is disjoint from $\nu_X$, and $\mu(T_\varphi)$ is nilpotent on \eqref{eq: standard C} by \cite[Proposition~7.5]{kronheimer2010knots}, so the cobordism map $I(X,\nu_X)$ preserves the surface grading.

Hence the surface grading is independent of the choice of the gluing map compatible with $\cA$. Furthermore, \cite[\S 3]{li2019direct} showed that the surface grading is independent of the choice of the arc data.

\brem\label{rem: support region}
We point out for later that from the construction of the excision cobordism, we know that $(X,\nu_X)$ is \emph{supported} in the \emph{region} $\sR=N(R\sqcup R_\varphi)$ in the sense of \cite[Definition 5.2]{TY2026infinity}. Moreover, the cobordisms of submanifolds in \eqref{eq: cobordism of pt and R} and \eqref{eq: surface in excision} are also supported in $\sR$ in the sense of \cite[Definition 5.8]{TY2026infinity}.
\erem

\subsection{Summary of constructions}
In this subsection, we summarize the main results of this section, and leave the proofs to the remaining subsections.

We start with the setup for one curve and then consider multiple curves. Suppose $(M,\ga)$ is a balanced sutured manifold and $\eta\subset \partial M$ is a connected simple closed curve intersecting the suture twice. The curve $\eta$ gives rise to two bypass arcs $\eta^P$ and $\eta^N$ as in Figure \ref{fig: meridian}.

We will consider certain cobordisms between closures that realize bypass attachments along $\eta^P$ and $\eta^N$, and also the cobordism for the $-1$-surgery on a pushoff of $\eta$ into $\inr M$, where the surgery coefficient is given with respect to the framing induced from $\partial M$.

\begin{notation}\label{not: bypass N and P}
We will often use the superscripts $P$ and $N$ to denote whether a positive bypass or a negative bypass is involved, and the superscript $H$ will likewise indicate a $(-1)$-surgery on $\eta$. (This is meant to be compatible with the notation we will use in \S\ref{subsec: Dehn surgery and bypass maps}.)  In case some discussion might apply equally well to several or all of these situations, we will use labels $\ci,\bu,\st$ to mean
\begin{align} \label{eq: any of P, N, H}
\ci &\in\{P,N\}, &
\bu &\in\{P,N,H\}, &
\st &\in\{N,H\}.
\end{align}
We will also use underlining, as in $\un{M}$, to denote the resulting manifolds \emph{after} a bypass attachment or $(-1)$-surgery.   Sometimes this is redundant because we have already used a superscript $P$, $N$, or $H$ (or $\ci$, $\bu$, or $\st$), but we leave it in for clarity.

Note that we avoid the more natural $+$ and $-$ for bypasses of either sign, in order to reserve this notation for the subsurfaces $R_\pm(\ga)$ associated to $(M,\ga)$.
\end{notation}

We now describe the construction of $(\un{M}^\ci,\un{\ga}^\ci)$ for $\ci\in\{P,N\}$ from the corresponding bypass attachments, following \cite[\S 5]{baldwin2016contact} and \cite[\S 4]{BS2022khovanov}.  We first attach a contact $1$-handle $h^\ci$ to the endpoints of $\eta^\ci$ to obtain a sutured manifold $(M_1^\ci,\ga_1^\ci)$.  We then attach a contact $2$-handle to $(M_1^\ci,\ga_1^\ci)$ along the \emph{bypass curve} $C^\ci$ formed as the union of $\eta^\ci$ (minus the neighborhood of its endpoints where the 1-handle was attached) and an arc on $\partial h^\ci$ that meets $\ga_1^\ci$ once.

Note that the resulting balanced sutured manifolds $(\un{M}^\ci,\un{\ga}^\ci)$ are both diffeomorphic to the one $(\un{M}^H,\un{\ga}^H)$ obtained from $(M,\gamma)$ by $(-1)$-surgery along $\eta$, or equivalently by a positive Dehn twist along $\eta$; and these diffeomorphisms are canonical up to isotopy. We write $(\un{M},\un{\ga})$ for any one of the three cases and identify it with the other two via these diffeomorphisms.

Suppose $\sD=(Y,R,\omega)$ is a closure of $(M,\ga)$ for which we can identify each of the contact 1-handles $h^P$ and $h^N$ as domains inside $Y$, so that $\sD$ is also a closure of $(M_1^\ci,\ga_1^\ci)$. The bypass curve $C^\ci$ can be isotoped to be disjoint from $R$ and $\omega$, and then the bypass map associated to $\eta^\ci$ is induced by the \emph{bypass cobordism} \begin{equation}\label{eq: bypass cobordism}
    (W^\ci,\nu_W^\ci=I\times \omega):(Y,\omega)\to(\un{Y}^{\ci},\un{\omega}^\ci)=(Y_0(C^\ci),\omega),
\end{equation}
in which we can identify $W^\ci$ as the trace of the $0$-surgery on $C^\ci$ with the framing induced from $\partial M_1^\ci$. Note that the $0$-surgery on $C^\ci \subset (M_1^\ci,\ga_1^\ci)$ does not produce $(\un{M}^\ci,\un{\ga}^\ci)$ directly, but the union of $(M_1^\ci,\ga_1^\ci)$ and a contact $1$-handle $\un{h}^\ci$ attached to the endpoints of the dual bypass arc $\un{\eta}^\ci$, which we denote by $(\un{M}_1^\ci,\un{\ga}_1^\ci)$. The $3$-manifold $\un{Y}^\ci$ contains the dual $1$-handle $\un{h}^\ci$, so we only need to consider the $0$-surgery cobordism map on the level of closures. 

On the other hand, we can write $C^H$ for the pushoff of $\eta$ into $\inr M$, with framing chosen on $C^H$ so that we can naturally identify $Y_0(C^H) \cong Y_{-1}(\eta)$. This surgery gives rise to a cobordism of the form
\begin{equation}\label{eq: surgery cobordism}
    (W^H,\nu_W^H=I\times \omega):(Y,\omega)\to(\un{Y}^{H},\un{\omega}^H) \cong (Y_0(C^H),\omega).
\end{equation}

For $\bu\in\{P,N,H\}$, let $\un{\sD}^{\bu}=(\un{Y}^\bu,\un{R}^\bu,\un{\omega}^\bu)$ be the resulting closure of $(\un{M}^\bu,\un{\ga}^\bu)$. Since these are all closures of the same balanced sutured manifold and only differ by the respective gluing maps, there are excision cobordisms from \eqref{eq: excision cob general} of the form
\begin{equation}\label{eq: excision cob NH}
    (X^\st,\nu_X^\st):(\un{Y}^\st,\un{\omega}^\st)\sqcup (Y_{\varphi^\st},\omega_{\varphi^\st})\to  (\un{Y}^P, \un{\omega}^P),
\end{equation}
for each $\st\in\{N,H\}$.
\brem
One might instead choose the excision cobordisms in \eqref{eq: excision cob NH} in a more symmetric way, by letting the input have labels $P$ and $N$ (for the two choices of bypass) and the output have label $H$.  We prefer to use $N$ and $H$ for the output because it will make the discussion of the surface grading easier. Roughly speaking, the two bypass maps are homogenous with respect to the surface grading, while the $(-1)$-surgery map is not.
\erem
\begin{notation}\label{not: bypass excision bold}
    Based on \cite[Construction 4.8 and Notation 5.1]{TY2026infinity}, we write $\bY=(Y,\omega)$ for the corresponding $\phi$-non-integral tuple with trivial subgroup $\phi$.
    
    We also write
    \begin{align*}
    \bW^\bu &= (W^\bu,\nu_W^\bu):\bY\to \un{\bY}^\bu, & \bu&\in\{N,P,H\} \\
    \bX^\st &= (X^\st,\nu_X^\st):\un{\bY}^\st\sqcup \bY_{\varphi^\st}\to \un{\bY}^P, & \st&\in\{N,H\}
    \end{align*}
    for the bypass and excision cobordisms in \eqref{eq: bypass cobordism}, \eqref{eq: surgery cobordism}, and \eqref{eq: excision cob NH}, all with trivial subgroup $\Phi$.
    
    When there are several disjoint curves $\{\eta_i\}_{i\in \un{n}}\subset \partial M$, we will track them by adding a subscript ``$i$''.
    All of these are implicitly equipped with almost complex structures, as discussed in Remark~\ref{rem: almost complex}. Finally, when we apply results from \cite[\S 5]{TY2026infinity}, we will also omit the choices of auxiliary data $a$ for $\bY$ and $\bfa$ for $\bW^\bu$ or $\bX^\st$, thanks to the discussion in \cite[\S 4.2]{TY2026infinity}.
\end{notation}

The first main goal of this subsection is to construct a special closure, in the case where there are multiple disjoint curves $\eta_i$ such that the excision cobordisms for different curves ``commute" with each other. More precisely, we will prove the following theorem.

\bthm\label{thm: special closure multiple curves}
Suppose $(M,\ga)$ is a balanced sutured manifold, and that we have a collection of disjoint connected simple closed curves $\{\eta_i\}_{i\in \un{n}}\subset \partial M$, each transverse to $\ga$ and satisfying $|\eta_i\cap \ga|=2$. Then there exists a closure $\sD=(Y,R,\omega)$ of $(M,\ga)$ such that the following hold.

\benum
\item\label{clo1} There is a subsurface $\Sigma_i\subset R$ for each $i\in\un{n}$ such that
\benum
    \item each self-diffeomorphism $\varphi_i^\st$ with $\st\in\{N,H\}$ appearing in the mapping tori of \eqref{eq: excision cob NH} restricts to the identity on $R \setminus \Sigma_i$;
    \item and for any distinct indices $i,j\in\un{n}$, we have $\Sigma_i\cap \Sigma_j=\emptyset$.
\eenu
In particular, the maps $\varphi_i^\st$ and $\varphi_j^{\stp}$ commute for any choice of $\st,\stp\in\{N,H\}$ and $i\neq j\in\un{n}$.
\item\label{clo2} 
For each of the bypass curves
\[ C^\ci_i, \qquad i\in\un{n}, \ \ci\in\{P,N\}, \]
there is an embedded torus $T^\ci_i \subset Y$ that meets $C^\ci_i$ once transversely and is disjoint from all of the other bypass curves in this set.
\eenu
\ethm
\brem
Theorem \ref{thm: special closure multiple curves} \eqref{clo2} will be used to get rid of the extra bundle set in the surgery cube, via \cite[Remark 5.5]{TY2026infinity}. Theorem \ref{thm: special closure multiple curves} \eqref{clo1} will be used in Corollary \ref{cor: regluing} after the following construction. We will use the results about $N,P$ in \S \ref{sec: mixed hypercube} and $H$ in \S \ref{subsec: relation between two cubes}.
\erem

We introduce the notation
\begin{align*}
    \Sn &= \{P,N\}^n, &
    \wSn &= \{P,N,H\}^n,
\end{align*}
and write $s_i$ for the $i$th coordinate of an element $s\in\Sn$ or $s\in\wSn$.  We will also sometimes identify $\Sn$ with $\{+,-\}^n$ by replacing each $P$ with $+$ and each $N$ with $-$, as in Notation \ref{not: bypass N and P}.

Suppose we have $(M,\gamma)$, $\{\eta_i\}_{i\in\un{n}}$ as in the setup of Theorem \ref{thm: special closure multiple curves}, and that $\sD$ is the corresponding closure of $(M,\gamma)$.  Given $s\in \wSn$, we let $(\un{M}^s,\un{\gamma}^s)$ be obtained from $(M,\gamma)$ by performing either 
 the bypass attachment with symbol $s_i\in\{P,N\}$ along curve $\eta_i$, or $(-1)$-surgery with symbol $s_i=H$ for all $i\in\un{n}$. Let $\un{\sD}^s=(\un{Y}^s,\un{R}^s,\un{\omega}^s)$ be the corresponding closure of $(\un{M}^s,\un{\gamma}^s)$ obtained from $\sD$.

Note that the surface $R$ in the original closure $\sD$ can be naturally identified with a surface $\un{R}^s$ in each $\un{Y}^s$, and that the $\un{R}^s$ likewise come with a natural choice of neighborhood $[-1,1]\times \un{R}^s$. We write $\un{R}$ for any one of the surfaces $\un{R}^s$. We can then regard the various maps $\{\varphi_i^\st\}_{i\in\un{n},\st\in\{N,H\}}$ from Theorem \ref{thm: special closure multiple curves} as self-diffeomorphisms of $\un{R}$. 

We fix a sequence of ordered real numbers
\[
-1<t_1<t_2<\cdots<t_n<1.
\]
The commutativity of Theorem \ref{thm: special closure multiple curves} \eqref{clo1} guarantees that the order of the surfaces $\{t_i\}\times \un{R}$ does not matter in the construction of the canonical cobordism. More precisely, we have the following corollary.
\bcor\label{cor: regluing}
Fix $s \in \wSn$, and suppose that $s^\p \in \wSn$ is obtained from $s$ by changing the entries at indices $\{i_q\}_{q\in\un{p}}$ from either $N$ or $H$ to $P$.  Then the $3$-manifold $\un{Y}^{s^\p}$ is obtained from $\un{Y}^s$ by cutting it open along the surfaces $\{t_{i_q}\}\times \un{R}$ and re-gluing using $\varphi_{i_q}$ for all $q\in\un{p}$. 
\ecor

Now we consider weakly admissible surfaces (cf.\ Definition \ref{defn: admissible surface}) and state the second main goal of this section. We start with the setup for one curve $\eta$ and one surface $S\subset (M,\ga)$ in the following definition and then consider the general case.

\bdefn\label{defn: merge setup}
Suppose $(M,\ga)$ is a balanced sutured manifold and $\eta\subset \partial M$ a curve with $|\eta\cap \ga|=2$. Let $S$ be a weakly admissible surface in $(M,\ga)$, and let $\sD=(Y,R,\omega)$ be a closure of $(M,\ga)$. The \emph{merge setup} for $S$ and $\eta$ in $\sD$ consists of the following conditions.

\begin{itemize}
    \item[\mylabel{M1}{M1}] For $\ci\in\{P,N\}$, there is an admissible surface $S^\ci$, disjoint from the bypass arc $\eta^{\ci}$, that is obtained from $S$ by stabilizations in a neighborhood of $\eta$ as in Figure \ref{fig:stabilization}, subject to the following conditions:
    \begin{enumerate}
        \item If $p_+^\ci$ and $p_-^\ci$ are the numbers of the positive and negative stabilizations for $S^\ci$, then we require that \begin{equation}\label{eq: difference of stabilizations}
        (p_+^P-p_-^P)-(p_+^N-p_-^N)=2\cdot  (\partial S\cdot \eta),
    \end{equation}where $\partial S\cdot \eta$ is the algebraic intersection number.
        \item If $\partial S\cap \eta=\varnothing$, we choose $S^P=S^N$, obtained by a single stabilization of $S$ to make it admissible.
        \item The surface $S^{\ci}$ extends to a closed surface $\ov{S}^{\ci}$ in $Y$, which is disjoint from the bypass curve $C^\ci$ and from $\omega$.  (This requires $S^\ci$ to be admissible, by Remark \ref{rem: admissible}.)
    \end{enumerate}
    \item[\mylabel{M2}{M2}] The extendability of $S^{\ci}$ to $\ov{S}^{\ci}$ in \ref{M1} tells us that $S^{\ci}$ also extends to a closed surface $\un{\ov{S}}^{\ci}$ in $\un{\bY}^{\ci}$, and then we have a cobordism of surfaces
    \begin{equation}\label{eq: cob of surface in bypass}
        \ov{\bfS}^\ci=I\times \ov{S}^{\ci}:\ov{S}^{\ci}\to \un{\ov{S}}^{\ci}
    \end{equation}
    away from $\nu_X$ in the bypass cobordism $\bW^\ci$ from \eqref{eq: bypass cobordism}.
    \item[\mylabel{M3}{M3}] In the excision cobordism $\bX_i^N$ from \eqref{eq: excision cob NH}, there is a cobordism of surfaces
    \begin{equation}\label{eq: cob of surface in excision}
        \bfS:\un{\ov{S}}^N\sqcup T_\varphi\to \un{\ov{S}}^P
    \end{equation}
    where $T_\varphi$ consists of vertical tori away from $\nu_X$, similarly to \eqref{eq: surface in excision}.
\end{itemize}
\edefn
\brem\label{rem: split setup}
The key point in the merge setup is \ref{M3}, where we need to make sure that the two surfaces in different closures are related by  the excision cobordism.

One could also consider a \emph{split setup} as follows.  Inside $(M,\ga)$, we can obtain an admissible surface $S_*$ by stabilizing $S$ several times so that becomes disjoint from both bypass arcs $\eta^P$ and $\eta^N$.  The surface $S_*$ extends to a closed surface $\ov{S}_*$ inside $Y$ that is disjoint from both bypass curves.

Then the surface $\ov{S}_*$ inside $Y$ induces surfaces $\un{\ov{S}}^{\ci}_*\subset \un{Y}^{\ci}$. However, if $\partial S\cdot \eta\neq 0$, then it is impossible to find a cobordism of surfaces analogous to \eqref{eq: cob of surface in excision}, because the surface gradings associated to each $\un{\ov{S}}^{\ci}_*$ differ by a nontrivial global shift, by \eqref{eq: difference of stabilizations} and Lemma \ref{lem: grading properties SHI} \eqref{g3}.

In order to avoid this problem, we need to find another surface $\un{\ov{S}}^{P^\p}_*$ in $\un{Y}^P$ that can be realized as the outgoing end of a cobordism of surfaces from $\un{\ov{S}}^{N}_* \sqcup T_*$ to $\un{\ov{S}}^{P^\p}_*$ for some vertical tori $T_*$, and then compare the surface gradings associated to $\un{\ov{S}}^{P^\p}_*$ and to $\un{\ov{S}}^{P}_*$. This seems to be more difficult than the construction in the merge setup.

Another reason to focus on the merge setup is that the construction of the grading associated with an admissible surface in instanton theory is more technically subtle. For other Floer theories (e.g.\ Heegaard Floer and monopole theory), the construction of the grading is more flexible (cf.\ Construction \ref{cons: surface grading}), enabling one to use the split setup suggested here rather than the above merge setup.
\erem

To describe the result for multiple curves $\{\eta_i\}_{i\in\un{n}}$ and multiple surfaces $\{S_l\}_{l\in\un{k}}$ more precisely, we introduce the following definition.

\bdefn\label{defn: merge collection}
Let $(M,\ga)$ be a balanced sutured manifold. Suppose $\{\eta_i\}_{i\in\un{n}}$ is a pairwise disjoint collection of connected, simple closed curves on $\partial M$, each satisfying $|\eta_i\cap \ga|=2$. Suppose $S$ is a weakly admissible surface in $(M,\ga)$. We define
\begin{multline}\label{eq: S(i)}
\fS(S)=\fS(S;\{\eta_i\}_{i\in\un{n}}) \\
=\left\{s=(s_1,\ldots,s_n)\,\middle\vert\, s_i=\begin{cases}
        P ~\mathrm{or}~ N&\rmif \partial S\cap \eta_i\neq \varnothing\\
        \ci & \otherwise
    \end{cases} \text{ for all }i.\right\}
\end{multline}
    
For $s\in \Sn=\{P,N\}^n=\{+,-\}^n$, we define $[s]$ be the image of $s$ in $\fS(S)$ by consider both $P$ and $N$ as $\ci$.

Given a closure $\sD = (Y,R,\omega)$ of $(M,\gamma)$, a \emph{merge collection} for $S$ and $\{\eta_i\}_{i\in\un{n}}$ is a collection of surfaces $\{S^s\}_{s\in \Sn}$ in $(M,\ga)$ satisfying the following properties.
    \begin{itemize}
        \item [(MC1)]\label{MC1} The surface $S^s$ is obtained from $S$ by stabilizations in neighborhoods of $\{\eta_i\}_{i\in\un{n}}$. The surfaces $S^s$ and $S^{s^\p}$ are the same if $[s]=[s^\p]\in \fS(S)$, and they only differ in neighborhoods of $\{\eta_i\}_{i\in\un{n}}$ with $s_i\neq s_i^\p$.
        \item [(MC2)]\label{MC2} If $s,s^\p\in\Sn$ only differ in a single entry, say with $s_i=P$ and $s_i^\p=N$, then the surfaces $S^s$ and $S^{s^\p}$ satisfy the merge setup of Definition \ref{defn: merge setup} for $S$ and $\eta_i$. In particular, given $s\in\Sn$, we have
        \begin{itemize}
            \item a closed surface $\ov{S}^s$ in $\sD$ that only depends on $[s]$, and is disjoint from the bypass curves $\{C^{s_i}_i\}_{i\in\un{n}}$ and from $\omega$;
            \item the induced surfaces $\un{\ov{S}}^s_i$ in $\un{\sD}^\ci_i$, as in \eqref{M2};
            \item cobordisms of surfaces in $\bW_i^\ci$ from \eqref{eq: cob of surface in bypass}, of the form
            \begin{equation}\label{eq: cob of surface bypass collection}
                \ov{\bfS}^s_i=I\times \ov{S}^s:\ov{S}^s\to \un{\ov{S}}^s_i;
            \end{equation}
            \item and cobordisms of surfaces in $\bX_i^N$ from \eqref{eq: cob of surface in excision}, of the form
            \begin{equation}\label{eq: cob of surface excision collection}
                \bfS_i^s:\un{\ov{S}}^s\sqcup T_i^s\to \un{\ov{S}}^{s^\p}.
            \end{equation}
        \end{itemize}
        Note that $T_i^s$ and $\bfS_i^s$ are only defined when $s_i=N$ and the corresponding $s^\p$ is obtained from $s$ by replacing $s_i=N$ with $s^\p_i = P$.
    \end{itemize}
\edefn
The following is then the main result of this subsection.

\bthm\label{thm: special closures multiple surfaces}
Suppose that $(M,\gamma)$ and $\{\eta_i\}_{i\in \un{n}}$ satisfy the hypotheses of Theorem \ref{thm: special closure multiple curves}, and let $\{S_l\}_{l\in\un{k}}$ be a collection of pairwise transverse weakly admissible surfaces in $(M,\ga)$. Then there exists a special closure $\sD$ of $(M,\gamma)$ with the property that for each $l\in\un{k}$, there is a merge collection for $S_l$ and $\{\eta_i\}_{i\in\un{n}}$ as in Definition \ref{defn: merge collection}.
\ethm
We will generally label the merge collections of Theorem~\ref{thm: special closures multiple surfaces} by using ``$l$'' as the first subscript in any notation referring to the merge collection involving the surface $S_l$.
 
\subsection{Weak arc data}\label{subsec: Changing the condition (A1)}
In this subsection, we show that condition \ref{A1} in the definition of (strong) arc data $(\cA=\{\al_i\}_{i\in\un{n}},h)$ can be weakened. More precisely, we can replace \ref{A1} (which asserted the linear independence of the arcs $\alpha_i$ in $H_1(T,\partial T;\Q)$) with the following:
\begin{itemize}
	\item [\mylabel{A4}{A4}] For any $i\in\un{n}$, let $\theta_{\pm}\subset \partial \wti{S}\cap R_{\pm}$ be the component of $\partial \wti{S}$ containing $\{\pm 1\}\times \al_i$, then there exists a gluing diffeomorphism $h: R_+\to R_-$ compatible with $\cA$ such that $h(\theta_+) = \theta_-$.
\end{itemize}
We call $(\cA,h)$ satisfying Conditions \ref{A2}, \ref{A3}, and \ref{A4} a collection of \emph{weak arc data} for $S$.
\brem
Condition \ref{A1} implies condition \ref{A4}: if the classes $[\al_i]$ are linearly independent, then we have freedom to choose the compatible gluing map $h$ to identify any component of $\partial \wti{S}\cap R_+$ with any component of $\partial \wti{S}\cap R_-$.  Thus any strong arc data $(\cA,h)$ is also weak arc data.
\erem
The main result of this subsection is the following.
\bprop\label{prop: arcs need not to be independent}
Let $(\cA,h)$ be weak arc data for $S$.  The corresponding surface grading is independent of the choice of $(\cA,h)$, and in particular coincides with the grading constructed using strong arc data.
\eprop
The proof is divided into the following two lemmas.
\blem\label{lem:claim1}
Suppose $(\cA,h)$ and $(\cA,h^\p)$ are two choices of weak arc data for $S$ with the same set $\cA$ of arcs. Then the grading induced by $\ov{S}_{\cA,h}\subset Y_{h}$ coincides with that induced by $\ov{S}_{\cA,h^\p}\subset Y_{h^\p}$.
\elem
\bpf
This follows verbatim from the proof in \cite[\S 3]{li2019direct} for the fact that the surface grading is independent of the choice of arc data. Note that condition \ref{A1} is used there to make sure that condition \ref{A3} can be satisfied.
\epf
\blem\label{lem:claim2}
Suppose $(\cA,h)$ is weak arc data for $S$. Let $\beta\subset T$ be a non-separating simple closed curve that is independent to all $\al_i$.

Then there exists an arc $\al_1^\p$ with $[\al_1^\p] = [\al_1] + [\beta]$ and a gluing diffeomorphism $h^\p$ such that
\[ (\cA^\p = \{\al_1^\p, \al_2,\al_3,\ldots,\al_n\}, h^\p) \]
is also weak arc data for $S$. Furthermore, the grading induced by $\ov{S}_{\cA^\p,h^\p}\subset Y_{h^\p}$ coincides with that induced by $\ov{S}_{\cA,h}\subset Y_{h}$.
\elem
\bpf
We first pick a gluing map $h_1$ that is compatible with $\cA$ and satisfies the following three extra conditions:
\benum
	\item There exists a point $z_1\in \al_1$ such that $h_1(\{1\}\times \{z_1\}) = \{-1\}\times \{z_1\}$.
	\item $h_1(\beta) = \beta$.
	\item There exists a point $z_2\in \beta$ such that $h_1(\{1\}\times \{z_2\}) = \{-1\}\times \{z_2\}$.
\eenu
Note such a diffeomorphism exists by the assumption of condition \ref{A4} and the fact that $\beta$ is linearly independent of the $\al_i$. We can further pick an arc $\zeta\subset T$ connecting $z_1$ and $z_2$. After isotopy we may assume that $h_1$ preserves the whole of $\zeta$.
We know from Lemma~\ref{lem:claim1} that the gradings induced by $\ov{S}_{\cA,h}\subset Y_{h}$ and $\ov{S}_{\cA,h_1}\subset Y_{h_1}$ coincide. Now we take $\al_1^\p$ as the band sum of $\al_1$ with $\beta$ along the arc $\zeta$. It is then clear that both $\ov{S}_{\cA,h_1}$ and $\ov{S}_{\cA^\p,h_1}$ exist inside $Y_{h_1}$, and moreover that 
\[
[\ov{S}_{\cA^\p,h_1}] = [\ov{S}_{\cA,h_1}] +[S^1\times\beta] \in H_2(Y_{h_1}).
\]
Since $S^1\times\beta$ is a torus, we conclude the claim.
\epf
\bpf[Proof of Proposition \ref{prop: arcs need not to be independent}]
This is a combination of Lemmas \ref{lem:claim1} and \ref{lem:claim2}, where we apply Lemma \ref{lem:claim2} several times to make all arcs linearly independent.
\epf

\subsection{Extensions of multiple surfaces}\label{subsec: grading for multiple surfaces}
Suppose $(M,\gamma)$ is a balanced sutured manifold and $\{S_l\}_{l\in\un{k}}$ is a set of pairwise transverse weakly admissible surfaces. In this subsection, we describe a way to find a closure $\sD$ of $(M,\gamma)$ so that after some necessary stabilization, the surfaces $\{S_l\}_{l\in\un{k}}$ extend simultaneously to closed surfaces. First, we prove the following proposition.

\blem\label{lem: closure multiple}
Suppose $(M,\gamma)$ is a balanced sutured manifold and $\{S_l\}_{l\in\un{k}}$ is a set of pairwise transverse weakly admissible surfaces. Without loss of generality, we assume that \[(\partial S_l\cap\partial S_{l^\p})\cap \gamma = \varnothing\rmfor l\neq l^\p\in\un{k}.\]Then after stabilizations of the surfaces, we can find sets of arcs $\{\cA_l\}_{l\in\un{k}}$ and a gluing diffeomorphism $h$ such that the following hold.
	\benum
		\item Arcs from all $\cA_l$ are disjoint from each other.
        \item For each $l\in\un{k}$, the pair $(\cA_l,h)$ is weak arc data for $S_l$.
	\eenu
As a result of the construction in \S \ref{subsec: review about closures}, there is a closure $\sD$ of $(M,\gamma)$ such that each surface $S_l$ extends to a closed surface $\ov{S}_l$.
\elem
\bpf
Since $[\partial S_l] = 0 \in H_1(M;\mathbb{Z})$ for any $l\in\un{k}$, the algebraic intersection numbers satisfy \[\partial S_l\cdot \partial S_{l^\p}=\partial S_l\cdot S_{l^\p}=0\rmfor l,l^\p\in\un{k}.\]Hence all the intersection points between any fixed pair of surfaces come in pairs. We could label them as \[p^{\pm}_1,\ldots, p^{\pm}_r\] such that the $p_q^{\pm}$ are in the same fixed pair of surfaces and they count $\pm 1$ in the intersection number, respectively. 

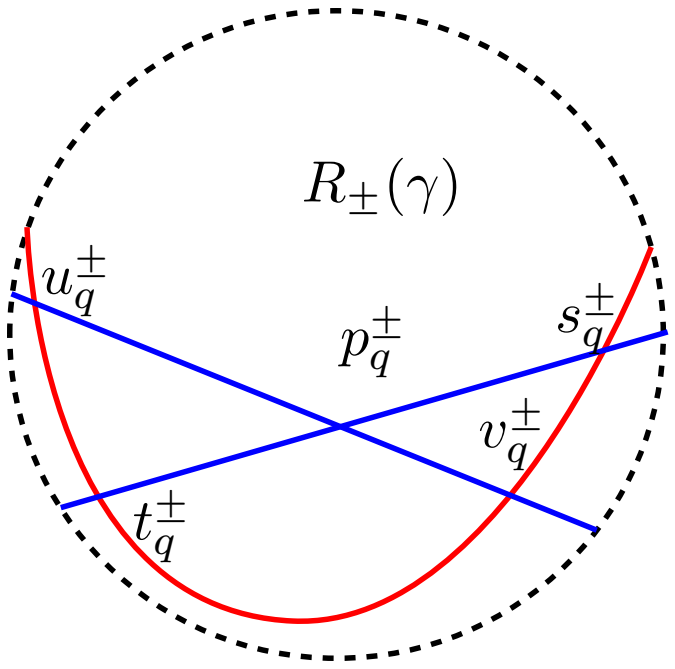
\begin{figure}[htbp]
	\centering
	\begin{overpic}[width = 2in]{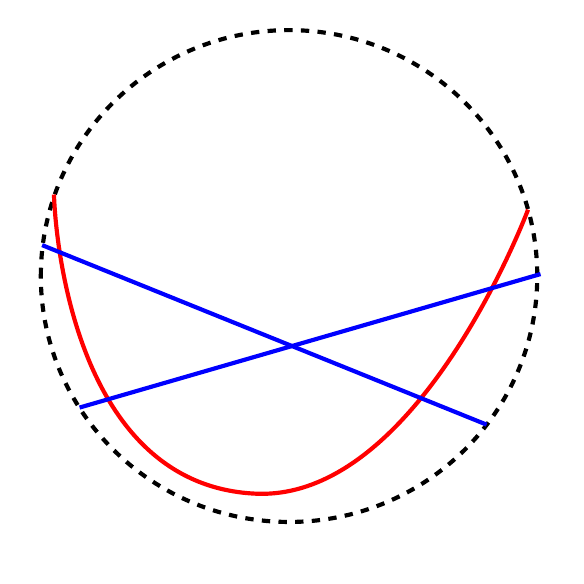}
		\put(45,70){$R_{\pm}(\gamma)$}
		\put(50,50){$p_q^{\pm}$}
		\put(23,26){$t_q^{\pm}$}
		\put(78,53){$s_q^{\pm}$}
		\put(11,58){$u_q^{\pm}$}
		\put(68,38){$v_q^{\pm}$}
	\end{overpic}
	\caption{The red arc is the suture $\gamma$. The blue arcs are $\partial S_l$ and $\partial S_{l^\p}$.}\label{fig: intersection p_k}
\end{figure}

For each $p_q^{\pm}$, we pick a disk neighborhood $N^{\pm}_q\subset \partial M$. We can isotope the suture $\gamma$ to achieve the following; see Figure \ref{fig: intersection p_k}.
\benum
	\item The surfaces after stabilizations (still denoted by $S_l$ and $S_{l^\p}$ for simplicity) are admissible.
	\item $p_q^{\pm}\in R_{\pm}(\gamma)$.
	\item $\partial S_l\cap N^{\pm}_q$, $\partial S_{l^\p}\cap N^{\pm}_q$, and $\gamma\cap N^{\pm}_q$ are all connected arcs. 
	\item $|\partial S_l\cap \gamma\cap N^{\pm}_q|=|\partial S_{l^\p}\cap \gamma\cap N^{\pm}_q|=2$.
\eenu

We write \[\partial S_l\cap \gamma\cap N^{\pm}_q=\{t_q^{\pm},s_q^{\pm}\}\aand\partial S_{l^\p}\cap \gamma\cap N^{\pm}_q=\{u_q^{\pm},v_q^{\pm}\}.\] When constructing pre-closures $\wti{M}$ (cf.\ \S \ref{subsec: review about closures}), we pick an auxiliary surface $T$ of large enough genus and linearly independent properly embedded arcs $A_q^{\pm}$ and $B_q^{\pm}$ on $T$ such that \[\partial A_q^{\pm}=\{t_q^{\pm},s_q^{\pm}\}\aand\partial B_q^{\pm}=\{u_q^{\pm},v_q^{\pm}\}.\]

Choose more arcs if necessary to fully pair the intersection points of $\{S_l\cap \gamma\}_{l\in\un{k}}$. Thus, inside the pre-closure, the surfaces $\{S_l\}_{l\in\un{k}}$ extends to surfaces $\{\wti{S}_l\}_{l\in\un{k}}$ and by performing more stabilizations if needed and carefully choose the arcs, we can make sure that the following hold.
\benum
	\item For each $q\in\un{r}$, there exist boundary components $C_q^{\pm}\subset\wti{S}_l\cap R_{\pm}$ and $D_q^{\pm}\subset\wti{S}_{l^\p}\cap R_{\pm}$, such that $p_q^{\pm}=C_q^{\pm}\cap D_q^{\pm}$.
	\item For each $l\in\un{k}$, the intersections $\wti{S}_l\cap R_{\pm}$ have the same number of components.
	\item All components of all the intersections $\wti{S}_l\cap R_{\pm}$ for $l\in\un{k}$ are linearly independent.
\eenu
Then we could choose a gluing diffeomorphism $h: R_+\to R_-$ such that
\[
h(C_i^+)=C_i^-,~h(D_i^+)=D_i^-,
\]
and $h$ pairs all other intersections of $\wti{S}_l\cap R_{\pm}$ for all $l\in\un{k}$. Note since $p_q^{\pm}$ are chosen to count opposite intersection numbers, such an $h$ can indeed be chosen so that it glues the boundary of $\wti{S}_l$ in the correct way to result in a closed surface.
\epf

\brem
The construction in the proof of Lemma \ref{lem: closure multiple} can be done ``partially". Instead of choosing the auxiliary surface at the beginning, we could only choose arcs $A_q^{\pm}$ and $B_q^{\pm}$ to deal with the intersection points of $p_q^{\pm}$, and keep the rest of the construction the same, as long as we could move all intersections away from the relevant region (e.g.\ a neighborhood of the meridian of the tangle within which we attach the bypasses.)
\erem
Moreover, the independence of the weak arc data in Lemma \ref{lem: closure multiple} is indeed achieved by an excision cobordism in the following lemma, which generalize the construction in (\ref{eq: surface in excision}).
\blem\label{lem: surfaces are cobordant inside canonical map}
Suppose $(M,\gamma)$ is a balanced sutured manifold and $S\subset (M,\gamma)$ is an admissible surface. Let $T$ be an auxiliary surface of large enough genus, and $\wti{M}$ is the associated pre-closure with $\partial\wti{M} = R_+\sqcup R_-$. Suppose we have two weak arc data 
\[
(\cA=\{\al_1,\cdots,\al_n\},h)  \aand  (\cA^\p = \{\al_1^\p,\cdots,\al_n^\p,h^\p)\}.
\] 
Suppose further that after necessary permutations, for any $i\in\un{n}$, we have $\partial \alpha_i = \partial \al_{i}^\p$. Then there exists an excision cobordism
\[
	X: Y_h\sqcup Y_{\varphi} \to Y_{h^\p},
\]and a cobordism of surfaces\[\bfS:\ov{S}_{\cA,h}\sqcup T_{\varphi}\to \ov{S}_{\cA^\p,h^\p}\]
where $Y_{\varphi}$ is the mapping torus associated to some diffeomorphism $\varphi:R_+\to R_+$ and $T_\varphi\subset Y_{\varphi}$ is a vertical tori.

Furthermore, if there exists a subsurface $\Sigma\subset T$ such that the following hold.
\benum
	\item $(h^\p)^{-1}\ci h$ is supported inside $\Sigma$, i.e.\ it is identity outside $\Sigma$.
	\item For any $i\in\un{n}$, we have either $\al_i\cap\Sigma = \al^\p_i\cap\Sigma = \varnothing$, in which case $\alpha_i = \alpha_i^\p$, or $\al_i\subset \Sigma$ and $\al_i^\p\subset \Sigma$.
\eenu
Then we can pick $\varphi$ to be supported inside $\Sigma$.
\elem

\bpf
The proof is essentially a generalization of the proof of \cite[Theorem 3.5]{BS2022khovanov}. We pick a self-diffeomorphism $g: T\to T$
that restricts to the identity on $\partial T$ and satisfying $g(\cA) = \cA^\p$. It extends to a pair of diffeomorphisms
\[
g_{\pm}: R_{\pm} \to R_{\pm}.
\]
We can view $(A^\p,h^\p)$ as $(\cA, (g_-)^{-1}\ci h^\p\ci g_+)$. Then there is an excision cobordism with\[\varphi = ((g_-)^{-1}\ci h^\p\ci g_+)^{-1}\ci h.\]

When the subsurface $\Sigma$ as in the hypothesis exists, we can assume $g$ to be the identity outside of $\Sigma$. Hence $\varphi$ is supported inside $\Sigma$.
\epf

\subsection{Bypass arcs}\label{subsec: bypass}In this subsection, we describe the topological construction about bypass arcs. First, we describe more details about the construction before (\ref{eq: bypass cobordism}).


	
	
	
	

We recall how the bypass attachment maps are constructed. Note that $\ci\in\{N,P\}$ from Notation \ref{not: bypass N and P}. First, we attach a $1$-handle $h^{\ci}$ to $(M,\ga)$ along the two endpoints of bypass arc $\partial \eta^{\ci}\subset \gamma$. Let the resulting sutured manifold be $(M_1^{\ci},\ga_1^{\ci})$. Then the union of the bypass arc $\eta^{\ci}$ and the core of the $1$-handle $h^{\ci}$ forms a closed curve $\zeta^{\ci}\subset \partial M_1^{\ci}$ which intersects the suture $\ga_1^{\ci}$ twice. There is a diffeomorphism
\[f^{\ci}_1:\left((M^{\ci}_1)_0(\what{\zeta}^{\ci}),\ga^{\ci}_1\right)\xra{\cong}(\un{M}^{\ci}_1,\un{\ga}^{\ci}_1),\]
where $\what{\zeta}^{\ci}$ is a push off of the curve $\zeta^{\ci}$ into the interior of the $3$-manifold with framing coming from $\partial M^{\ci}_1$, and $(M^{\ci}_1)_0(\what{\zeta}^{\ci})$ is the $0$-surgery along $\what{\zeta}^{\ci}$. 

On the other hand, we know that $(\un{M}^{\ci}_1,\un{\ga}^{\ci}_1)$ is obtained from $(\un{M}^{\ci},\un{\ga}^{\ci})$ by attaching a $1$-handle $\un{h}^{\ci}$. To better understand this diffeomorphism, observe that $\what{\zeta}^{\ci}$ and $\zeta^{\ci}$ co-bound an annulus inside the $3$-manifold, and $\what{\zeta}^{\ci}$ is capped off by a disk after performing the $0$-surgery. 

As a result, we obtain a disk $D^{\ci}\subset (M^{\ci}_1)_0(\what{\zeta}^{\ci})$ such that $\partial D^{\ci}=\zeta^{\ci}$ which intersects the suture twice. Decomposing along $D^{\ci}$ is the inverse operation to attaching a contact $1$-handle, which gives rise to $\un{h}^{\ci}$. Note the Dehn filling along $\what{\zeta}^{\ci}$ is to glue a solid torus but decomposing along $D^{\ci}$ removes a neighborhood of a meridional disk from the solid torus. The remaining part is diffeomorphic to $[-1,1]\times D^2$ glued along $[-1,1]\times D^2$, which serves as a $3$-dimensional $2$-handle. A further examination of the suture makes sure this coincides with the contact $2$-handle associated to the bypass attachment. For more details, see \cite[\S 3.3]{BS2016instanton}.

\begin{figure}[htbp]
\begin{overpic}[width=\textwidth]{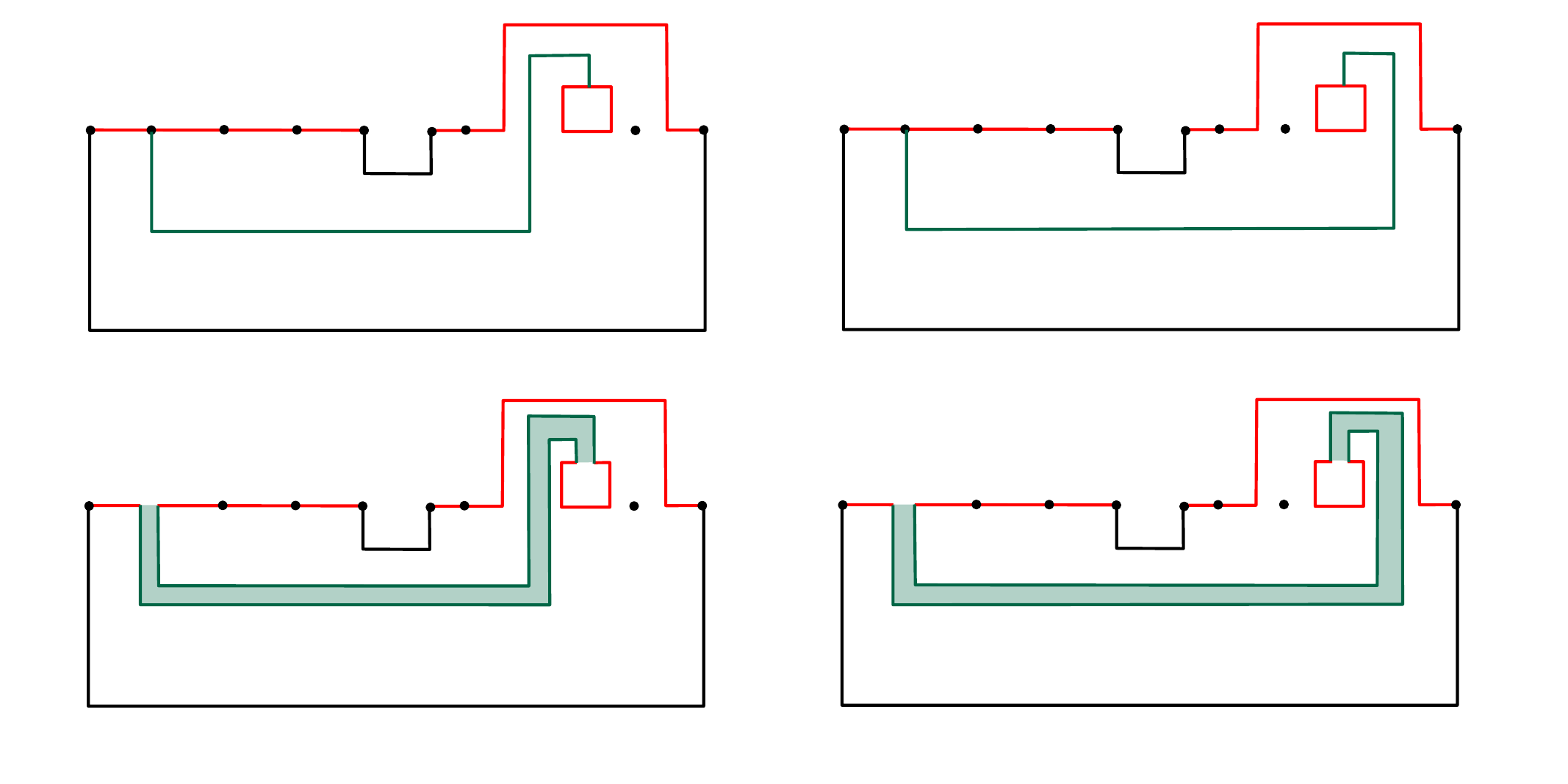}
	\put (5,42.5) {\footnotesize $M$}
	\put (9,42.5) {\footnotesize $D$}
	\put (13.5,42.5) {\footnotesize $E$}	
	\put (18,42.5) {\footnotesize $F$}
	\put (22.5,42.5) {\footnotesize $Q$}	
	\put (27,42.5) {\footnotesize $P$}
	\put (44,42.5) {\footnotesize $L$}
	\put (29,39.5) {\footnotesize $C$}	
	\put (39.5,39.5) {\footnotesize $A$}
	\put (81,39.5) {\footnotesize $B$}
	
	\put (37,49) {$h^P$}	
	\put (85,49) {$h^P$}	
	
	\put (22.5,32.5) {$\eta^P$}
	\put (33,31) {$R_+(\gamma_1^P)$}
	\put (72.5,32.5) {$\eta^P$}
	\put (83,31) {$R_-(\gamma_1^P)$}
	
	\put (22.5,9) {$\un{h}^P$}
	\put (33,7.5) {$R_+(\un{\gamma}_1^P)$}
	\put (72.5,9) {$\un{h}^P$}
	\put (83,7.5) {$R_-(\un{\gamma}_1^P)$}
\end{overpic}
\caption{The difference between $R_+$ and $R_-$ configurations is that the bypass arc $\eta^{P}$ has difference trajectories: as in Figure \ref{fig: meridian}, on $R_+$ $\eta^P$ goes between $B$ and $D$ while on $R_-$ it goes between $A$ and $D$.}\label{fig: R_+ and R_-}
\end{figure}
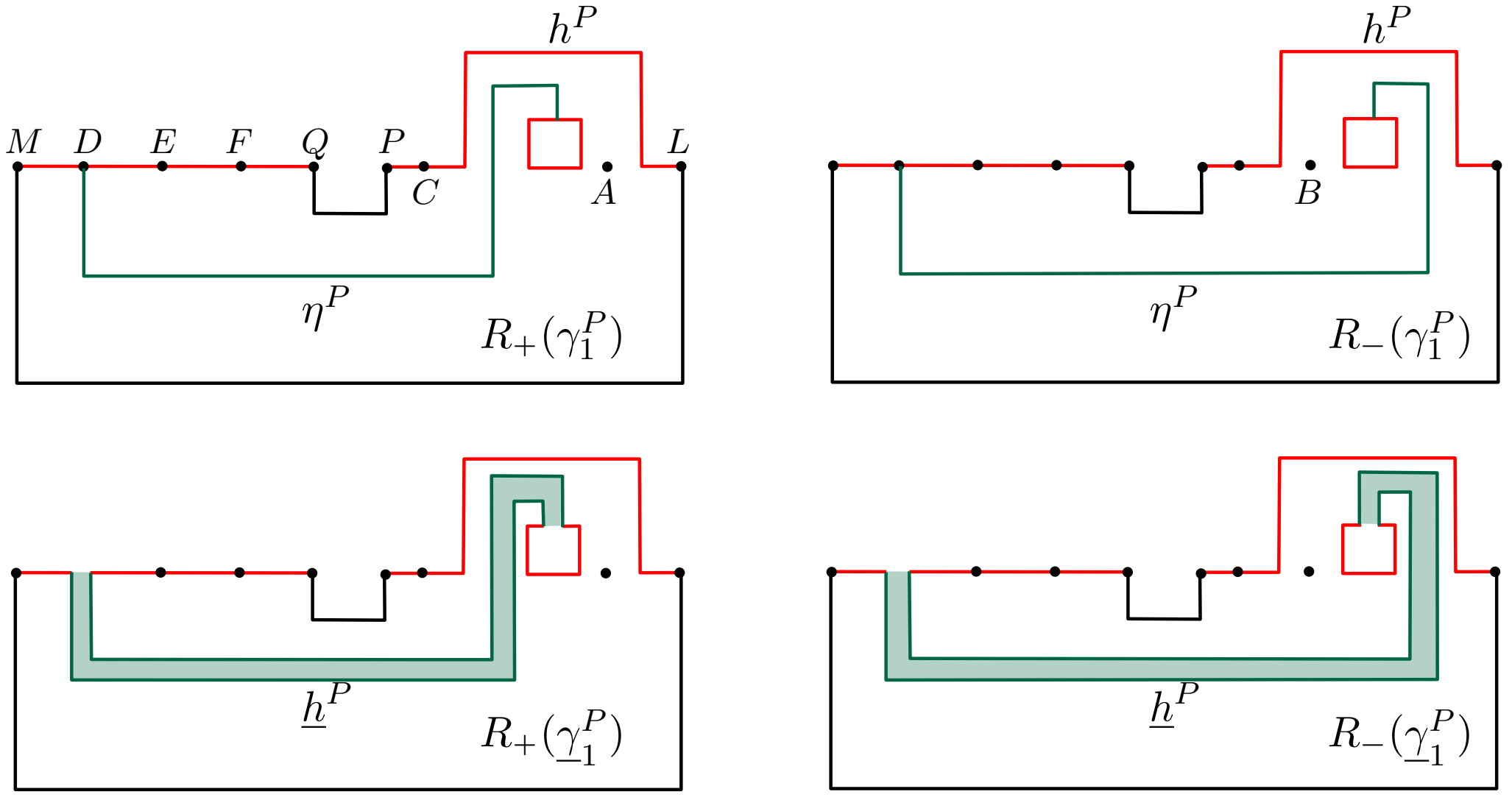

Since the curve $\what{\zeta}^{\ci}$ is in the interior of the $3$-manifold, there is an identification 
\[\partial (M^{\ci}_1)_0(\what{\zeta}^{\ci}) = \partial M^{\ci}_1.\]
As a result, the diffeomorphism $f^{\ci}_1$ gives rise to a diffeomorphism
\[f^{\ci}_{1,\partial}:\partial M_1^{\ci}\cong \partial \un{M}_1^{\ci}.\]
See Figure \ref{fig: R_+ and R_-} for the positive bypass as an example.

Then we compare the two closures $\un{Y}^P$ and $\un{Y}^N$. We will attach both $1$-handles $h^P$ and $h^N$ to $(M,\ga)$. Thus, we obtain a ``commutative diagram" of $1$-handle attachments. On $(\un{M},\un{\ga})$ we can also attach the ``dual" $1$-handles.
\begin{equation*}
		\xymatrix{
		(M,\ga)\ar[rr]^{h^P}\ar[d]^{h^N}&&(M_1^P,\ga_1^P)\ar[d]^{h^N}&&(\un{M},\un{\ga})\ar[rr]^{\un{h}^P}\ar[d]^{\un{h}^N}&&(\un{M}_1^P,\un{\ga}_1^P)\ar[d]^{\un{h}^N}\\
		(M_1^N,\ga_1^N)\ar[rr]^{h^P}&&(M_2,\ga_2)&&(\un{M}_1^N,\un{\ga}_1^N)\ar[rr]^{\un{h}^P}&&(\un{M}_2,\un{\ga}_2)
		}
	\end{equation*}

\begin{figure}[htbp]
\begin{overpic}[width=0.4\textwidth]{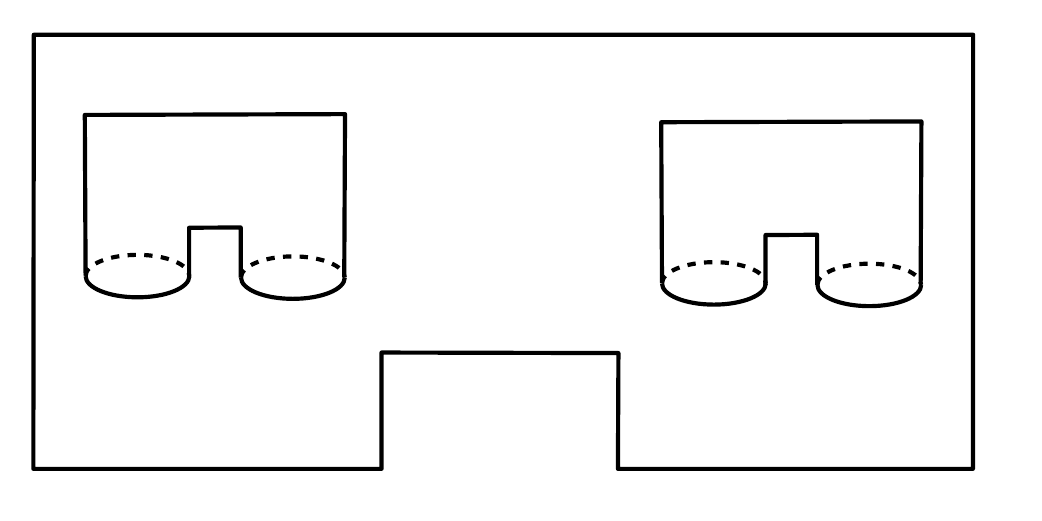}
	\put (47,30) {$\what{T}$}		
\end{overpic}
\caption{The subsurface $\what{T}$, with the two bottom horizontal line segments are glued to part of $R_{\pm}(\ga)\cap N(\mu)$.}\label{fig: T-hat}
\end{figure}

Next we pick an auxiliary surface $T$ for $(M,\ga)$. There is a subsurface $\what{T}\subset T$ as shown in Figure \ref{fig: T-hat} such that a part of its boundary is glued to $\ga\cap N(\mu)$. Let
\begin{equation}\label{eq: form pre-closure for M}
	\wti{M}=M\cup [-1,1]\times T
\end{equation}
be the pre-closure with $\partial\wti{M}=R_+\sqcup R_-$. 

Write
\[\Sigma_{\pm}=\left(N(\mu)\cap R_{\pm}(\ga)\right)\cup\{\pm1\}\times \what{T}\subset R_{\pm}.\]

We have curves $\what{\zeta}^P$ and $\what{\zeta}^N$ inside ${\rm int}(\wti{M})$, and $0$-surgeries along them lead to a pre-closures of $(\un{M},\un{\ga})$. Especially, there exist auxiliary surfaces $\un{T}^P$ and $\un{T}^N$ of $(\un{M},\un{\ga})$ such that there are diffeomorphisms
\[f^{\ci}:\wti{M}_0(\what{\zeta}^{\ci})\cong \wti{\un{M}}^{\ci}=\un{M}\cup[-1,1]\times \un{T}^{\ci}.\]
Write
\[\partial\wti{\un{M}}^{\ci}=\un{R}_{+}^P\cup \un{R}_{-}^P \aand f^{\ci}_{\pm}=f^{\ci}|_{R_{\pm}}.\]

To construct a closure $Y$ for $(M,\gamma)$, we can pick a gluing diffeomorphism 
\begin{equation}\label{eq: gluing diffeo h for M-tilde}
	h:R_+\to R_-.
\end{equation}
We can construct
\[h^{\ci}=f^{\ci}_-\ci h\ci(f^{\ci}_+)^{-1}:\un{R}_+^{\ci}\to \un{R}_+^{\ci}.\]
Using $h^{\ci}$ we can construct the closure $\un{Y}^{\ci}$.

Now we look at $\Sigma_{\pm}$. Write $\un{\Sigma}_{\pm}^{\ci}=f^{\ci}_{\pm}(\Sigma_{\pm})$. We can take
\[\un{\what{T}}^{\ci}=\un{\Sigma}^{\ci}_{+}-\left(N(\mu)\cap R_+(\un{\ga})\right).\]
We have 
\[\un{\Sigma}_-^{\ci}=\left(N(\mu)\cap R_+(\un{\ga})\right)\cup\{-1\}\times \un{\what{T}}^{\ci}.\]
Note that we have 
\[f^{\ci}_{\pm}|_{R_{\pm}(\ga)-N(\mu)}=\id:\left(R_{\pm}(\ga)-N(\mu)\right)\to \left(R_{\pm}(\un{\ga})-N(\mu)\right).\]
One can fix an identification
\[\left(T-\what{T}\right)\cong\left(\un{T}^P-\un{\what{T}}^P\right)\cong\left(\un{T}^N-\un{\what{T}}^N\right).\]
As a result, we can say
\[f^{\ci}_{\pm}|_{R_{\pm}-\Sigma_{\pm}}=\id: \left(R_{\pm}-\Sigma_{\pm}\right)\to \left(\un{R}^{\ci}_{\pm}-\un{\Sigma}^{\ci}_{\pm}\right).\]

To construct the excision cobordism, one need to first find a diffeomorphism
\begin{equation}\label{eq: the identification g^N}
	\un{g}^N:\wti{\un{M}}^N\to \wti{\un{M}}^P
\end{equation}
such that the following two conditions hold.
\benum
	\item $\un{g}^N(\un{M})=\un{M}$ and
	\[\un{g}^N|_{R_{\pm}(\un{\ga})-N(\mu)}=\id.\]
	\item There exists a diffeomorphism
	\[\un{g}^N_T:\un{T}^N\to \un{T}^P\]
	such that
	\[\un{g}^N_T|_{\un{T}^N-\un{\what{T}}^N}=\id \aand \un{g}^N|_{[-1,1]\times \un{\what{T}}^N}=\id_{[-1,1]}\times \un{g}^N_T.\]
\eenu
Write
\[\un{g}^N_{\pm}=\un{g}^N|_{\un{R}^P_{\pm}}.\]

\begin{figure}[htbp]
\begin{overpic}[width=\textwidth]{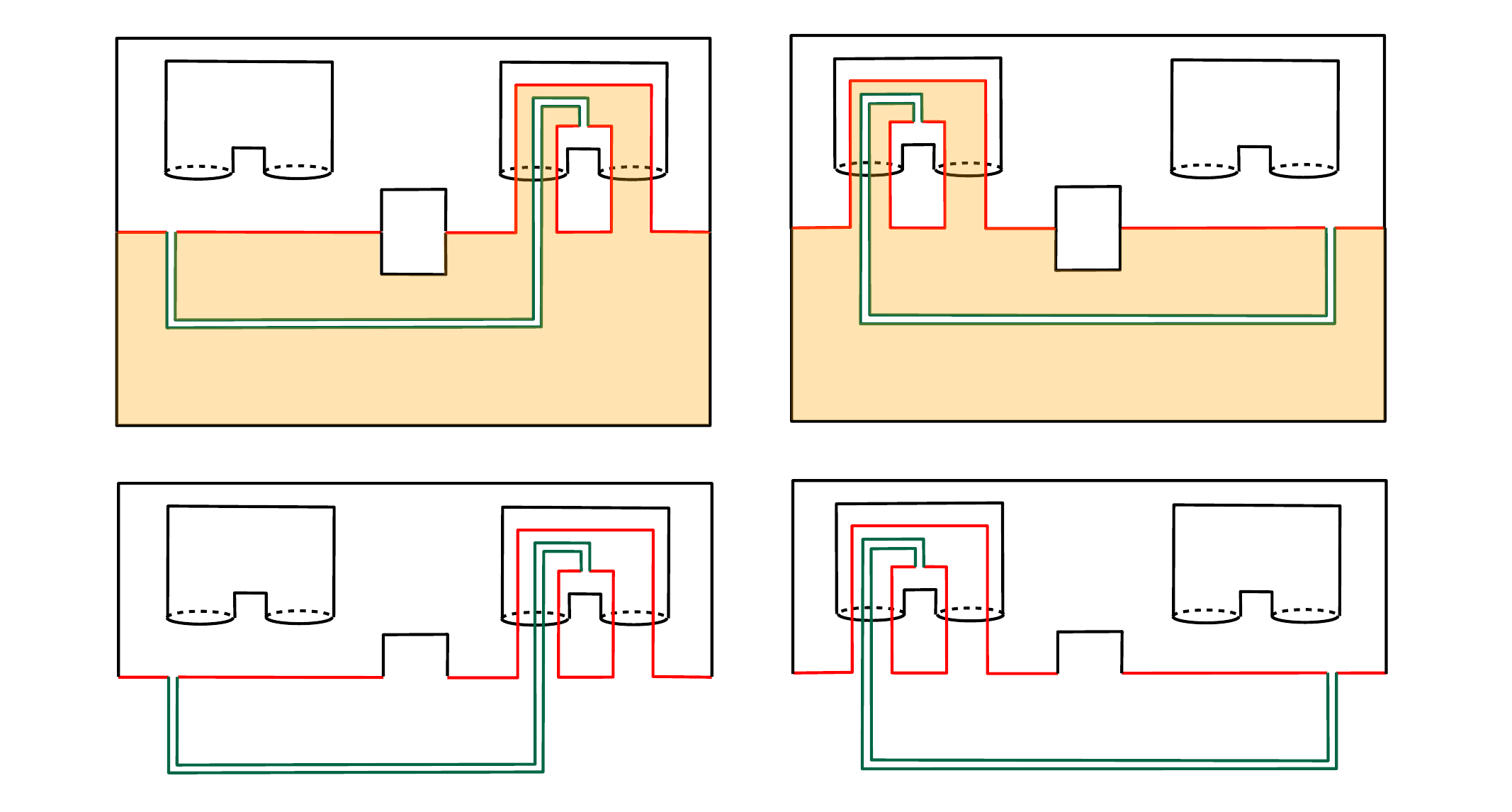}
	\put (26,45) {$\un{\Sigma}_+^P$}	
	\put (71,45) {$\un{\Sigma}_+^N$}
	
	\put (26,15) {$\what{\un{T}}^P$}	
	\put (71,15) {$\what{\un{T}}^N$}	
\end{overpic}
\caption{ Top left: The surface $\un{\Sigma}_+^P$. The orange part is $R_{+}(\un{\ga}^{P})\cap N(\mu)$, which is a disk. Top right: The surface $\un{\Sigma}_+^N$. The orange part is $R_{+}(\un{\ga}^{N})\cap N(\mu)$. The rest parts are $\un{\what{T}}^P$ and $\un{\what{T}}^N$ which are identified by $\un{g}_T$. They are drawn in bottom left and bottom right respectively. Note the map $\un{g}$ preserves the black part of the boundary.}\label{fig: g_T}
\end{figure}

Next, we would like to describe $\un{g}^N_+$. Note $\un{g}^N_+$ is the identity map outside of $\un{\Sigma}_+^N$. Note that $N(\mu)\cap R_{\pm}$ are disks so there is a unique way (up to isotopy) to extend the identity on the proper boundary to the entire part. The remaining part is  $\un{g}^N_T|_{\un{\what{T}}^N}$. It sends $\what{\un{T}}^N$ to $\what{\un{T}}^N$. See Figure \ref{fig: g_T}.

To understand the excision cobordism from $Y^N$ to $Y^P$, we need to understand the difference between the two diffeomorphisms
\[h^P\aand \un{g}^N_-\ci h^N \ci (\un{g}^N_+)^{-1}: R_+^N\to R_-^N\]
or equivalently the diffeomorphism
\[\what{h}^P_+=\un{g}_-\ci h^N \ci (\un{g}_+)^{-1}\ci (h^N)^{-1}:R_+^P\to R_+^P.\]

We have the following.
\blem\label{lem: region where gluing diffeo is supported, for N}
Suppose $x\in R_{+}$ so that
\[x\notin \Sigma_+\cup h^{-1}(\Sigma_-)\]
Then we know that the point $y=f^N_-(x)\in R_+^P$ satisfies the identity
\[h^P(y)=\un{g}^N_-\ci h^P \ci (\un{g}^N_+)^{-1}(y).\]
\elem

\bpf
From the description of these diffeomorphisms we know that
\[\un{g}^N_+\ci f^N_+(x)=\id(x)=f^P_+(x)\]
and
\[\un{g}^N_-\ci f^N_-\left(h(x)\right)=\id\left(h(x)\right)=f^N_-\left(h(x)\right).\]
Hence, the identity of the lemma follows from the definitions of $h^P$ and $h^N$.

To visualize this argument, in the following diagram, the two horizontal trapezoids commute by construction. If a point $x$ together with $h(x)$ makes the two vertical triangle commute as well, then the point $y=f^N_+(x)$ has the same image under the two diffeomorphism in question.
\begin{equation*}
\xymatrix{
	\un{R}^N_+\ar[rrr]^{h^N}\ar[dd]^{\un{g}^N_+}&&&\un{R}^N_-\ar[dd]^{\un{g}^N_-}\\
	&R_+\ar[r]^{h}\ar[ul]^{f^N_+}\ar[dl]^{f^P_+}&R_-\ar[ur]^{f^N_-}\ar[dr]^{f^P_-}&\\
	\un{R}^P_+\ar[rrr]^{h^P}&&&\un{R}^N_-
}
\end{equation*}
\epf

\subsection{(\texorpdfstring{$-1$}{-1})-surgeries}\label{subsec: -1 surgeries}
As in \S \ref{subsec: bypass}, we start with a balanced sutured manifold $(M,\gamma)$ and a connected simple closure curve $\eta\subset\partial M$ such that $|\eta\cap \gamma| = 2$. Now instead of performing bypass attachments along the pair of arcs $\eta^{\circ}$ for $\circ\in\{P,N\}$, we can push $\eta$ into the interior of $M$ and perform a $(-1)$-surgery along the push-off curve $\eta^\p$, where the surgery slope is with respect to the framing from $\partial M$. 

Let $(\un{M}^H,\un{\gamma}^H)$ be the resulting balanced sutured manifold. Note since the surgery happens inside the interior of $M$, we have a canonical identification of pairs
\[
	(\partial M,\gamma) = (\partial\un{M}^H,\un{\gamma}^H).
\]
Note the boundary components $R_{\pm}$ of $\widetilde{M}$ now corresponds to $R^H_{\pm}$, and the surface $\Sigma_{\pm}$ correspond to $\Sigma_{\pm}^H$.

When forming the pre-closure $\widetilde{M}$ as in (\ref{eq: form pre-closure for M}), we simply glue the same auxiliary surface $T$, which we will also denote as $T^H$ in the same via the above identification on the boundary. The surface $\what{T}\subset T$ is also denoted as $\what{T}^H$ for $(\un{M}^H,\un{\gamma}^H)$. The same gluing diffeomorphism $h$ as in (\ref{eq: gluing diffeo h for M-tilde}) can be used to derive a closure $\un{Y}^H$ for $(\un{M}^H,\un{\gamma}^H)$. Note $\un{Y}^H$ can be obtained from $Y$, which the corresponding closure for $(M,\gamma),$ by performing a $(-1)$-surgery along the curve $\eta^\p$. Similar to the bypass case, we also have a diffeomorphism
\[
	(\un{M}^H,\un{\ga}^H)\cong (\un{M}^P,\un{\ga}^P).
\]
Hence we also want to describe the excision cobordism from $\un{Y}^H$ to $\un{Y}^P$.
\begin{equation}\label{eq: the identification g^N 2}
	\un{g}^H:\wti{\un{M}}^H\to \wti{\un{M}}^P
\end{equation}
such that the following two conditions hold.
\benum
	\item $\un{g}^H(\un{M})=\un{M}$ and
	\[\un{g}^H|_{R_{\pm}(\un{\ga})-N(\mu)}=\id.\]
	\item There exists a diffeomorphism
	\[\un{g}^H_T:\un{T}^H\to \un{T}^H\]
	such that
	\[\un{g}^H_T|_{\un{T}^H-\un{\what{T}}^H}=\id \aand \un{g}^H|_{[-1,1]\times \un{\what{T}}^H}=\id_{[-1,1]}\times \un{g}^H_T.\]
\eenu
Write
\[\un{g}^H_{\pm}=\un{g}^H|_{{R}^H_{\pm}}.\]

Note $\un{g}^H_+$ is the identity map outside of $\un{\Sigma}_+^H$. Again since $N(\mu)\cap R_{\pm}$ are disks, there is a unique way (up to isotopy) to extend the identity on the proper boundary to the entire part. The remaining part is  $\un{g}^H_T|_{\un{\what{T}}^H}$. It sends $\what{\un{T}}^H$ to $\what{\un{T}}^P$. Similar to Lemma \ref{lem: region where gluing diffeo is supported, for N}, we have the following.
\blem\label{lem: region where gluing diffeo is supported, for H}
Suppose $x\in R_{+}$ so that
\[x\notin \Sigma_+\cup h^{-1}(\Sigma_-)\]
Then we know that the point $y=f^H_-(x)\in R_+^P$ satisfies the identity
\[h^P(y)=\un{g}^H_-\ci h^P \ci (\un{g}^H_+)^{-1}(y).\]
\elem

\subsection{Proof of the main theorems}
In this subsection, we prove Theorems \ref{thm: special closure multiple curves} and \ref{thm: special closures multiple surfaces}. Recall the set up: Let $(M,\gamma)$ be a balanced sutured manifold and $\{\eta_i\}_{i\in\un{n}}$ is a set of pair-wise disjoint simple closed curves with $|\eta_i\cap \ga|=2$. Let $N(\eta_i)$ be an annular neighborhood of $\eta_i$ and we can assume that $N(\eta_i)\cap N(\eta_j)=\varnothing$ if $i\neq j\in\un{n}$. Take $N$ to be the union of all $N(\eta_i)$. 

Let $\{S_l\}_{l\in \un{k}}$ be a set of transverse intersecting weakly admissible surfaces. We will overlook the admissibility as we could always perform stabilizations on the surfaces away from $N$. Without loss of generality, we can assume that for any $i\in\un{n}$, the intersection $(\bigcup_{l=1}^kS_l)\cap N(\eta_i)$ consists of parallel arcs, each of which intersects $\eta_i$ once. We impose the following extra assumptions on the set of surfaces.

\bcons\label{cons: divide surface}
For any $l\in\un{k}$, we can divide $\partial S_l$ into a few parts
\[
\partial S_l = \bigsqcup_{i=0}^n\partial_{i} S_l
\]
such that the following hold.
\benum
	\item For any $l\in\un{k}$, we have $\partial_0S_l\cap N = \varnothing$.
	\item For any $i\in\un{n}$ and $l\in\un{k}$, we have 
	$
		\partial S_l\cap N(\eta_i) = \partial_i S_l\cap N(\eta_i).
	$
	\item For any $i\in\un{n}$, all components of $\{\partial_i S_l\}_{l\in\un{k}}$ are parallel to each other on $\partial M$ and each intersects $\eta_i$ once.
	\item For any $l,l^\p\in\un{k}$, we have
	$\partial S_l\cap\partial S_{l^\p} = \partial_0 S_l\cap \partial_0 S_{l^\p}$.	
\eenu

These conditions can indeed be fulfilled: We only describe the construction for one particular $\eta_i$ here as a sample case. As $\eta_i$ are disjoint, the same construction applies to all other curves.

\begin{figure}[htbp]
\begin{overpic}[width=0.8\textwidth]{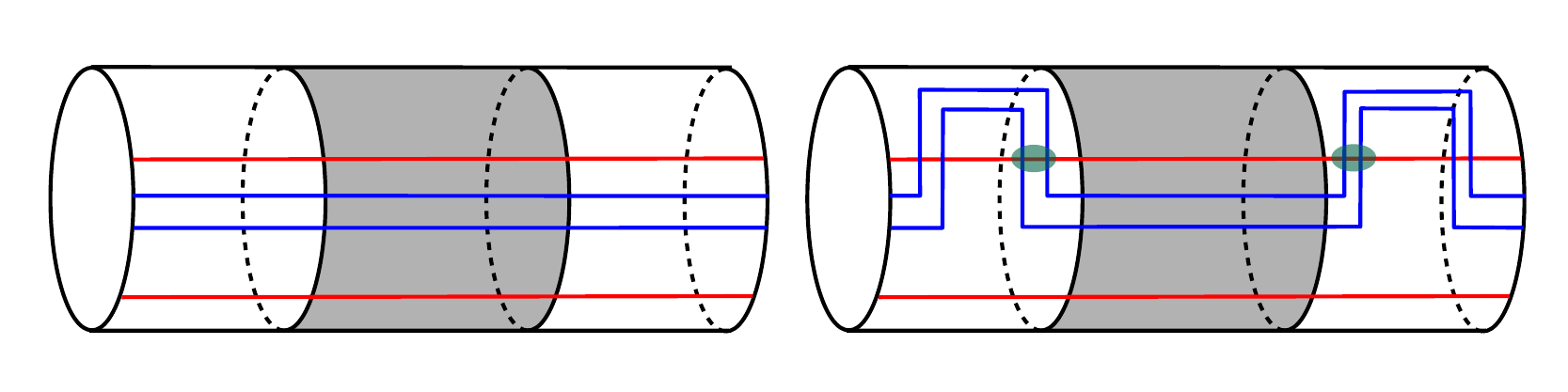}		
	\put(38,0) {$N^\p(\eta_i)$}
	\put(40,16) {\color{red}$\gamma$}
\end{overpic}
\caption{Left: The gray-shaded region is $N(\eta_i)$, and the whole annulus is $N^\p(\eta_i)$. The red curve is $\gamma$ and the blue curve is the boundary of the surfaces. We only draw two arcs here, but in actual it might be many (parallel) copies. Right: the isotopy of the surfaces inside $N^\p(\eta_i) - N(\eta_i)$. The $1$-handle $\what{h}$ is attached along the two green-shaded disks.}\label{fig: isotopy in N'-N}
\end{figure}

For a moment, we fix an $i$. Let $N^\p(\eta_i)$ be an enlarged annular neighborhood of $\eta_i$ containing $N(\eta_i)$. We do stabilizations for all $S_l$ in the region $N^\p(\eta_i) - N(\eta_i)$ and attach a $1$-handle $\what{h}$ along two disks that lie in two components of $N^\p(\eta_i) - N(\eta_i)$, as in Figure \ref{fig: isotopy in N'-N}. 

\begin{figure}[htbp]
\begin{overpic}[width=0.8\textwidth]{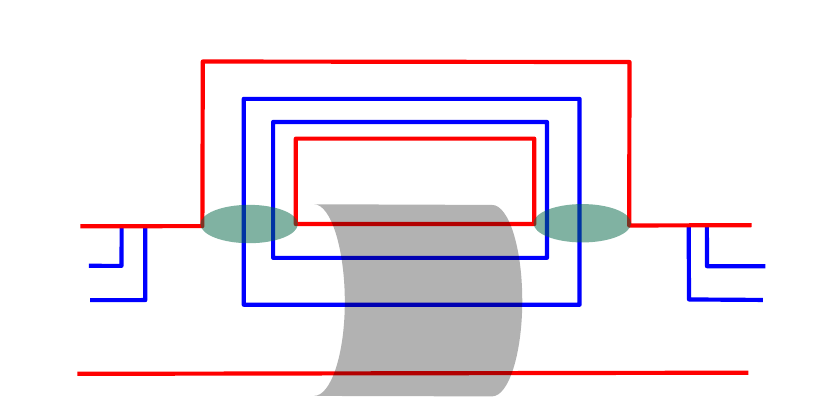}		
	\put(48,8) {$N(\eta_i)$}
	\put(70,12) {\color{blue}$\partial_i$}
\end{overpic}
\caption{The red curve is the suture after attaching the $1$-handle $\what{h}$. The blue curve is the boundary of the surfaces, and the middle part are the $\partial_i$ part of the boundary. Note it consists of multiple parallel copies. The gray-shaded region represents the annular neighborhood $N(\eta_i)$.}\label{fig: parallel boundary}
\end{figure}

Extend $\{S_l\}_{l\in\un{k}}$ to surfaces $\{S^\p_l\}_{l\in\un{k}}$ as in \cite[\S 6.5 and Figure 8]{kronheimer2010knots}. The difference is that in \cite{kronheimer2010knots}, they attached one band to the surface but in the current subsection, we need to attach multiple bands, one for each intersection of $(\bigcup_{l=1}^kS_l)\cap N(\eta_i)$. See Figure \ref{fig: parallel boundary}.

This construction makes sure that all the conditions are satisfied. Proposition \ref{prop: arcs need not to be independent} makes sure that surfaces $S_l$ and $S^\p_{l}$ induce the same grading on $\SHI(M,\gamma)$.
\econs
Next, we construct the surfaces $S^{s}_l$ for $l\in \un{k}$ and $s\in\mathbb{S}^n$ that satisfy the merge setup in Definition \ref{defn: merge setup}. Note now we have assumed that the surfaces to fulfill Construction \ref{cons: divide surface}. Within each $N(\eta_i)$, we do stabilizations for the arcs $(\bigcup_{l=1}^k\partial S_l)\cap N(\eta_i)$ according whether $s[i]=P$ or $s[i]=N$ as in Figure \ref{fig: S^P and S^N}. 

As in \S \ref{subsec: bypass}, for each curve $\eta_i$, we need to attach a pair of $1$-handles, which we denote by $h^P_i$ and $h^N_i$. Slightly abusing the notation, we use $(M,\gamma)$ from now on to denote the result of attaching all these $1$-handles. For $\ci\in\{P,N\}$ and $i\in\un{n}$, let $D_i^{\ci}$ be the co-core disk of $h^{\ci}_i$ and $C_i^{\ci}$ be the union of the bypass curve $\eta^{\ci}_i$ and the core of the $1$-handle $h^{\ci}_i$, and pushing it off into the interior of the $3$-manifold. 

For $i\in\un{n}$ and $\ci\in\{P,N\}$, let $(\un{M}_i^{\ci},\un{\gamma}_i^{\ci})$ be the result of bypass attachment along the curve $\eta_i^{\ci}$. As in \S \ref{subsec: bypass}, there is a self-diffeomorphism $\un{g}_i: \un{M}_i^N\to \un{M}_i^P$, which restricts to the identity outside of a neighborhood of $\eta_i$. Note our construction of $S_l^{s}$ makes sure the following statement holds: If the entries of $s,s^\p\in \mathbb{S}^n$ coincide except $s[i_0]=N$ and $s^\p[i_0]=P$, then for any $l\in\un{k}$, we know that $S_{l}^{s}$ becomes a surface $\un{S}_l^s\subset(\un{M}_{i_0}^N,\un{\gamma}_{i_0}^N)$ and $S_{l}^{s^\p}$ becomes a surface $\un{S}_l^{s^\p}\subset(\un{M}_{i_0}^P,\un{\gamma}_{i_0}^P)$. Furthermore, we have $\un{g}_{i_0}(\un{S}^s_l)$ and $\un{S}^{s^\p}_l$ are isotopic relative to $(\un{M}_{i_0}^N,\partial \un{M}_{i_0}^N, \un{\gamma}_{i_0}^N)$. Ignoring the isotopy, we simply write
\begin{equation}\label{eq: g(S^N)=S^P.}
	\un{g}_{i_0}(\un{S}^s_l) = \un{S}^{s^\p}_l.
\end{equation}

Take an auxiliary surface $T$ for $(M,\gamma)$ with large enough genus. Let
\[
	\wti{M} = M\cup [-1,1] \times T \aand R_{\pm} = R_{\pm}(\gamma)\cup \{\pm 1\}\times T.
\]
As in \S \ref{subsec: grading for multiple surfaces}, there are pair-wise disjoint subsurfaces $\Sigma_{i,\pm}$ for $i\in\un{n}$ arising from understanding the difference between closures associated to a pair of bypasses. Note the surface constructed in \S \ref{subsec: grading for multiple surfaces} has genus two as in Figure \ref{fig: T-hat}, however, we could increase their genus (in order to fulfill the requirements for the choices of arcs $\cA$ below) while still making them pair-wise disjoint.

To obtain extensions of all surfaces $S_l$, we need to pick a set of properly embedded arcs $\cA$ as in \S \ref{subsec: grading for multiple surfaces}. We impose the following requirements on $\cA$:
\begin{itemize}
	\item [(AC1)]\label{AC1} All arcs in $\cA$ are independent.
	\item [(AC2)]\label{AC2} We have a partition of $\cA$
	\[
	\cA = \cA_{\eta}\cup \left(\bigcup_{s\in\mathbb{S}^n}\bigcup_{i=0}^n\bigcup_{l = 1}^k \cA^{s}_{i,l}\right)
	\]
	such that the following hold.
	\begin{itemize}
		\item For any $i\in\un{n}$ and $\ci\in\{P,N\}$, there exists $\alpha\in\cA_{\eta}$ such that $\partial \alpha = \partial D_{i}^{\ci}\cap \gamma$.
		\item For any $s\in\mathbb{S}^n$, $i\in\un{n}\cup\{0\}$, and $l\in\un{k}$, we have
		\[
			\partial_i S_l^{s}\cap \gamma = \bigcup_{\alpha\in \cA^{s}_{i,l}}\partial \alpha.
		\]
	\end{itemize}
	\item [(AC3)]\label{AC3} For any $i\in\un{n}$, $s\in\mathbb{S}^n$, and $l\in\un{k}$, if $\theta$ is a component of $\partial_i S^s_l$, then there exists $\alpha\in \cA^{s}_{i,l}$ such that $\theta\cap \gamma = \partial \alpha$.
	\item [(AC4)]\label{AC4} If $\al\in \cA^{s}_{0,l}$ for some $s\in\mathbb{S}^n$ and $l\in\un{k}$, then $\{\pm 1\}\times\al\cap\Sigma_{i,\pm}=\varnothing$ for any $i\in \un{n}$.
	\item [(AC5)]\label{AC5} For any any $s\in\mathbb{S}^n$,  $i\in \un{n}$, and $l\in\un{n}$, if $\al\in \cA^{s}_{i,l}$ then $\{\pm1\}\times \alpha \subset \Sigma_{i,\pm}$.
	
	\item [(AC6)]\label{AC6} We can use $\cA$ to extend $S^{s}_l$ to $\wti{S}_l^{s}$ and decompose
	\[
	\partial \wti{S}_l^{s} = \bigcup_{i=0}^n \partial_i\wti{S}_l^{s}\with \partial_i S^{s}_l \subset \partial_i\wti{S}_l^{s}.
	\]
	Furthermore, $\cA$ also extends $D_{i}^{\ci}$, for $i\in\un{n}$ and $\ci\in\{P,N\}$, to $\wti{D}_i^{\ci}$.
	\item [(AC7)]\label{AC7} We require that there exists a gluing diffeomorphism $h:R_+\to R_-$ such that the following hold.
	\begin{itemize}
		\item For any $s\in\mathbb{S}^n$, $i\in\un{n}$, $\ci\in\{P,N\}$, and $l\in\un{k}$, we have
	\[
		h(\partial_i\wti{S}_l^{\ci}\cap R_+) = \partial_i\wti{S}_l^{\ci}\cap R_- \aand h(\partial \wti{D}_i^{\ci}\cap R_+) = \partial \wti{D}_i^{\ci}\cap R_-.
	\]
		\item For any $i\neq j\in\un{n}$, we have
	\[
		h(\Sigma_{i,+})\cap\Sigma_{j,-} = \varnothing.
	\]
	\end{itemize}
	 
\end{itemize}

\bpf[Proof of Theorem \ref{thm: special closure multiple curves}]
We use the gluing diffeomorphism $h$ as above to construct the closure $\mathbb{Y}$. For any $i\in\un{n}$ and $\bullet\in\{P,N,H\}$, as in \S \ref{subsec: bypass} and \S \ref{subsec: -1 surgeries}, we can construct the associated closure $\un{\mathbb{Y}}_i^{\bullet}$ such that if we perform a surgery along the curve $C_i^{\bullet}$, we obtain $\un{\mathbb{Y}}_i^{\bullet}$ from $\mathbb{Y}$. The cobordism $\mathbb{W}_i^{\bullet}$ thus follows a routine construction for cobordisms associated to surgeries. The surface $\Sigma_i$ is the union of $\Sigma_{i,+}$ and $h^{-1}(\Sigma_{i,-})$. Condition (AC7) insures that these sub-surfaces are disjoint from each other. Lemmas \ref{lem: region where gluing diffeo is supported, for N} and \ref{lem: region where gluing diffeo is supported, for H} make sure that the diffeomorphism $\varphi_i$ used when constructing the excision cobordism is supported in $\Sigma_i$. This completes the proof for (\ref{clo1}). 

For (\ref{clo2}), note that Condition (AC7) also makes sure that for $i\in\un{n}$ and $\ci\in\{P,N\}$, the disks $D^{\ci}_{i}$ extend to tori $T^\ci_i\subset Y$ that are disjoint from each other, each intersects $C_i^{\ci}$ at one point, and are disjoint from all other $C_{i^\p}^{\ci^\p}$.
\epf

\bpf[Proof of Theorem \ref{thm: special closures multiple surfaces}]
Above construction makes sure that Condition (MC1) in the merge collection is satisfied. Equation (\ref{eq: cob of surface bypass collection}) in (MC2) is also satisfied since in the above construction the cobordism $\mathbb{W}_i^{\bullet}$ is the $2$-handle cobordism associated to the curve $C_i^{\bullet}$ that is disjoint from the relevant surfaces. It remains to verify Equation (\ref{eq: cob of surface excision collection}).

We first recall how the excision cobordism between the closures $\mathbb{Y}_i^{P}$ and $\mathbb{Y}_i^{N}$ are constructed. Recall we have a pair of sutured manifolds $(\un{M}_i^{\ci},\un{\gamma}_i^{\ci})$ for $\ci\in\{P,N\}$, which are related by a diffeomorphism $\un{g}_i:\un{M}_i^{N}\to \un{M}_i^{P}$. As in \S \ref{subsec: bypass}, there are pre-closures $\wti{\un{M}}^{\ci}_i$ obtained from $\wti{M}$ by surgery along curves $C_i^{\ci}\subset\wti{M}$. In particular, if we write
\[
\partial \wti{\un{M}}^{\ci}_{i} = R_{i,+}^{\ci}\cup R_{i,-}^{\ci},
\]
then there are diffeomorphisms
\[
f^{\ci}_{i,\partial,\pm} : R_{\pm}\to R_{i,\pm}^{\ci}.
\]
The closures $\mathbb{Y}_i^{\ci}$ are then constructed using the gluing diffeomorphism 
\[
h_i^{\ci} = f_{i,\partial,-}^{\ci}\ci h\ci(f_{i,\partial,+}^{\ci})^{-1}
\]
In order to construct the excision cobordism, we need to view $\mathbb{Y}_{i}^P$ as a closure of $(\un{M}_i^N,\un{\gamma}_i^N)$. For this purpose, as in \S \ref{subsec: bypass}, extend $\un{g}_i$ to a diffeomorphism
\[
\wti{\un{g}}_i : \wti{\un{M}}_i^{N}\to \wti{\un{M}}_i^{P}
\]
and let $\wti{\un{g}}_{i,\partial,\pm}: R^N_{i,\pm} \to R^P_{i,\pm}$ be the restriction. Then $\mathbb{\un{Y}}^P_i$ can be viewed as obtained from the pre-closure $\wti{\un{M}}_i^N$ with the gluing diffeomorphism 
\[
\what{h}^{N}_{i} = (\wti{\un{g}}_{i,\partial,-})^{-1}\ci h_i^{P}\ci \wti{\un{g}}_{i,\partial,+}
\]
Given $l\in\un{k}$ and $s,s^\p\in\mathbb{S}^n$ such that they only differed at entries $s[i]=N$ and $s^\p[i]=P$, we know from above construction that there is a surface $\un{S}^{s}_l\subset (\un{M}_i^N,\un{\gamma}_i^N)$ extending to a closed surface $\ov{\un{S}}^s_i\subset\mathbb{Y}_i^N$ and a surface $\un{S}^{s^\p}_l\subset (\un{M}_i^P,\un{\gamma}_i^P)$ extending to a closed surface $\ov{\un{S}}^{s^\p}_i\subset\mathbb{Y}_i^P$. When viewing $\mathbb{Y}_i^P$ as a closure of $(\un{M}_i^N,\un{\gamma}_i^N)$, we also regard $\ov{\un{S}}^{s^\p}_i$ as an extension of $\un{S}^{s}_l\subset (\un{M}_i^N,\un{\gamma}_i^N)$ using data $((\wti{\un{g}}_i)^{-1}(\cA),\what{h}_i^N)$. Then Equation (\ref{eq: cob of surface excision collection}) follows from Lemma \ref{lem: surfaces are cobordant inside canonical map}. Note the hypothesis of the lemma is satisfied due to Condition (AC3) and Equation (\ref{eq: g(S^N)=S^P.}).
\epf

\section{Mixed hypercube}\label{sec: mixed hypercube}
\subsection{Summary}
\label{subsec: cube data}
In this section, we use the closure from Theorem \ref{thm: special closure multiple curves} and \ref{thm: special closures multiple surfaces} to construct a mixed cube complex (cf.\ \cite[\S 3]{TY2026infinity}) with sutured instanton homology as vertices.

We collect the assumptions about the balanced suture manifold $(M,\ga)$ as follows.

\bdata[Suture data]\label{data: suture}
We fix $n,m\in\N$ and use $i,j\in\un{n},h\in\un{m}$ for unspecified indices, where $n$ is the dimension of the cube from bypasses and $m$ is the number of gradings from surfaces. We use $h,m$ instead of $l,k$ as in Theorem \ref{thm: special closures multiple surfaces} because $l,k$ are reserved to denote the morphisms in the mixed cube, and we no longer need $h$ for the gluing map. Note that $S_k$ in this section will be a subset of $\un{n}$, and $S_h$ will be a weakly admissible surface.

Suppose $(M,\ga)$ is a connected balanced sutured manifold. Inside $M$, there are the following submanifolds.
\benum
    \item\label{s1} Let $T=\bigcup_{i=1}^nT_i$ be an oriented vertical tangle, i.e.\, each component $T_i$ has endpoints on $R_\pm(\ga)$. We define $(M_T,\ga_T)$ as in (\ref{eq: M T}).
    
    \item\label{s2} For $i\in\un{n}$, let $\zeta_{i,\pm}\subset R_{\pm}(\ga)$ be arcs connecting the endpoints of $T_i$ on $R_{\pm}(\ga)$ and points on $\ga$. Suppose all $\zeta_{i,\pm}$ are disjoint. With those arcs, following the way at the beginning of \S \ref{subsec: general case} (replacing $k$ by $n$), we can construct the suture $\ga_{\vec{n}}$ on $\partial M_T$ for \begin{equation}\label{eq: vec n}
        \vec{n}=(n_1,\ldots,n_n)\in(\Z\cup \{+,-\})^n
    \end{equation} such that $\ga_{\vec{+}}=\ga_T$, each $(M,\ga_{\vec{n}})$ is balanced, and $m_i$ intersects $\ga_{\vec{n}}$ twice if $n_i\in\Z$.
    \item\label{s3} Let $\{S_h\}_{h\in\un{m}}$ be a collection of weakly admissible surfaces (cf.\ Definition \ref{defn: admissible surface}) in $(M_T,\ga_T)$. We write $\{e_h\}_{h\in\un{m}}$ for the standard basis of $\Z^m$ and define the elements $\{f_i\}_{i\in\un{n}}$ by \begin{equation}\label{eq: elements}
        f_i=-2\cdot \sum_{h=1}^m(\pa S_h\cdot  m_i)\cdot e_h\in \Z^m,
    \end{equation}where $\pa S_h\cdot  m_i$ denotes the algebraic intersection number. Note that for any subset $P\subset \un{n}$, if $\{f_i\}_{i\in P}$ are linearly independent, then the homology classes $\{[m_i]\}_{i\in P}$ are also linearly independent. Moreover, if $\{[S_h,\partial S_h]\}_{h\in\un{m}}$ generates $H_2(M_T,\partial M_T;\Z)$, then the converse argument also holds.
\eenu
\edata
The main result of this section is the following theorem. We will use the notations from \cite[\S 3]{TY2026infinity}. In particular, we have $\bbox^n=(0\to 1)^n$ and $\tbox^n=(0\rightrightarrows 1)^n$, regarded as \(\infty\)-categories. Moreover, we have $\D_2^c=\D_2^c(\C)$ is the derived category of $2$-periodic finite dimensional complexes over $\C$ in \(\infty\)-category, where the superscript corresponds to object with finite dimensional homology. A \emph{cube complex} is a functor $\sX:\bbox\to \D_2^c$ and a \emph{mixed cube complex} is a functor $\wti{\sX}:\tbox^n\to \D_2^c$. 

For every finite set $S$, let $P (S)$ denote the collection of all subsets of $S$, regarded as a $1$-category from the poset with respect to inclusions. From \cite[\texttt{00LK}]{kerodon}, we have $\bbox^S= \rN(P(S))$. Thus, we can represent an object in $\bbox^n$ or $\tbox^n$ by a subset $S\subset \un{n}$. For such an $S$, we write $\ep(S)\in\{0,1\}^n$ for the corresponding element recording whether the element $i$ is in $S$ or not, i.e.\ \[\ep(S)=(\ep(S)_i)_{i\in\un{n}}\with \ep(S)_i=\begin{cases}
    0 & i\notin S;\\
    1 & i\in S.
\end{cases}\]
\bthm\label{thm: mixed cube}
Suppose we have Data \ref{data: suture} and fix $\vec{n}\in\Z^{n}$. Then there exists a mixed $n$-cube complex $\wti{\sX}_{\sut}$ with the following properties.
\benum
\item\label{m1} For any subset $S\subset \un{n}$, we have $\wti{\sX}_{\sut}(S)=\iSHI(M_T,\ga_{\vec{n}+\ep(S)})$. Moreover, there is a $(2\Z)^m$-multi-grading on $\iSHI(M_T,\ga_{\vec{n}+\ep(S)})$ associated to surfaces $\{S_h\}_{h\in\un{m}}$ in Data \ref{data: suture} (\ref{s3}), which coincides with the surface grading from Lemma \ref{lem: grading properties SHI} up to a global multi-grading shift. We write the decomposition as \begin{equation}\label{eq: eigen decomp}
\iSHI(M_T,\ga_{\vec{n}+\ep(S)})=\bigoplus_{\vec{\la}\in(2\Z)^{m}}\iSHI(M_T,\ga_{\vec{n}+\ep(S)},\vec{\la}).
\end{equation}and call the multi-grading by the \emph{surface multi-grading}.
    
\item\label{m2} For any sequence of proper subsets\[S_0\subsetneqq\cdots\subsetneqq S_k\subset \un{n}\with |S_k\bs S_0|=l,\]and any $s\in \{+,-\}^{S_k\bs S_0}$, the corresponding $k$-morphism \begin{equation}\label{eq: k morphism}
    \wti{\sX}_{\sut}(S_0\subsetneqq\cdots\subsetneqq S_k)^s
\end{equation}is homogeneous about the surface multi-grading, with multi-grading shift\begin{equation}\label{eq: grading shift e}
\sum_{\substack{i\in S_k\bs S_0\\s_i=-}} f_i.
\end{equation}In particular, the multi-grading shift is the sum of those of the $1$-morphisms \begin{equation}\label{eq: 1-morphisms}
    \wti{\sX}_{\sut}(S_{g-1}\subset S_g)^{s_g}~\mathrm{for}~g\in \un{k}.
\end{equation}Moreover, the $k$-morphism in (\ref{eq: k morphism}) is homogeneous about the relative $\Z/2$-gradings, and satisfies the similar properties as for (\ref{eq: 1-morphisms}) 

\item\label{m3} For any $S\subset S^\p\subset \un{n}$ with $S^\p\bs S=\{i\}$, the two $1$-morphisms $\psi^S_{\pm,S^\p}=\wti{\sX}_\sut(S\subset S^\p)^\pm$ are both restrictions of cobordism maps. The morphism $\psi^S_{+,S^\p}$ is induced by the bypass cobordism $\bW_i^P$ from (\ref{eq: bypass cobordism}) associated to $\eta=m_i$, with the source depending on $S$. The morphism $\psi^S_{-,S^\p}$ is induced by the composition of the bypass cobordism $\bW^N_i$ from (\ref{eq: bypass cobordism}) and the excision cobordism $\bX_i^N$ from (\ref{eq: excision cob NH}), both associated to $\eta=m_i$, with the source depending on $S$.

\item\label{m4} For $\vec{+}=+\cdots +\in \{+,-\}^N$, let \[\sX^{\vec{+}}_{\sut}=\bigoplus_{\vec{\la}\in\Z^{m}}\sX^{\vec{+}}_{\sut,\vec{\la}}:\bbox^n\to \D_2^c\]be cube complex obtained from the restriction of $\wti{\sX}_{\sut}$, where the decomposition follows from (\ref{m2}). Then there is a choice of absolute $\Z/2$-gradings on vertices of $\sX^{\vec{+}}_{\sut}$ (hence also $\sX_{\sut}$) such that all $k$-morphisms in $\sX^{\vec{+}}_{\sut}$ are degree $1$. Moreover, there are two isomorphisms in $\D_2^c$ (i.e.\ quasi-isomorphisms for the chain complexes)\begin{equation}\label{eq: quasi iso 2}
        \cF:\Tcofib \sX^{\vec{+}}_{\sut}\to \iSHI(M_T,\ga_T)\aand\cG:\iSHI(M_T,\ga_T)\to \Tcofib \sX^{\vec{+}}_{\sut},
    \end{equation}which respects the $\Z/2$- and surface multi-gradings, where $\Tcofib$ is the total cofiber operatation from \cite[Construction 3.5]{TY2026infinity}.
\eenu
\ethm
The construction of the mixed cube in Theorem \ref{thm: mixed cube} is divided into three steps in the following subsections. 

In the first two steps, we achieve all results except the surface multi-grading by applying Theorem \ref{thm: special closure multiple curves} to the balanced sutured manifold $(M_T,\ga_{\vec{n}})$ and the curves $\{\eta_i=m_i\}_{i\in\un{n}}$. As a result, we obtain a special closure $\sD$ of $(M_T,\ga_{\vec{n}})$.

We adopt Notation \ref{not: bypass excision bold}. In particular, we write $\bY=(Y,\omega)$ for closed $3$-manifold with bundle set. Also, we will use bypass cobordisms $\{\bW^\ci_i\}_{i\in\un{n}}$ and excision cobordisms $\{\bX_i^N\}_{i\in\un{n}}$.

The first step focuses on the construction about special closures and the second step focuses on the construction about sutured instanton homology.

In the last step, we achieve the results about the surface multi-grading by further applying Theorem \ref{thm: special closures multiple surfaces}, which is a refinement of the previous two steps. Indeed, the surface multi-grading is induced from the \emph{graded mixed cube complex} in \cite[Definition 3.27]{TY2026infinity}. The essential part of this step is to construct the \emph{mixing data} in \cite[Construction 3.29]{TY2026infinity}.

\subsection{Step I: box complexes.}\label{subsec: box complex}

First, we consider the cube complex in Theorem \ref{thm: mixed cube} (\ref{m4}). We start with the special closure $\sD=(Y,R,\omega)$ of $(M_T,\ga_{\vec{n}})$ from Theorem \ref{thm: special closure multiple curves}. We will use the results in \cite[\S 3.2]{TY2026infinity}.

Note that there are bypass curves $\{C_i^P\}_{i\in\un{n}}$ in $Y$ that are disjoint from the bundle set $\omega$ and the distinguish surface $R$. From \cite[Proposition 5.4]{TY2026infinity}, we obtain a surgery cube complex \begin{equation}\label{eq: surgery 1}
    \sX^{\vec{+}}=\sX(\bY,\{C_i^P\}_{i\in\un{n}}):\Box^n\to \D_2^c.
\end{equation}Moreover, from \cite[Remark 5.5]{TY2026infinity}, we obtain two isomorphisms in $\D_2^c$\begin{equation}\label{eq: quasi-iso +}
    \cF:\Tcofib\sX^{\vec{+}}\to CI(\bY_{\vec{2}})\aand \cG:CI(\bY_{\vec{2}})\to \Tcofib\sX^{\vec{+}},
\end{equation}where $\bY_{\vec{2}}$ together with the surface induced by $R$ forms a closure of $(M_T,\ga_T)$ by Remark \ref{rem: bundle data}. By Theorem \ref{thm: special closure multiple curves} (\ref{clo2}) and \cite[Remark 5.5]{TY2026infinity}, The extra bundle set in the surgery cube (we pick the second line in \cite[Figure 1]{Scaduto2015instanton}) do not alter the isomorphism class of $CI(\bY_{\vec{2}})$ and can therefore be omitted.

The goal of this step is to extend $\sX^{\vec{+}}$ to a collection of $n$-cube complexes $\{\sX^{s}\}_{s\in\Sn}$ for $\Sn=\{P,N\}^n=\{+,-\}^n$. One may hope that they satisfy \cite[Formula (3.20)]{TY2026infinity} and then we obtain a mixed cube complex from \cite[Construction 3.18]{TY2026infinity}. However, this can only be done after we pass to sutured instanton homology in the next step.

For $s\in\Sn$ other than $\vec{+}$, a naive guess of $\sX^{s}$ is the one obtained by applying \cite[Proposition 5.4]{TY2026infinity} to the collection of bypass curves \[\{C_i^{s_i}\}_{i\in\un{n}}\subset Y.\]However, the resulting closures $\un{\sD}^{P}_i$ and $\un{\sD}^{N}_i$ after surgeries on $C_i^P$ and $C_i^N$ are different, we also need to use the excision cobordisms $\bX_i^N$ to relate the two closures. This induces a box complex as in \cite[Definition 3.12]{TY2026infinity} and we will apply compression procedure in \cite[Construction 3.13]{TY2026infinity} to obtain an $n$-cube complex. We provide more details as follows.

From now on, we fix $s\in\Sn$ and may omit it from the notations. Let \[\vec{d}=\vec{d}(s)=(d_1,\ldots,d_n)\] be defined by \[d_i=\begin{cases}
    1 & s_i=+;\\
    2 & s_i=-.
\end{cases}\]and let \[\un{\vec{d}(s)}=\prod_{i=1}^n\un{d_i}\with \un{d_i}=\{1,\ldots,d_i\}.\]We will construct the collection of $n$-cube complexes $\{\sX^{s,\de}\}_{\de\in\un{\vec{d}(s)}}$ satisfying identification for the box complex in \cite[Formula (3.14)]{TY2026infinity}, and then apply \cite[Construction 3.15]{TY2026infinity} to obtain a $\vec{d}$-box complex $\fX^s$. Then the compression procedure in \cite[Construction 3.13]{TY2026infinity} produces the desired $n$-cube complex $\sX^s=\Comp \fX^s$.

For $\de=\vec{1}$, we set \begin{equation}\label{eq: surgery cube complex vec 1}
    \sX^{s,\vec{1}}=\sX(\bY,\{C_i^{s_i}\}_{i\in\un{n}})
\end{equation}to be the surgery cube complex from \cite[Proposition 5.4]{TY2026infinity}. 

For other $\de\in\un{{\vec{d}(s)}}$, we write \begin{equation}\label{eq: S de}
    S(\de)=\{i\mid \de_i=2\}.
\end{equation}Let $\bY_{\de}$ be obtained from $\bY$ by $0$-surgeries along $\{C_i^{s_i}\}_{i\in S(\de)}$. For $i\in \un{n}\bs S(\de)$, let $\bW_{i,\de}^{s_i}$ be the bypass cobordism with the source $\bY_{\de}$ and associated to the induced bypass curve in $\bY_{\de}$ from $C_i^{s_i}$. 

From \cite[Proposition 5.7]{TY2026infinity}, we set
\begin{equation}\label{eq: X s de no cap off}
\sX^{s,\de}=\sX(\bY_{\de}\sqcup\bigsqcup_{i\in S(\de)}\bY_{\varphi_i},\{\bX_i^N\}_{i\in S(\de)}\cup \{\bW_{i,\de}^{s_i}\}_{i\in\un{n}\bs S(\de)}),
\end{equation}where we abuse the notations of $\bX_i^N$ and $\bW_{i,\de}^{s_i}$ to denote the disjoint union of them with some product cobordisms of mapping tori. Note that the cobordisms are supported in disjoint regions from Remark \ref{rem: support region} and the construction in Corollary \ref{cor: regluing}.

From the above construction and \cite[Theorem 5.4 (2)(3)]{TY2026infinity}, the identification for the box complex in \cite[Formula (3.14)]{TY2026infinity} is obvious. Hence we obtain the collection of $n$-cube complexes \begin{equation}\label{eq: sX s}
    \{\sX^s\}_{s\in\Sn}=\{\Comp\fX^s\}_{s\in\Sn}=\{\Comp\{\sX^{s,\de}\}_{\de\in\un{\vec{d}(s)}}\}_{s\in\Sn}
\end{equation}that generalizes $\sX^{\vec{+}}$. Note that they do not satisfy the indentification for the mixed cube in \cite[Formula (3.20)]{TY2026infinity} due to the existence of the extra mapping tori components from the excision cobordisms.

\subsection{Step II: sutured instanton homology}\label{subsec: sutured instanton homology}

In this step, we use the results in \cite[\S 5.2]{TY2026infinity} to obtain a mixed $n$-cube $\wti{\un{\sX}}_\sut$ that satisfies all results in Theorem \ref{thm: mixed cube} except the surface multi-grading. We use the underline to distinguish it from the final mixed $n$-cube for Theorem \ref{thm: mixed cube}.

For $\vec{+}\in\Sn$, the construction is indeed contained in the proof of \cite[Theorem 1.1]{TY2026infinity} in \cite[\S 6.2]{TY2026infinity}, but we still provide more details as follows.

Note that the bypass curves $\{C_i^P\}_{i\in\un{n}}$ are all disjoint from the distinguish surface $R$ in the closure $\sD$. We also suppose $\pt$ is a point in $Y$ that is disjoint from all bypass curves and the surface $R$. We will abuse the notations of $\pt$ and $R$ to denote the induced submanifolds in the closures after bypass attachments. 

Then we apply \cite[Proposition 5.14]{TY2026infinity} to \begin{equation}\label{eq: choice of Z}
  r=2,~\wti{Z}_{1,i}=I\times \pt,\aand \wti{Z}_{2,i}=I\times R~\mathrm{for}~ i\in\un{n}.
\end{equation}Note that $I\times \pt$ and $I\times R$ for different $i$ are indeed in different cobordisms due to the abuse of the notations. In particular, the target of $I\times R$ for subscript $i$ is $\un{R}^P_i$ in the closure $\un{\sD}^P_i$. The setting in (\ref{eq: choice of Z}) provides a lift of $\sX^{\vec{+}}$\begin{equation}\label{eq: lift}
    \ov{\sX}^{\vec{+}}\in\End^{2}(\Fun(\Box^n,\D_2^c)).
\end{equation}Following the eigendecomposition in \cite[\S 2.2]{TY2026infinity} and the homological perturbation in \cite[Lemma 3.10]{TY2026infinity}, we write \begin{equation}\label{eq: sut eigen}
\un{\sX}^{\vec{+}}_{\sut}=\Per\ov{\sX}^{\vec{+}}_{(2,2g-2)}:\Box^n\to \D_2^c
\end{equation}for homological perturbation of the $(2,2g-2)$-generalized eigenspace (as an $n$-cube complex) associated with the first and the second indices, where $g=g(R)$. From the definition in (\ref{eq: SHI of closure}), Notation \ref{not: SHI}, and our choice of closure $\sD$ from Theorem \ref{thm: special closure multiple curves}, we have \begin{equation}\label{eq: X S + SHI}
    \un{\sX}^{\vec{+}}_{\sut}(S)=\iSHI(M_T,\ga_{\vec{n}+\ep(S)})
\end{equation}for any subset $S\subset\un{n}$. Moreover, from \cite[Proposition 5.14 (3)]{TY2026infinity}, we know $\un{\sX}^{\vec{+}}_{\sut}(S)$ satisfies Theorem \ref{thm: mixed cube} (\ref{m4}) except the surface multi-grading.

For other fixed $s\in\Sn$ and $\de\in \un{\vec{d}(s)}$ with $S(\de)$ in (\ref{eq: S de}), we need to use the cobordism of submanifolds in the excision cobordisms from (\ref{eq: cobordism of pt and R}). We add subscripts $i$ to denote the correspondence with $m_i$.

Then we replace the setting in (\ref{eq: choice of Z}) with \begin{equation}\label{eq: choice of Z for R and pt}
    r=2+2|S(\de)|,~(\wti{Z}_{p,i})_{p\in\un{r}}=\begin{cases}
(\bfP_i,\bfR_i,\bfP_{\varphi_i},\bfR_{\varphi_i},(I\times \pt_j,I\times R_{\varphi_j})_{j\in S(\de)\bs\{i\}}) & \rmif i\in S(\delta);\\
       (I\times \pt,I\times R,(I\times \pt_j,I\times R_{\varphi_j})_{j\in S(\de)}) & \rmif i\in \un{n}\bs S(\delta),
    \end{cases}
\end{equation}where we need to reorder the submanifolds in the case of $i\in S(\de)$ such that $\bfP_{\varphi_i},\bfR_{\varphi_i}$ are inserted in the place $j=i$. Note that we omit some product cobordisms of surfaces in the product cobordisms of mapping tori. Then we obtain a lift of $\sX^{s,\de}$ in (\ref{eq: X s de no cap off})\begin{equation}\label{eq: lift 2}
\ov{\sX}^{s,\de}\in\End^{2+2|S(\de)|}(\Fun(\Box^n,\D_2^c)).
\end{equation}

Similar to (\ref{eq: sut eigen}) but with little modification, we define\begin{equation}\label{eq: box eigen without cap off}
\un{\sX}^{s,\de}_{\sut}=\Per\ov{\sX}^{s,\de}_{(2,2g-2,\ldots,2,2g-2)},
\end{equation}where $2$ and $2g-2$ appear alternatively, indicating that we take the $2$-generalized eigenspace for all points and the $(2g-2)$-generalized eigenspaces for all surfaces. 

Note that two parallel copies of $\pt$ and $\un{R}^P_i$ in the targets of $\bfP_i,\bfR_i,\bfP_{\varphi_i},\bfR_{\varphi_i}$ are homologous in $\un{\bY}^P_i$, respectively. From \cite[Construction 4.21]{TY2026infinity}, the corresponding $\mu$ maps are identical on the instanton homology, and the $(2,2g-2,2,2g-2)$-generalized eigenspace of two copies of $\pt$ and $\un{R}^P_i$ coincides with the $(2,2g-2)$-generalized eigenspace for one copy of $\pt$ and $\un{R}^P_i$. 

The above observation generalizes to the cube complex in (\ref{eq: box eigen without cap off}). Note that if two endomorphisms of cube complexes are identical on the vertices, then their difference is nilpotent. Then we apply \cite[Remark 1.12]{TY2026infinity} to identify the subcubes of (\ref{eq: box eigen without cap off}) involving parallel copies of $\pt$ and $\un{R}^P_i$ with the subcube corresponding to generalized eigenspace about one copy of $\pt$ and $\un{R}^P_i$.

Again from \cite[Theorem 5.4 (2)(3)]{TY2026infinity}, it is straightforward to verify that the collection \[\{\un{\sX}^{s,\de}_{\sut}\}_{\de\in \un{\vec{d}(s)}}\] satisfies the box identification in \cite[Formula (3.14)]{TY2026infinity}, and then form a box complex $\un{\fX}^{s}_{\sut}$. We write \begin{equation}\label{eq: X s sut}
\un{\sX}^s_{\sut}=\Comp\un{\fX}^{s}_{\sut}:\bbox^n\to \D_2^c
\end{equation}for the compression of the box complex. Similar to (\ref{eq: X S + SHI}), for any subset $S\subset\un{n}$, we have\begin{equation}\label{eq: X S general SHI}
    \un{\sX}^s_{\sut}(S)=\iSHI(M_T,\ga_{\vec{n}+\ep(S)})\ot \bigotimes_{\substack{i\in\un{n}\bs S\\s_i=-}}I(\bY_{\varphi_i})_{(2,2g-2)},
\end{equation}
By fixing units in $I(\bY_{\varphi_i})_{(2,2g-2)}\cong \C$ for all $i$, we can identify (\ref{eq: X S general SHI}) with (\ref{eq: X S + SHI}). After this identification, the collection \[\{\un{\sX}^s_{\sut}\}_{s\in\Sn}\] satisfies the mixed cube identification in \cite[Formula (3.20)]{TY2026infinity} Thus, the collection produces a mixed cube \[\wti{\un{\sX}}_{\sut},\]which satisfies the results of Theorem \ref{thm: mixed cube}, albeit without the surface multi-grading. We will modify the definition of $\wti{\un{\sX}}_{\sut}$ in the next step to include the multi-grading information and use the notations without underlines.

\brem\label{rem: isomorphic cube}
Note that the restrictions of the excision cobordism maps are isomorphisms between $\iSHI(\sD)$. From \cite[Proposition 3.16]{TY2026infinity}, we know that there is an isomorphism between $\un{\sX}^s_{\sut}$ and $\un{\sX}^{s,\vec{1}}_{\sut}$ as cube complexes, where the latter one is the generalized eigenspace of the surgery cube. Moreover, the isomorphism only depends on the fixed units in $I(\bY_{\varphi_i})_{(2,2g-2)}\cong \C$ all $i$. This fact extends to other cube complex obtained from compression of a box complex with excision cobordisms. See \S \ref{subsec: relation between two cubes}.
\erem
\subsection{Step III: surface multi-grading}\label{subsec: gradings}
In this step, we use the construction in Theorem \ref{thm: special closures multiple surfaces} and apply \cite[Proposition 5.14]{TY2026infinity} again to decompose further the mixed cube complex $\wti{\un{\sX}}_{\sut}$ constructed in Step II. The construction is relied on \cite[\S 3.4]{TY2026infinity}.

Similar to (\ref{eq: choice of Z}), for $\vec{+}\in\Sn$, we apply \cite[Proposition 5.14]{TY2026infinity} to \begin{equation}\label{eq: choice of Z grading}
  r=2+m,~\wti{Z}_{1,i}=I\times \pt,~\wti{Z}_{2,i}=I\times R~,\aand \wti{Z}_{2+h,i}=\ov{\bfS}^{\vec{+}}_{h,i}~\mathrm{for}~ i\in\un{n}, h\in\un{m}.
\end{equation}for $\ov{\bfS}^{\vec{+}}_{h,i}$ from Theorem \ref{thm: special closures multiple surfaces}. The result is a further lift of the functor in (\ref{eq: lift})\begin{equation}\label{eq: further lift}
    \ovv{\sX}^{\vec{+}}\in\End^{2+m}(\Fun(\Box^n,\D_2^c)).
\end{equation}

Similar to (\ref{eq: sut eigen}), we define \begin{equation*}
\sX^{\vec{+}}_{\sut}=\Per\ovv{\sX}^{\vec{+}}_{(2,2g-2)}:\Box^n\to \D_2^c
\end{equation*}and have a decomposition from \cite[\S 2.2]{TY2026infinity} \begin{equation}\label{eq: decomp X sut}
\sX^{\vec{+}}_{\sut}=\bigoplus_{\vec{\la}\in\C^m}\sX^{\vec{+}}_{\sut,\vec{\la}}~\mathrm{for}~\sX^{\vec{+}}_{\sut,\vec{\la}}=\Per\ovv{\sX}^{\vec{+}}_{(2,2g-2,\vec{\la})}.
\end{equation}

From \cite[Proposition 7.5]{kronheimer2010knots}, we know that the direct summand is nontrivial only for finitely many $\vec{\la}\in(2\Z)^m$. Thus, we use this decomposition for the surface multi-grading in Theorem \ref{thm: mixed cube} (\ref{m1}). From the discussion in \S \ref{subsec: Construction of closures}, this decomposition coincides with the surface multi-grading from Lemma \ref{lem: grading properties SHI} up to a global shift induced from the stabilizations in Condition (MC1). See Definition \ref{defn: merge collection}. 



For other fixed $s\in\Sn$ and $\de\in \un{\vec{d}(s)}$ with $S(\de)$ in (\ref{eq: S de}), we apply \cite[Proposition 5.14]{TY2026infinity} to 
\begin{equation}\label{eq: choice of Z grading general}
r=2+2|S(\de)|+m,~\wti{Z}_{2+2|S(\de)|+h,i}=\begin{cases}
     \bfS_{h,i}^s & \rmif i\in S(\delta);\\
     \ov{\bfS}_{h,i,\delta}^{s} & \rmif i\in \un{n}\bs S(\delta),
  \end{cases}
\end{equation}and the first $2+2|S(\de)|$ submanifolds $\wti{Z}_{p,i}$ are from (\ref{eq: choice of Z for R and pt}), where $\bfS_{h,i}^s$ is again from Theorem \ref{thm: special closures multiple surfaces} and $\ov{\bfS}_{h,i,\delta}^{s}$ is induced from $\ov{\bfS}_{h,i}^{s}$ in Theorem \ref{thm: special closures multiple surfaces} for the bypass cobordism $\bW_{i,\de}^{s_i}$. Note that we omit some product cobordisms of surfaces in the product cobordisms of mapping tori. The result is a further lift of the functor in (\ref{eq: lift 2})
\begin{equation}\label{eq: further lift 2}
    \ovv{\sX}^{s,\de}\in \End^{2+2|S(\de)|+m}(\Fun(\Box^n,\D_2^c)).
\end{equation}

Similar to (\ref{eq: box eigen without cap off}) and (\ref{eq: decomp X sut}), we define
\begin{equation*}
\sX^{s,\de}_{\sut}=\Per\ovv{\sX}^{s,\de}_{(2,2g-2,\ldots,2,2g-2)}
\end{equation*}and have a decomposition
\begin{equation}\label{eq: decomp X sut s de}
\sX^{s,\de}_{\sut}=\bigoplus_{\vec{\la}\in\C^m}\sX^{s,\de}_{\sut,\vec{\la}}~\mathrm{for}~\sX^{s,\de}_{\sut,\vec{\la}}=\Per\ovv{\sX}^{s,\de}_{(2,2g-2,\ldots,2,2g-2,\vec{\la})}.
\end{equation}

The box identification in \cite[Formula (3.14)]{TY2026infinity} can still be verified since all new submanifolds in (\ref{eq: choice of Z grading general}) we used only depend on the fixed $s\in \Sn$. Similar to (\ref{eq: X s sut}), we define \[\sX^s_{\sut}=\Comp \fX_{\sut}^s=\Comp \{\sX_{\sut}^{s,\de}\}_{\de\in\un{\vec{d}(s)}}:\bbox^n\to \D_2^c\]by compression of the box complex, which has a decomposition \[\sX^s_{\sut}=\bigoplus_{\vec{\la}\in\C^m}\sX^s_{\sut,\vec{\la}}\]for $\sX^s_{\sut,\vec{\la}}$ defined similarly.

For $\vec{\la}\in\C^m$ and some $s\in\Sn$ with $s_i=+$, let \[I(\bY_{\varphi_i})^s_{(2,2g-2,\vec{\la})}\]be the $\vec{\la}$-generalized eigenspace of the operators \[\{\mu([T^s_{h,i}])\}_{h\in\un{m}}\]for the vertical tori $T^s_{h,i}\subset Y_{\varphi_i}$ in the source of $\bfS^s_{h,i}$. From \cite[Proposition 7.5]{kronheimer2010knots} and the fact that \[I(\bY_{\varphi_i})_{(2,2g-2)}\cong \C,\] we know for any choice of $s$ that \begin{equation*}\label{eq: I varphi 1d tori}
    \dim I(\bY_{\varphi_i})^s_{(2,2g-2,\vec{\la})}=\begin{cases}
        1 & \rmif \vec{\la}=\vec{0};\\
        0 & \mathrm{otherwise}.
    \end{cases}
\end{equation*}In particular, we have \begin{equation}\label{eq: I varphi indep of s}
    I(\bY_{\varphi_i})^s_{(2,2g-2,\vec{0})}=I(\bY_{\varphi_i})_{(2,2g-2)},
\end{equation}which is independent of $s$.

Similar to (\ref{eq: X S general SHI}), from (\ref{eq: I varphi 1d tori}) and (\ref{eq: I varphi indep of s}), for any subset $S\subset \un{n}$, we define\begin{equation}\label{eq: computation of shift}
    f(s,S)=\sum_{\substack{i\in\un{n}\bs S\\s_i=-}} f_i\in (2\Z)^m
\end{equation}and then have
\begin{equation}\label{eq: grading shift}
    \begin{aligned}
        \sX^s_{\sut,\vec{\la}}(S)=&\bigoplus_{\substack{\vec{\la}_1,\vec{\la}_2\in\C^m\\\vec{\la}_1+\vec{\la}_2=\vec{\la}}}\iSHI(M_T,\ga_{\vec{n}+\ep(S)},\vec{\la}_1-f(s,S))\ot \bigotimes_{\substack{i\in\un{n}\bs S\\s_i=-}}I(\bY_{\varphi_i})^s_{(2,2g-2,\vec{\la}_2)}\\=&\iSHI(M_T,\ga_{\vec{n}+\ep(S)},\vec{\la}-f(s,S))\ot \bigotimes_{\substack{i\in\un{n}\bs S\\s_i=-}}I(\bY_{\varphi_i})^s_{(2,2g-2,\vec{0})}\\=&\iSHI(M_T,\ga_{\vec{n}+\ep(S)},\vec{\la}-f(s,S))\ot \bigotimes_{\substack{i\in\un{n}\bs S\\s_i=-}}I(\bY_{\varphi_i})_{(2,2g-2)}.
    \end{aligned}
\end{equation}

The reason that there is a shift of multi-grading in $\iSHI$ is that the collection of surfaces $\{S^s_h\}_{h\in\un{m}}$ (and the induced surfaces in closures and cobordisms) we used to define the eigendecomposition for $\sX^s_{\sut}$ depends on $s$, but we use $\{S^{\vec{+}}_h\}_{h\in\un{m}}$ to define the multi-grading. Due to the cobordism of surfaces $\bfS^s_{h,i}$ in the excision cobordism $\bX_i^N$, if $s_i=-$, the surfaces $S^s_h$ and $S^{\vec{+}}_h$ differ at the vertex associated with the subset $S$ that does not include $i$, and they become identical at the vertex associated with $S\cup\{i\}$. The computation of the shift (\ref{eq: computation of shift}) follows from Lemma \ref{lem: grading properties SHI} (\ref{g3}), the formula (\ref{eq: difference of stabilizations}) in the merge setup, and the definition of $\{f_i\}_{i\in\un{n}}$ from (\ref{eq: elements}).

From (\ref{eq: grading shift}), again by fixing generators of $I(\bY_{\varphi_i})_{(2,2g-2)}$, we have an identification \begin{equation}\label{eq: identify on vertex}
    \sX^s_{\sut,\vec{\la}}(S)=
\sX^{\vec{+}}_{\sut,\vec{\la}-f(s,S)}(S).
\end{equation}
In particular, we have identifications on vertices of cube complexes 
\begin{equation}\label{eq: identify on vertex total}
    \sX^s_{\sut}(S)=\bigoplus_{\vec{\la}\in\C^m}\sX^s_{\sut,\vec{\la}}(S)=\bigoplus_{\vec{\la}\in\C^m}
\sX^{\vec{+}}_{\sut,\vec{\la}-f(s,S)}(S)=\bigoplus_{\vec{\la}\in\C^m}\sX^{\vec{+}}_{\sut,\vec{\la}}(S)=\sX^{\vec{+}}_{\sut}(S).
\end{equation}

\bpf[Proof of Theorem \ref{thm: mixed cube}]
Based on \cite[Definition 3.27 and Construction 3.28]{TY2026infinity}, we construct $\wti{\sX}_{\sut}$ by specifying the mixing data 
\[\ov{\sX}^{\vec{k}}=(\sX^{\vec{k}},(T_{p,w}^{\vec{k}})_{p\in\un{r},w\in W(\vec{k})})\in \End^{r,W(\vec{k})}(\Fun(F_0(\vec{k}),\D_2^c))\rmfor \vec{k}\in \cK^n_\gr\]that satifies Conditions (MD1) and (MD2) in the reference. For short, we use the notations in \cite{TY2026infinity} without introducing them.

Recall that $\cK^n_\gr=(\cK_\gr)^n$ and $\cK_\gr$ has four objects $0,1,+,-$. Given $\vec{k}\in \cK^n_\gr$, we have\begin{equation}\label{eq: defn of W(k)}
    W(\vec{k})=\{w=(w_1,\ldots,w_n)\in \{+,-\}^n\mid w_i\begin{cases}
    =k_i \rmif k_i\in\{+,-\}\\
    \in\{+,-\} \rmif k_i\in\{0,1\}
\end{cases}\}.
\end{equation}

Let $\sX^{\vec{k}}$ be the subcube of $\un{\sX}_\sut^w$ for any $w\in W(\vec{k})$ corresponding to the subset\[S(\vec{k})=\{i\mid k_i=1\}\subset \un{n}.\]From the discussion in \S \ref{subsec: sutured instanton homology}, it is independent of the choice of $w$. Inside the closures and the cobordism maps corresponding to $\sX^{\vec{k}}$, the surfaces $S^w_{h,i}$ for any $w\in W(\vec{k})$ exists and extends to closed surfaces and cobordisms of surfaces. Let $T_{p,w}^{\vec{k}}$ be the endomorphism induced from $S^w_{h,i}$ for $h=p$ in a futher lift of (\ref{eq: further lift 2}).

Condition (MD1) follows directly from the above construction, and Condition (MD2) follows from the identification on the vertices in (\ref{eq: identify on vertex}), and the following facts from linear algebra.
\benum
\item Two commutative endomorphisms on a vector space with the identical eigendecomposition has nilpotent difference.
\item A block triangular matrix is nilpotent if and only if the diagonal blocks are nilpotent. Hence an endomorphism on a cube complex is nilpotent if and only if the restrictions on the vertices are nilpotent .
\eenu

Now we verify properties of $\wti{\sX}_{\sut}$. We already verifid Terms (\ref{m1})(\ref{m4}) when discussing $\sX_{\sut}^{\vec{+}}$ at the beginning of this subsection. Term (\ref{m3}) follows from the compression procedure in Step I and the unit fixing in Step II, especially based on Corollary \ref{cor: regluing}.

The homogeneous result about surface multi-grading in Term (\ref{m2}) follows from the above construction about the mixing data. The grading shift formula follows from (\ref{eq: computation of shift}) and (\ref{eq: identify on vertex}). More explicitly, the $k$-morphism
\[\wti{\sX}_{\sut}(S_0\subsetneqq\cdots\subsetneqq S_k)^s\]sends \[\sX^{\vec{+}}_{\sut,\vec{\la}-f(s,S_0)}(S_0)=\sX^s_{\sut,\vec{\la}}(S_0)~\mathrm{to}~\sX^s_{\sut,\vec{\la}}(S_k)=\sX^{\vec{+}}_{\sut,\vec{\la}-f(s,S_k)}(S_k).\]Hence the grading shift is \[
    -f(s,S_k)+f(s,S_0)=-\sum_{\substack{i\in\un{n}\bs S_k\\s_i=-}} f_i+\sum_{\substack{i\in\un{n}\bs S_1\\s_i=-}} f_i=\sum_{\substack{i\in S_k\bs S_0\\s_i=-}} f_i.
\]
\epf

\section{Grading and homology}\label{sec: Grading and homology}

\subsection{Summary}\label{subsec: summary homology}

In this section, we use Theorem \ref{thm: mixed cube} to construct chain complexes mentioned in \S \ref{sec: Construction of the differential}, and provide a way to compute their homology.

From now on, suppose we have Data \ref{data: suture} and apply Theorem \ref{thm: mixed cube}. We write $\cR=\cR_n=\C[\{U_i\}_{i\in\un{n}}]$ and assume the $\Z/2$- and surface multi-gradings of the variable $U_i$ are $0$ and $-f_i$ from (\ref{eq: elements}), respectively, which aims to cancel the grading shift in (\ref{eq: grading shift e}).

We fix $a,b\in(\Ct)^n$. Let $\wti{\sX}_{\sut}$ be the mixed $n$-cube from Theorem \ref{thm: mixed cube} and let \[\sX_{\sut}^U=\Mix^U_{a,b}\wti{\sX}_{\sut}\in\Fun(\Box^n,\D_2^c(\cR))\]be the $n$-cube $\cR$-complex from \cite[Construction 3.18]{TY2026infinity} with coefficients $a$ and $b$ for the positive and negative morphisms, respectively. Indeed, by changing the units for the excision cobordisms in (\ref{eq: standard C}), we can adjust the ratio $a_i/b_i$ for the $i$-th entries of $a$ and $b$. Indeed, we will use $a=b=\vec{1}$ and omit them from $\Mix^U_{a,b}$. 

Let \[(C_U,D_U)=\Tcofib \sX_{\sut}^U\in\D_2^c(\cR)\] be the $\cR$-complex obtained from the total cofiber in \cite[Construction 3.5]{TY2026infinity}.

For any subset $P\subset \un{n}$, we write \[\cR_P=\C[\{U_i\}_{i\in\un{n}\bs P}].\] We construct a $\cR_P$-complex $(C_{P,U},D_{P,U})$ by setting set $U_i=1$ in $(C_U,D_U)$ for $i\in P$, i.e.\,
\begin{equation}\label{eq: P U complex}
    (C_{P,U},D_{P,U})=(C_U,D_U)\ot_{\cR}\cR/\{(U_i-1)\}_{i\in P}\in \D_2^c(\cR_P).
\end{equation}Note that $(C_U,D_U)=(C_{\varnothing,U},D_{\varnothing,U})$. We also construct a $\C$-complex $(C_P,D_P)$ by further setting $U_i=0$ for $i\in \un{n}\bs P$, i.e.\,\begin{equation}\label{eq: P complex}
    (C_P,D_P)=(C_{P,U},D_{P,U})\ot_{\cR_P}\cR_P/\{(U_i)\}_{i\in\un{n}\bs P}\in\D_2^c=\D_2^c(\C).
\end{equation}

From the grading shift formula (\ref{eq: grading shift e}) and the multi-gradings of $\{U_i\}_{i\in\un{n}}$ as above, we know that there are $\bH_P$-gradings on $(C_{P,U},D_{P,U})$ and $(C_P,D_P)$ for \begin{equation}\label{eq: H P grading}
     \bH_{P}=\Z^m/\{(f_i)\}_{i\in P}.
 \end{equation}such that the differentials preserve the gradings. 
 

Moreover, we write \begin{equation}\label{eq: C,D+}
    (C,D^+)=(C_{\varnothing},D_{\varnothing})=\Tcofib\sX^{\vec{+}}_{\sut}
\end{equation}and the induced isomorphisms on the homologies from (\ref{eq: quasi iso 2})\[\cF_*:H_*(C,D^+)\to \iSHI(M_T,\ga_T)\aand \cG_*:\iSHI(M_T,\ga_T)\to H_*(C,D^+).\]We will also use the same notations to denote the induced maps over $\cR_P$. We also write \[D^-_{P,U}=D_{P,U}-D^+\aand D^-_P=D^-_P-D^+.\]

\bcons[Differential]\label{cons: diff d I}
In the above setting, suppose $h$ is a perturbation homotopy in Lemma \ref{lem: homological perturbation lemma} for \begin{equation}\label{eq: case 1 cancel}
    (C,d^+)=(C,D^+)
\end{equation}that also preserves the surface multi-grading. Such an $h$ always exists because we works over $\C$.

If $\{f_i\}_{i\in P}$ are linearly independent, from Theorem \ref{thm: mixed cube} (\ref{m2}) and the definition of $D^{-}_{P}$, we know that $D^{-}_{P}\circ h$ is locally nilpotent since only finitely many surface multi-grading summands are nontrivial. Thus, Lemma \ref{lem: homological perturbation lemma} yields a differential $D^{-}_{P,\bu}$ for the induced differential on $H_*(C,D^+)$. Furthermore, we can define a differential $\pa_P$ on $\iSHI(M_T,\ga_T)$  by\begin{equation}\label{eq: d I diff}
    \pa_P=\cF_*\ci D^{-}_{P,\bu}\ci\cG_*.
\end{equation}

Note that a perturbation homotopy $h$ for (\ref{eq: case 1 cancel}) also induces an $\cR_P$-equivariant perturbation homotopy for 
\begin{equation}\label{eq: case 2 cancel}
  (C,d^+)=(C,D^+)\ot_{\cR}\cR_P.
\end{equation}by tensoring with identity in $\cR_P$, for which we still use the same notation.

Similarly, if we can show that $D^{-}_{P,U}\circ h$ is locally nilpotent, then Lemma \ref{lem: homological perturbation lemma} yields a differential $D^{-}_{P,U,\bu}$ for the induced differential on $H_*(C,D^+)\ot_{\cR}\cR_P$. In such a case, we define a differential $\pa_{P,U}$ on $\iSHI(M_T,\ga_T)\ot\cR_P$ by\begin{equation}\label{eq: d I diff U}
    \pa_{P,U}=\cF_*\ci D^{-}_{P,U,\bu}\ci\cG_*.
\end{equation}
\econs
\brem\label{rem: prove nilpotency}
Note that with the existence of formal variables, there are infinitely many surface multi-grading summands. A priori, we do not know if $D^{-}_{P,U}\circ h$ is locally nilpotent, even when $\{f_i\}_{i\in P}$ are linearly independent. We do need to use the Alexander grading in \S \ref{subsec: Formal variables for the grid diagram} to prove the locally nilpotency.
\erem

\brem\label{rem: reduce to U_i=0}
If both $D^{-}_{P}\circ h$ and $D^{-}_{P,U}\circ h$ are locally nilpotent, then $D^{-}_{P,\bu}$ can be obtained from $D^{-}_{P,U,\bu}$ by setting all $\{U_i\}_{i\in \un{n}\bs P}$ to be zeros. In such a case, \cite[Proposition 5.14 (3)]{TY2026infinity} for the positive bypass exact triangle implies that $\pa_P$ is also obtained from $\pa_{P,U}$ by setting $U_i=0$ for all $i\in \un{n}\bs P$.
\erem
\brem\label{rem: preserves grading}
Since both $h$ and $D^{-}_{P,U}$ are $\cR_P$-equivariant, the explicit formulae in Lemma \ref{lem: homological perturbation lemma} indicates that the differential $\pa_{P,U}$ is also $\cR_P$-equivariant.

From Theorem \ref{thm: mixed cube} (\ref{m4}), we know $\cF_*$ and $\cG_*$ preserves the $\Z/2$- and surface multi-gradings. Hence we also use the $\bH_P$-grading to denote the induced gradings on $\iSHI(M_T,\ga_T)\ot\cR_P$ and $\iSHI(M_T,\ga_T)$ such that the differential $\pa_{P,U}$ and $\pa_P$, if exists, preserve the $\bH_P$-grading, respectively.
\erem
\begin{notation}
    For two elements $\bfx$ and $\bfy$ in $\iSHI(M_T,\ga_T)$ and an element $U^{\vec{o}}\in \cR_P$ for $\vec{o}\in\N^{\un{n}\bs P}$, we write \begin{equation}\label{eq: coefficient}
   \langle \pa_{P,U} \bfx,U^{\vec{o}}\cdot \bfy\rangle\in\C
\end{equation}for the coefficient of the differential by regarding $\bfx$ and $U^{\vec{o}}\cdot \bfy$ as generators over $\C$.
\end{notation}

The main results of this section are the following, which will be proved in \S \ref{subsec: Z/2 grading} and \ref{subsec: relation between two cubes}, respectively.

\bprop\label{prop: mod 2 grading shift}
If the differentials $\pa_{P,U}$ and $\pa_P$ in Construction \ref{cons: diff d I} are well-defined, i.e.\ the corresponding locally nilpotent conditions are held, then they shift the $\Z/2$-grading by $1$.
\eprop

\bthm\label{thm: compute homology}
Given Data \ref{data: suture}, suppose $P\subset \un{n}$ such that $\{f_i\}_{i\in P}$ from (\ref{eq: elements}) are linearly independent and the entries of $\{n_i\}_{i\in P}\in\Z^P$ in Theorem \ref{thm: mixed cube} are all large enough. Similar to (\ref{eq: M T}), let \begin{equation}\label{eq: M P}
    T_P=\bigcup_{i\in\un{n}\bs P}T_i\aand (M_P,\ga_P)=(M_{T_P},\ga_{T_P}).
\end{equation}Then for $(C_P,D_P)$ from (\ref{eq: P complex}), we have \begin{equation}\label{eq: dim equality}
    \dim H_*(C_P,D_P)=\dim \iSHI(M_P,\ga_P).
\end{equation}
Moreover, if a subset of surfaces $\{S_h\}_{h\in Q}$ in Data \ref{data: suture} (\ref{s3}) for some $Q\subset \un{m}$ are disjoint from $\{m_i\}_{i\in P}$ and hence induce surfaces $\{S_{h,P}\}_{h\in Q}$ in $(M_P,\ga_P)$, then the dimension equality holds for each $\Z^Q$-grading summand that associated to $\{S_h\}_{h\in Q}$ on the left and $\{S_{h,P}\}_{h\in Q}$ on the right, respectively.
\ethm
\bthm\label{thm: compute homology 2}
Given Data \ref{data: suture}, suppose $P\subset \un{n}$ such that $|P|\ge 3$ and $\{f_i\}_{i\in P}$ from (\ref{eq: elements}) satisfy exactly one linear relation (i.e.\ the subspace spanned by all elements has dimension $|P|-1$). Suppose an entry $n_p$ in $\{n_i\}_{i\in P}\in \Z^P$ for some fixed $p\in P$ in Theorem \ref{thm: mixed cube} is large enough and the rest entries are large enough with respect to $n_p$. Then the results in Theorem \ref{thm: compute homology} still hold.
\ethm
\brem
In this section, we use two notations $\iSHI$ and $\SHI$ for sutured instanton homology. The difference and the relation of them can be found in Notation \ref{not: SHI}.
\erem
\brem
The proof of Theorem \ref{thm: compute homology 2} is a modification of that of Theorem \ref{thm: compute homology 2}. Theorem \ref{thm: compute homology 2} is only used to prove (\ref{eq: cross rule}) in Theorem \ref{thm: d1 differential grid}.
\erem

\subsection{Dehn surgery and bypass maps}\label{subsec: Dehn surgery and bypass maps}
In this subsection, we collect results about $(-1)$-surgery and bypass maps from \cite[\S 3.2]{LY2020}, \cite[\S 3]{LY2021enhanced}, and \cite[\S 4]{LY2022integral1}. 



Suppose $(M,\ga)$ is a balanced sutured manifold and $\eta\subset\partial M$ is a connected simple closed curve with the surface fraiming such that $|\eta\cap\ga|=2$. Let $\ga_n$ be obtained from $\ga$ by positive Dehn twists along $-\eta$ for $n$ times. 

There are two natural bypass arcs associated to $\eta$ from Figure \ref{fig: meridian}), which induces bypass triangles (cf.\ \cite[\S 4]{BS2022khovanov})
\begin{equation}\label{eq: bypass triangle}
	\xymatrix{
	\SHI(-M,-\ga_0=-\ga)\ar[rr]^{\psi_{\pm}}&&\SHI(-M,-\ga_1)\ar[dl]\\
	&\SHI(-M,-\ga_{\pm})\ar[ul]&
	}
\end{equation}
where $\ga_{\pm}$ arise from bypass attachments, as shown in Figure \ref{fig: the new Ga_n with 2-handle attached}; however, the $\pm$ signs are reversed according to Remark \ref{rem: switch signs}. Note that the related closures differ, which is why we use $\SHI$ instead of $\iSHI$ as in Notation \ref{not: SHI}.

Let $(M_\f,\ga_\f)$ be obtained from $(M,\ga)$ by attaching a $3$-dimensional $2$-handle along $\eta$, with $\f$ denotes ``filling". From \cite[\S 3.3]{BS2016instanton}, it has been shown that a closure of $(-M_\f,-\ga_\f)$ is diffeomorphic to a closure of the sutured manifold obtained from $(-M,-\ga)$ by $0$-surgery along $\eta$ with respect to the surface framing. Since the Dehn twist along $-\eta$ corresponds to $(-1)$-surgery on $\eta$ inside $-M$, there is also a surgery exact triangle, where map $H_{\eta}$ is the cobordism map associated to the $(-1)$-surgery along $\eta$ (cf.\ \cite[Lemma 3.21]{LY2020}).
\begin{equation}\label{eq: surgery triangle}
	\xymatrix{
	\SHI(-M,-\ga_0)\ar[rr]^{H_{\eta}}&&\SHI(-M,-\ga_1)\ar[dl]^{F_{\eta,1}}\\
	&\SHI(-M_\f,-\ga_\f)\ar[ul]^{G_{\eta,0}}&
	}
\end{equation}
Note that the subscripts are not the surgery coefficients but the number of Dehn twists.

We can also look at the $0$, $1$, $\infty$ surgery triangle associated to $\eta$ and obtain another triangle
\begin{equation}\label{eq: surgery triangle, 2}
	\xymatrix{
	\SHI(-M,-\ga_{-1})\ar[rr]^{H_{\eta,-1}}&&\SHI(-M,-\ga_0)\ar[dl]^{F_{\eta,0}}\\
	&\SHI(-M_\f,-\ga_\f)\ar[ul]^{G_{\eta,-1}}&
	}
\end{equation}
Indeed, we can replace $(0,1)$ with $(n,n+1)$ for any $n\in\Z$ in (\ref{eq: bypass triangle}) and (\ref{eq: surgery triangle}) and obtain exact traingles with the same third sutured manifolds. We write $\psi_{\pm,n}$, $H_{\eta,n}$, $F_{\eta,n+1}$, and $G_{\eta,n}$ for the corresponding maps, respectively.
\brem
In \cite{LY2020,LY2021enhanced,LY2022integral1}, the maps $\psi_{\pm,n}$ were denoted by $\psi_{\pm,n+1}^n$.
\erem
\brem\label{rem: minus sign}
In the above bypass exact triangles and surgery exact triangles, we add minus signs to the manifold $M$ and the suture $\ga$, denoting the orientation reversals. Those signs are used in references due to the notation consistency, while in this paper we state many results without signs. There are two ways to resolve the signs, which are expected to be equivalent. The first is to start with $(-M,-\ga)$, and then the signs appearing in the statement cancel the starting ones. Alternatively, we can also take the dual spaces in the original statement with minus signs because \[\SHI(-M,-\ga)\cong \operatorname{Hom}(\SHI(M,-\ga),\mathbb{C})\cong \operatorname{Hom}(\SHI(M,\ga),\mathbb{C})\]from Lemma \ref{lem: grading properties SHI} (\ref{g2}). Note that the first isomorphism preserves the surface grading while the second isomorphism reverses the surface grading. That is why in the references the positive bypass map decreases the surface grading while in this paper it increases the surface grading.
\erem

We have the following lemmas.
\blem[{\cite[Remark 3.7]{LY2021enhanced}}]\label{lem: F_eta and psi cite}
The following equation hold up to units in $\C$.
\[
F_{\eta,n} = F_{\eta,n+1}\ci \psi_{\pm ,n}.
\]
\elem
\blem[{\cite[Proposition 4.1]{LY2022integral1}}]\label{lem: -1 surgery and bypass}
There exist constants $c_{+,n},c_{-,n}\in\Ct$, such that
\[H_{\eta,n}=c_{+,n} \psi_{+,n} + c_{-,n} \psi_{-,n}.\]
\elem
\blem\label{lem: injective}
Suppose $[\eta]\neq 0\in H_1(M;\Q)$. Then there exists a weakly admissible surface $S\subset(M,\ga)$ such that the algebraic intersection number $\partial S\cdot \eta=q>0$. If $n$ is larger than a number determined by $q$, $\chi(S)$, and $|\partial S\cap \ga_+|$, then for any constants $c_+,c_-\in\Ct$, the sum $c_+\psi_{+,n}+c_-\psi_{-,n}$ is injective. In particular, from Lemma \ref{lem: -1 surgery and bypass} we know $H_{\eta,n}$ is injective.
\elem
\bpf
This is essentially \cite[Lemma 3.22]{LY2020}. We sketch the proof as follows. The surface $S$ induces a $\Z$-grading from Lemma \ref{lem: grading properties SHI}, and $[\eta]\neq 0$ implies that the grading shifts of $\psi_{\pm,n}$ are different (indeed differed by $q$). Hence the injectivity does not depend on the choice of constants. For large enough $n$, \cite[Lemma 3.22]{LY2020} implies that $G_{n,0}=0$. Then the exactness of (\ref{eq: surgery triangle}) implies that $H_{\eta,n}$ is injective. Then Lemma \ref{lem: -1 surgery and bypass} implies that the sum of bypass maps is injective.

Then we consider the large condition of $n$. From \cite[Lemma 3.20]{LY2020} (or \cite[Lemma 3.5]{LY2021enhanced}), we know $\psi_{+,n}$ is an isomorphism on bottom grading summands, and $\psi_{-,n}$ is an isomorphism on top grading summands. The computations before \cite[Definition 3.11]{LY2021enhanced} and in \cite[Remark 3.4]{LY2021enhanced} imply that when $n$ is large enough, then there is an overlap between such bottom and top gradings and the proof of \cite[Lemma 3.22]{LY2020} applies. Indeed, we need \[\chi(S)-\frac{1}{2}|\partial S\cap \ga_+|+(n+1)q>0.\]We do not need to consider the stabilizations in \cite[Remark 3.4]{LY2021enhanced} because it is contained in the construction of the grading for weakly admissible surface.
\epf
\subsection{\texorpdfstring{$\Z/2$}{Z/2}-grading}\label{subsec: Z/2 grading}
In this subsection, we use Lemma \ref{lem: -1 surgery and bypass} to prove Proposition \ref{prop: mod 2 grading shift}.

\blem\label{lem: same shift}
If we fix the closures of $(M,\ga_0)$ and $(M,\ga_1)$ in (\ref{eq: bypass triangle}) and use $\iSHI$ instead of $\SHI$ as in Notation \ref{not: SHI}. Then the two bypass maps $\psi_\pm$ have the same $\Z/2$-grading shift.
\elem
\bpf
We can also use the same closures for the map $H_\eta$ in (\ref{eq: surgery triangle}) and write \[\psi_+,\psi_-,H_\eta:\iSHI(M,\ga)\to \iSHI(M,\ga^\p).\] Hence from Notation \ref{not: SHI} and Lemma \ref{lem: -1 surgery and bypass}, we have\begin{equation}\label{eq: sum maps}
    c_+\psi_+ + c_- \psi_-=c\cdot H_\eta
\end{equation}for some $c\in\Ct$. From Remark \ref{rem: bundle data} (or Theorem \ref{thm: mixed cube} (\ref{m3})), the bypass maps $\psi_+$ and $\psi_-$ are ultimately from cobordism maps (cf.\ Remark \ref{rem: bundle data}), which are homogeneous about the $\Z/2$-gradings. Also, the map $H_\eta$ is homogeneous about the $\Z/2$-gradings. From (\ref{eq: sum maps}), we know $\psi_+,\psi_-,H_\eta$ all have the same $\Z/2$-grading shift.
\epf
Then we obtain the $\Z/2$-grading shifts of $\pa_{P,U}$ and $\pa_P$ from Construction \ref{cons: diff d I} as follows.

\bpf[Proof of Proposition \ref{prop: mod 2 grading shift}]
We adopt notations in Theorem \ref{thm: mixed cube}. From Lemma \ref{lem: same shift} and Remark \ref{rem: minus sign}, for any $S\subset S^\p\subset \un{n}$ with $S^\p\bs S=\{i\}$, the two $1$-morphisms $\psi^S_{\pm,S^\p}=\wti{\sX}_{\sut}(S\subset S^\p)^\pm$ have the same $\Z/2$-grading shift. 

From Theorem \ref{thm: mixed cube} (\ref{m4}), we can fix absolute $\Z/2$-gradings on vertices of $\wti{\sX}_{\sut}$ such that all $k$-morphisms in  $\sX^{\vec{+}}_{\sut}$ are degree $1$. From Theorem \ref{thm: mixed cube} (\ref{m2}), the $\Z/2$-grading shift of a $k$-morphism (\ref{eq: k morphism}) in $\wti{\sX}_{\sut}$ is the sum of those of the corresponding $1$-morphisms (\ref{eq: 1-morphisms}). Hence they all have the same $\Z/2$-grading shift.

Thus, from the construction of $\pa_P^U$ and $\pa_P$, we know the $\Z/2$-grading shifts are $1$.
\epf

\subsection{Homology of the surgery cube}\label{subsec: surgery cube}In this subsection, we study the homology of the surgery cube for $H_\eta$ as in \S \ref{subsec: Dehn surgery and bypass maps}. In the next subsection, we establish the relation between such a cube and the cube used in Construction \ref{cons: diff d I} to prove Theorem \ref{thm: compute homology}.

Suppose $(M,\ga)$ is a balanced sutured manifold. Suppose there are disjoint connected simple closed curves $\{\eta_i\}_{i\in \un{n}}\subset \partial M$ with the surface framing such that $|\eta_i\cap \ga|=2$. For $\ep\in \{0,1,2\}^n$, let $(M_\ep,\ga_\ep)$ be obtained from $(M,\ga)$ by surgeries on pushoff curves of $\{\eta_i\}_{i\in\un{n}}$ in $\inr M$ with coefficients in $\{\infty,-1,0\}^n$. Note that $M_{\ep}\cong M$ for any $\ep\in\{0,1\}^n$. For $\ep,\epp\in\{0,1,2\}^n$, we write $\ep<\epp$ for the partial order induced from $0<1<2$ and $|\ep-\epp|$ for the $L^1$ norm.

Similar to the case in \S \ref{subsec: Dehn surgery and bypass maps}, for any fixed $\vec{n}\in\Z^n$, we can construct a suture $\ga_{\vec{n}}$ by positive Dehn twists along $\eta_i$ for $n_i$ times. There is no minus sign before $\eta_i$ since we will apply Remark \ref{rem: minus sign}. We can also set \begin{equation*}\label{eq: cube with n}
    (M_\ep,\ga_\ep)=(M,\ga_{\vec{n}+\ep}) \rmfor \ep\in\{0,1\}^n.
\end{equation*}

If entries of $\ep$ with indices in $P\subset \un{n}$ are $2$, we set $(M_\ep,\ga_\ep)$ to be obtained from $(M,\ga)$ by attaching $3$-dimensional $2$-handle along $\{\eta_i\}_{i\in P}$ and applying Dehn twists along $\{\eta_i\}_{i\in\un{n}\bs P}$. In such a case, we write $M_P=M_{\ep}$ and $T_P\subset M_P$ for the tangle that is the union of cocores of $2$-handles. Then we have \[M=M_P\bs \inr N(T_P).\]

By fixing a closure of $(M,\ga_{\vec{n}})$ and using the construction in the proof of \cite[Theorem 1.1]{TY2026infinity}, there is a surgery cube \[\sX_H=\sX_{H,\vec{n}}\in \Fun(\Box^n,\D_2^c)\]generalizing (\ref{eq: surgery triangle}), which satisfies the following conditions.
\benum
\item Let \begin{equation}\label{eq: H cube}
    (C^H,D^H)=\Tcofib \sX_H\in \D_2^c
\end{equation}be the total cofiber with the cube filtration from \cite[Constructions 3.5 and 3.7]{TY2026infinity}. We have\[H_*(C^H,D^H)\cong \iSHI(M_{\vec{2}},\ga_{\vec{2}}).\]Here, to avoid the extra bundle set, we pick the third line in \cite[Figure 1]{Scaduto2015instanton} such that the extra bundle set is a copy of curves $\{\eta_i\}_{i\in P}$, and use Lemma \ref{lem: extra bundle}, Remark \ref{rem: modify 1 cycle local}, and the twisted version of $\iSHI$ as in Notation \ref{not: SHI} to show that the extra bundle set does not alter the isomorphism class.
\item Let $(C^{H,e},D^{H,e})$ be the first page of the spectral seqence associated to the cube filtration (called \emph{cube spectral sequence} for short later). We write \begin{equation}\label{eq: first page edge}
    C^{H,e}=\bigoplus_{\ep\in\{0,1\}^n}C^{H,e}_{\ep}\aand D^{H,e}=\sum_{\substack{\ep<\epp\in \{0,1\}^n\\ |\ep-\epp|=1}}D^{H,e}_{\ep,\epp}.
\end{equation}Note that for any $\ep,\epp,\de,\dep\in\{0,1\}$ that are identical on $n-2$ entries and are $00,11,01,10$ on the remaining entries, we have \begin{equation}\label{eq: d2=0}
    D^{H,e}_{\de,\epp}\circ D^{H,e}_{\ep,\de}+D^{H,e}_{\dep,\epp}\circ D^{H,e}_{\ep,\dep}=0.
\end{equation}Then $C^{H,e}_{\ep}=\iSHI(M_\ep,\ga_\ep)$ and $D^{H,e}_{\ep,\epp}$ are all induced by $H_{\eta_i,n_i}$. For simplicity, we write $H_\eta$ for any $D^{H,e}_{\ep,\epp}$, called an \emph{edge component} of $D^{H,e}$ or $D^H$.
\eenu

The main result of this subsection is the following.

\bprop\label{prop: surgery cube H support}
  If $\{[\eta_i]\}_{i\in\un{n}}$ in $H_1(M;\Q)$ are linearly independent and all entries in $\vec{n}$ are large enough, then any edge component in $D^{H,e}$ is injective. Moreover, the homology $H_*(C^{H,e},D^{H,e})$ is generated by elements in $\iSHI(M_{\vec{1}},\ga_{\vec{1}})$.
\eprop
\bprop\label{prop: surgery cube H support 2}
  If $\{[\eta_i]\}_{i\in\un{n}}$ in $H_1(M;\Q)$ satisfy exactly one linear relation, and for some fixed $p\in\un{n}$, the entries in $\vec{n}$ other than $n_p$ is large enough with respect to $n_p$, then any edge component in $D^{H,e}$ in the direction other than $p$ is injective. Moreover, the homology $H_*(C^{H,e},D^{H,e})$ is generated by elements in\[\iSHI(M_{\vec{1}},\ga_{\vec{1}})\oplus \iSHI(M_{\vec{1}_p},\ga_{\vec{1}_p}),\] where $\vec{1}_p$ is obtained from $\vec{1}$ by replacing the $p$-th entry $1$ with $0$.
\eprop
\bcor\label{cor: collapse}
In the assumption of either Proposition \ref{prop: surgery cube H support} or Proposition \ref{prop: surgery cube H support 2}, the cube spectral sequence from $(C^H,D^H)$ collapses at the second page. In particular, we have\[H_*(C^{H,e},D^{H,e})\cong H_*(C^{H},D^{H})\cong \iSHI(M_{\vec{2}},\ga_{\vec{2}}).\]
\ecor
\bpf
There is no space for higher differentials, so the cube spectral sequence collapses.
\epf

\bpf[Proof of Proposition \ref{prop: surgery cube H support}]
The linearly independent condition implies that \[\dim H_1(M;\Q)=\dim H_1(M_{\vec{2}};\Q)+n.\]Let $T=T_{\un{n}}$ be the tangle in $M_{\vec{2}}$ that is the union of all cocores. The From \cite[Lemma 3.19]{LY2021enhanced}, we know each component of $T$ is trivial in $H_1(M_{\vec{2}},\partial M_{\vec{2}};\Q)$ or more generally $H_1(M_P,\partial M_P;\Q)$ for any $P\subset \un{n}$.

Then we can find tangle Seifert surfaces of each component of $T$ that intersects the other components transversely. They induce weakly admissible surfaces $\{S_i\}_{i\in\un{n}}$ in $(M,\ga_{\vec{n}})$ such that the algebraic intersection numbers\[\partial S_i\cdot \eta_j=q_i\cdot \delta_{i,j}\ge 0\]for Kronecker symbol $\delta_{i,j}$ and positive integers $q_i$. 

The transverse condition implies that $\partial S_i\cap \eta_j=\varnothing$ if $i\neq j\in\un{n}$. This geometric condition implies that the large condition of $n_i$ to achieve Lemma \ref{lem: injective} for $\eta_i$ (especially the condition about $|\partial S\cap \ga_+|$ in the statement of Lemma \ref{lem: injective}) is independent of the bahavior of the suture in $N(\eta_j)$ for $i\neq j\in\un{n}$. Hence the assumption that all entries in $\vec{n}$ are large enough will imply that any edge component in $D^{H,e}$ is injective.

To prove the argument about $H_*(C^{H,e},D^{H,e})$, we use the induction on $n$. The idea is mentioned in the end of \S \ref{subsec: Two tangle components}.

The case $n=1$ follows from the injectivity. For general case, we first introduce notations as follows. We fix an index $i\in\un{n}$ and consider any other index $j\in\un{n}$. We write $C_{00}=C_\ep^{H,e}$ for $\ep\in \{0,1\}^n$ with $\ep_i=\ep_j=0$ and write $C_\de$ for $\de\in\{0,1,2\}^2$ similarly by varing $\ep_i$ and $\ep_j$ but fixing the rest entries. We write $H_{i}=H_{\eta_i,n_i}$ and $H_{j}=H_{\eta_j,n_j}$ for the edge components in the corresponding directions.

Then the exact triangle from (\ref{eq: surgery triangle}) and the injectivity involving $H_{i}$ provide the following commutative diagram
\begin{equation}\label{eq: commute H}
\xymatrix@C=2.5pc@R=2pc{0\ar[r]&C_{01}\ar[r]^{H_{i}}&C_{11}\ar[r]^{F_i}& C_{21}\ar[r]&0\\0\ar[r]&C_{00}\ar[r]^{H_i}\ar[u]_{H_j}&C_{10}\ar[r]^{F_i}\ar[u]_{H_j}& C_{20}\ar[r]\ar[u]_{H_j}&0}
\end{equation}
where $F_i=F_{\eta_i,n_i}$.

Then we regard the left square as a chain complex with horizontal filtration by adding minus sign to one of the map. The resulting complex from cancelling two $H_{i}$ maps via Remark \ref{rem: cancellation lemma} is supported in the middle column and is isomorphic to the right column via the two maps $F_{i}$. Furthermore, by picking a total order lifting the partial order of $\{0,1\}^{\un{n}\bs\{i\}}$, we obtain a filtration on $(C^{H,e},D^{H,e})$ generalizing the horizontal filtration. The resulting complex from cancelling all $H_i$ maps via Remark \ref{rem: cancellation lemma} is supported in the subcube with $\ep_i=1$ and is isomorphic to the $(n-1)$-dimensional cube with $\ep_i=2$. Hence the induction hypothesis provides the desired result.
\epf
\bpf[Proof of Proposition \ref{prop: surgery cube H support 2}]
The proof is a modification to that of Proposition \ref{prop: surgery cube H support}. The linear relation among $\{[\eta_i]\}_{i\in\un{n}}$ implies that we can only find tangle Seifert surfaces of the tangle components for indices $\un{n}\bs \{p\}$ such that they intersect the other components for indices $\un{n}\bs \{p\}$ transversely, but their boundaries will contain parallel copies of $T_p$. The large condition again implies the injectivity in the direction other than $p$. The argument about the homology is again from induction, but now the case of $n=1$ is trivial and does not depend on the injectivity.
\epf

\subsection{Relation between two cubes}\label{subsec: relation between two cubes}
In this subsection, we mainly focus on the special case of Theorem \ref{thm: compute homology} for $P=\un{n}$. The proofs of Theorems \ref{thm: compute homology} and \ref{thm: compute homology} will be provided in the end.

From the discussion on $(M_P,\ga_P)$ in \S \ref{subsec: surgery cube}, we know that $(M_{\un{n}},\ga_{\un{n}})$ from (\ref{eq: M P}) is exactly $(M_{\vec{2}},\ga_{\vec{2}})$. Based on Corollary \ref{cor: collapse}, one may hope to identify the complex $(C_{\un{n}},D_{\un{n}})$ from (\ref{eq: P complex}) with $(C^H,D^H)$ from (\ref{eq: H cube}). However, there are still issues listed below.

\benum
\item The closures for vertices in $(C_{\un{n}},D_{\un{n}})$ and $(C^H,D^H)$ are different.
\item We only have the relation of edge components in $(C_{\un{n}},D_{\un{n}})$ and $(C^H,D^H)$ from Lemma \ref{lem: -1 surgery and bypass}, but no known relation of higher morphisms.
\item The constants in Lemma \ref{lem: -1 surgery and bypass} may depend on the choice of the edge component.
\eenu

To resolve those issues, we use the special closure for $(M_T,\ga_{\vec{n}})$ (that is $(M,\ga_{\vec{n}})$ in \S \ref{subsec: surgery cube}) constructed in Theorem \ref{thm: special closure multiple curves}. Note that the construction of $(C_{\un{n}},D_{\un{n}})$ already relies on Theorems \ref{thm: special closure multiple curves} and \ref{thm: special closures multiple surfaces}, but indeed not the arguments about $H$. Now we use the arguments in Theorem \ref{thm: special closure multiple curves} (\ref{clo1}) about $H$.

Sketchily, the first issue will be resolved by the procedure mentioned in \S \ref{subsec: box complex}--\ref{subsec: sutured instanton homology}, relying on Theorem \ref{thm: special closure multiple curves} (\ref{clo1}) and Corollary \ref{cor: regluing}. The second issue will be resolved by considering the first page of \((C_{\underline{n}}, D_{\underline{n}})\), similarly to the approach in Proposition \ref{prop: surgery cube H support}. The final issue forms the main technical component of this subsection. We will employ several commutative diagrams to establish relationships between the constants for different edges and demonstrate that these undetermined constants do not affect the homology.

Now we describe the setup and provide more details to resolve the first issue.

Let $\habox^n$ be the $n$-fold product of the $\infty$-category made by two objects $0$ and $1$ and $\Hom(0,1)=\{P,N,H\}$. With the excision cobordisms $\bX^H_i$ from (\ref{eq: excision cob NH}) and the compression procedure in \S \ref{subsec: box complex}-\ref{subsec: sutured instanton homology}, we extend the mixed cube complex $\wti{\sX}_\sut$ in Theorem \ref{thm: mixed cube} to a \emph{triply mixed cube complex}\[\what{\sX}_\sut:\habox^n\to \D_2^c\]such that $P$ and $N$ correspond to $+$ and $-$, and $H$ corresponds to the $(-1)$-surgeries on $\{\eta_i\}_{i\in\un{n}}$.

From Remark \ref{rem: isomorphic cube}, for the inclusion $\iota^H:\bbox^n\to \habox^n$ that sends all morphisms to $H$, we have\[\Tcofib(\what{\sX}_\sut\circ \iota^H)\cong (C^H,D^H).\]This resolves the second issue. 
\begin{notation}\label{not: id of cube}
    From now on, we abuse the notations and use $(C^H,D^H)$ to denote $\Tcofib(\what{\sX}_\sut\circ \iota^H)$. Implicitly, we use Remark \ref{rem: isomorphic cube} for all inclusions $\iota:\bbox^n\to \habox^n$.
\end{notation}

\brem
Though the morphisms and higher morphisms about $H$ may satisfy some grading property similar to Theorem \ref{thm: mixed cube} (\ref{m3}), we do not need any of them from the construction in \S \ref{subsec: gradings} since it might be complicated and subtle to provide a clean statement. As mentioned in the second issue, we will only consider the grading shift property of the edge components about $H$, which will follow from Lemma \ref{lem: -1 surgery and bypass} and the grading shifts of bypass maps. Since the edge components are cobordism maps, they are indeed independent of the choice of closures and we use the surface multi-grading from Lemma \ref{lem: grading properties SHI}.
\erem

Then we focus on the remaining two issues. Let $(C^e_{\un{n}},D^e_{\un{n}})$ be the first page of cube spectral sequence from $(C_{\un{n}},D_{\un{n}})$, with a similar description as in (\ref{eq: first page edge}), but the edge components are in the form of $\psi_++\psi_-$. From Notation \ref{not: id of cube}, the underlying vector space $C^e_{\un{n}}$ is the identical with that of $C^{H,e}$. We write \begin{equation}\label{eq: decomposition ep}
    C=C^e_{\un{n}}=C^{H,e}=\bigoplus_{\ep\in\{0,1\}}C_\ep.
\end{equation}

However, when applying Lemma \ref{lem: -1 surgery and bypass} to edge components of $D^{H,e}$, the constants $c_+$ and $c_-$ may depend on the choice of edge components. We solve this issue in the following proposition.
\bprop\label{prop: chain isomorphism}
Given Data \ref{data: suture}, suppose any two elements in $\{f_i\}_{i\in \un{n}}$ from (\ref{eq: elements}) are linearly independent and all entries of $\vec{n}\in\Z^{n}$ in Theorem \ref{thm: mixed cube} are large enough. Then there exists a chain isomorphism \begin{equation}\label{eq: chain iso phi}
    \Phi: (C,D^{H,e})\to (C,D^e_{\un{n}})
\end{equation}that preserves the decomposition in (\ref{eq: decomposition ep}).
\eprop
\brem\label{rem: weaker assumption}
When $n\ge 3$, the assumption in Propsition \ref{prop: chain isomorphism} (any two elements are linearly independent) is weaker than that of Proposition \ref{prop: surgery cube H support} (all elements are linearly independent). In particular, the assumption in Proposition \ref{prop: surgery cube H support 2} also implies that of Propsition \ref{prop: chain isomorphism}. The proof only needs this weaker assumption is because there are only edge components in the chain complexes in (\ref{eq: chain iso phi}).
\erem
\bpf[Proof of Proposition \ref{prop: chain isomorphism}]
Since we fix the closures and the units for the excision cobordisms and work with $\iSHI$ instead of $\SHI$, all maps and equations do not have the ambiguity of the unit multiplication. We divide the proof into three steps. Note that the case $n=1$ is almost trivial and we only need a simpler version of Step II. Hence we assume $n\ge 2$ in the following steps.

{\bf Step I}. The constants $c_+,c_-$ may depend on the choice of the edge component, but the relation (\ref{eq: d2=0}) restricts the freedom of the constants. To state (\ref{eq: d2=0}) clearly, we omit the identical $n-2$ entries on subscripts similar to (\ref{eq: commute H}) and use the superscripts $1,2,3,4$ to distingish edge compoments in the following commutative diagram (with an extra minus sign on one edge)\begin{equation}\label{eq: involved commutative diagram}
\xymatrix@C=6pc@R=2pc{C_{01}\ar[r]^{H^3=c_{+}^3\psi_+^3+c_-^3\psi_-^3}&C_{11}\\
C_{00}\ar[r]_{H^1=c_{+}^1\psi_+^1+c_-^1\psi_-^1}\ar[u]^{H^2=c_{+}^2\psi_+^2+c_-^2\psi_-^2}&C_{10}\ar[u]_{H^4=c_{+}^4\psi_+^4+c_-^4\psi_-^4}}
\end{equation}

Note that an analog of (\ref{eq: d2=0}) for the cube complexes for the bypass maps implies that \begin{equation}\label{eq: comm of bypass maps}
    \psi^4_\pm\circ \psi^1_\pm =-\psi^3_\pm\circ \psi^2_\pm
\end{equation}Then a direct computation from (\ref{eq: involved commutative diagram}) shows that \begin{equation}\label{eq: sum equal zero}
    \begin{aligned}
        (c_+^4c_+^1-c_+^3c_+^2)\cdot \psi^4_+\circ \psi^1_++&(c_-^4c_-^1-c_-^3c_-^2)\cdot \psi^4_-\circ \psi^1_-\\+(c_+^4c_-^1-c_-^3c_+^2)\cdot \psi^4_+\circ \psi^1_-+&(c_-^4c_+^1-c_+^3c_-^2)\cdot \psi^4_-\circ \psi^1_+=0.
    \end{aligned}
\end{equation}

Since any two elements in $\{f_i\}_{i\in\un{n}}$ from (\ref{eq: elements}) are linearly independent from the assumption, Theorem \ref{thm: mixed cube} (\ref{m2}) implies the surface multi-grading shifts of the compositions in (\ref{eq: comm of bypass maps}) are all different. 

In the last step, we will show that any composition in (\ref{eq: comm of bypass maps}) is nonzero, then (\ref{eq: sum equal zero}) implies that all constants before the comopositions vanish. Then we have \begin{equation}\label{eq: c_+ equation}
    c_+^4c_+^1=c_+^3c_+^2, ~c_+^1/c_-^1=c_+^3/c_-^3\aand c_+^2/c_-^2=c_+^4/c_-^4.
\end{equation}Hence for edge components in any fixed direction, we know $c_+/c_-$ is a fixed constant. Without loss of generality, we can adjust the units in the excision cobordisms $\{\bX^H_i\}_{i\in\un{n}}$ to assume $c_+/c_-=1$ for any edge components.

{\bf Step II}. There is still an overall constants $c_+$ for each edge component. Note that the automorphism $\Phi:C\to C$ with \[\Phi=\begin{cases}
    c_+^4c_+^1\cdot \id=c_+^3c_+^2\cdot \id & \text{ on }C_{00}\\
    c_{+}^4\id & \text{ on }C_{10}\\
    c_{+}^3\cdot \id & \text{ on }C_{01}\\
    \id & \text{ on }C_{11}
\end{cases}\]provides the desired chain isomorphism in (\ref{eq: chain iso phi}) in the $2$-dimensionial case. For general case, we can define $\Phi$ inductively to be a constant times the identity on $C_\ep$ for the reversal of the partial order on $\{0,1\}^n$.

{\bf Step III}. We remain to show that any composition in (\ref{eq: comm of bypass maps}) is nonzero. We only show the case with two positive signs. The other cases are similar. We consider the following diagram with $i,j$ corresponding the first and the second entries and write $F_{n_i}$ for $F_{\eta_i,n_i}$
\begin{equation}\label{eq: commute triangle}
	\xymatrix{
	C_{01}\ar[rr]^{F_{n_i}^3}\ar[dr]^{\psi_+^3}&&C_{21}\\
	&C_{11}\ar[ur]_<<<{F_{n_i+1}^3}&\\
 C_{00}\ar@{.>}[rr]^>>>>>{F_{n_i}^1}\ar[dr]_{\psi_+^1}\ar[uu]^{\psi_+^2}&&C_{20}\ar[uu]_{\psi_+^{\f}}\\
	&C_{10}\ar[ur]_{F^1_{n_i+1}}\ar[uu]^>>>>>{\psi_+^4}&
	}
\end{equation}
The top and bottom triangles are derived from Lemma \ref{lem: F_eta and psi cite}, and they commute up to units. We also include superscripts to denote their correspondence with the bypass maps. While the three squares may commute up only up to units, this does not affect the proof.

Since any two elements in $\{f_i\}_{i\in\un{n}}$ are linearly independent from the assumption, we know the corresponding homology classes $[\eta_i]=[m_i]$ and $[\eta_j]=[m_j]$ are linearly independent. Then curve $\eta_j$ is still homological essential after attaching the $2$-handle along $\eta_i$. From the proof of Lemma \ref{lem: injective} (indeed from \cite[Lemma 3.20]{LY2020}) and the large condition on $n_j$, we have $\psi_+^\f$ is an isomorphism on some grading summand. Pick any element $x\in C_{20}$ in such a grading summand. Then $\psi_+^\f(x)\neq 0$. 

On the other hand, since $n_i$ is large enough from the assumption, we know $F_{n_i}^1$ is surjective from (\ref{eq: surgery triangle}) and Lemma \ref{lem: injective}. Then there exists $y\in C_{00}$ with $F_{n_i}^1(y)=x$. Then by commutativity, we have the following equations up to units\[0\neq \psi_+^\f(x)=\psi_+^\f\circ F_{n_i}^1(y)=F_{n_i}^3\circ \psi_{+}^2(y)=F_{n_i+1}^3\circ \psi_+^3\circ \psi_{+}^2(y).\]Hence $\psi_+^3\circ \psi_{+}^2\neq 0$, which finishes the proof of the case with two positive signs.
\epf

Finally, we finish the proofs of Theorems \ref{thm: compute homology} and \ref{thm: compute homology}.

\bpf[Proof of Theorem \ref{thm: compute homology}]
We first consider the case $P=\un{n}$ as above. From Propositions \ref{prop: chain isomorphism} and \ref{prop: surgery cube H support}, we have $H_*(C^e_{\un{n}},D^e_{\un{n}})$ is also generated by elements in $\iSHI(M_{\vec{1}},\ga_{\vec{1}})$. Then cube spectral sequence from $(C_{\un{n}},D_{\un{n}})$ also collapses at the second page, i.e.\, we have\[H_*(C_{\un{n}},D_{\un{n}})\cong H_*(C^e_{\un{n}},D^e_{\un{n}}).\]Then the dimension inequality (\ref{eq: dim equality}) follows from Corollary \ref{cor: collapse}.

The dimension equality (\ref{eq: dim equality}) for general $P$ follows from the similar strategy. Note that in the proof of Proposition \ref{prop: surgery cube H support}, we explain the geometric reason why the large condition of $n_i$ is independent of the choice of other entries in $\vec{n}$. Also, all above proofs only use the fact that $\{n_i\}_{i\in P}$ are large enough.

The results about the surface multi-grading follow from the discussion about gradings on the cube complex for $\vec{+}$ in \S \ref{subsec: gradings}.
\epf
\bpf[Proof of Theorem \ref{thm: compute homology}]
The proof is similar to that of Theorem \ref{thm: compute homology}, but we replace Proposition \ref{prop: surgery cube H support} with Proposition \ref{prop: surgery cube H support 2}. See also Remark \ref{rem: weaker assumption}.
\epf

\part{Compuatation of the differential}\label{part: Computation of the differential}
In this part, we adopt the construction in Part \ref{part: Construction of the differential} to Heegaard diagrams and carry out the sketch in \S \ref{sec: Compuatation of the differential}. In particular, we finish the proofs of Theorems \ref{thm: main nice diagram} and \ref{thm: main grid diagram}. To specify the correspondence, each section has the same title as in the subsections of \S \ref{sec: Compuatation of the differential}. 

\S \ref{sec: Restrictions from nice and grid diagrams} review results in sutured Heegaard Floer theory and grid homology (cf.\ Juh\'{a}sz \cite{juhasz2006holomorphic,juhasz2008floer,juhasz2010polytope}, Ozsv\'{a}th--Stipsicz--Szab\'{o} \cite{OSS2015grid}, and Li-Ye \cite[\S 4]{LY2021enhanced}). Also, it includes the proof of the first paragraph and the decomposition (\ref{eq: decomposition odd maslov main}) of Theorem \ref{thm: main nice diagram}. 

\S \ref{sec: computations of the first differential} deals with model calculations for the bigon, rectangle, and cross regions and proves the correspondence of the differentials (\ref{eq: diff if and only if}) in Theorem \ref{thm: main nice diagram}, where the result for the cross regions is used in \S \ref{sec: Independence of the coefficients}.

\S \ref{sec: Independence of the coefficients} deals with the unit assignment from the coefficients in (\ref{eq: diff if and only if}) and proves Theorem \ref{thm: main grid diagram}.

\section{Restrictions from Heegaard and grid diagrams}\label{sec: Restrictions from nice and grid diagrams}
\subsection{Summary}
In this section, we apply construction \ref{cons: diff d I} to data from either the (nice) Heegaard diagram in \S \ref{Generators by disk decomposition} or the grid diagram in \S \ref{subsec: Formal variables for the grid diagram}. In those cases, we obtain a strong restriction of the differential by the spin$^c$ decomposition and the Maslov index. To be clear, we summarize the construction as follows.

\bcons\label{cons: Heegaard diagram}
Suppose $(\un{M},\un{\ga})$ is a balanced sutured manifold with $H_2(\un{M};\Z)=0$ and suppose $\un{\cH}=(\un{\Sigma},\al,\be)$ is a Heegaard diagram of $(\un{M},\un{\ga})$ with $r=|\al|=|\be|$. We construct another balanced sutured manifold $(M,\ga)$ with a Heegaard diagram $\cH=(\Sigma,\al,\be)$ as in \S \ref{Generators by disk decomposition} by decomposing $(\un{M},\un{\ga})$ along product disks. We also have $H_2(M;\Z)=0$.

Then we pick up submanifolds in Data \ref{data: suture} as follows. We set 
$n=k$ and the vertical tangle $T=\bigcup_{i=1}^kT_i$ corresponds to regions $\{\cD_i\}_{i\in\un{k}}$. The existence of $\zeta_{i,\pm}$ follows from (\ref{eq: subjective pi 0}). The weakly admissible surfaces $\{S_h\}_{h\in\un{m}}$ consists of the tangle Seifert surfaces $\{S_i\}_{i\in\un{k}}$ of tangle components $\{T_i\}_{i\in\un{k}}$ and the disk surfaces $\{D_j\}_{j\in\un{l}}$ corresponding to the intersections of $\al$ and $\be$, mentioned in \S \ref{subsec: general case} and \S  \ref{Generators by disk decomposition}, respectively. In particular, we have $m=k+l$. We call the corresponding multi-gradings in Theorem \ref{thm: mixed cube} (\ref{m1}) the \emph{tangle multi-grading} and the \emph{disk multi-grading}, respectively. Note that from \S \ref{Generators by disk decomposition}, we know $\{D_j\}_{j\in\un{l}}$ generates $H_2(M,\pa M;\Z)$, possibly with linear dependence.

Note that for $i\in\un{n}$, the projection of $f_i$ onto the tangle multi-grading is \[-2\cdot (\partial S_i\cdot m_i)\cdot e_i.\]Since the homology classes $\{[m_i]\}_{i\in\un{n}}$ are linearly indepndent, the elements $\{f_i\}_{i\in\un{n}}$ are also linearly independent. Then we apply Construction \ref{cons: diff d I} to $P=\un{n}$. As a result, we obtain a $\C$-complex \begin{equation}\label{eq: nice diff}
    (\iSHI(M_T,\ga_T),\pa_{I,\cH}=\pa_P).
\end{equation}By Proposition \ref{prop: mod 2 grading shift}, Theorem \ref{thm: compute homology} and the isomorphism (\ref{eq: 1 handle id}), we know $\pa_{I,\cH}$ shifts the $\Z/2$-grading by $1$ and the homology is isomorphic to $\iSHI(\un{M},\un{\ga})$.
\econs

\bcons\label{cons: grid diagram}
Suppose $\bG=(T^2,\al,\be,O,X)$ is a grid diagram of a knot $K\subset S^3$ with $r=|\al|=|\be|=|O|=|X|$. We can apply Construction \ref{cons: Heegaard diagram} to $(M,\ga)$ defined by \begin{equation}\label{eq: H for grid}
    \cH=(T^2\bs \inr N(O\cup X),\al,\be)
\end{equation}to obtain Data \ref{data: suture} and the $\C$-complex in (\ref{eq: nice diff}). 

There is another way to obtain Data \ref{data: suture} from \S \ref{subsec: Formal variables for the grid diagram}, which is related to notions with overlines. Let $(\ov{M},\ov{\ga})$ be defined by \begin{equation}\label{eq: H bar for grid}
    \ov{\cH}=(T^2\bs \inr N(X),\al,\be).
\end{equation}We set $k=r^2-2r$, $l=r^2$ and $n=k+r$. The vertical tangle $\ov{T}$ now consists of $k$ components $\{T_i\}_{i\in\un{k}}$ related to $\cH$ and $r$ extra components $\{T_{k+i}\}_{i\in \un{r}}$ related to $O$-marks. The arcs $\zeta_{i,\pm}$ also exist. The weakly admissible surfaces $\{S_h\}_{h\in\un{m}}$ consists of the tangle Seifert surfaces $\{S_i\}_{i\in\un{k}}$ of $\{T_i\}_{i\in\un{k}}$, the disk surfaces $\{D_j\}_{j\in\un{l}}$, and also the Seifert surface $S_K$ of the knot $K$. In particular, we have $m=k+l+1=2r^2-2r+1$.

Similar to Construction \ref{cons: Heegaard diagram}, we know $\{f_i\}_{i\in\un{k}}$ are linearly independent. To apply Construction \ref{cons: diff d I} to $\partial_{P,U}$ with $P=\un{k}$, we also need to use the Alexander grading to show the locally nilpotency as in \S \ref{subsec: Formal variables for the grid diagram}.

Also note that $(M_{\ov{T}},\ga_{\ov{T}})=(M_T,\ga_T)$. As a result, we obtain an $\cR_r$-complex \begin{equation}\label{eq: grid diff}
(\iSHI(M_T,\ga_T)\ot\cR_r,\pa_{I,\bG}=\pa_{P,U}),
\end{equation}where the variable $U_p$ in $\cR_r=\C[\{U_p\}_{p\in\un{r}}]$ corresponds to $O_p$, i.e.\, we shift the subscript by $k$. By Proposition \ref{prop: mod 2 grading shift}, we know $\pa_{I,\bG}$ also shifts the $\Z/2$-grading by $1$. By Remark \ref{rem: reduce to U_i=0}, we know \begin{equation}\label{eq: reduction}
\pa_{I,\cH}=\pa_{I,\bG}\ot_{\cR_r}\id_\C.
\end{equation}
\econs
\brem\label{rem: determined by disk-multigrading}
From Theorem \ref{thm: mixed cube} (\ref{m2}), the shift of surface multi-grading of a $k$-morphism is the sum of those of the corressponding $1$-morphisms components are determined by the shift. From Remarks \ref{rem: disk grading} and \ref{rem: disk grading for cube}, the tangle multi-grading and the Alexander grading are indeed determined by the disk multi-grading. Thus, it is indeed not necessary to pick up tangle Seifert surface and the Seifert surface of the knot in Constructions \ref{cons: Heegaard diagram} and \ref{cons: grid diagram}. However, we still include them for the surface multi-grading to make some arguments more understandable.
\erem
The main result of this section is the following, which will be proved in \S \ref{subsec:Restrictions from Heegaard diagram main}.

\bthm\label{thm: restriction nice diagram}
Consider the balanced sutured manifold $(M,\ga)$, the Heegaard diagram $\cH$ (not necessarily nice), and the differential $\pa_{I,\cH}$ in (\ref{eq: nice diff}) from Construction \ref{cons: Heegaard diagram}. Under the identification (\ref{eq: BLY identification})\begin{equation}\label{eq: BLY identification 2}
    \iSHI(M_T,\ga_T)\cong \C\langle \{e_\bfx\}_{\bfx\in \bfS(\cH)}\rangle,
\end{equation}the coefficient \begin{equation}\label{eq: nonzero}
    \langle\pa_{I,\cH} e_{\bfx},e_{\bfy}\rangle\neq 0
\end{equation}only if $\bfx$ and $\bfy$ correspond to the same spin$^c$ structure and different relative $\Z/2$-gradings in $\SFC(M,\ga)$. Hence there is a unique domain $\cD$ of odd Maslov index from $\bfx$ to $\bfy$. 

Moreover, (\ref{eq: nonzero}) holds only if $\cD$ is positive. Hence if $\cH$ is a nice diagram, then the Maslov index $\mu(\cD)$ is positive and $\pa_{I,\cH}$ decreases the Maslov grading oddly and we have a decomposition of $\pa_{I,\cH}=\sum_{i=0}^N\pa_{2i+1}$ as in (\ref{eq: decomposition odd maslov main}).
\ethm

\bthm\label{thm: restriction grid diagram}
Consider the grid diagram $\bG$ of a knot $K\subset S^3$ and the differential $\pa_{I,\bG}$ in (\ref{eq: grid diff}) from Construction \ref{cons: grid diagram}. For $\vec{o}=(o_p)_{p\in\un{r}}\in\Z^r$, we write \begin{equation}\label{eq: U power}
    U^{\vec{o}}=\prod_{p=1}^rU^{o_p}.
\end{equation}Under the identification (\ref{eq: BLY identification 2}), the coefficient \begin{equation}\label{eq: nonzero 2}
    \langle\pa_{I,\bG} e_{\bfx},U^{\vec{o}}\cdot e_{\bfy}\rangle\neq 0
\end{equation}only if there exists a unique domain $\cD$ from $\bfx$ to $\bfy$ such that the multiplicities $O_p(\cD)$ on $O_p$ is $o_p$ for all $p\in\un{r}$. Moreover, the domain $\cD$ is positive with an odd Maslov index.

There is also a similar decomposition $\pa_{I,\bG}=\sum_{i\ge 0}\pa_{2i+1}^U$ as in (\ref{eq: decomposition odd maslov main}), where we need to consider the coefficient $\langle\pa_{I,\bG} e_{\bfx},U^{\vec{o}}\cdot e_{\bfy}\rangle$ and domains with multiplicities on $O_p$ as above.
\ethm
\subsection{Spin\texorpdfstring{$^c$}{c} decomposition and surface grading}\label{subsec: grading in SFH}
In this subsection and the next three subsections, we adapt results in Heegaard Floer theory based on \cite{juhasz2006holomorphic,juhasz2008floer,OSS2015grid} to our cases in Constructions \ref{cons: Heegaard diagram} and \ref{cons: grid diagram}. We discuss the case of nice diagram $\cH$ in detail while pointing out the difference for the grid diagram $\bG$. In this subsection, we consider the spin$^c$ decomposition and surface grading on $\SFC(M,\ga)$ for a balanced sutured manifold $(M,\ga)$ with $H_2(M;\Z)=0$.

First, we consider the set of spin$^c$ structures $\spinc(M,\ga)$ on $(M,\ga)$. Note that $\spinc(M,\ga)$ depends on a nowhere vanishing vector field $v_0$ on $\pa M$ with the following conditions from \cite[Notation 4.1]{juhasz2006holomorphic}.\begin{itemize}
    \item $v_0$ points into $M$ along $R_-(\ga)$;
    \item $v_0$ points out of $M$ along $R_+(\ga)$;
    \item $v_0$ is the gradient of the height function $N(\ga)\times  I\to I$.
\end{itemize}We refer the above conditions by \emph{sutured conditions}. The space of vector fields with suture conditions is contractible so we can pick an arbitrary one. The set $\spinc(M,\ga)$ consists of homology classes of nowhere nonzero vector fields on $M$ with restriction $v_0$ on $\pa M$, where two vector fields are called \emph{homologous} if they are homotopic on the complement of a $3$-ball through nowhere vanishing vector
fields relative to the boundary. We know that the set $\spinc(M,\ga)$ is an affine space over $H^2(M,\pa M;\Z)$.

Suppose $\cH$ is a Heegaard diagram of $(M,\ga)$. Let $\bfS(\cH)=\bT_\al\cap \bT_\be$ be the set of generators of $\SFC(M,\ga)=\SFC(\cH)$ from (\ref{eq: generators}). For a generator $\bfx\in\bfS(\cH)$, let $\fs(\bfx)\in \spinc(M,\ga)$ be the corresponding spin$^c$ structure from \cite[Definition 4.5]{juhasz2006holomorphic}. We know that $\SFC(M,\ga)$ decomposes along $\spinc(M,\ga)$, which we write as \[\SFC(M,\ga)=\bigoplus_{\fs\in\spinc(M,\ga)}\SFC(M,\ga,\fs).\] 

Recall from Data \ref{data: suture} (\ref{s1}) that for a vertical tangle $T$ in $(M,\ga)$, we define \[(M_T,\ga_T)=(M\bs \inr N(T),\ga\cup\bigcup_{i=1}^nm_i),\]where $m_i$ is the oriented meridian of a component $T_i$ of the vertical tangle $T$. We write $v_{T}$ for the vector field on $\pa M_T$ with suture conditions and write $\wti{s}(\bfx)\in \spinc(M_T,\ga_T)$ for the spin$^c$ structure associate to $\bfx$. Since $N(T_i)\cong [0,1]\times D^2\times I$ and $m_i\cong \{1/2\}\times \pa D^2$ is a component of $\ga_T$, there is a canonical extension map \begin{equation}\label{eq: extension spinc}
    \cE:\spinc(M_T,\ga_T)\to \spinc(M,\ga)
\end{equation}by setting the vector field in $N(T)$ to be tangent to $T$ (comparing with the filling map in the link case \cite[\S 3.7]{ozsvath2008multivariable}). Note that \[H^2(M,\pa M;\Z)\cong H_1(M;\Z)\cong H_1(M_T;\Z)/([m_i])_{i\in\un{n}}.\]Hence the map $\cE$ is not injective, and we have the following.
\blem \label{lem: spinc same extension}
The images of $\wti{\fs}_1,\wti{\fs}_2\in\spinc(M_T,\ga_T)$ under the map $\cE$ of \eqref{eq: extension spinc} are the same if and only if \begin{equation}\label{eq: diff spin c meridians}
    PD(\wti{\fs}_1-\wti{\fs}_2)=\sum_{i=1}^na_i\cdot [m_i]\in H_1(M_T;\Z),
\end{equation}where $PD$ is the Poincar\'{e} duality map and $a_i\in\Z$.
\elem
We will also write $\cE$ for the map induced by the inclusion\begin{equation}\label{eq: diff homology}\cE:H_1(M_T;\Z)\to H_1(M;\Z)~\mathrm{or}~ H^2(M_T,\pa M_T;\Z)\to H^2(M,\pa M;\Z).\end{equation}

We describe the relation between the spin$^c$ decomposition and the surface grading from Lemma \ref{lem: grading properties SFC} in our case as follows.
\bcons[Grading embedding]\label{cons: grading embedding}
In the setup of Construction \ref{cons: Heegaard diagram}, we know $M_T$ is a handlebody. Hence $H^2(M_T,\pa M_T;\Z)$ is free. Then by universal coefficient theorem\[H^2(M_T,\pa M_T;\Z)\cong \Hom(H_2(M_T,\pa M_T;\Z),\Z).\]

From Construction \ref{cons: Heegaard diagram}, the disks $\{D_j\}_{j\in\un{l}}$ generate $H_2(M_T,\pa M_T;\Z)$. Hence there is an embedding \begin{equation}\label{eq: embedding}
        \Xi: \spinc(M_T,\ga_T)\rightarrow \Z^{m}\cong \Z^k\times \Z^l
\end{equation}
       by sending $\fs$ to \begin{equation}\label{eq: pairing}
          \left(\left(-r(S_i,t)-\langle c_1(\fs,t),[S_i,\pa S_i]\rangle\right)_{i\in\un{k}},\left(-r(D_j,t)-\langle c_1(\fs,t),[D_j,\pa D_j]\rangle\right)_{j\in\un{l}}\right) .
       \end{equation}Then we have a decomposition\begin{equation}\label{eq: decomposition xi}
\SFC(M_T,\ga_T)=\bigoplus_{\vec{\lambda}\in \Z^m}\SFC(M_T,\ga_T,\vec{\la})
\end{equation}such that the summand is nonvanishing only when $\vec{\la}\in \img\Xi$. Note that the embedding $\Xi_D$ in (\ref{eq: embedding D}) is a quotient of $\Xi$.

Similar to Construction \ref{cons: Heegaard diagram}, we call the multi-gradings associated to the surfaces in (\ref{eq: pairing}) by the \emph{tangle multi-grading} and the \emph{disk multi-grading}, respectively. Note that by Lemma \ref{lem: grading properties SFC} (\ref{g2})(\ref{g3})(\ref{g4}) and the fact that $\{D_j\}_{j\in\un{l}}$ generate $H_2(M_T,\pa M_T;\Z)$, the tangle multi-grading is determined by the disk multi-grading.
\econs

From (\ref{eq: diff spin c meridians}) and the definitions of $\{f_i\}_{i\in\un{n}}$ in (\ref{eq: elements}), We know that $\cE(\wti{\fs}_1)=\cE(\wti{\fs}_2)$ for $\cE$ in (\ref{eq: extension spinc}) if and only if \begin{equation}\label{eq: xi equal}
    \Xi(\wti{\fs}_1)-\Xi(\wti{\fs}_2)=\sum_{i=1}^n a_i\cdot f_i\in \Z^m \with a_i\in\Z
\end{equation}where we use (\ref{eq: chern factor 2}) and \[\langle PD([m_i]),[S_h,\pa S_h]\rangle =-\pa S_h\cdot m_i.\]

Using the notation in (\ref{eq: H P grading}), the condition (\ref{eq: xi equal}) is equivalent to \begin{equation}\label{eq: xi equal 2}
\Xi(\wti{\fs}_1)=\Xi(\wti{\fs}_2)\in \bH_{\un{n}}=\Z^m/(f_i)_{i\in \un{n}},
\end{equation}

The above discussion can also be generalized to the balanced sutured manifold $(M_P,\ga_P)$ from (\ref{eq: M P}) for any subset $P\subset \un{n}$, which is summarized in the following lemma.

\blem\label{lem: Heegaard spinc}
In the setup of Construction \ref{cons: Heegaard diagram}, suppose $P\subset \un{n}$ and $(M_P,\ga_P)$ is from (\ref{eq: M P}). Suppose\[\cE_P:\spinc(M_T,\ga_T)\to \spinc(M_P,\ga_P)~\mathrm{or}~H^2(M_T,\pa M_T;\Z)\to H^2(M_P,\ga_P;\Z)\]is the extension map similar to (\ref{eq: extension spinc}) or (\ref{eq: diff homology}). Then $\cE_P(\fs_1)=\cE_P(\fs_2)$ if and only if \begin{equation*}\label{eq: xi equal P}
    \Xi(\wti{\fs}_1)=\Xi(\wti{\fs}_2)\in \bH_P=\Z^m/(f_i)_{i\in P}
\end{equation*}for the embedding $\Xi$ in (\ref{eq: embedding}). More generally, we have \[\cE_P(\fs_1)-\cE_P(\fs_2)=\cE_P(PD(\sum_{i=1}^na_i\cdot [m_i]))\]for $a_i\in\Z$ if and only if \[\Xi(\wti{\fs}_1)-\Xi(\wti{\fs}_2)=\sum_{i=1}^na_i\cdot f_i\in \bH_P.\]
\elem

\subsection{Domains}\label{subsec: domains}
In this subsection, we discuss the domains related to the differential $\pa_{\SFC}=\pa_{\SFC,\cH}$ on $\SFC(M,\ga)=\SFC(\cH)$.

From \cite[Definition 3.6]{juhasz2006holomorphic}, A \emph{domain} $\cD$ from a generator $\bfx$ to another $\bfy$ (also said connecting $\bfx$ to $\bfy$) is a formal linear combination over $\Z$ of the (closures of) components (also called \emph{regions}) $\{\cD_{i}\}_{i\in\un{n}}$ such that the portions $\pa_\al\cD$ and $\pa_\be \cD$ of $\pa \cD$ inside $\al$ and $\be$, satisfy \begin{equation}\label{eq: domain condition}
    \pa(\pa_\al\cD)=\bfy-\bfx\aand \pa(\pa_\be\cD)=\bfx-\bfy,
\end{equation}respectively. Note that either condition in (\ref{eq: domain condition}) determines the other. Let $\sD(\bfx,\bfy)$ denotes the set of domains from $\bfx$ to $\bfy$. The \emph{concatenation} $\cD*\cD^\p$ of a domain $\cD\in\sD(\bfx,\bfy)$ and a domain $\cD^\p\in\sD(\bfy,\bfz)$ is a domain in $\sD(\bfx,\bfz)$ by adding the linear combinations. 

A \emph{positive domain} is a domain with the combination over $\N$. Note that the trivial domain from $\bfx$ to $\bfx$ is also positive. From \cite[Lemma 3.2]{ozsvath2004holomorphic}, a holomorphic disk connecting two generators is related to a positive domain. A domain $\cD$ from $\bfx$ to $\bfy$ is called \emph{empty} if points in $\bfx$ and $\bfy$ are not in the interior of $\cD$. A domain $\cD$ is called \emph{periodic} if $\pa_\al\cD$ and $\pa_\be\cD=0$ are collections of $\al$ and $\be$ curves, respectively. By \cite[Corollary 3.12]{juhasz2006holomorphic}, since $H_2(M;\Z)=0$ in the assumption of Construction \ref{cons: Heegaard diagram}, there is no periodic domain. By \cite[Corollary 4.8 and Proposition 4.9]{juhasz2006holomorphic} and the first paragraph in the proof of \cite[Lemma 3.14]{juhasz2006holomorphic}, for any two generators $\bfx,\bfy\in\bfS(\cH)$, we have\begin{equation}\label{eq: set of domains}
    |\sD(\bfx,\bfy)|=\begin{cases}
        1 & \rmif\fs(\bfx)=\fs(\bfy);\\
        0 & \rmif\fs(\bfx)\neq \fs(\bfy).
    \end{cases}
\end{equation}
Moreover, we have the following lemma.
\blem\label{lem: Heegaard domain}
In the setup of Construction \ref{cons: Heegaard diagram}, for two generators $\bfx$ and $\bfy$ in $\bfS(\cH)$ with $\fs(\bfx)=\fs(\bfy)\in\spinc(M,\ga)$, suppose the unique domain $\cD$ from $\bfx$ to $\bfy$ is the linear combination\begin{equation}\label{eq: linear combination}
    \cD=\sum_{i=1}^n b_i\cdot \cD_i\with b_i\in\Z,
\end{equation}where the component $\cD_i$ of $\Sigma\bs (\al\cup \be)$ for $i\in\un{n}$ corresponds the tangle component $T_i$ and the meridian $m_i$. Then the coefficient $b_i$ in (\ref{eq: linear combination}) coincides the coefficient $a_i$ in (\ref{eq: diff spin c meridians}) when \[\wti{\fs}_1=\wti{\fs}(\bfx)\aand \wti{\fs}_2=\wti{\fs}(\bfy).\]
\elem
\bpf
Recall that $p_i$ is the basepoint corresponding to $T_i$ and $\Sigma_T=\Sigma\bs\bigcup_{i=1}^nN(p_i)$. Then $(\Sigma_T,\al,\be)$ is a Heegaard diagram of $(M_T,\ga_T)$. Though $\cD$ does not exist on $\Sigma_T$, we can regard $\pa\cD$ as a collection of curves on $\Sigma_T$, with the homology class \[[\pa\cD]=\sum_{i=1}^nb_i\cdot [m_i]\in H_1(M_T,\ga_T).\]By \cite[Lemma 7.4]{juhasz2006holomorphic} and the discussion after \cite[Definition 2.11]{ozsvath2004holomorphic}, we have\[PD(\wti{\fs}(\bfx)-\wti{\fs}(\bfy))=[\pa \cD]\in H_1(M_T,\ga_T).\]Since $H_1(M_T;\Z)$ is free and for $i\in\un{n}$, the tangle Seifert surface $S_i$ intersects $m_i$ positively and disjoint from other $m_j$ for $j\in \un{n}\bs\{i\}$, we know $\{[m_i]\}_{i\in\un{n}}$ are linearly independent in $H_1(M_T;\Z)$, which implies $b_i=a_i$ for $i\in\un{n}$. 
\epf

\subsection{Maslov grading}\label{subsec: Maslov grading}
In this subsection, we describe the Maslov grading on $\SFC(M,\ga)=\SFC(\cH)$.

The \emph{Maslov index} $\mu(\cD)$ of a domain $\cD$ is defined in \cite[Definition 5.4]{juhasz2006holomorphic} by the formal dimension of the related moduli space, which is additive under concatenation of domains. It can be computed by the index formula in \cite[Proposition 7.3]{juhasz2008floer} (originally from Lipshitz \cite[Corollary 4.3]{Lipshitz2006cylindrical}). From the index formula, in a nice diagram (or a grid diagram), a positive domain always has a nonnegative Maslov index.

Following \cite[Definition 8.2]{juhasz2006holomorphic}, for two generators $\bfx$ and $\bfy$ with $\fs(\bfx)=\fs(\bfy)\in\spinc(M,\ga)$, there is a relative grading defined by \begin{equation}\label{eq: maslov grading}
    \gr(\bfx,\bfy)=\mu(\cD)\with\cD\in \sD(\bfx,\bfy),
\end{equation}where the existence of $\cD$ is from (\ref{eq: set of domains}). It is usually called the \emph{Maslov grading}, or the \emph{homological grading} since the differential $\pa_{\SFC}$ on $\SFC(\cH)$ shifts it by $-1$. Since $H_2(M;\Z)=0$ in the setup of Construction \ref{cons: Heegaard diagram}, this relative grading is indexed by $\Z$.

Though we do not use it, it is worth mentioning that the spin$^c$ structure and the relative grading of a generator $\bfx$ can be combined to provide an oriented $2$-plane field grading $\xi(\bfx)$ following the idea in \cite{Huang}. Here we also need to fix a vector $v_0$ on $\pa M$ with suture conditions.

\subsection{Grid diagram}\label{subsec: Grid diagram case}
In this subsection, we consider the case of the grid diagram $\bG$ from Construction \ref{cons: grid diagram}. The embedding $\Xi$ in (\ref{eq: embedding}) and Lemma \ref{lem: Heegaard spinc} still hold simply by replacing $\cH$ with $\bG$. Note that the same statement implies a stronger result because we also consider the basepoints in $O$.

The case in (\ref{eq: set of domains}) still holds if $\sD(\bfx,\bfy)$ denotes the set of domains disjoint from $O$ and $X$ and we replace $\fs(\bfx)$ by the relative spin$^c$ structure $\ft(\bfx)\in \un{\spinc}(Y,K)$ from \cite[Equation (6)]{ozsvath2008multivariable}, or equivalently in $\spinc(S^3\bs N(K),\ga_O\cup \ga_X)$, where $\ga_O$ and $\ga_X$ consist of oriented meridians around basepoints in $O$ and $X$, respectively. This is because $H_2(S^3\bs N(K);\Z)=0$ and there is no periodic domain disjoint from $O$ and $X$. Note that this condition does not hold if we replace $K$ by a link $L\subset S^3$. This is the main reason why we only focus on the knot case.

More generally, we consider domains only disjoint from $X$. For $\bfx,\bfy\in \bfS(\bG)$ and 
$\vec{o}=(o_p)_{p\in\un{r}}\in \Z^r$, we write $\sD_{\vec{o}}(\bfx,\bfy)$ for the set of domains $\cD$ from $\bfx$ to $\bfy$. With multiplicities $O_p(\cD)=o_p$ for $p\in\un{r}$. Note that $\un{\spinc}(S^3,K)$ is an affine space over \begin{equation}\label{eq: relative grading}
    H^2(S^3\bs N(K),\pa ( S^3\bs N(K));\Z)\cong H_1(S^3\bs N(K);\Z)\cong \Z\langle [m_K]\rangle,
\end{equation}where $m_K$ is the meridian of $K$. Then from \cite[Equation (4), Lemmas 3.10 and 3.11]{ozsvath2008multivariable} (we set $\bfw=X$ and $\bfz=O$), we have\begin{equation}\label{eq: set of domains over O}
    |\sD_{\vec{o}}(\bfx,\bfy)|=\begin{cases}
        1 & \rmif \ft(\bfx)-\ft(\bfy)=\left(\sum_{p=1}^ro_p\right)\cdot [m_K];\\
        0 & \otherwise.
    \end{cases}
\end{equation}
We also modify Lemma \ref{lem: Heegaard domain} as follows, with essentially the same proof.

\blem\label{lem: Heegaard domain O}
Suppose $\vec{o}=(o_p)_{p\in\un{r}}\in \Z^r$ and $o=\sum_{p=1}^ro_p$. For two generators $\bfx$ and $\bfy$ in $\bfS(\bG)$ with $\ft(\bfx)-\ft(\bfy)=o\cdot [m_K]$, suppose the unique domain $\cD$ in $\sD_{\vec{o}}(\bfx,\bfy)$ is the linear combination\begin{equation}\label{eq: linear combination with o}
    \cD=\sum_{i=1}^{k} b_i\cdot \cD_i+\sum_{p=1}^{r}o_p\cdot \cD_{k+p}\with b_i\in\Z,
\end{equation}where the component $\cD_i$ of $T^2\bs (\al\cup \be)$ for $i\in \un{k}$ corresponds the tangle component $T_i$ and the meridian $m_i$ which are not related to $O$- and $X$- marks. Suppose \[\wti{\fs}_1=\wti{\fs}(\bfx)\aand \wti{\fs}_2=\wti{\fs}(\bfy)\in\spinc(M_T,\ga_T).\]Then we have\[PD(\wti{\fs}_1-\wti{\fs}_2)=\sum_{i=1}^{k} b_i\cdot [m_i]+\sum_{p=1}^{r}o_p\cdot [m_{k+p}].\]
\elem
\bpf
The only difference from the proof of Lemma \ref{lem: Heegaard domain} is that $\{[m_i]\}_{i\in\un{n}}$ are linearly dependent, via the boundaries of some periodic domains covering $O_p$. However, if we specify the coefficients of $[m_{k+p}]$ relating $\{O_p\}_{p\in\un{r}}$, then the homology classes of the rest meridians are linearly independent.
\epf

For the Maslov grading, now the relative grading can be defined for any two generators because of (\ref{eq: set of domains over O}). Note that we always use the domain disjoint from $X$ to define (\ref{eq: maslov grading}), so the term about the multiplicities on $X$ vanishes. The grading indexed by $\un{\spinc}(S^3,K)\cong \Z$ from (\ref{eq: relative grading}) is usually called the \emph{(relative) Alexander grading}. There are several standard ways to lift the relative gradings to absolute gradings (e.g.\, \cite[\S 4.3]{OSS2015grid}, where our Maslov grading is related to $M_{\bX}$ rather than $M_{\bX}$; see also Definition \ref{defn: a grading on generators}), but we do not need them in this section.

\subsection{Restrictions of the differential}\label{subsec:Restrictions from Heegaard diagram main}
In this subsection, we prove Theorems \ref{thm: restriction nice diagram} and \ref{thm: restriction nice diagram}. The proof of Theorem \ref{thm: restriction nice diagram} basically follows from \S \ref{subsec: Restrictions on the differential}. We restate it with more details by specifying the results proved in previous sections.

\bpf[Proof of Theorem \ref{thm: restriction nice diagram}]
By replacing Lemma \ref{lem: grading properties SHI} with Lemma \ref{lem: grading properties SFC} and running the arguments in \S \ref{Generators by disk decomposition} again for $\SFH$, we obtain the same identification in (\ref{eq: BLY identification}) by replacing $\SHI$ with $\SFH$.

Then we consider surface multi-grading on $\iSHI(M_T,\ga_T)$ from Theorem \ref{thm: mixed cube} (\ref{m1}) associated to the tangle Seifert surfaces $\{S_i\}_{i\in\un{k}}$ and the disk surfaces $\{D_j\}_{j\in\un{l}}$. The generators of $\SHI(M_T,\ga_T)$ and $\SFH(M_T,\ga_T)$ under the identification in (\ref{eq: BLY identification}) have the same surface multi-grading and the relative $\Z/2$-grading.

From Remark \ref{rem: preserves grading} and Proposition \ref{prop: mod 2 grading shift}, the differential $\pa_{I,\cH}$ preserves the $\bH_{\un{n}}$-grading and the shifts the $\Z/2$-grading by $1$. Note that $\bH_{\un{n}}$-grading is a quotient of the surface multi-grading. Hence by (\ref{eq: xi equal 2}) or Lemma \ref{lem: Heegaard spinc}, for $\bfx,\bfy\in\bfS(\cH)$, we have $\langle\pa_Ie_\bfx,e_{\bfy}\rangle\neq 0$ only if \[\fs(\bfx)=\cE(\wti{\fs}(\bfx))=\cE(\wti{\fs}(\bfy))=\fs(\bfy)\in \spinc(M,\ga).\]Hence by (\ref{eq: set of domains}), there exists a unique domain from $\bfx$ to $\bfy$. 

By Lemma \ref{lem: Heegaard domain}, the coefficients of the domain $\cD$ are the same as the coefficients of the meridians in (\ref{eq: diff spin c meridians}). Note that for $i\in\un{n}$, the tangle Seifert surface $S_i$ intersects $m_i$ positively and disjoint from other $m_j$ for $j\in \un{n}\bs\{i\}$. Then the difference of the tangle multi-gradings of $\bfx$ and $\bfy$ correspond to twice the coefficients of the meridians, where the factor $2$ comes from our renormalization in Lemma \ref{lem: grading properties SHI}. From Theorem \ref{thm: mixed cube} (\ref{m2}), the differential $\pa _{I,\cH}$ shifts the tangle multi-grading nonpositively and decreases at least one multi-grading. Hence the domain $\cD$ must be a positive domain.

Finally, the case that $\cH$ is a nice diagram follows from the discussion at the end of \S \ref{subsec: Restrictions on the differential}.
\epf
The proof of Theorem \ref{thm: restriction grid diagram} is essentially the same as that of Theorem \ref{thm: restriction nice diagram}. The main difference is to apply the results in \S \ref{subsec: Grid diagram case} and consider the formal variables in Constructions \ref{cons: diff d I} and \ref{cons: grid diagram}. To be clear, we provide more details about the different points as follows. 
\bpf[Proof of Theorem \ref{thm: restriction grid diagram}]
Now we consider surface multi-grading on $\iSHI(M_T,\ga_T)$ from Theorem \ref{thm: mixed cube} (\ref{m1}) associated to the tangle Seifert surfaces $\{S_i\}_{i\in\un{k}}$, the Seifert surface $S_K$ of $K$, and the disk surfaces $\{D_j\}_{j\in\un{l}}$.

Recall from the beginning of \S \ref{subsec: summary homology}, we set the surface multi-grading of $U_p\in\cR_r$ to be $-f_i$. Also recall from Construction \ref{cons: grid diagram} that we fix $P=\un{k}\subset \un{n}$ and shift the subscripts of $U_p$ variables by $k$. 

From Remark \ref{rem: preserves grading}, the differential $\pa_{I,\bG}=\pa_{P,U}$ preserves the $\bH_P$-grading. Hence if $\langle \pa_{I,\bG}\bfx,U^{\vec{o}}\cdot \bfy\rangle\neq 0$ for $\vec{o}=(o_p)_{p\in \un{r}}\in\Z^r$, the difference of the surface multi-gradings of $\bfx$ and $\bfy$ is \[\sum_{p=1}^ro_p\cdot f_{p}.\]

Then from the general case in Lemma \ref{lem: Heegaard spinc}, we have\[\ft(\bfx)-\ft(\bfy)=\cE_P(\wti{\fs}(\bfx))-\cE_P(\wti{\fs}(\bfy))=\cE_P(\sum_{i=1}^ro_p\cdot PD([m_{k+p}]))=\sum_{i=1}^ro_p\cdot [m_K]\]where the last equality follows from the fact that $m_{k+p}$ is the meridian of $O_p$.

Then from (\ref{eq: set of domains over O}), there exists a unique domain $\cD$ from $\bfx$ to $\bfy$ such that the multiplicities $O_p(\cD)$ on $O_p$ is $o_p$ for $p\in\un{r}$. By a similar argument as in the proof of Theorem \ref{thm: restriction nice diagram}, but replacing Lemma \ref{lem: Heegaard domain} with Lemma \ref{lem: Heegaard domain O}, we obtain that $\cH$ is a positive domain with an odd Maslov index.

Finally, the decomposition $\pa_{I,\bG}=\sum_{i\ge 0}\pa_{2i+1}^U$ could be an infinite sum because there are infinite generators over $\C$ and infinite nontrivial Maslov grading summands.
\epf

\section{Computations of the first differential}\label{sec: computations of the first differential}

\subsection{Summary}\label{subsec: d1 summary}

In this section, we use Theorem \ref{thm: compute homology} to compute the first differential in the decomposition (\ref{eq: decomposition odd maslov main}). Moreover, we prove a result for some cross region using Theorem \ref{thm: compute homology 2}, which will be used in the next section. The main results of this section is the following.

\bthm\label{thm: d1 differential nice}
In the setup of Theorem \ref{thm: restriction nice diagram}, suppose all entries of $\vec{n}\in\Z^n$ is large enough. If for $\bfx,\bfy\in \bfS(\cH)$, there exists a positive domain $\cD$ from $\bfx$ to $\bfy$ with $\mu(\cD)=1$, then $\langle \pa_1 e_\bfx,e_\bfy\rangle\neq 0$, where $\pa_1$ is the first differential in the decomposition of $\pa_{I,\cH}=\sum_{i=0}^N\pa_{2i+1}$.
\ethm
\bdefn\label{defn: orderly large enough}
We call $\vec{n}=(n_1,\ldots,n_r)\in \Z^r$ is \emph{orderly large enough} if $n_1$ is large enough, $n_2$ is large enough with respect to $n_1$, and so on.
\edefn
\bthm\label{thm: d1 differential grid}
In the setup of Theorem \ref{thm: restriction grid diagram}, suppose $(n_{k+i})_{i\in\un{r}}\in \Z^r$ is orderly large enough and suppose $\{n_i\}_{i\in \un{k}}\in \Z^k$ are large enough with respect to all $\{n_{k+i}\}_{i\in\un{r}}$. If for $\bfx,\bfy\in \bfS(\bG)$, there exists a positive domain $\cD$ from $\bfx$ to $\bfy$ with $\mu(\cD)=1$, multiplicity $o_p$ on $O_p$, and multiplicity zero on $X$-marks, then $\langle \pa_1^U e_\bfx,U^{\vec{o}}e_\bfy\rangle\neq 0$, where $\pa_1^U$ is the first differential in the decomposition of $\pa_{I,\bG}=\sum_{i\ge 0}\pa_{2i+1}^U$. 

Furthermore, suppose $r=|\al|=|\be|>2$ and suppose the difference of $\bfx$ and $\bfy$ are the four corner points of the component of $T^2\bs(\al\cup \be)$ related to an $X$-mark. Suppose $\cD_h$ and $\cD_v$ are the horizontal and vertical rectangles from $\bfx$ to $\bfy$, covering $O_p$ and $O_q$ once, respectively. Then the corresponding coefficients satisfy\begin{equation}\label{eq: cross rule}
    \langle \pa_1^U e_\bfx,U_pe_\bfy\rangle=-\langle \pa_1^U e_\bfx,U_qe_\bfy\rangle.
\end{equation}
\ethm

\subsection{Bigon and rectangle}\label{subsec: bigon and rectangle}
Following \S \ref{subsec: Computation of the first differential} and Theorem \ref{thm: compute homology}, the proof of Theorem \ref{thm: d1 differential nice} reduces the computation of $\iSHI(M_\cD^\p,\ga_\cD^\p)=0$ for $(M_\cD^\p,\ga_\cD^\p)$ defined after (\ref{eq: M D}). To be clear, we describe the setup and then $(M_\cD^\p,\ga_\cD^\p)$ more carefully as follows.

From Construction \ref{cons: Heegaard diagram}, suppose $\cH=(\Sigma,\al,\be)$ with $|\al|=|\be|=r$ is a nice Heegaard diagram of $(M,\ga)$ and $T=\bigcup_{i=1}^n p_i\times I$ is a vertical tangle in $(M,\ga)$ such that $\Sigma\bs\{p_i\}_{i\in\un{n}}$ deformation retracts to $\al\cup \be$. Let \[(M_T,\ga_T)=(M\bs \inr N(T),\ga\cup\bigcup_{i=1}^nm_i),\]where $m_i$ is the oriented meridian of $T_i$. Let $\{q_j\}_{j\in\un{l}}$ be the intersection points between $\alpha$ and $\beta$ and let $\{D_j\}_{j\in\un{l}}$ be the corresponding disk. We have the following.
\begin{itemize}
	\item The complement of all disks
	$M_T \bs\bigcup_{j=1}^l D_j$ is the disjoint union of $2r$ many $3$-balls related to $\alpha$ handles and $\beta$-handles. 
	\item For $j\in\un{l}$, the geometric intersection number if $|D_j\cap \ga_T| = 4$.
\end{itemize}

Suppose $\cD$ is a positive domain from $\bfx$ to $\bfy$ with $\mu(\cD)=1$. Since $H_2(M;\Z)=0$ by assumption, there is no periodic domain and (\ref{eq: set of domains}) implies that $\cD$ is the unique domain from $\bfx$ to $\bfy$. From \cite[Theorems 3.3]{SW2010nice}, it must be either an embedded empty bigon, or an embedded empty rectangle. 

From now on, we fix $\bfx,\bfy,\cD$. We write \begin{equation}\label{eq: P D}
    P_{\cD}=\{i\in\un{n}\mid p_i\in \cD\}\aand \ov{P}_{\cD}=\{i\in\un{n}\mid p_i\notin \cD\},
\end{equation}
\begin{equation}\label{eq: Q D}
    Q_{\cD}=\{j\in\un{l}\mid q_j\in \cD\}\aand \ov{Q}_{\cD}=\{j\in\un{l}\mid q_j\notin\cD\}.
\end{equation}Note that some points in $Q_\cD$ may be on $\pa \cD$. Also, we write \begin{equation}\label{eq: T D}
    T_{\cD}=\bigcup_{i\in P_\cD}T_i\aand (M_\cD,\ga_\cD)=(M_{T_\cD},\ga_{T_\cD})
\end{equation}from (\ref{eq: M P}).

Suppose $(M_T^\p,\ga_T^\p)$ and $(M_\cD^\p,\ga_\cD^\p)$ are obtained from $(M_T,\ga_T)$ and $(M_\cD,\ga_\cD)$ by decomposing along disks $\{D_j\}_{j\in\un{Q}_\cD}$ with orientations from the common disk multi-gradings of $\bfx$ and $\bfy$.

For $M_\cD^\p$, there is a natural handle decomposition: the $0$-handles are $3$-balls related to $\alpha$ and $\beta$ curves; the $1$-handles corresponds to disks $D_j$ for $j\in Q_\cD$; the $2$-handles are attached along the meridians $m_i$ for $i\in P_\cD$. 

Note that $(M_{\cD}^\p,\ga_{\cD}^\p)$ may be disconnected and contain some trivial components: if there is an $\alpha$ curve disjoint from $\cD$, then $(M_{\cD}^\p,\ga_{\cD}^\p)$ contains a corresponding component of $3$-ball with a connected suture on its boundary. From Lemmas \ref{lem: disjoint union} and \ref{lem: SHI balls}, we can drop those components from $(M_{\cD}^\p,\ga_{\cD}^\p)$ and assume that $0$-handles of $M_{\cD}^\p$ only involves $3$-balls that are from $\al$ and $\be$ curves intersecting $\cD$. As a corollary to the handle decomposition of $M_{\cD}^\p$, we conclude that
\begin{equation}\label{eq: Euler Char}
	\chi(\partial M_{\cD}^\p) = 2\cdot \left(\#(\alpha~\mathrm{curves}\text{ in }\cD)+\#(\beta~\mathrm{curves}\text{ in }\cD)-| Q_\cD| + | P_\cD|\right)
\end{equation}

\begin{figure}[htbp]
	\begin{overpic}[width=0.8\textwidth]{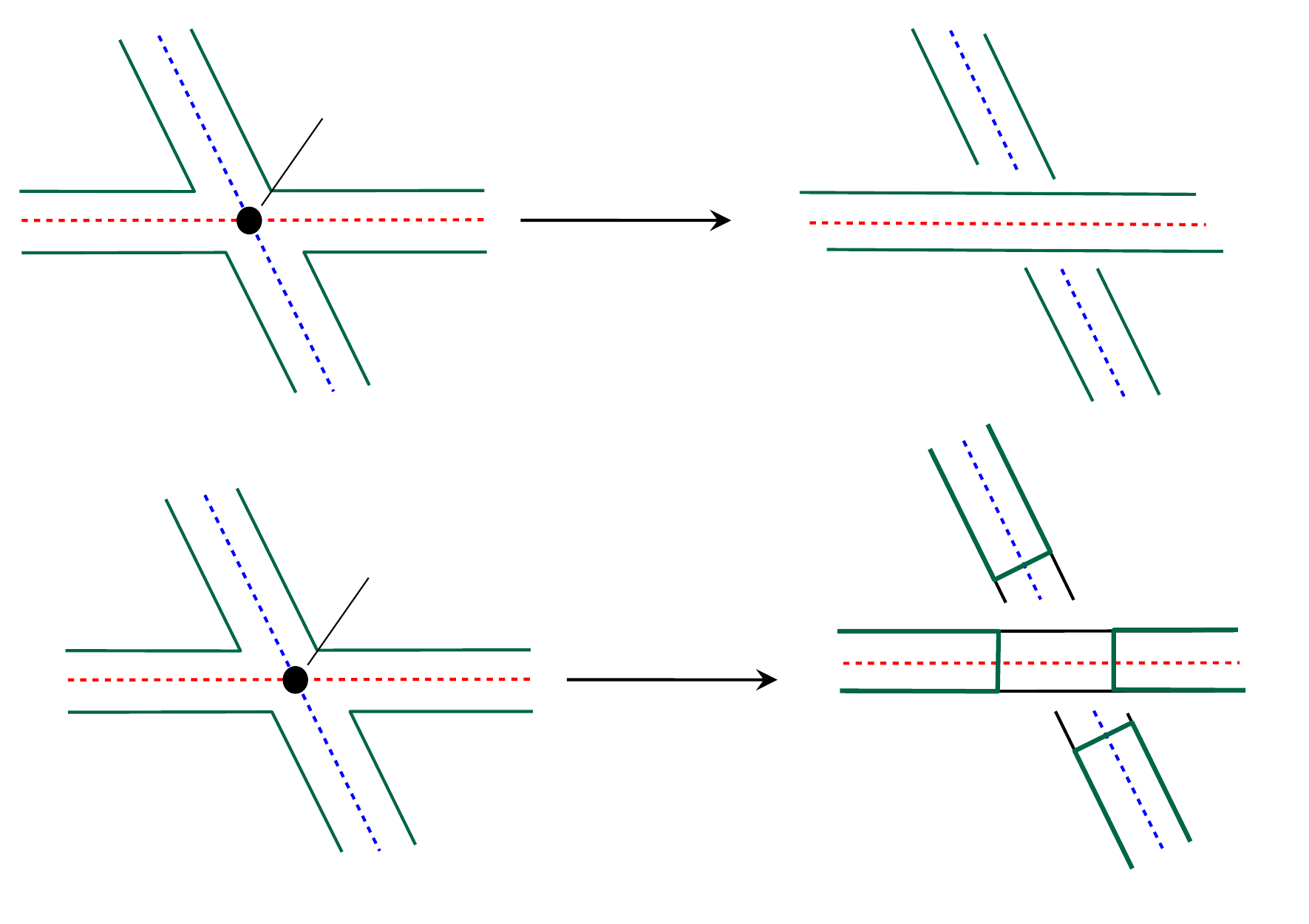}
		\put (19,62) {$q_j$ with $j\in\ov{Q}_\cD$, not in $\bfx$ or $\bfy$}
		\put (41,55) {Decompose}
		\put (43,51) {along $D_j$}
		\put (11,69) {$\alpha$}
		\put (14,34) {$\alpha$}
		\put (-1,53) {$\beta$}
		\put (2,18) {$\beta$}
		
		\put (23,28) {$q_j$ with $j\in\ov{Q}_\cD$, in $\bfx$ and $\bfy$}
		\put (44,20) {Decompose}
		\put (46,16) {along $D_j$}
	\end{overpic}
	\caption{Green curves are local pictures of the suture. The left is $\ga_T$ and the right is $\ga_{\cD}^\p$. Note on the right the stripes are neighborhoods of $\alpha$ and $\beta$ curves on the $0$-handles. The decomposition along $D_j$ reverses a $1$-handle attachment and splits the two $0$-handles apart.}\label{fig: decompose along D_q}
\end{figure}
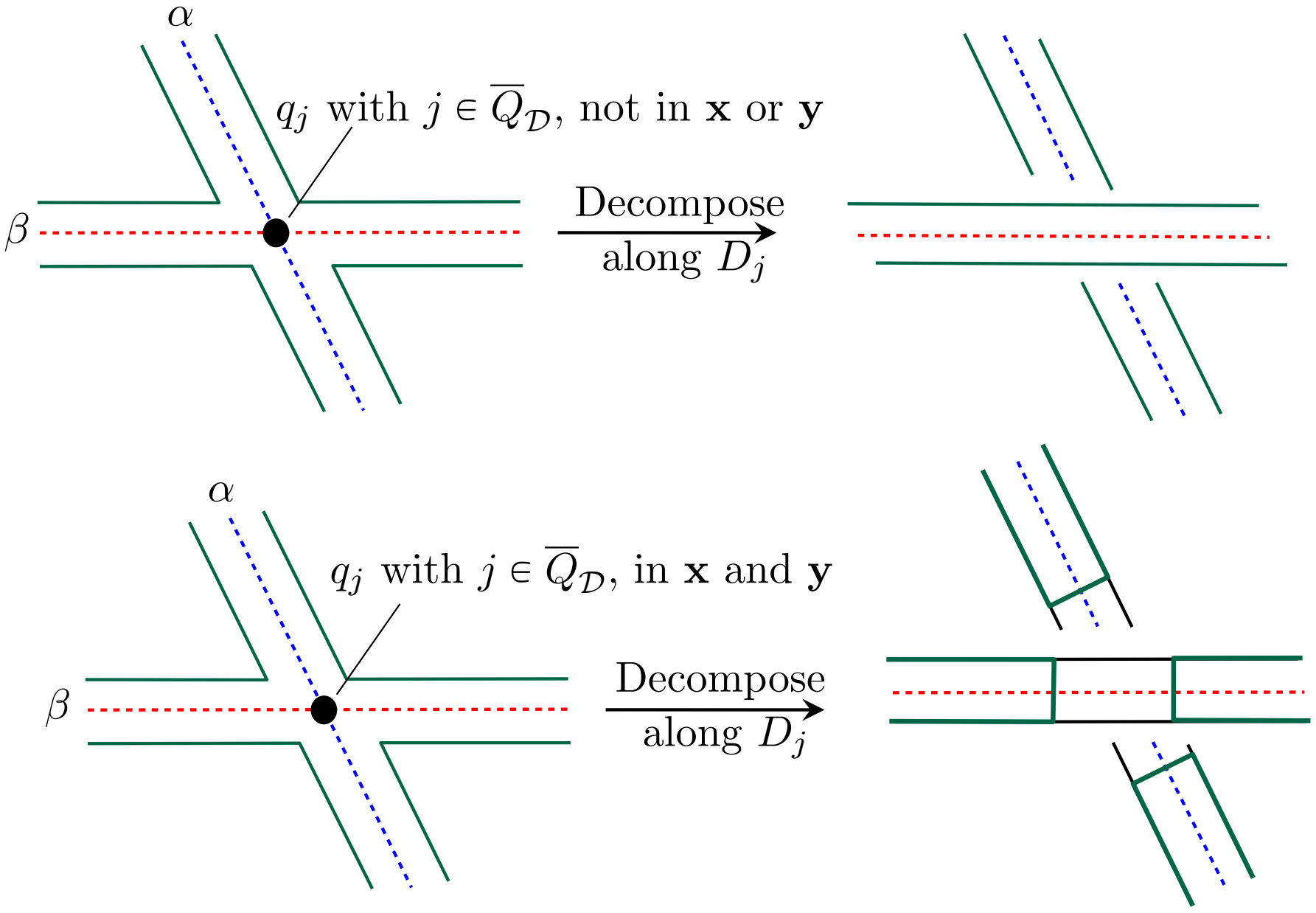

Next, we will describe the suture $\ga_{\cD}^\p$. Note that the suture $\ga_T$ can be viewed as
\[
\ga_T = \partial N(\al\cup \be)\subset \Sigma_T.
\]
To obtain $\ga_{\cD}^\p$, we need to change the suture according to the disk decomposition and filling. The filling part is easy, that is to simply drop the corresponding suture component contained in $\cD$. The disk decomposition should refer to \cite[Figure 9]{BLY2020}. For an intersection point $q_j$ with $j\in\ov{Q}_\cD$, note $q_j$ is in $\bfx$ if and only if $q_j$ is in $\bfy$. We change the suture from $\ga_T$ to $\ga_{\cD}^\p$ as in Figure \ref{fig: decompose along D_q}.

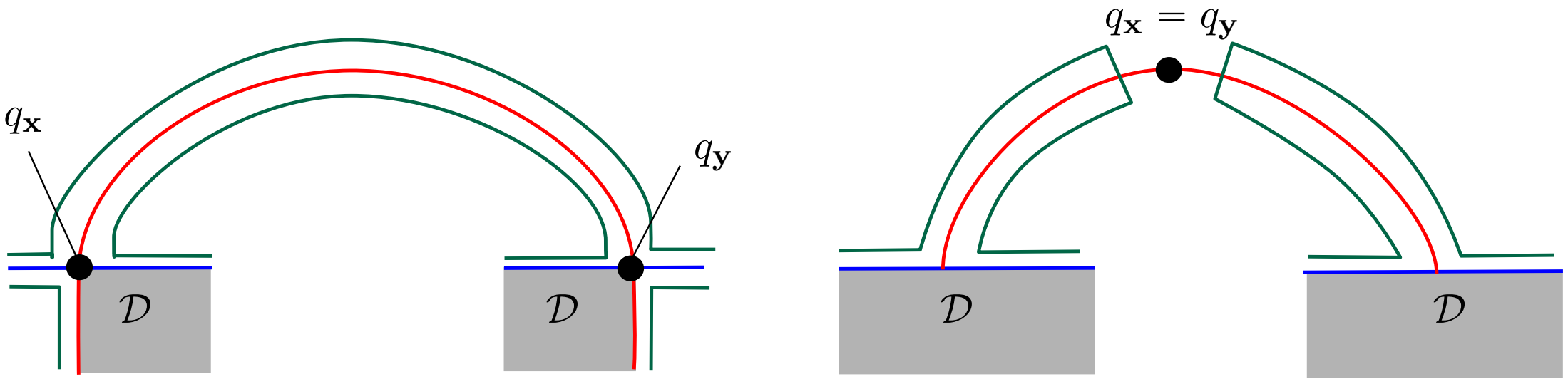
\begin{figure}[htbp]
	\begin{overpic}[width=\textwidth]{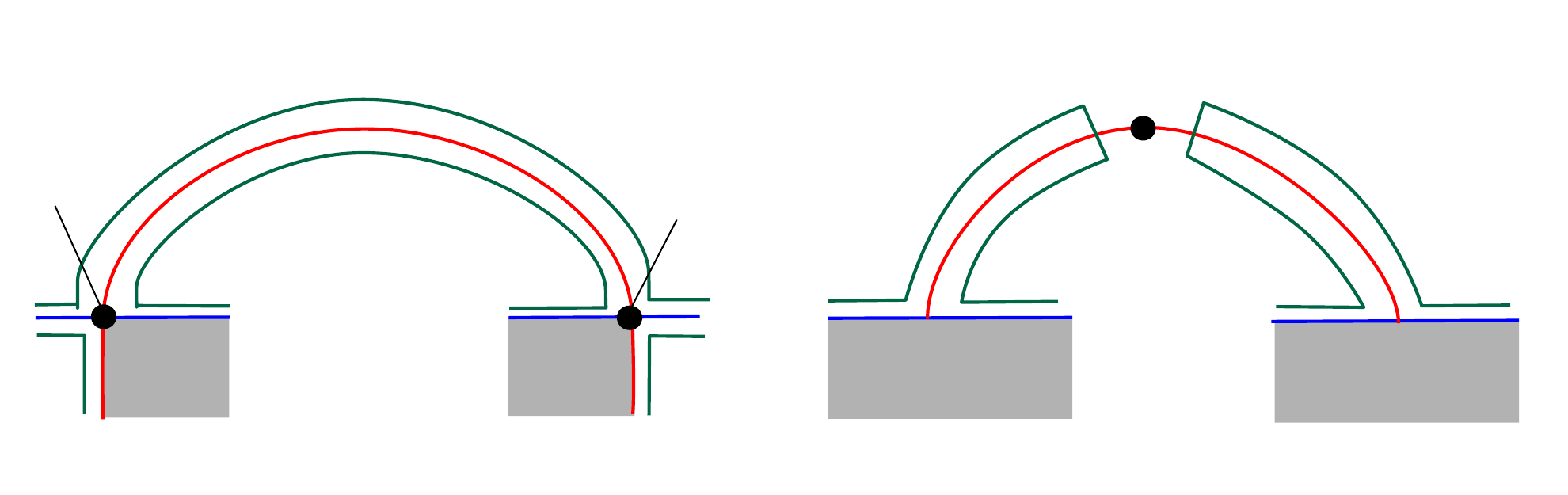}
		\put (2,20) {$q_{\bfx}$}
		\put (44,18) {$q_{\bfy}$}
		\put (69,26) {$q_{\bfx} = q_{\bfy}$}
		\put (9,8) {$\cD$}
		\put (35,8) {$\cD$}
		\put (59,8) {$\cD$}
		\put (89,8) {$\cD$}
	\end{overpic}
	\caption{The red curve is the $\alpha$ curve, and the blue one is the $\beta$ curve. The green curve is the suture $\ga_{\cD}^\p$. Left: The case when $\alpha$ co-bounds $\cD$. Right: The case when $\alpha$ does not co-bound $\cD$.}\label{fig: suture near alpha}
\end{figure}

Note that from the definition of the generators of $\SFC(\cH)$, on any fixed $\al$ curve $\al_s$, there is exactly one intersection point $q_{\bfx}\in\al_s$ that is in $\bfx$ and exactly one intersection point $q_{\bfy}\in\al_s$ that is in $\bfy$. Hence we have the following description of $\ga_{\cD}^\p$.
\begin{itemize}
	\item If $\al_s$ co-bounds the domain $\cD$,  then we know that $q_{\bfx},q_{\bfy}\in \cD$. Hence the suture in $N(\al_s)\bs\cD$ is depicted as in the left picture of Figure \ref{fig: suture near alpha}
	\item If $\al_s\cap \cD\neq\varnothing$ but $\al_s$ does not bound $\cD$, we have $q_{\bfx}=q_{\bfy}\notin \cD$. Hence the suture in $N(\al_s)\bs \cD$ is depicted as in the right picture of Figure \ref{fig: suture near alpha}.
\end{itemize}
We have similar descriptions for any fixed $\beta$ curve $\be_t$ as well.

Now we do model calculations for bigons and rectangles.

\begin{figure}[htbp]
	\begin{overpic}[width=\textwidth]{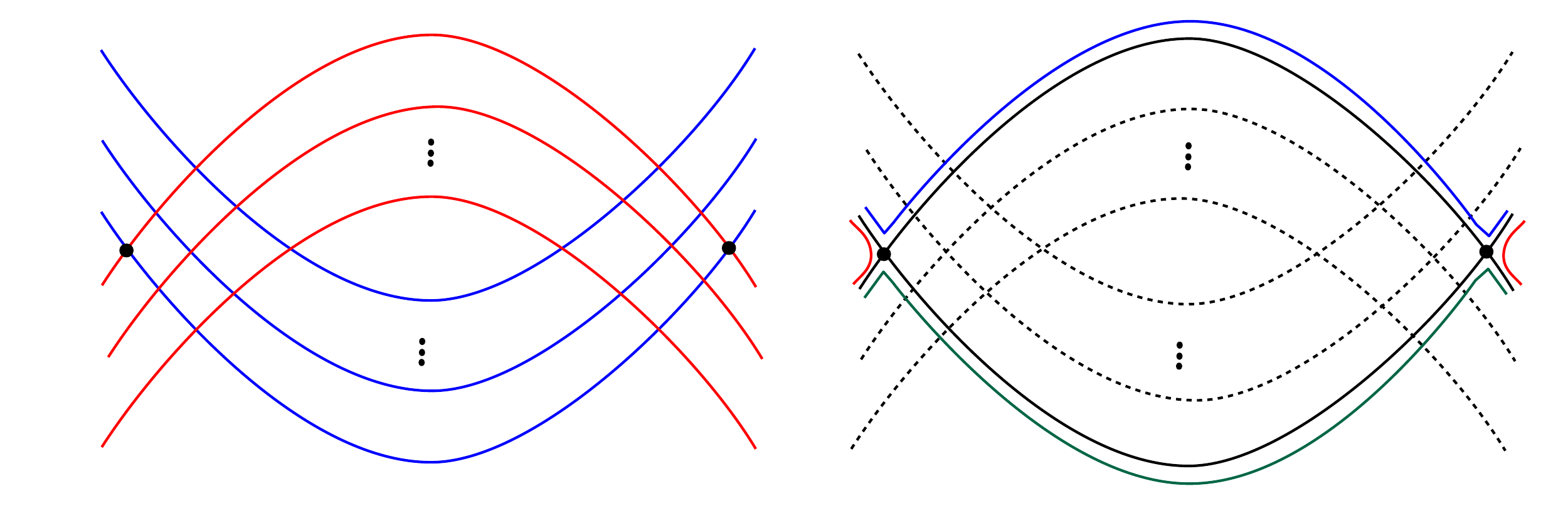}
		\put (5,17) {$x$}
		\put (47.5,17) {$y$}
		\put (48.5,19.5) {$\beta_1$}
		\put (48.5,24) {$\beta_2$}
		\put (48.5,30) {$\beta_b$}
		
		\put (48.5,14) {$\alpha_1$}
		\put (48.5,10) {$\alpha_2$}
		\put (48.5,4) {$\alpha_a$}
		
		\end{overpic}
	\caption{The case when $\cD$ is an embedded empty bigon. The red curves are the $\alpha$ curves, and the blue ones are the $\beta$ curves. Left: General case of a bigon. Right: The black curves are $\alpha$ curves and $\beta$ curves. The solid ones co-bound $\cD$ and the other ones are dashed. Three components of the suture $\ga_1$ are depicted in red, blue, and green.}\label{fig: bigon}
\end{figure}
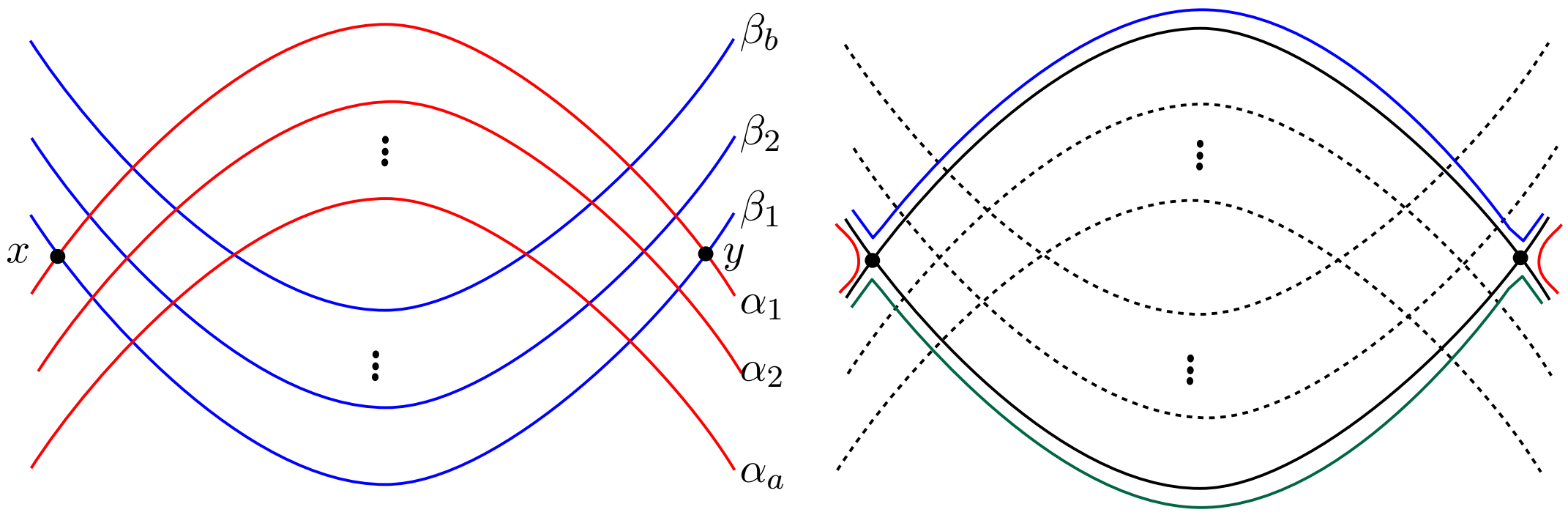

\blem[Bigon]\label{lem: bigon}
If $\cD$ is an embedded empty bigon as in Figure \ref{fig: bigon}, then $\iSHI(M_{\cD}^\p,\ga_{\cD}^\p) = 0$.
\elem

\bpf
Assume that there are $a$ many $\alpha$ curves and $b$ many $\beta$ curves in $\cD$. It is straightforward to count that
\[
| Q_\cD| = 2ab \aand | P_\cD| = 2ab - a - b + 1.
\] 
As a result, (\ref{eq: Euler Char}) implies that
\[
\chi(\pa M_{\cD}^\p) = 2.
\]Note that we already drop the trivial components of $(M_{\cD}^\p,\ga_{\cD}^\p)$.

First, we prove that $\partial M_{\cD}^\p$ is connected, and hence $\partial M_{\cD}^\p \cong S^2$ by the Euler characteristic.

Let $M_1$ be the union of $0$- and $1$-handles as in the natural handle decomposition of $M_{\cD}^\p$ and let $\ga_1$ be the union of $\ga_\cD^\p$ and the meridians of tangles in $\cD$. Hence to show that $\partial M_{\cD}^\p$ is connected, it is equivalent to show that all the attaching curves of the $2$-handles are linearly independent in $H_1(\partial M_1;\Z)$. Note there is a non-trivial pairing (we work with $\F_2$ to avoid sign ambiguity)
\[
I:H_2(M_1,\partial M_1;\F_2)\times H_1(M_1;\F_2)\to \F_2.
\]

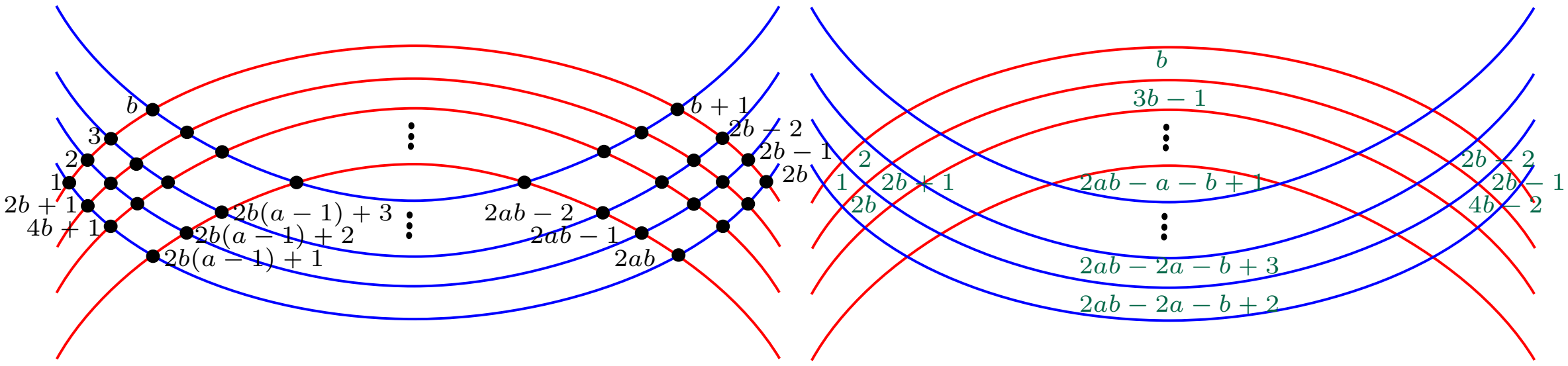
\begin{figure}[htbp]
	\begin{overpic}[width=\textwidth]{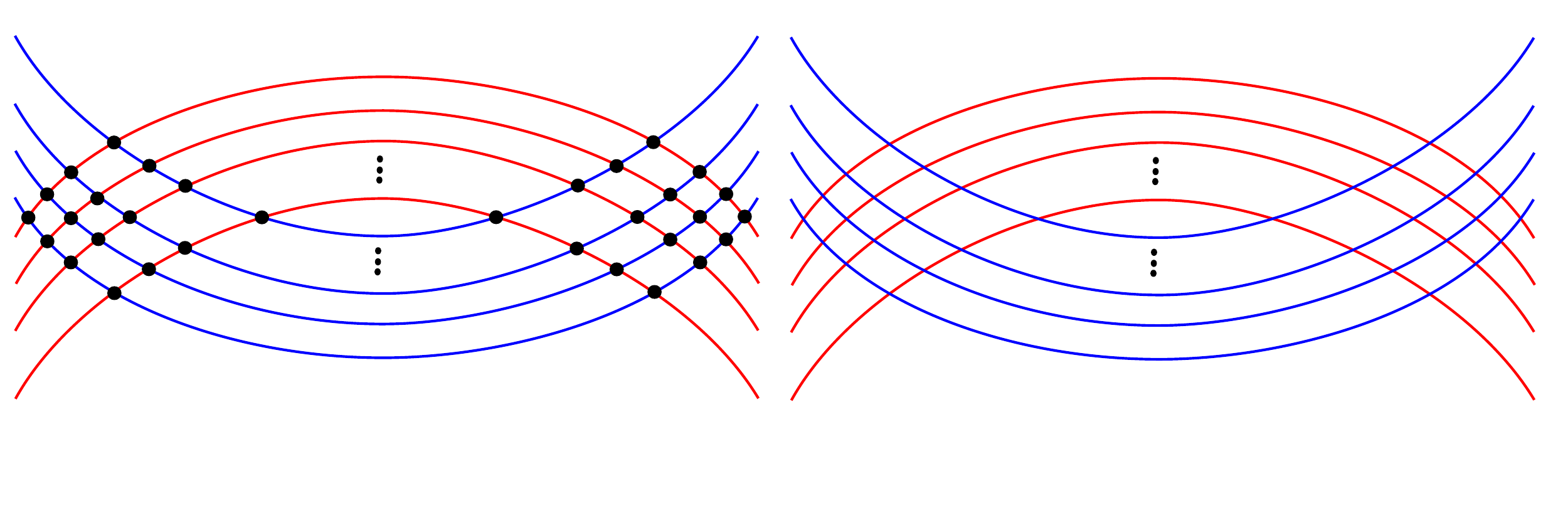}
		\put (0.5,19) {\tiny $1$}
		\put (1.5,20.5) {\tiny $2$}
		\put (3,22) {\tiny $3$}
		\put (5.5,24) {\tiny $b$}
		\put (42.5,24) {\tiny $b+1$}
		\put (45,22.5) {\tiny $2b-2$}
		\put (47,21) {\tiny $2b-1$}
		\put (48.5,19.5) {\tiny $2b$}
		\put (8,14) {\tiny $2b(a-1)+1$}
		\put (10,15.5) {\tiny $2b(a-1)+2$}
		\put (12.5,17) {\tiny $2b(a-1)+3$}
		\put (29,17) {\tiny $2ab-2$}
		\put (32,15.5) {\tiny $2ab-1$}
		\put (37.5,14) {\tiny $2ab$}
		
		\put (-2.5,17.5) {\tiny $2b+1$}
		\put (-1,16) {\tiny $4b+1$}
		
		\put (52, 19) {\tiny \color{lygreen} $1$}
		\put (53.5, 20.5) {\tiny \color{lygreen} $2$}
		\put (73, 27) {\tiny \color{lygreen} $b$}
		\put (71.5, 24.5) {\tiny \color{lygreen} $3b-1$}
		\put (93, 20.5) {\tiny \color{lygreen} $2b-2$}
		\put (95, 19) {\tiny \color{lygreen} $2b-1$}
		\put (53, 17.5) {\tiny \color{lygreen} $2b$}
		\put (55, 19) {\tiny \color{lygreen} $2b+1$}
		\put (93.5, 17.5) {\tiny \color{lygreen} $4b-2$}
		\put (68, 11) {\tiny \color{lygreen} $2ab-2a-b+2$}
		\put (68, 13.5) {\tiny \color{lygreen} $2ab-2a-b+3$}
		\put (68, 19) {\tiny \color{lygreen} $2ab-a-b+1$}
		
	\end{overpic}
	\caption{The $\alpha$ curves are drawn in red and $\beta$ curves are drawn in blue. Left: The intersection between $\alpha$ and $\beta$ curves are labeled by $j$ for $j\in[1,2ab]$ in black. Right: the meridians are labeled by $i$ for $i\in[1,2ab-a-b+1]$ in green.}\label{fig: bigon labels}
\end{figure}

We use this pairing to prove the linearly independence by considering disks $D_j$ for $j\in Q_{\cD}$ and meridians $m_i$ for $i\in P_{\cD}$ as in Figure \ref{fig: bigon labels}. In the following three steps, we will show that for $i\in[1,2ab-a-b-1]$ there exists $\epsilon_i\in H_2(M_1,\partial M_1;\Z/2)$ such that
\begin{equation}\label{eq: dual basis}
	I(\epsilon_i,[m_{i^\p}]) = \begin{cases}
	    1 & i = i^\p;\\
             0 & i\neq i^\p.
	\end{cases}
\end{equation}

{\bf Step 1}. We construct $\epsilon_i$ for $i\in[1,2b-1]$ by induction. For $i=1$, we simply take
\[
\epsilon_1 = [D_1]
\]
as the disk $D_1$ intersects $m_1$ once and is disjoint from all other meridians. Assume we have constructed $\epsilon_l$. To construct $\epsilon_{l+1}$, observe that 
\[
|D_{l+1}\cap m_{l}| = |D_{l+1}\cap m_{l+1}| = 1 \aand |D_{l+1}\cap\mu_{i^\p}| = 0 \text{ for all other } i^\p.
\]
Hence we take $\epsilon_{l+1} = \epsilon_l + [D_{l+1}]$.

{\bf Step 2}. We construct $\epsilon_i$, where $i=1+(2b-1)\cdot k$ for $k\in[0,a-1]$, by induction. For $k=0$, $i=1$, we already constructed $\epsilon_1$ in Step 1. Now assume that $\epsilon_{1+(2b-1)l}$ has been constructed. To construct $\epsilon_{1+(2b-1)(l+1)}$, observe that
\[
|D_{1+2b\cdot (l+1)}\cap m_{1+(2b-1)l}| = |D_{1+2b\cdot (l+1)}\cap m_{1+(2b-1){l+1}}| = 1 \aand \]\[|D_{1+2b\cdot (l+1)}\cap m_{i^\p}| = 0 \text{ for all other } i^\p.
\]
Hence we take $\epsilon_{1+(2b-1)(l+1)} = \epsilon_{1+(2b-1)l} + [D_{1+(2b-1)(l+1)}]$.

{\bf Step 3}. We construct $\epsilon_j$ for a general $i$. We write $i = (2b-1)\cdot r + s$ for $r\in[0,a-1]$ and $s\in[1,2b-1]$, by induction.\footnote{Note when $r= a-1$ we indeed have $s\in[1,b-1]$ instead. But this does not affect the construction.} We use induction and the starting case $r = 0$ and $s = 1$ has been done in previous steps. To perform induction, it suffices to construct $\epsilon_{(2b-1)\cdot r + s}$ from $\epsilon_{(2b-1) \cdot (r-1) + s}$, $\epsilon_{(2b-1)\cdot r + (s-1)}$, and $\epsilon_{(2b-1)\cdot (r-1) + (s-1)}$. To do this, observe that we have a disk $D_{2b\cdot r + s}$ such that
\[
|D_{2b\cdot r + s} \cap m_{{(2b-1)\cdot u + v}}| = 1
\]
for $u\in\{r-1,r\}$ and $v\in\{s-1,s\}$ and
\[
|D_{2b\cdot r + s} \cap m_{i^\p}| = 0
\]
for all other $i^\p$. As a result, we take
\[
\epsilon_{(2b-1)\cdot r + s} = \epsilon_{(2b-1) \cdot (r-1) + s} + \epsilon_{(2b-1)\cdot r + (s-1)} + \epsilon_{(2b-1)\cdot (r-1) + (s-1)} + [D_{2n\cdot r + s}].
\]



On the other hand, from Figure \ref{fig: bigon} and the construction of $\ga_{\cD}^\p$, we know it has three components. Hence by Lemma \ref{lem: not taut} and Remark \ref{rem: compressible surface}, we conclude the desired vanishing result.
\epf

\begin{figure}[htbp]
	\begin{overpic}[width=\textwidth]{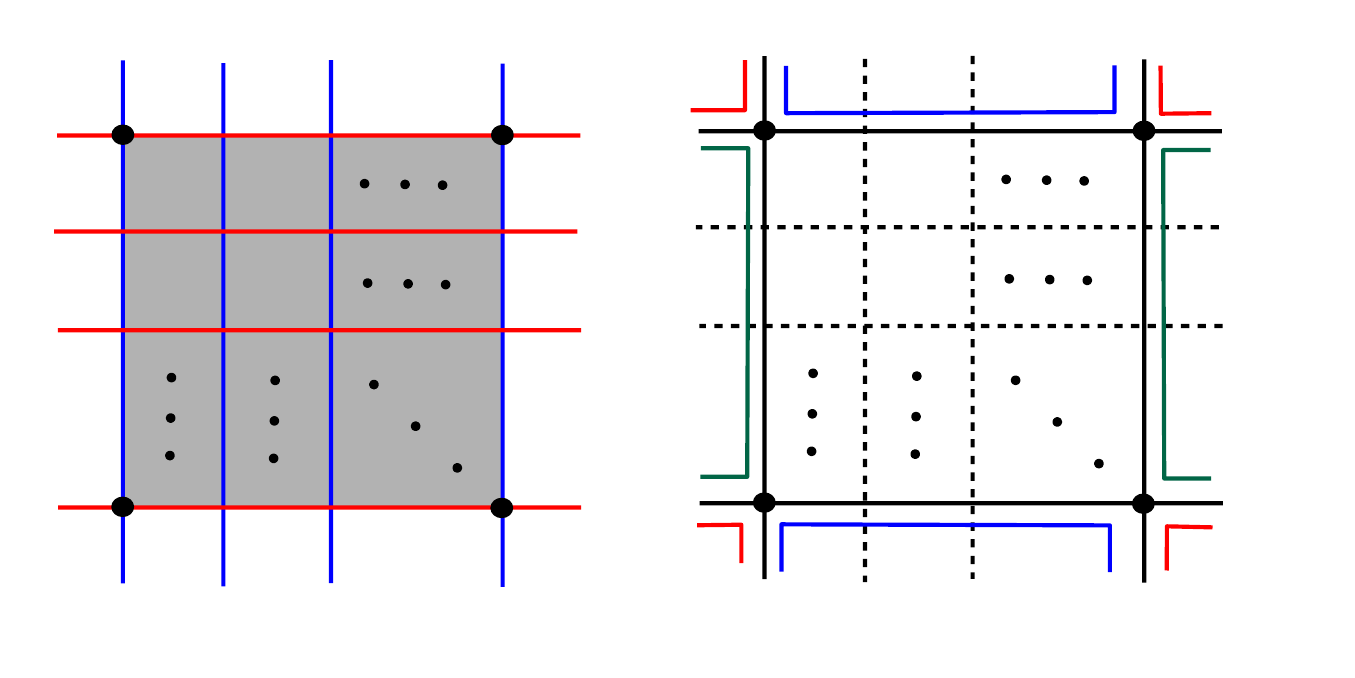}
		\put (7,41) {$y$}
		\put (38,41) {$x$}
		\put (38,11) {$y$}
		\put (7,11) {$x$}
	\end{overpic}
	\caption{The case when $\cD$ is an embedded empty rectangle. Left: The $\al$ curves are drawn
in red and $\be$ curves are drawn in blue. The domain $\cD$ is drawn as the shaded region. Right: The $\alpha$ and $\beta$ curves are drawn in black. The ones co-bounding $\cD$ are solid and the rest are dashed. The three components of the sutures $\ga_{\cD}^\p$ are drawn in red, blue, and green.}\label{fig: rectangle}
\end{figure}
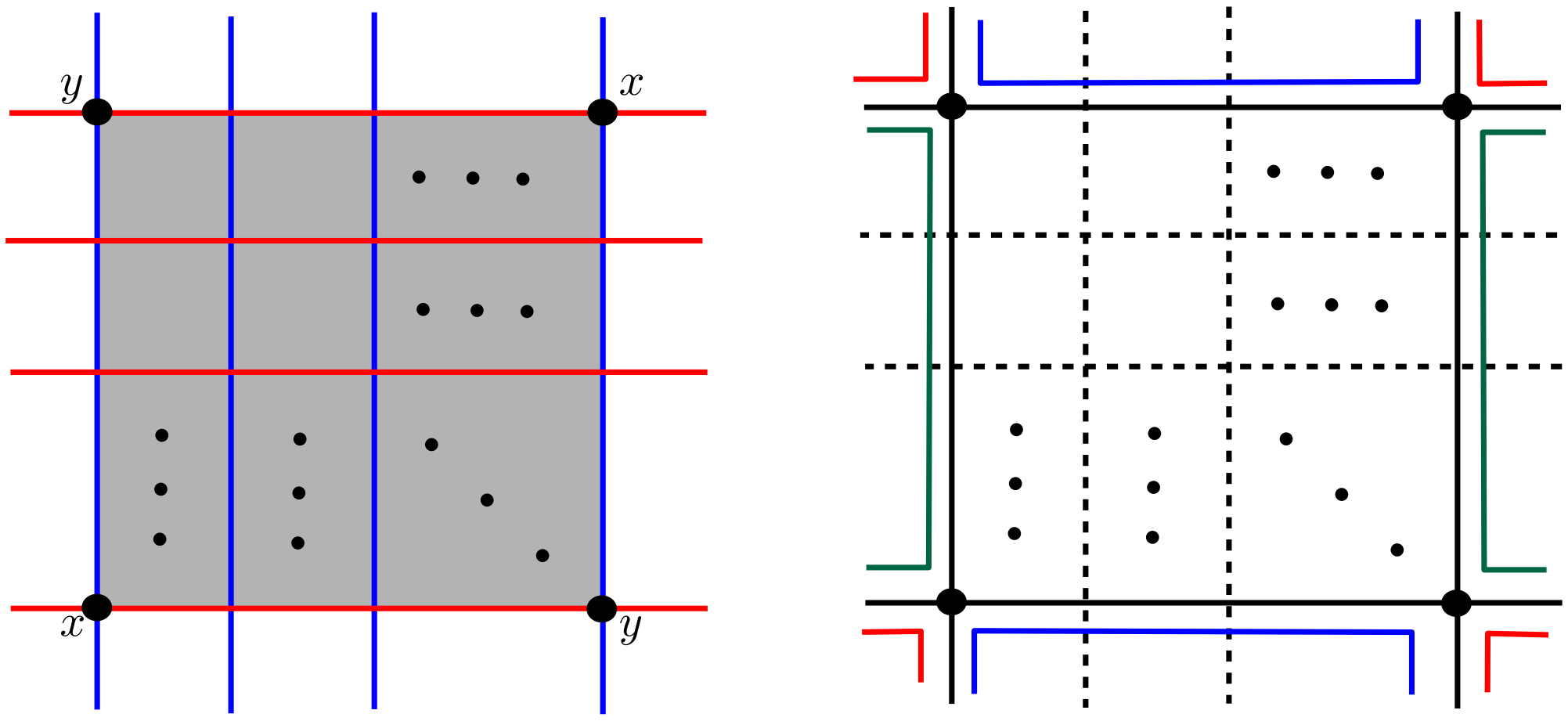

\blem[Rectangle]\label{lem: rectangle}
If $\cD$ is an embedded empty rectangle as in Figure \ref{fig: rectangle}, then $\iSHI(M_{\cD}^\p,\ga_{\cD}^\p) = 0$.
\elem

\bpf
Assume that there are $a$ many $\alpha$ curves and $b$ many $\beta$ curves. It is straightforward to count that
\[
| Q_\cD| = ab \aand | P_\cD| = (a-1)(b-1).
\] 
As a result, (\ref{eq: Euler Char}) implies that
\[
\chi(\pa M_{\cD}^\p) = 2.
\]
A similar argument as in the proof of Lemma \ref{lem: bigon} applies here to show that $\partial M_{\cD}^\p$ is connected and hence must be a $2$-sphere. Again $\ga_{\cD}^\p$ has three components as in Figure \ref{fig: rectangle} and hence we conclude the vanishing result by Lemma \ref{lem: not taut} and Remark \ref{rem: compressible surface}.
\epf
\subsection{Cross region}\label{subsec: cross region}
In this subsection, we consider the model calculation for cross regions and finishes the proof of Theorem \ref{thm: d1 differential grid}.

For the equation (\ref{eq: cross rule}), we replace $\cD$ by $\cD_h+\cD_v$ in (\ref{eq: P D}), (\ref{eq: Q D}), and (\ref{eq: T D}) and use $hv$ for the subscripts. In particular, we write \begin{equation*}\label{eq: fix P for D h D v}
    P_{hv}=\{i\in\un{n}\mid p_i\in \cD_h~\mathrm{or}~\cD_v\},~T_{hv}=\bigcup_{i\in P_{hv}}T_i,\aand(M_{hv},\ga_{hv})=(M_{T_{hv}},\ga_{T_{hv}}).
\end{equation*}Let $(M_T^\p,\ga_T^\p)$ and $(M_{hv}^\p,\ga_{hv}^\p)$ be obtained by decomposing along all disks disjoint from $\cD_h$ and $\cD_v$. A similar argument as in \S \ref{subsec: Computation of the first differential} shows that \[\dim \iSHI(M_{hv}^\p,\ga_{hv}^\p)=2,\]which exactly comes from the generators $\bfx$ and $\bfy$. Then (\ref{eq: cross rule}) follows from Theorem \ref{thm: compute homology} and the following lemma.

\blem[Cross region]\label{lem: cross region}
We have $\dim \iSHI(M_{hv}^\p,\ga_{hv}^\p)=2$.
\elem

\begin{figure}[htbp]
	\begin{overpic}[width=\textwidth]{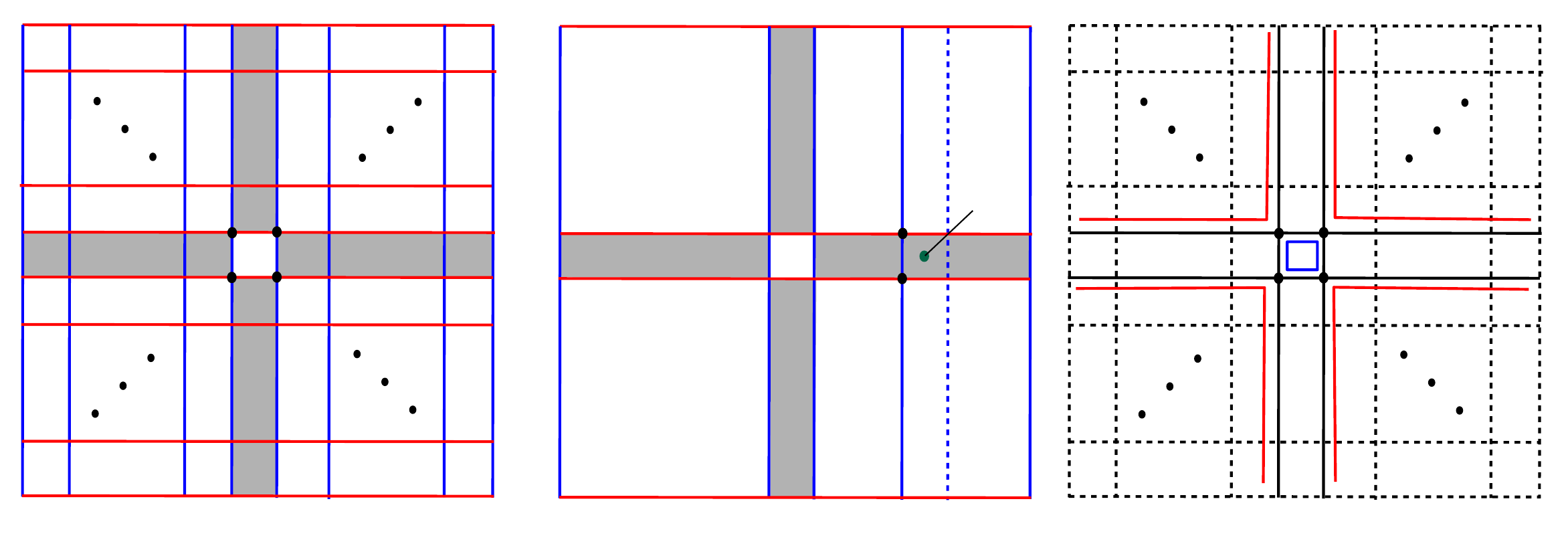}
		\put (13.2,21.2) {\footnotesize$x$}
		\put (18.2,21.2) {\footnotesize$y$}
		\put (13.2,16.5) {\footnotesize$y$}
		\put (18.2,16.5) {\footnotesize$x$}
		\put (15.2,18.6) {$X$}
		\put (49.5,18.6) {$X$}
		\put (55,21.2) {$q_1$}
		\put (55,16.2) {$q_2$}
		\put (55,10) {$\beta_s$}
		\put (62,23) {\color{red} $p$}
	\end{overpic}
	\caption{The case when $\cD$ is a cross region. Left: The middle $X$ denotes an $X$-basepoint for the grid diagram. Middle: the curve $\beta_s$. Right: The $\alpha$ and $\beta$ curves are drawn in black. The ones co-bounding $\cD$ are solid and the rest are dashed. The two components of the sutures $\ga_{\cD}^\p$ are drawn in red and blue.}\label{fig: cross}
\end{figure}
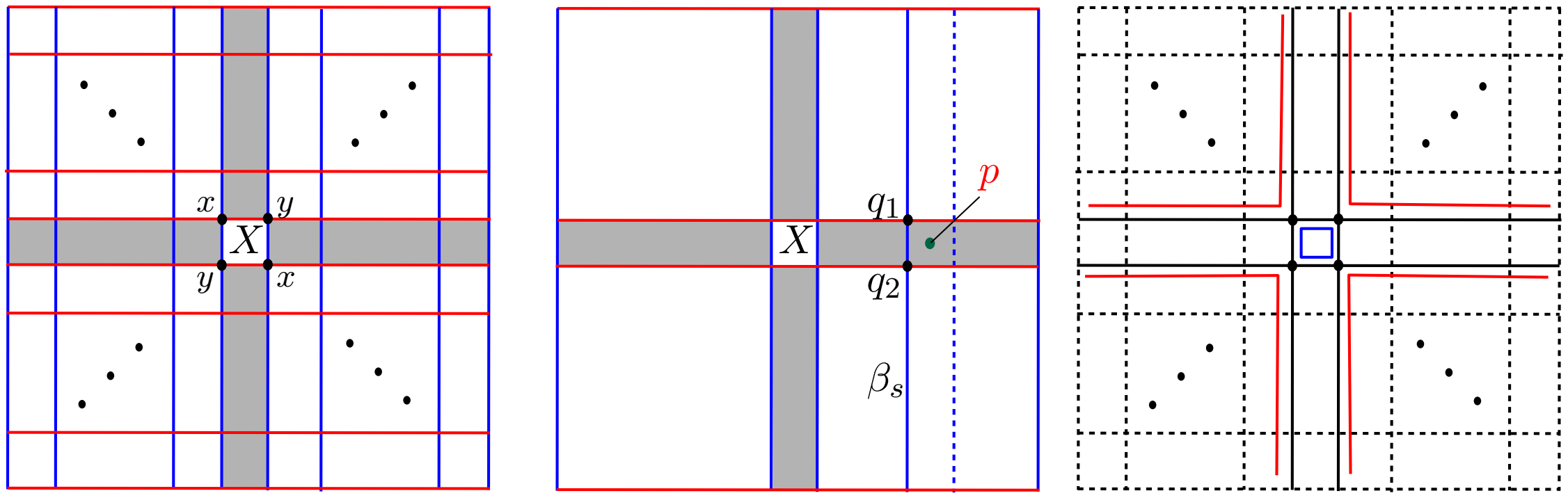

\bpf
Indeed we can work with a general case instead of the square grid diagram, and assume that we have $a$ many $\alpha$ curves and $b$ many $\beta$ curves. Let the corresponding balanced suture manifold be $(M_{a,b},\ga_{a,b})$. The case in the statement is $(M_{r,r},\ga_{r,r})$ for $r\ge 2$. 

We first prove that when $b\geq 3$, we have $M_{a,b}\cong M_{a,b-1}$. Similarly, when $a\geq 3$, we have $M_{a,b}\cong M_{a-1}$. We only prove the first statement. The other is similar. Recall there is a natural handle decomposition of $M_{a,b}$ as in \S \ref{subsec: bigon and rectangle}.

Since $b\geq 3$, we can take an $\be$ curve $\beta_s$ such that $\be_s$ does not co-bound $\cD=\cD_h+\cD_v$. Then it is clear that there are two intersection points $q_1,q_2$ in $\be_s\cap \cD$. Hence in the handle description of $M_{a,b}$, there are two corresponding $1$-handles between $\be_s$ and all $\al$ curves. Now let $p_{i^\p}$ with $i^\p\in P_\cD$ be a base point in a region co-bounded by $\be_s$ as shown in Figure \ref{fig: cross}. Note we fill the meridian $m_{i^\p}$ by a $2$-handle. Now the following four handles actually form a $(0,1)$ cancelation pair and $(1,2)$ cancelation pair.
\begin{itemize}
	\item The $0$-handle corresponding to $\be_s$.
	\item The two $1$-handle corresponding to $q_1$ and $q_2$.
	\item The $2$-handle attached along $m_{i^\p}$.
\end{itemize}

Then by induction, we have $M_{a,b}\cong M_{2,2}$.

We still write $(M_1,\ga_1)$ as the union of $0$- and $1$-handles as in the natural handle decomposition of $M_{a,b}$ when $(a,b)$ is fixed. For the case $M_{2,2}$, the manifold $M_1$ is obtained from four $0$-handle by attaching four $1$-handles, and hence a solid torus. There are four regions on a $2\times 2$ grid and hence there are four components of the suture $\ga_T$. For any point $q_j$, the disk $D_j$ is a meridian disk of the solid torus and it intersects the suture four times. Hence each component of $\ga_T$ intersects the meridian disk once and is a longitude. There are two regions in $\cD=\cD_h+\cD_v$ so we fill two of the four components of $\ga_T$. Hence we conclude that
\[
M_{a,b}\cong M_{2,2}\cong [-1,1]\times S^2.
\]

As in Figure \ref{fig: cross}, it is straightforward to check that there are exactly two components of the suture $\ga_{a,b}$. From the fact that $M_{a,b}$ has two boundary components and $(M_{a,b},\ga_{a,b})$ is a balanced sutured manifold, we know $\ga_{a,b}$ must have one component on each boundary component of $\partial M_{a,b}$. Hence the computation follows from Lemma \ref{lem: S2 times I}.
\epf

\bpf[Proof of Theorem \ref{thm: d1 differential grid}]
 The first part of the theorem follows from the results about rectangles in \S \ref{subsec: bigon and rectangle}. We describe the difference in more detail as follows.

Similar to (\ref{eq: restriction of differential}), for an embedded empty rectangle $\cD$ from $\bfx$ to $\bfy$ and away from $X$-marks in the grid diagram $\bG$, we need to consider the restriction of $\pa_1^U$:
 \begin{equation}\label{eq: restriction of differential U}
\pa_{1,\bfx,\bfy}^U~\mathrm{on}~\left(\iSHI(M_T,\ga_T,\vec{c}(\bfx))\oplus \iSHI(M_T,\ga_T,\vec{c}(\bfy)\right)\otimes\cR= \cR\langle e_\bfx\rangle \oplus\cR\langle e_\bfy\rangle,
\end{equation}where $\cR=\C[\{U_i\}_{i\in \un{r}}]$. 

From Theorem \ref{thm: restriction grid diagram}, we know that \begin{equation}\label{eq: coefficient d 1 U}
    \langle \pa_{1,\bfx,\bfy}^Ue_\bfx,U^{\vec{o}}\cdot e_\bfy\rangle\neq 0
\end{equation}only when $\vec{o}$ is obtained from multiplicities of $\{O_i\}_{i\in\un{r}}$ in $\cD$. To show the coefficient (\ref{eq: coefficient d 1 U}) is nonzero, it suffices to show that \begin{equation}\label{eq: R homology zero}
    H_*\left((\cR\langle e_\bfx\rangle \oplus\cR\langle e_\bfy\rangle,\pa_{1,\bfx,\bfy}^U)\ot_{\cR} \cR/\{(U_p-1)\}_{p\in \un{r}}\right)=0.
\end{equation}

Since $\cD$ is embedded, the homology classes of meridians of tangles in $\cD$ (i.e.\ for $i\in \cP_\cD$ in (\ref{eq: P D})) are linearly independent. From the definition (\ref{eq: elements}) and the fact that $\{D_j\}_{j\in\un{l}}$ generate $H_2(M_T,\partial M_T;\Z)$, we know that $\{f_i\}_{i\in \cP_\cD}$ is linearly independent. Then the differential $\pa_{I,\cH,\cD}$ in (\ref{eq: pa about domain}) is still well-defined, even when $\cD$ covers some $O$-marks, because we can prove the locally nilpotent condition for $D_{\cD}^-\circ h$ in Lemma \ref{lem: homological perturbation lemma} by the linearly independence of $\{f_i\}_{i\in \cP_\cD}$ similar to $\pa_P$ as in Construction \ref{cons: diff d I}. 

Thus, we can still apply Theorem \ref{thm: compute homology}. As a result, (\ref{eq: R homology zero}) again follows from $\iSHI(M_\cD^\p,\ga_\cD^\p)=0$ in Lemma \ref{lem: rectangle}.

Similarly, the second part of the theorem follows from \begin{equation}\label{eq: R homology two}
    H_*\left((\cR\langle e_\bfx\rangle \oplus\cR\langle e_\bfy\rangle,\pa_{1,\bfx,\bfy}^U)\ot_{\cR} \cR/\{(U_p-1)\}_{p\in \un{r}}\right)\cong \C^2
\end{equation}for the generators $\bfx$ and $\bfy$ correspond to $\cD_h+\cD_v$.

Note that meridians in $\cD_h+\cD_v$ are not linearly independent but satisfy exactly one linear relation. Moreover, the meridians of two $O$-marks have the same homology class after we quotent all the homology classes of the other meridians in $\cD_h+\cD_v$. To make the differential $\partial_{I,\cH,\cD_h+\cD_v}$ analogous to (\ref{eq: pa about domain}) well-defined, we again need the locally nilpotent condition for $D^-_{\cD_h+\cD_v}\circ h$ in Lemma \ref{lem: homological perturbation lemma}.

The homological conditions on the meridians imply that we can pick tangle Seifert surfaces for all meridians other than those for the two $O$-marks, such that each surface intersects other tangle components (including those at two $O$-marks) transversely. Moreover, we can pick another tangle Seifert surface whose boundary intersects the meridians of $O$-marks positively, and intersects the other tangle components transversely. Since the disk surfaces generate the homology, the multi-grading of such surfaces is also linear combinations of disk multi-grading; see Remark \ref{rem: determined by disk-multigrading}. From the constructions of those surfaces, we know that $D^-_{\cD_h+\cD_v}$ shifts the multi-grading associated to the above tangle Seifert surfaces nonpositively, and decreases at least one of the multi-grading. Note that the negative bypasses about two $O$-marks both decrease the surface grading associated to the last tangle Seifert surface. Hence we obtain the desired locally nilpotent condition by the finiteness of the generators.

The orderly large enough assumption in Theorem \ref{thm: d1 differential grid} implies that we always satisfy the assumption of Theorem \ref{thm: compute homology 2}. We need $r=|\al|=|\be|>2$ because of the assumption $|P|\ge 3$ in Theorem \ref{thm: compute homology 2}. Then (\ref{eq: R homology two}) follows from Theorem \ref{thm: compute homology 2} and Lemma \ref{lem: cross region}. 
\epf
\section{Independence of the coefficients}\label{sec: Independence of the coefficients}
\subsection{Summary}
This section is self-contained, except for Theorem \ref{thm: homology of the first diff}, which serves as our main output. The main technical result, Theorem \ref{thm: unit extension Lemma}, is related to the sign assignments on grid diagrams and may be of independent interest. 

We may employ notations different from those used in previous sections to maintain compatibility with certain references, particularly \cite[\S 4.1]{MOST2007grid}. Additional notations related to Heegaard Floer theory can be found in \S \ref{subsec: grading in SFH}.

We will work on a fixed $n\times n$ grid diagram $\bG$ (previously we use $r$ to denote the size of $\bG$). We view it as integral grids in $[1,n+1]\times[1,n+1]\subset \mathbb{R}^2$. Note that $\{n+1\}\times \mathbb{R}$ is identified with $\{1\}\times \mathbb{R}$ and $\mathbb{R}\times \{n+1\}$ is identified with $\mathbb{R}\times\{1\}$. There are $n$ many $O$ marks and $n$ many $X$ marks (previously we call them basepoints), one for each row and column. We might not mention $O$ marks in this section, as only $X$ marks are relevant. Generators of a grid diagram are often denoted by $\bfx$ and $\bfy$. The set of generators is denoted by $\bfS=\bfS(\bG)$. Note that each generator can be viewed as the collection of $n$ integral points in $[1,n]\times[1,n]$ and can be canonically identified with a permutation of $n$ elements.

In this section, if not mentioned, all rectangles are, by default, empty (i.e.\, with Maslov index one), and we will omit the word ``empty". A rectangle of width one (contained in some vertical region $[i,i+1]\times \mathbb{R}$) is called a \emph{thin rectangle}. Note that a thin rectangle is always empty. For two generators $\bfx$ and $\bfy$, we denote ${\rm Rect}^\ci(\bfx,\bfy)$ as the set of (empty) rectangles from $\bfx$ to $\bfy$. Similarly, let $\tRect(\bfx,\bfy)$ be the set of thin rectangles from $\bfx$ to $\bfy$ (cf.\ \cite[Definition 4.3]{MOST2007grid}). Write
$${\rm Rect}^\ci = \bigcup_{\bfx,\bfy\in\bfS}{\rm Rect}^\ci(\bfx,\bfy),~\tRect = \bigcup_{\bfx,\bfy\in\bfS}\tRect(\bfx,\bfy),$$
and
$${\rm Rect}^\ci_{X=0}=\{r\in {\rm Rect}^\ci\mid r\text{ avoid all }X\text{-marks}\}.$$

For two rectangles $r_1 \in \mathrm{Rect}^\ci(\bfx,\bfy)$ and $r_2 \in \mathrm{Rect}^\ci(\bfy,\bfz)$, we can concatenate them to obtain a positive domain from $\bfx$ to $\bfz$, which we denote by $r_1 * r_2$.

There are some fundamental periodic domains on a grid diagram, i.e.\, the vertical and horizontal annuli. A vertical annulus can be represented by $[i,i+1] \times [1,n+1]$ for some $i$ in the grid diagram, and a horizontal annulus can be represented by $[1,n+1] \times [j,j+1]$ for some $j$.

\bdefn\label{defn: X free unit assignment}
	An \emph{$X$-free unit assignment} is a map
	$$\cU :{\rm Rect}^\ci_{X=0}\ra \Ct$$
	such that the following hold.
	\begin{itemize}
		\item [(Sq-0)] For any four rectangles $r_1,r_2,r_3,r_4\in {\rm Rect}^\ci_{X=0}$ such that
		$$r_1*r_2=r_3*r_4,$$
		we have
		$$\cU (r_1)\cU (r_2)=-\cU (r_3)\cU (r_4).$$
		\item [(Cross)] Let $r\in {\rm Rect}^\ci$ be a $1\times 1$ square (i.e.\, of the form $[i,i+1]\times [j,j+1]$) that contains an $X$-mark. If $r_1,r_2\in {\rm Rect}^\ci_{X=0}$ are two rectangles such that $r_1*r$ is a vertical annulus, and $r_2*r$ is a horizontal annulus, then
		$$\cU (r_1)=-\cU (r_2).$$
	\end{itemize}
\edefn

\bdefn\label{defn: unit assignment}
A \emph{unit assignment} is a map
\[\cU:{\rm Rect}^\ci\ra \Ct\]
such that the following hold.
\begin{itemize}
		\item [(Sq)] For any four rectangles $r_1,r_2,r_3,r_4\in {\rm Rect}^\ci$ such that
		$$r_1*r_2=r_3*r_4,$$
		we have
		$$\cU (r_1)\cU (r_2)=-\cU (r_3)\cU (r_4).$$
		\item [(Ver)] If $r_1,r_2\in {\rm Rect}^\ci$ are two rectangles such that $r_1*r_2$ is a vertical annulus, then
		$$\cU (r_1)\cU (r_2)=-1.$$
		\item [(Hor)] If $r_1,r_2\in {\rm Rect}^\ci$ are two rectangles such that $r_1*r_2$ is a horizontal annulus, then
		$$\cU (r_1)\cU (r_2)=1.$$
	\end{itemize}
Similarly, a \emph{sign assignment} is a map
$$\mathcal{S}:{\rm Rect}^\ci\ra \{\pm1\}$$
which is also a unit assignment.
\edefn

In this section, we aim to prove the following theorem.

\bthm[Unit extension Lemma]\label{thm: unit extension Lemma}
Any $X$-free unit assignment
$$\cU : {\rm Rect}^\ci_{X=0}\ra \Ct$$
extends uniquely to a unit assignment 
$$\wti{\cU }:{\rm Rect}^\ci \ra \Ct.$$ Furthermore, for any other unit assignment
$$\wti{\cU }^{\p}: {\rm Rect}^\ci\ra \Ct,$$
there exists a function (usually called a \emph{gauge transformation})
$$f:\bfS(\bG)\ra\Ct$$
such that for any rectangle $r\in {\rm Rect}^\ci(\bfx,\bfy)$, we have
$$f(\bfy)\wti{\cU }(r)=\wti{\cU }^{\p}(r)f(\bfx).$$
\ethm
\brem
The (Cross) rule in Definition \ref{defn: X free unit assignment} is necessary to derive the (Hor) rule in Definition \ref{defn: unit assignment}, and the (Hor) rule is necessary for the existence of the gauge transformation in Theorem \ref{thm: unit extension Lemma}. See Remark \ref{rem: comments for extension lemma} for more detailed comments.
\erem
Assuming Theorem \ref{thm: unit extension Lemma}, we prove the following theorem.

\bthm\label{thm: homology of the first diff}
The differential $\pa_1^U$ from Theorems \ref{thm: restriction grid diagram} and \ref{thm: d1 differential grid} provide an $X$-free unit assignment $\cU$. Let $\pa_1$ be obtained from $\pa_1^U$ by setting all $U_p=0$. Let $\cH=(T^2\bs(N(O)\cup N(X)),\al,\be)$ be obtained from the grid diagram $\bG$. Then we have an isomorphism of chain complexes\begin{equation}\label{eq: iso}
    (\iSHI(M_T,\ga_T),\pa_1)\cong (\wti{GC}(\bG;\C),\pa_{\wti{GC}(\bG)}),
\end{equation}where $\wti{GC}(\bG;\C)$ is the tilde version of grid chain complex from \cite[Definitions 4.4.1 and 15.1.2]{OSS2015grid}.
\ethm
\bpf
We first construct $\cU$ as follows. From \cite[Theorem 3.3]{SW2010nice}, all positive domains of Maslov index one are rectangles in a grid diagram. From Theorem \ref{thm: d1 differential grid}, a rectangle $r$ from $\bfx$ to $\bfy$ relates to a nonzero coefficient of $\pa_1^U$. We define \[\cU(r)=\langle\pa_1^U\bfx,U^{\vec{o}}\cdot \bfy\rangle.\]Then the (Cross) rule follows directly from (\ref{eq: cross rule}). To verify the (Sq-0) rule, let $\cD=r_1*r_2=r_3*r_4$ from $\bfx$ to $\bfz$ and let $\vec{o}$ be the multiplicities of $\{O_p\}_{p\in\un{r}}$ in $\cD$. From \cite[Cases (R-1) and (R-2)]{OSS2015grid}, the given two decompositions are the only ones. Then the (Sq-0) rule follows from \[\langle \left(\pa_1^U\right)^2\bfx,U^{\vec{o}}\cdot \bfz\rangle=0.\]


From \cite[Definition 15.1.2]{OSS2015grid}, the differential $\partial_{\wti{GC}(\bG)}$ is also obtained from some chain complex \[(GC^-(\bG),\pa_{GC^-(\bG)})\] over $\cR_r=\C[\{U_p\}_{p\in\un{r}}]$ by setting all $U_p=0$, which provides another $X$-free sign assignment. Indeed, the differential $\pa_{GH^-(\bG)}$ comes from a sign assignment $\wti{\cU}^\p$ and lifts to $\Z[\{U_p\}_{p\in\un{r}}]$.

By Theorem \ref{thm: unit extension Lemma}, the $X$-free unit assignment extends uniquely to a unit assignment $\wti{\cU}$ and the gauge transformation between $\wti{\cU}$ and $\wti{\cU}^\p$ provides an isomorphism between $\cR_r$-complexes\begin{equation}\label{eq: iso U}
    (\iSHI(M_T,\ga_T),\pa_1^U)\cong (GC^-(\bG),\pa_{GC^-(\bG)}).
\end{equation}Hence the first isomorphism in (\ref{eq: iso}) follows by setting $U_p=0$ for $p\in\un{r}$ in (\ref{eq: iso U}).
\epf

\subsection{Sketch of the proof}\label{subsec: sketch of the proof}
We divide the proof of Theorem \ref{thm: unit extension Lemma} into a few steps. Some steps rely on results in \cite[\S 4.1]{MOST2007grid}, for which we will omit the details of the proofs and point out the difference. Let $\cU$ be an $X$-free unit assignment and let $\wti{\cU}$ denote the unit assignment we want to construct. 

{\bf Step I.} We define $\wti{\cU}$ for all thin rectangles. Since each column has only one $X$-mark, a thin rectangle $r$ contains at most one $X$-mark. If $r$ does not contain $X$-mark, then $r\in \mathrm{Rect}_{X=0}$, we define\begin{equation}\label{eq: usual thin}
    \wti{\cU}(r)=\cU(r).
\end{equation}If $r$ contains one $X$-mark, there exists exactly one rectangle $\what{r} \in \mathrm{Rect}_{X=0}$ such that $r * \what{r}$ is a vertical annulus. We call $\what{r}$ the \emph{vertical complement} of $r$. Then we use the (Ver) rule to define
\begin{equation}\label{eq: X thin}
    \wti{\cU}(r)=-\cU(\what{r})^{-1}.
\end{equation}

\begin{figure}[htbp]
 \centering
 \begin{overpic}[width=0.75\textwidth]{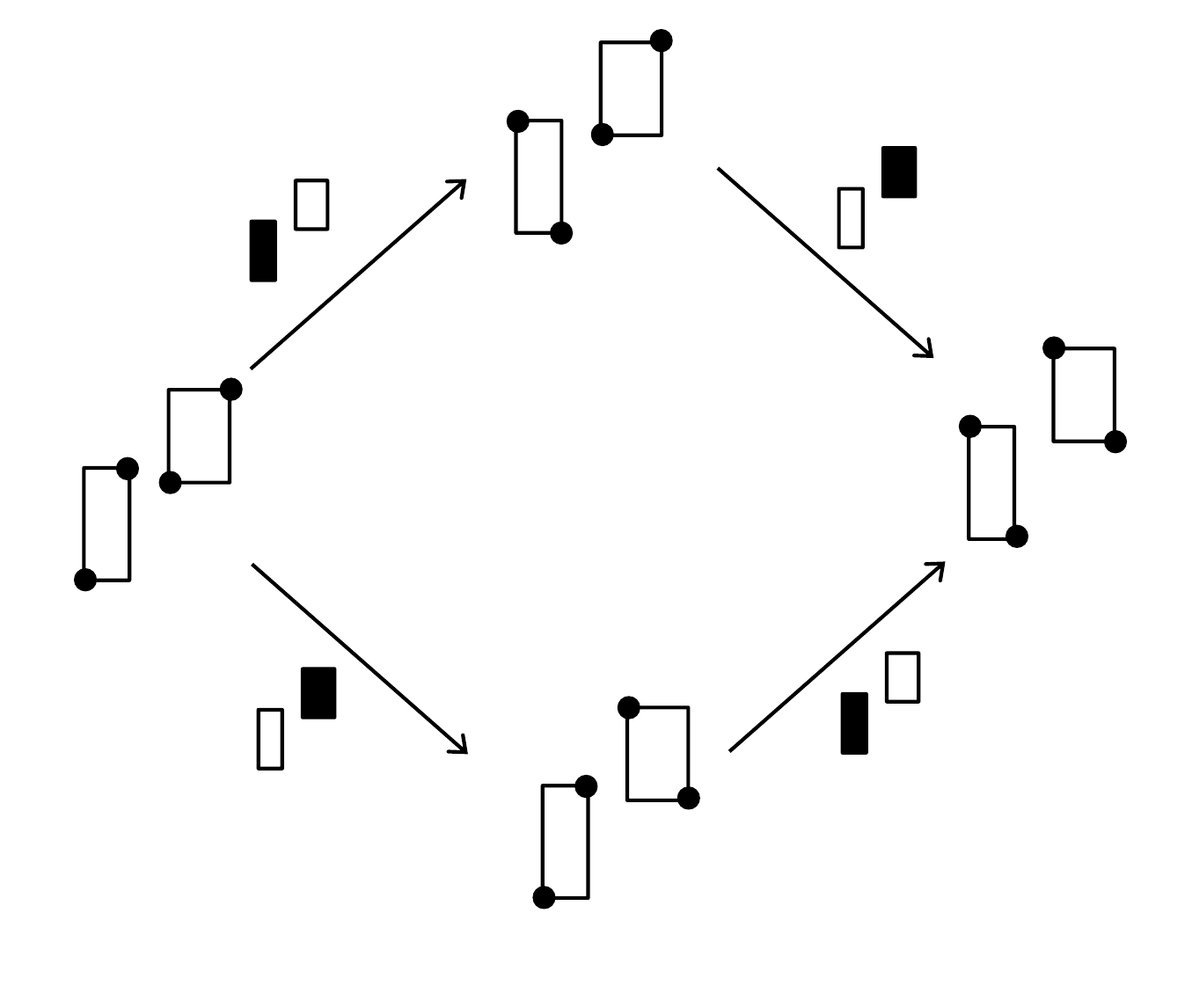}
 	\put(31,59) {$r_1$}
 	\put(67,59) {$r_2$}
 	\put(31,30) {$r^\p_1$}
 	\put(67,30) {$r^\p_2$}
 \end{overpic}
	\caption{The (Sq-thin) rule}\label{fig: sq-thin}
\end{figure}

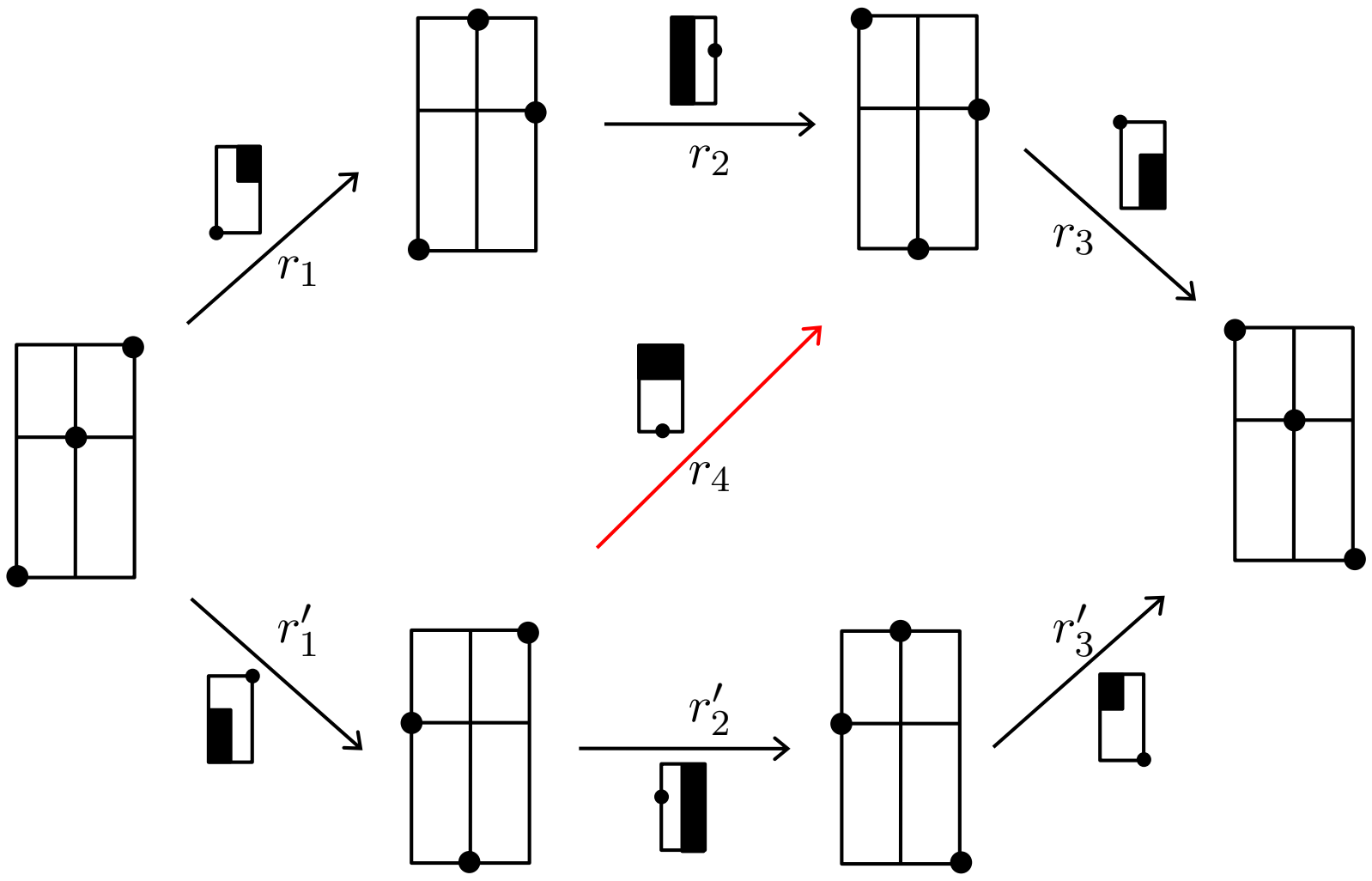
\begin{figure}[htbp]
 \centering
 \begin{overpic}[width=0.8\textwidth]{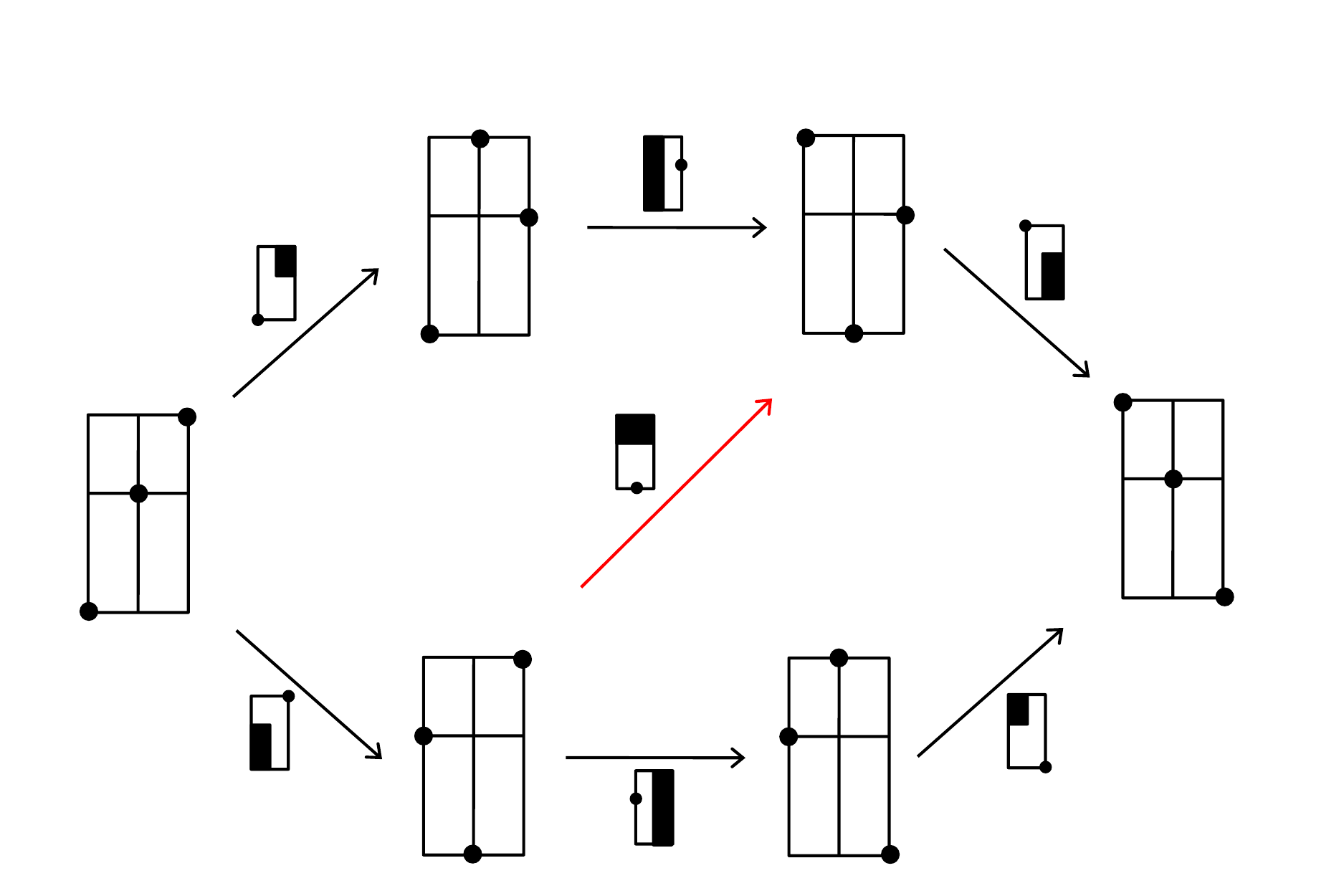}
 	\put(23,40) {$r_1$}
 	\put(49,47) {$r_2$}
 	\put(72,42) {$r_3$}
 	
 	\put(23,17) {$r^\p_1$}
 	\put(49,12) {$r^\p_2$}
 	\put(72,17) {$r^\p_3$}
 	
 	\put(49,27) {$r_4$}
 	
 \end{overpic}
	\caption{The (Hex-thin) rule}\label{fig: Hex-thin}
\end{figure}

{\bf Step II.} We prove  $\wti{\cU}$ constructed in Step I satisfies the three rules (Sq-thin), (-thin-thin), and (Ver) in the definition of a \textit{vertical sign assignment for thin rectangle} as in \cite[Definition 4.9]{MOST2007grid}. For reader's reference, we copy the rules as follows.
\begin{itemize}
	\item [(Sq-thin)] Given thin rectangles $r_1\in \tRect(\bfx,\bfy)$ and $r_2\in \tRect(\bfy,\bfz)$ with distinct corners, if $r_1^\p\in \tRect(\bfx,\bfy^\p)$ and $r_2^\p\in \tRect(\bfy^\p,\bfz)$ are two other rectangles such that $r_1*r_2=r_1^\p*r_2^\p$ (see Figure \ref{fig: sq-thin}), then we have that 
	\begin{equation}\label{eq: sq thin}
	    \wti{\cU}(r_1)\wti{\cU}(r_2)=-\wti{\cU}(r_1^\p)\wti{\cU}(r_2^\p).
	\end{equation}
	\item [(Hex-thin)] Given six thin rectangles $r_i\in \tRect(\bfx_i,\bfx_{i+1})$ and $r_i^\p\in \tRect(\bfx_i^\p,\bfx_{i+1}^\p)$ for $i=1,2,3$ with $\bfx_1=\bfx_1^\p$ and $\bfx_4=\bfx_4^\p$, such that the union of the support of $r_1,r_2$, and $r_3$ is a nonempty rectangle (with width two, see Figure \ref{fig: Hex-thin}), we have that 
	\begin{equation}\label{eq: hex thin}
	    \wti{\cU}(r_1)\wti{\cU}(r_2)\wti{\cU}(r_3)=\wti{\cU}(r_1^\p)\wti{\cU}(r_2^\p)\wti{\cU}(r_3^\p).
	\end{equation}
\end{itemize}

{\bf Step III}. We define $\wti{\cU}$ for all empty rectangles so that it satisfies rules (Sq) and (Ver). This is almost the same as in \cite[\S 4.1, Step 4]{MOST2007grid}. We define $\wti{\cU}$ inductively on the width of the rectangle. Suppose $\wti{\cU}$ is defined for all rectangles of width less than $w$ for some $w>1$. Given $r\in \mathrm{Rect}^\ci(\bfx,\bfy)$ of width $w$, there is exactly one rectangle $r_1$ ending at $\bfx$ with width one whose upper left corner coincides with the lower left corner of $r$. Then $r_1*r$ has an alternate decomposition as $r_2*r_3$, where $r_2$ has width $w-1$, and $r_3$ has width one. We can then define
\begin{equation}\label{eq: all rec}
    \wti{\cU}(r)=-\wti{\cU}(r_1)^{-1}\wti{\cU}(r_2)\wti{\cU}(r_3).
\end{equation}
Note that the main difference between sign and unit assignments is that the inverse of $\pm 1$ is itself, while the inverse of an element $c\in \Ct$ can be different from itself. Hence we need to consider the inverse of $\wti{\cU}(r_1)$ in (\ref{eq: all rec}). The inverses will appear later for the same reason.


{\bf Step IV}. For any rectangle $r\in{\rm Rect}^\ci_{X=0}$ that is not thin, we verify that
$$\wti{\cU}(r) = \cU(r).$$Note that this is necessary because the definition of $\wti{\cU}(r)$ comes from Step III, while the definition of $\cU(r)$ comes from the given $X$-free unit assignment $\cU$.


{\bf Step V}. We verify the (Hor) rule for $\wti{\cU}(r)$. The idea is to recover \cite[Lemma 4.16]{MOST2007grid}. Then we could use the (Cross) rule for $\cU$ to verify the (Hor) rule for $\wti{\cU}$.

{\bf Step VI}. We want to relate two unit assignments. Here are a few steps to do so:
\begin{itemize}
	\item We first work on $[1,n]\times[1,n]$, and need to modify the definition of sign assignment on Cayley graph in \cite[\S 4.1, Definition 4.5]{MOST2007grid} to a unit assignment on Cayley graph, and prove that the unit assignment $\wti{\cU}$ corresponds to a unit assignment on Cayley graph.
	\item Then we use the idea in the proof of \cite[Lemma 4.7]{MOST2007grid} to construct the function $f:\bfS(\bG)\ra\Ct$.
	\item Finally, we use the idea in \cite[\S 4.1, Proof of Theorem 4.2]{MOST2007grid} to verify the relation between two unit assignments.
\end{itemize}

\brem\label{rem: comments for extension lemma}
Comparing the steps to prove the current theorem in the note with the steps to prove \cite[Theorem 4.2]{MOST2007grid}, we utilize our Step I to skip Step 1 through Step 3 in \cite[\S 4.1]{MOST2007grid}. One might be curious about what would happen if we followed the same strategy as in \cite{MOST2007grid} and redid Step 1 through Step 3 in the reference. However, there is a subtlety. In Steps 1 and 2, they initially construct an assignment for thin rectangles inside the bottom-left $(n-1)\times(n-1)$ square, and then in Step 3, they extend it to an assignment for all thin rectangles on the torus. Nonetheless, their extension in Step 3 is explicitly written down, but a priori, such an extension is not unique. Only in Step 6 do they show that the extension in Step 3 (which guarantees the (Hor) rule, in an implicit way) is unique. Therefore, there is a possibility that other extensions in Step 3 could potentially result in a vertical sign assignment that does not satisfy the (Hor) rule and is an extension of an $X$-free assignment that does not satisfy the (Cross) rule.
\erem

\subsection{Step II: the rules (Sq-thin) and (Hex-thin)}
We verify the rules (Sq-thin) and (Hex-thin) in this subsection.
\bprop\label{prop: sq thin}
Let $\cU$ be an $X$-free unit assignment and let $\wti{\cU}:\tRect\to \Ct$ be constructed as in Step I of \S \ref{subsec: sketch of the proof}. Then $\wti{\cU}$ satisfies the (Sq-thin) rule in (\ref{eq: sq thin}).
\eprop
\bpf
Suppose $r_1,r_1,r_1^\p,r_2^\p$ are rectangles as in the (Sq-thin) rule. Since each column contains exactly one $X$-mark, we split the proof into three cases.

{\bf Case 1.} Neither $r_1$ nor $r_2$ contains $X$-mark.  Then neither $r_1^\p$ nor $r_2^\p$ contains $X$ by construction. Hence the (Sq-thin) rule follows directly from the definition of $\wti{\cU}$ and the (Sq-0) rule of $\cU$.

\begin{figure}[htbp]
\centering
\begin{overpic}[width=0.75\textwidth]{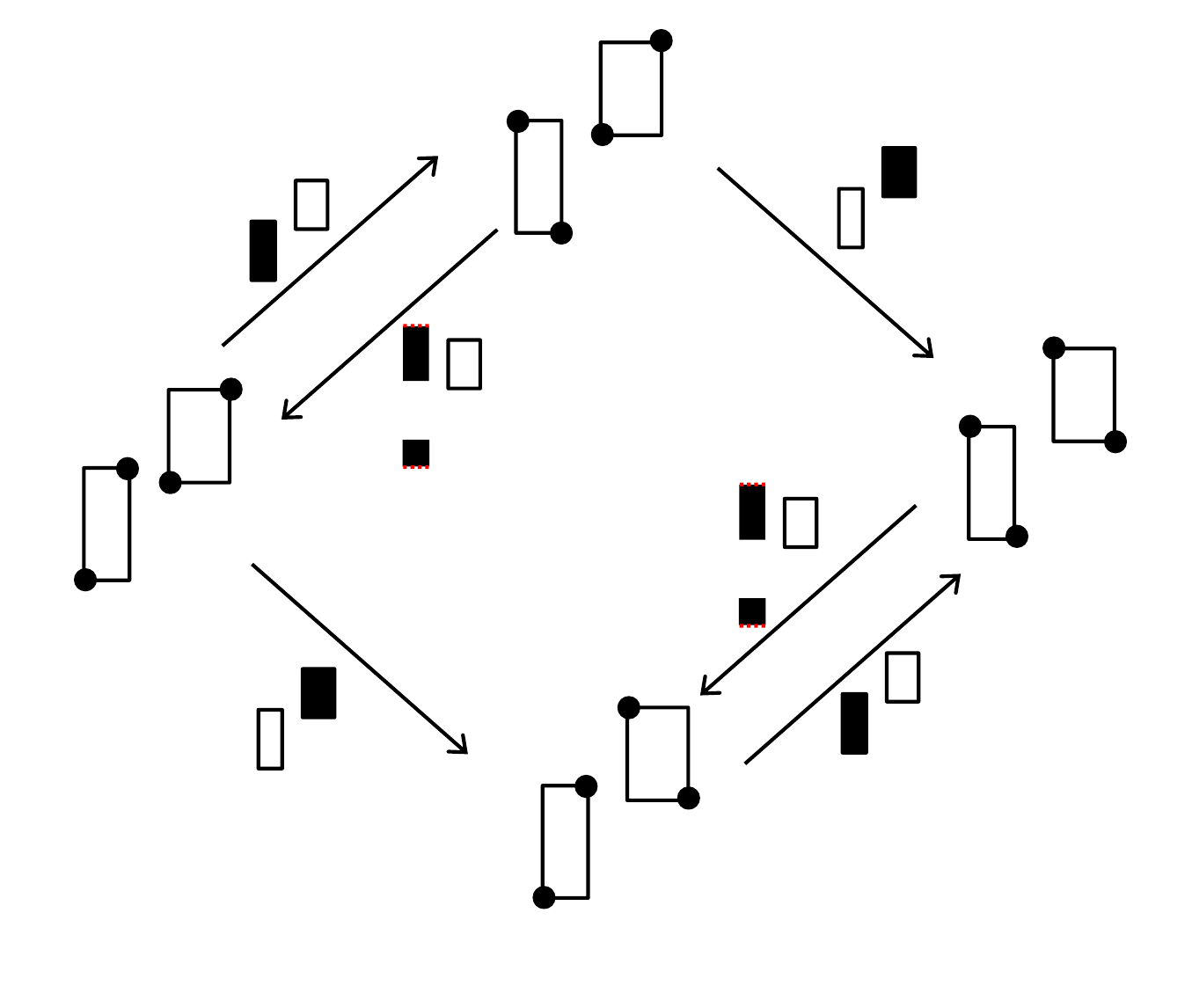}
\put(7.6,40) {$X$}
\put(46,14) {$X$}
\put(44,70) {$X$}
\put(82,44) {$X$}
 
\put(21.2,63) {\tiny \color{white} $X$}
\put(71,23.5) {\tiny \color{white} $X$}
 
\put(34,50) {\tiny $X$}
\put(62.2,36.5) {\tiny $X$} 
\put(70.7,66) {\tiny $X$}
\put(21.8,22) {\tiny $X$}
 
\put(25,59) {$r_1$}
\put(31,59) {$\hat{r}_1$}
\put(69,59) {$r_2$}

\put(30,30) {$r^\p_1$} 
\put(65,30) {$\hat{r}^\p_2$}
\put(70,30) {${r}^\p_2$}
 	
\end{overpic}
\caption{The vertical complement trick}\label{fig: vertical-trick}
\end{figure}
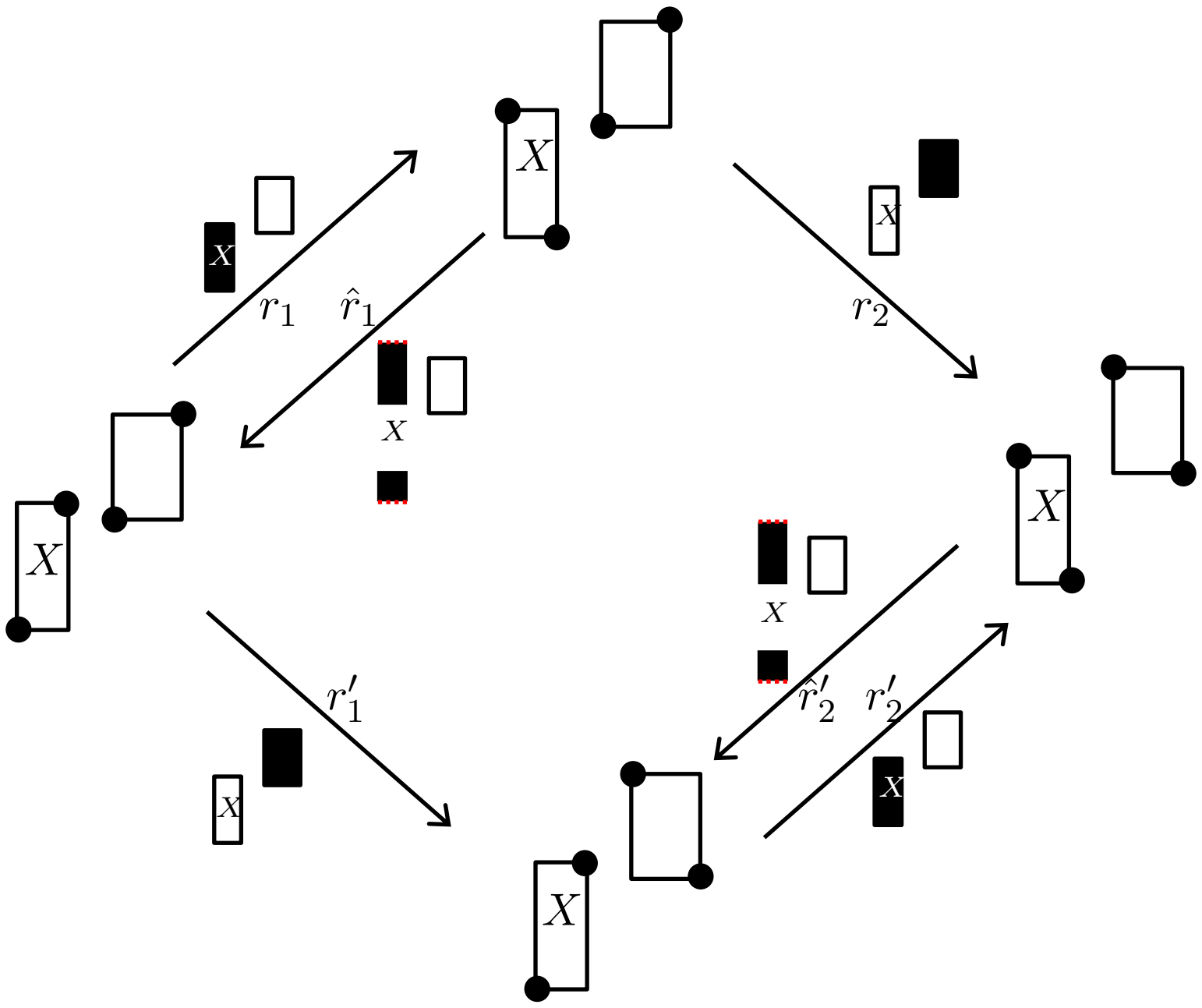

{\bf Case 2.} Exactly one of $r_1$ and $r_2$ contains $X$-mark. Since we consider the diagram on a torus, without loss of generality, we suppose $r_1$ contains $X$ and $r_2$ does not contain $X$-mark. Then $r_2^\p$ contains $X$ and $r_1^\p$ does not contain $X$ by construction. Let $\what{r}_1$ and $\what{r}_2^\p$ be the vertical complements of $r_1$ and $r_2^\p$, respectively. Note that they do not contain $X$ and satisfy $\what{r}_1*r_1^\p=r_2*\what{r}_2^\p$ (see Figure \ref{fig: vertical-trick}). Then the (Sq-thin) rule follows from (\ref{eq: X thin}) for $r_1, r_2^\p$ (i.e.\,  the (Ver) rule) and the (Sq-0) rule for $\what{r}_1*r_1^\p=r_2*\what{r}_2^\p$.

{\bf Case 3.} Both $r_1$ and $r_2$ contain $X$-mark. Then both $r_1^\p$ and $r_2^\p$ contains $X$-mark. The vertical complements of those rectangles do not contain $X$ and the proof is similar to Case 2, using (\ref{eq: X thin}) and the (Sq-0) rule.
\epf

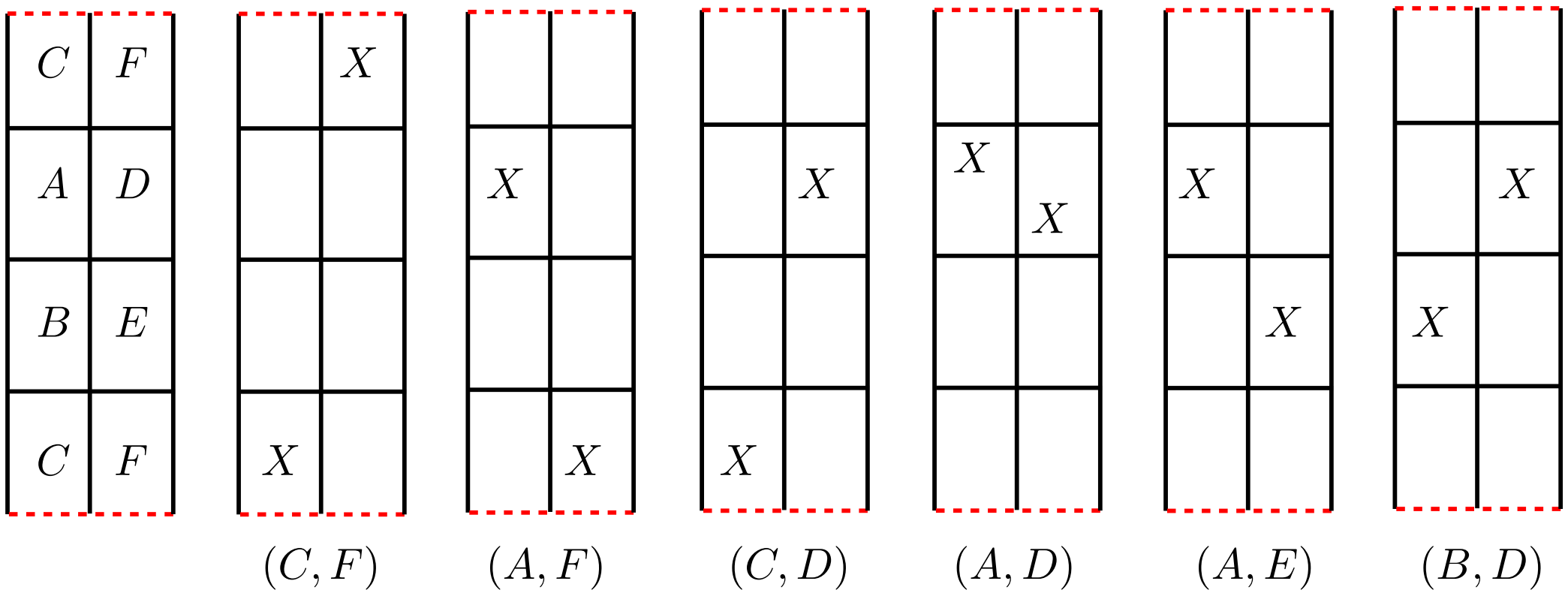
\begin{figure}[htbp]
 \centering
 \begin{overpic}[width=\textwidth]{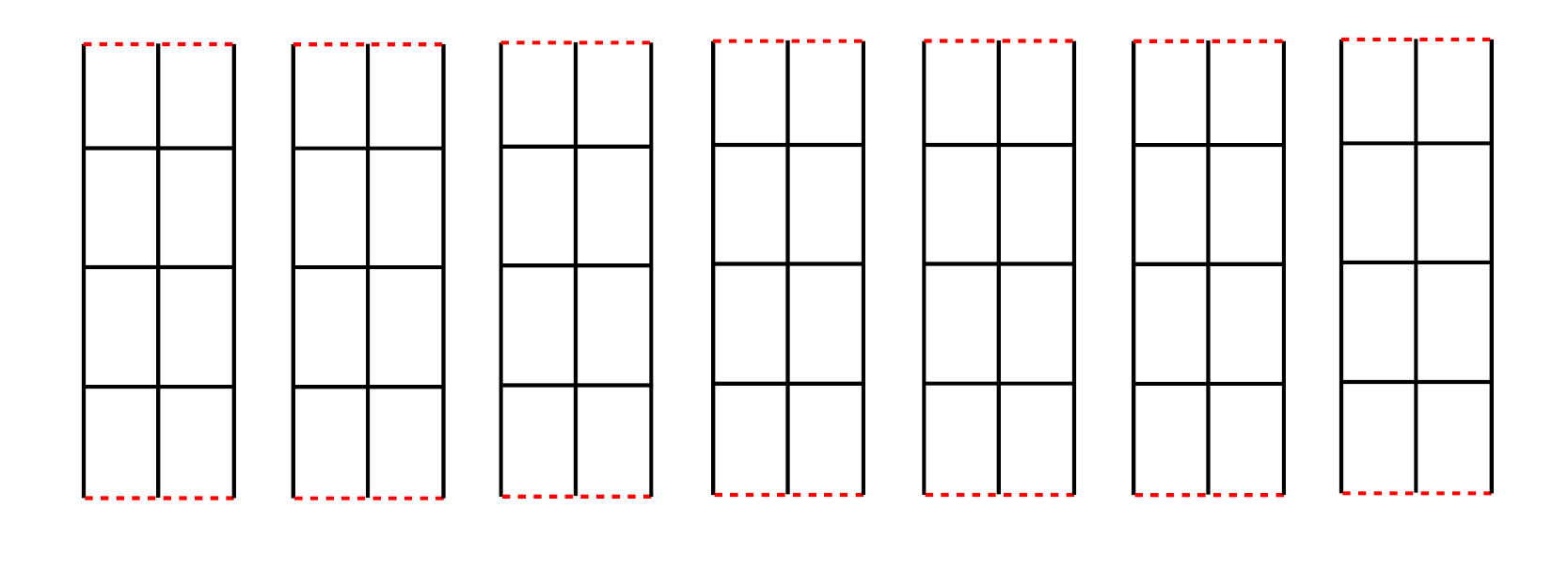}
 	\put(7,8) {$C$}
 	\put(7,16) {$B$}
 	\put(7,24) {$A$}
 	\put(7,31) {$C$}
 	\put(11.5,8) {$F$}
 	\put(11.5,16) {$E$}
 	\put(11.5,24) {$D$}
 	\put(11.5,31) {$F$}
 	
 	\put(20,2) {$(C,F)$}
 	\put(33,2) {$(A,F)$}
 	\put(47,2) {$(C,D)$}
 	\put(60,2) {$(A,D)$}
 	\put(74,2) {$(A,E)$}
 	\put(87,2) {$(B,D)$}
 	
 	\put(20,8) {$X$}
 	\put(24.5,31) {$X$}
 	
 	\put(33,24) {$X$}
 	\put(37.5,8) {$X$}
 	
 	\put(46.5,8) {$X$}
 	\put(51,24) {$X$}
 	
 	\put(60,25.5) {$X$}
 	\put(64.5,22) {$X$}
 	
 	\put(73,24) {$X$}
 	\put(78,16) {$X$}
 	
 	\put(86.5,16) {$X$}
 	\put(91.5,24) {$X$}
 \end{overpic}
	\caption{The six domains and different cases}\label{fig: six domain}
\end{figure}

\bprop\label{prop: hex thin}
Let $\cU$ be an $X$-free unit assignment and let $\wti{\cU}:\tRect\to \Ct$ be constructed as in Step I of \S \ref{subsec: sketch of the proof}. Then $\wti{\cU}$ satisfies the (Hex-thin) rule in (\ref{eq: hex thin}).
\eprop
\bpf
Suppose $r_i,r_i^\p$ for $i=1,2,3$ are rectangles as in the (Hex-thin) rule. Similar to the proof of Proposition \ref{prop: sq thin}, we split the proof into several cases. Let $A,B,C,D,E,F$ be the six domains as in Figure \ref{fig: six domain}, so that the union of $A,B,D,E$ is the union of the support of $r_1,r_2,r_3$, and the unions of $A,B,C$ and $D,E,F$ are two vertical annuli. Since each column contains exactly one $X$-mark, there are $3\times 3=9$ cases for the positions of the two $X$-marks. Up to $180$ degree rotation of the diagram with respect to the vertex in the common corner of $A,B,D,E$, there are still six cases: (CF), (AF), (CD), (AD), (AE), (BD), where the symbols represent the domains contain $X$-marks; see also Figure \ref{fig: six domain}. 

We prove Cases (CF) and (AE) in details. The proofs of other cases are based on the same idea, for which we only give diagrammatic proofs in Figure \ref{fig: case AF}, Figure \ref{fig: case AF}, Figure \ref{fig: case CD}, and Figure \ref{fig: case BF}.

{\bf Case (CF).} Note that all rectangles $r_i$ and $r_i^\p$ do not contain $X$-mark. Consider the rectangle $r_4\in {\rm Rect}^\ci(\bfx_2^\p,\bfx_3)$ with support $AD$ as in Figure \ref{fig: Hex-thin}. Since $r_4$ does not contain $X$-mark, we have a well-defined element $\cU(r_4)$. Then the (Hex-thin) rule follows from the (Sq-0) rule for $r_1*r_2=r_1^\p*r_4$ and $r_4*r_3=r_2^\p*r_3^\p$.

\begin{figure}[htbp]
\centering
\begin{overpic}[width=0.85\textwidth]{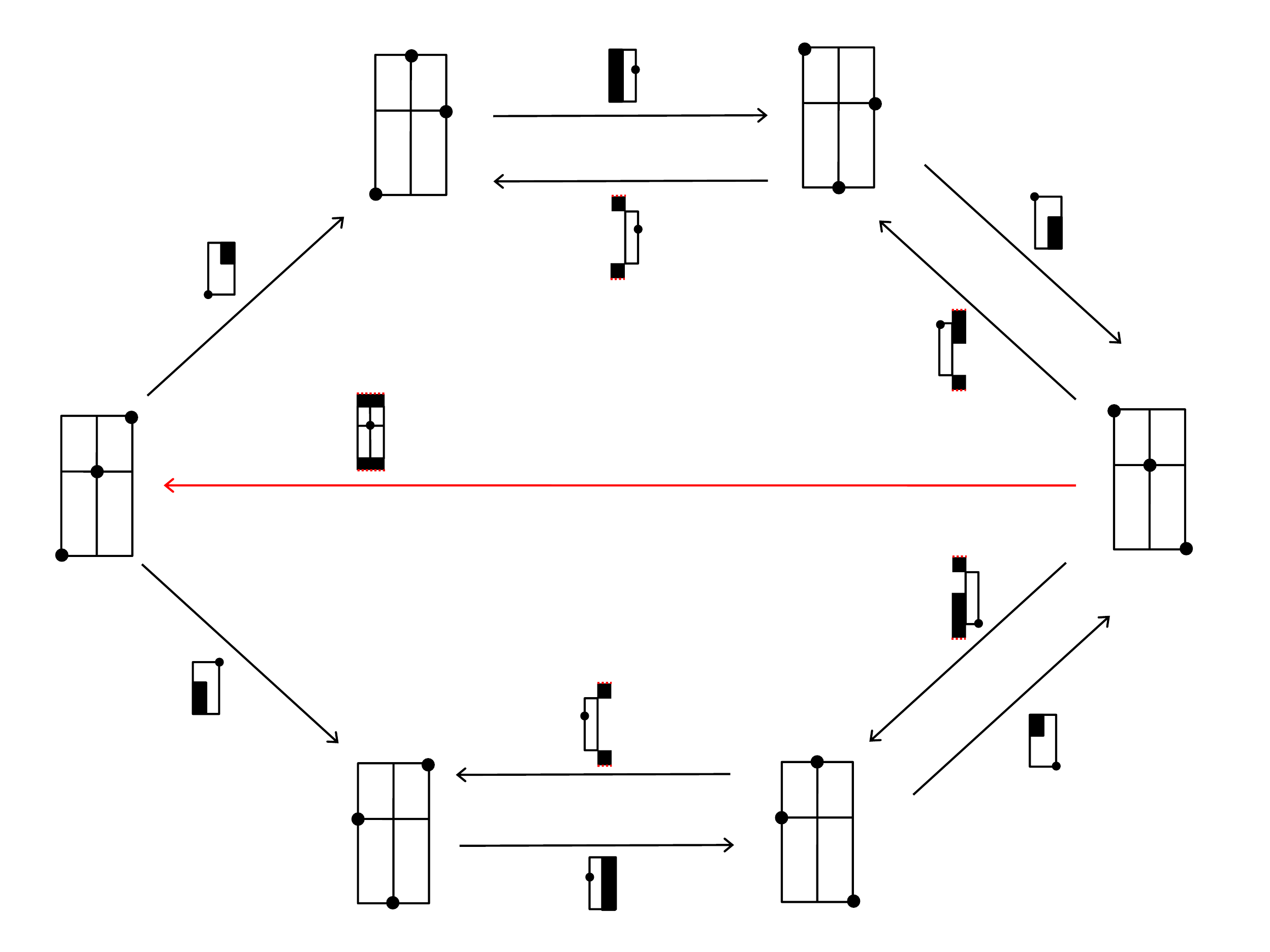}
	\put(5,39) {\small $X$}
	\put(8,34) {\small $X$}
	
	\put(30,68) {\small $X$} 
	\put(32.6,62) {\small $X$}
	
	\put(63.5,68) {\small $X$} 
	\put(66.5,62) {\small $X$} 	
	
	\put(88,40) {\small $X$}
	\put(91,35) {\small $X$}
	
	\put(28.6,12) {\small $X$} 
	\put(31.4,7) {\small $X$}
	
	\put(62,12) {\small $X$} 
	\put(64.7,7) {\small $X$}
	
	\put(20,50) {$r_1$}
	\put(51,56) {$\hat{r}_2$}
	\put(51,69) {${r}_2$}
	\put(71,47) {$\hat{r}_3$}
	\put(84.5,57) {${r}_3$}
	
	\put(31,40) {$r_5$}
	
	\put(19,24) {$r^\p_1$}
	\put(49,18) {$\hat{r}^\p_2$}
	\put(49,5) {${r}^\p_2$}
	\put(71,27) {$\hat{r}^\p_3$}
	\put(84.5,17) {${r}^\p_3$}
	
\end{overpic}
\caption{Case (AE)}\label{fig: case AE}
\end{figure}

{\bf Case (AE).} Note that $r_2,r_3,r_2^\p,r_3^\p$ contain $X$ while $r_1,r_1^\p$ do not. We take vertical complements $\what{r}_2,\what{r}_3,\what{r}_2^\p,\what{r}_3^\p$ and the rectangle $r_5\in {\rm Rect}^\ci(\bfx_4,\bfx_1)$ with support $CF$, as in Figure \ref{fig: case AE}. Then the (Hex-thin) rule follows from the (Sq-0) rule for $\what{r}_3*\what{r}_2=r_5*r_1$ and $\what{r}_3^\p*\what{r}_2^\p=r_5*r_1^\p$, and also the (Ver) rule (\ref{eq: X thin}) for vertical complements.

\begin{figure}[htbp]
\centering
\begin{overpic}[width=0.85\textwidth]{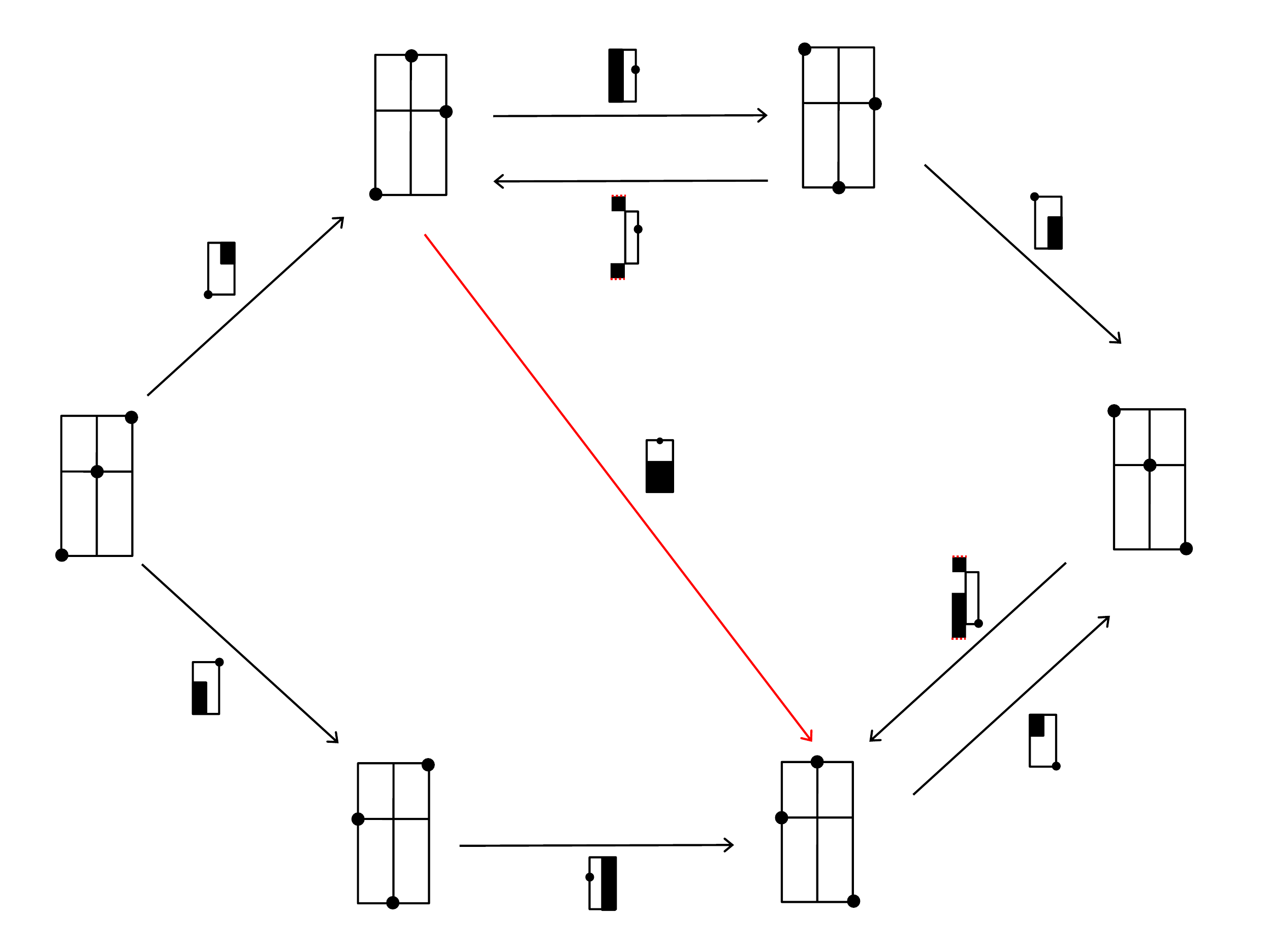} 
	\put(5,39) {\small $X$}
	
	\put(30,68) {\small $X$} 
	
	\put(63.5,68) {\small $X$} 
	
	\put(88,40) {\small $X$}
	
	\put(28.6,12) {\small $X$} 
	
	\put(62,12) {\small $X$} 
	
	\put(20,50) {$r_1$}
	\put(51,56) {$\hat{r}_2$}
	\put(51,69) {${r}_2$}
	\put(84.5,57) {${r}_3$}
	
	
	\put(19,24) {$r^\p_1$}
	\put(49,5) {${r}^\p_2$}
	\put(71,27) {$\hat{r}^\p_3$}
	\put(84.5,17) {${r}^\p_3$}
\end{overpic}
\caption{Case (AF)}\label{fig: case AF}
\end{figure}

\begin{figure}[htbp]
\centering
\begin{overpic}[width=0.85\textwidth]{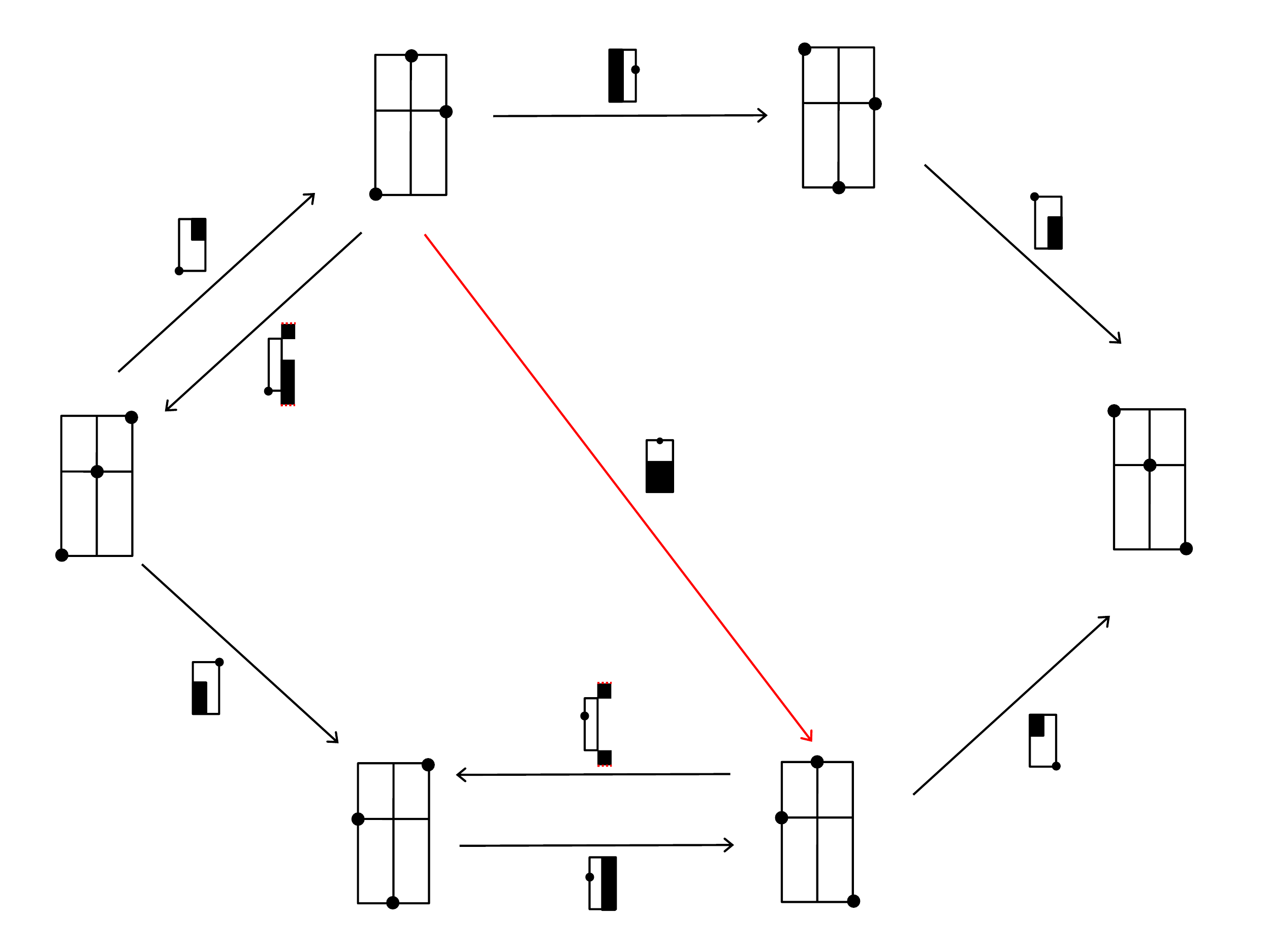} 	
	\put(5,39) {\small $X$}
	
	\put(30,68) {\small $X$} 
	
	\put(63.5,68) {\small $X$} 
	
	\put(88,40) {\small $X$}
	
	\put(28.6,12) {\small $X$} 
	
	\put(62,12) {\small $X$} 
	
	\put(17,56) {$r_1$}
	\put(24,46) {$\hat{r}_1$}
	\put(51,69) {${r}_2$}
	\put(84.5,57) {${r}_3$}
	
	
	\put(19,24) {$r^\p_1$}
	\put(49,18) {$\hat{r}^\p_2$}
	\put(49,5) {${r}^\p_2$}
	\put(84.5,17) {${r}^\p_3$}
\end{overpic}
\caption{Case (CD)}\label{fig: case CD}
\end{figure}

\begin{figure}[htbp]
\centering
\begin{overpic}[width=0.85\textwidth]{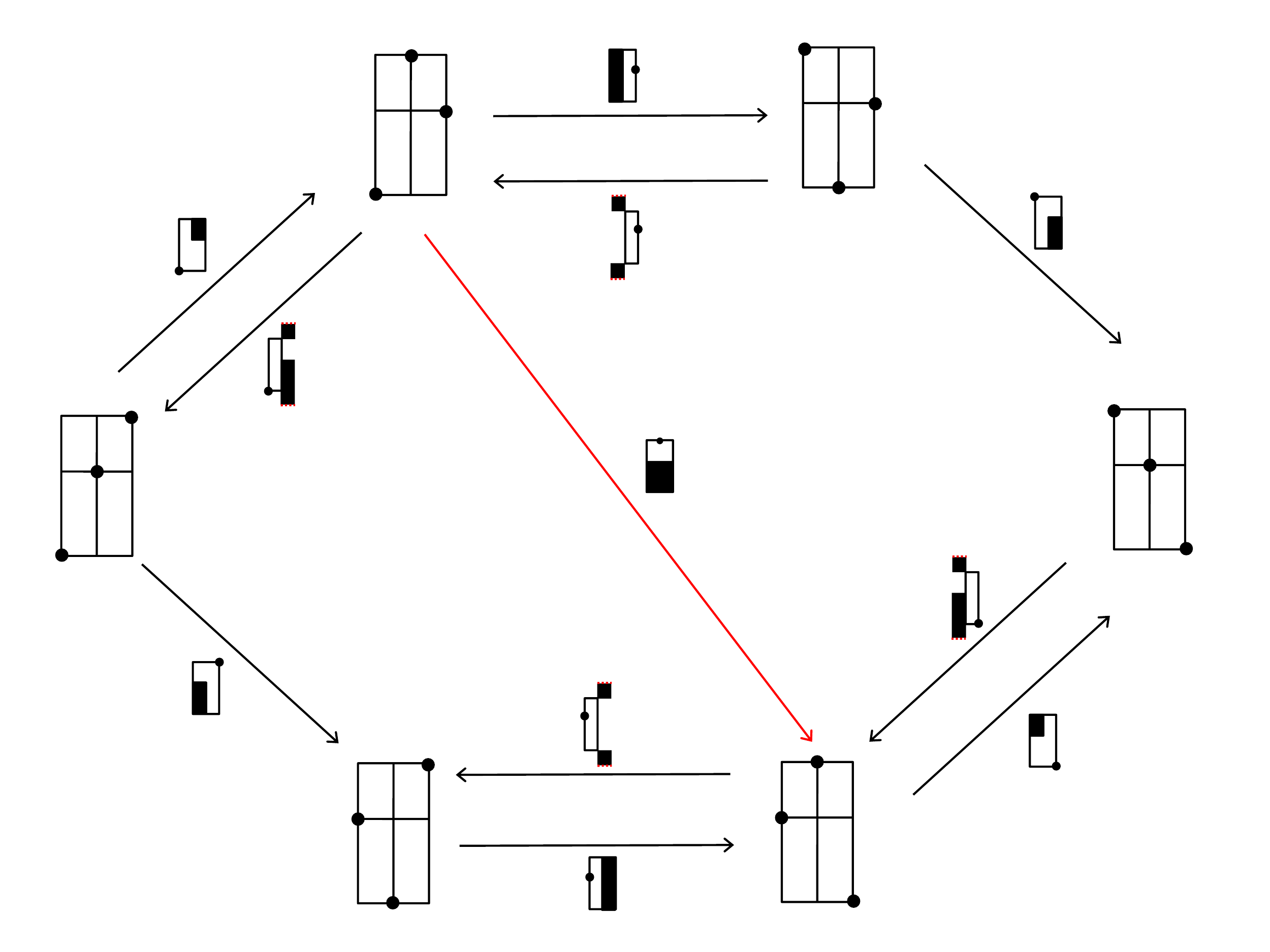} 	
	\put(5,39) {\small $X$}
	
	\put(30,68) {\small $X$} 
	
	\put(63.5,68) {\small $X$} 
	
	\put(88,40) {\small $X$}
	
	\put(28.6,12) {\small $X$} 
	
	\put(62,12) {\small $X$} 
	
	\put(17,56) {$r_1$}
	\put(24,46) {$\hat{r}_1$}
	\put(51,56) {$\hat{r}_2$}
	\put(51,69) {${r}_2$}
	\put(84.5,57) {${r}_3$}
	
	
	\put(19,24) {$r^\p_1$}
	\put(49,18) {$\hat{r}^\p_2$}
	\put(49,5) {${r}^\p_2$}
	\put(71,27) {$\hat{r}^\p_3$}
	\put(84.5,17) {${r}^\p_3$}
\end{overpic}
\caption{Case (AD)}\label{fig: case AD}
\end{figure}

\begin{figure}[htbp]
\centering
\begin{overpic}[width=0.85\textwidth]{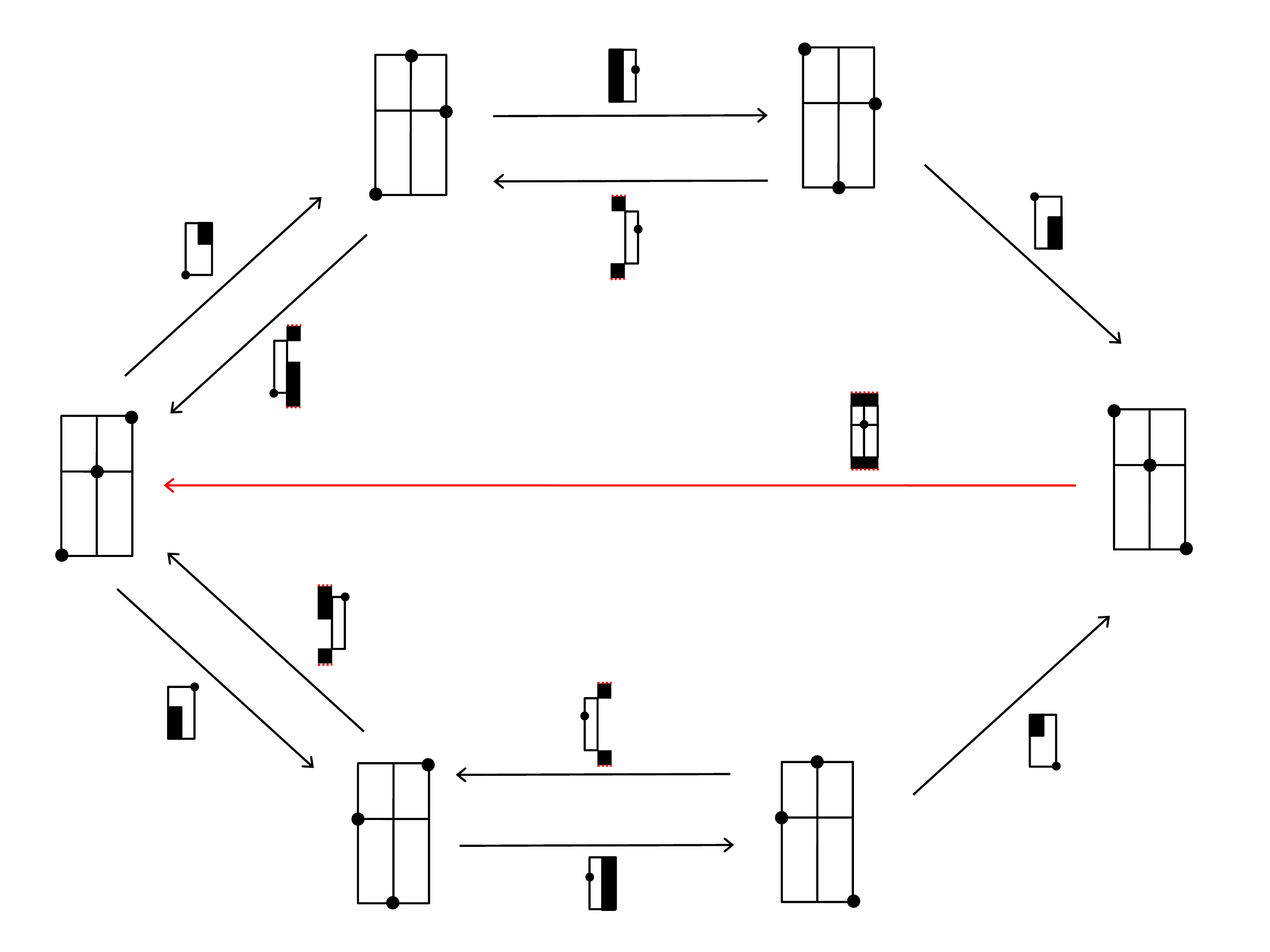} 	
	\put(5,39) {\small $X$}
	
	\put(30,68) {\small $X$} 
	
	\put(63.5,68) {\small $X$} 
	
	\put(88,40) {\small $X$}
	
	\put(28.6,12) {\small $X$} 
	
	\put(62,12) {\small $X$} 
	
	\put(17,56) {$r_1$}
	\put(24,46) {$\hat{r}_1$}
	\put(51,56) {$\hat{r}_2$}
	\put(51,69) {${r}_2$}
	\put(84.5,57) {${r}_3$}
	
	
	\put(16,18) {$r^\p_1$}
	\put(28,25) {$\hat{r}^\p_1$}
	\put(49,18) {$\hat{r}^\p_2$}
	\put(49,5) {${r}^\p_2$}
	\put(84.5,17) {${r}^\p_3$}
\end{overpic}
\caption{Case (BF)}\label{fig: case BF}
\end{figure}

\epf
\subsection{Step III and Step IV: the (Sq) rule and the identification}
We adopt the proofs in \cite[\S 4.1, Step 4]{MOST2007grid} to show the construction of $\wti{\cU}$ in Step III of \S \ref{subsec: sketch of the proof} satisfies the (Sq) rule. Note that it satisfies the (Ver) rule by Step I.

\begin{figure}[htbp]
 \centering
 \begin{overpic}[width=0.75\textwidth]{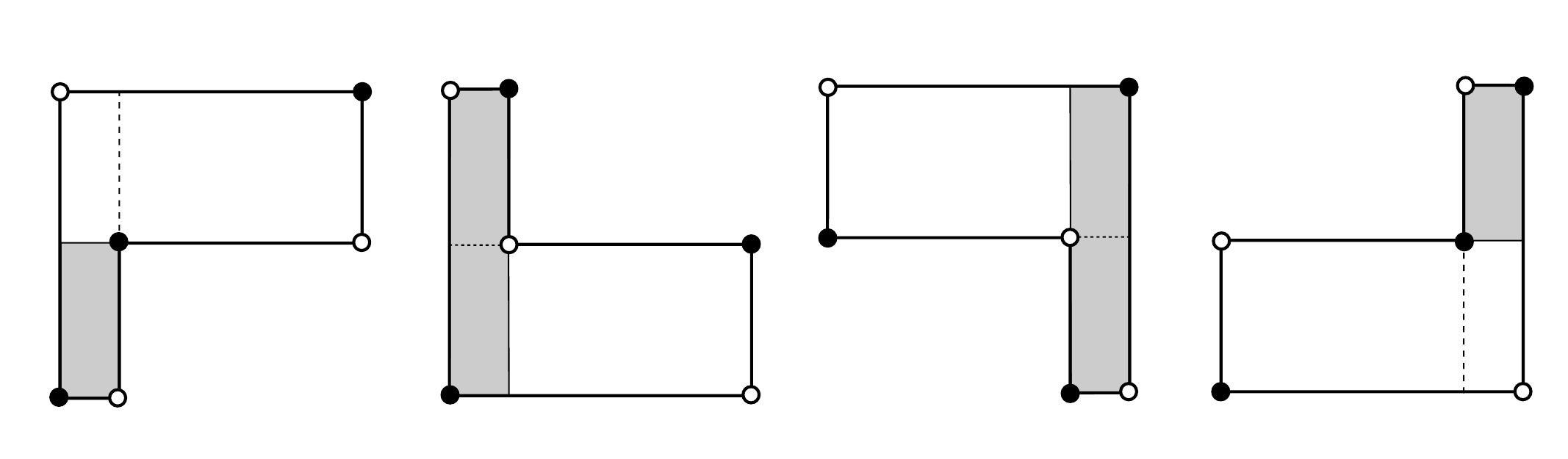}
 	
 \end{overpic}
	\caption{The four cases}\label{fig: fourcases}
\end{figure}

\blem[{\cite[Lemma 4.12]{MOST2007grid}}]\label{lem: 4.12}
Suppose that we have four rectangles $r_1,r_2,r_1^\p,r_2^\p\in{\rm Rect}^\ci$ with $r_1*r_2=r_1^\p*r_2^\p$, where $r_1$ and $r_2^\p$ have width one, and $r_1$ and $r_2$ share exactly one corner. Then we have $\wti{\cU}(r)$ for $r=r_1,r_2,r_1^\p,r_2^\p$ satisfying the (Sq) rule.
\elem
\bpf
Although \cite[Lemma 4.12]{MOST2007grid} deals with the sign assignment and we deal with the unit assignment, the proof is almost identical (modulo adding inverses). There are four cases in the proof, as illustrated in Figure \ref{fig: fourcases}, where the first case follows from the construction of $\wti{\cU}$.

The first two are related by taking vertical complements as follows. Let $r_1,r_2,r_1^\p,r_2^\p$ be rectangles in the second case. Then we have $\what{r}_1*r_1^\p=r_2*\what{r}_2^\p$ are in the shape of the first case, where $\what{r}_1$ and $\what{r}_2^\p$ are vertical complements of $r_1$ and $r_2^\p$, respectively. Similarly, the rest two are also related by taking vertical complements.

Similar to the proof of \cite[Lemma 4.12]{MOST2007grid}, the last two cases can be proved on the induction of the maximum of the widths of $r_2$ and $r_1^\p$. In the base case, the maximum is equal to two. The third case follows from the rules (Sq-thin) and (Hex-thin), as shown in Proposition \ref{prop: sq thin} and Proposition \ref{prop: hex thin}, respectively. The fourth case follows the third case and the (Ver) rule.

\begin{figure}[htbp]
 \centering
 \begin{overpic}[width=0.7\textwidth]{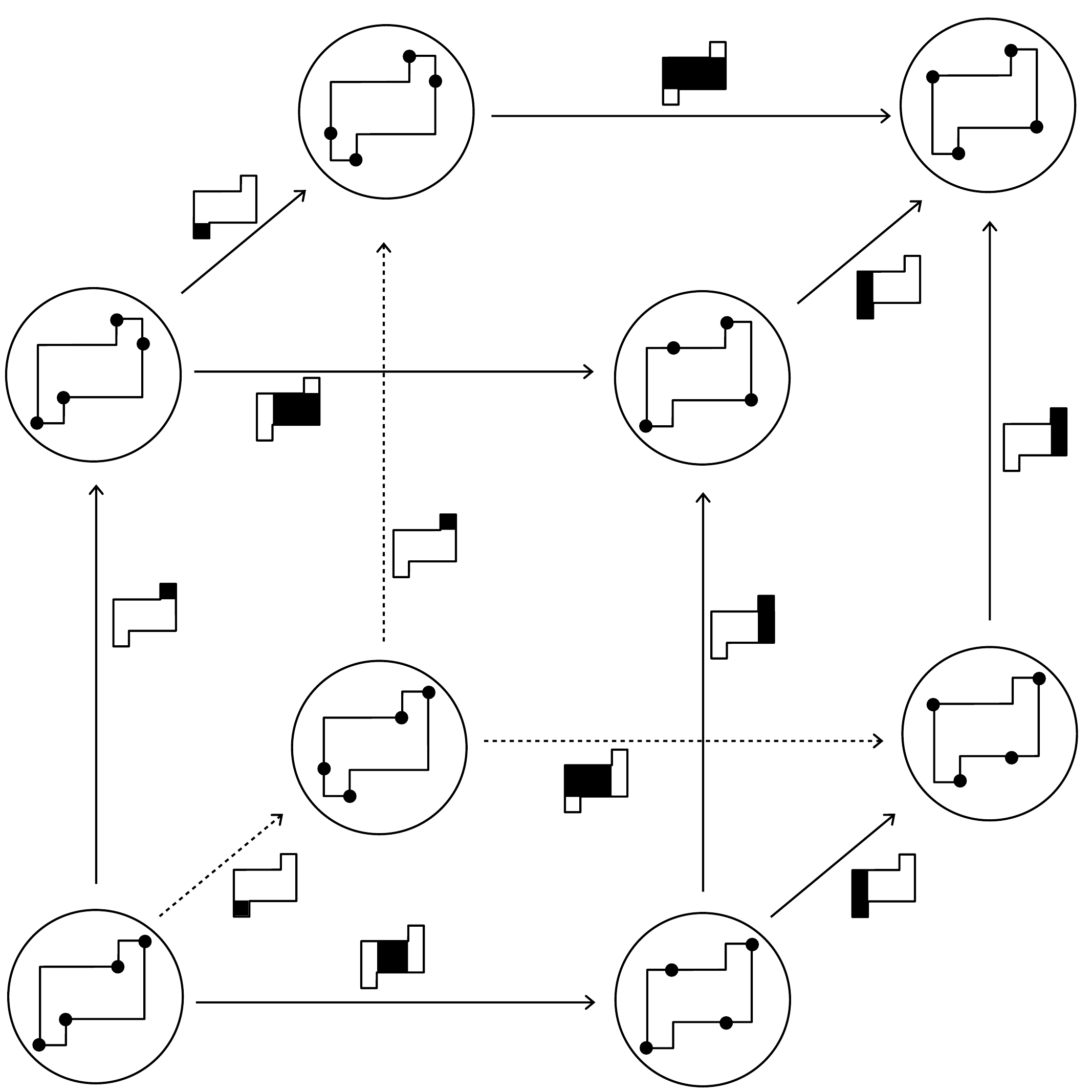}

 \end{overpic}
	\caption{The cube}\label{fig: cube}
\end{figure}

In the inductive procedure, we apply the (Ver) rule again to pass to the fourth case, so that the width of $r_2$ is greater than two. Hence we can find a thin rectangle $r_0$ to the initial point of $r_1$ so that it is disjoint from $r_1$, and shares a corner with $r_2$. The different decomposition of $p=r_0*r_1*r_2$ forms a cube in Figure \ref{fig: cube}. 

Since we are dealing with units rather than signs, we need to be careful about the inverses, and hence the faces are no longer \emph{anti-commute} in the sense that the product of the units associated with its four edges is $-1$. 

Instead, we need to consider the directions of the edges. We call a face \emph{directed anti-commute} if the product of the units or their inverses, depending on the direction of the edge in a loop around the face, is $-1$. Note that this definition does not depend on the direction of the loop. Then the front face of the cube is directed anti-commute by induction. The left and the right faces are directed anti-commute by the (Sq-thin) rule. The top and the bottom face are directed anti-commute by the first case (i.e.\  the construction of $\wti{\cU})$. The goal is to show the back face is also directed anti-commute. This follows from the fact that the directed loop of the back face is the sum of loops of the rest five faces with suitable directions, as illustrated in Figure \ref{fig: cube}.
\epf

\bprop[{\cite[Lemma 4.13 and Proposition 4.14]{MOST2007grid}}]\label{prop: 4.14}
Suppose that we have four rectangles $r_1,r_2,r_1^\p,r_2^\p\in{\rm Rect}^\ci$ with $r_1*r_2=r_1^\p*r_2^\p$. Then we have $\wti{\cU}(r)$ for $r=r_1,r_2,r_1^\p,r_2^\p$ satisfy the (Sq) rule.
\eprop
\bpf
The proof is similar to the ones for sign assignments, using Lemma \ref{lem: 4.12} and induction on the width of $r_1$ and $r_2$. Note that we need to consider cubes with directed edges and the directed anti-commute properties for faces as in the proof of Lemma \ref{lem: 4.12}.
\epf

Lemma \ref{lem: 4.12} is also useful in Step IV.
\bprop\label{prop: step IV}
Let $\cU$ be an $X$-free unit assignment and let $\wti{\cU}:{\rm Rect}^\ci\to \Ct$ be constructed as in Step I and Step III of \S \ref{subsec: sketch of the proof}. For any rectangle $r\in{\rm Rect}^\ci_{X=0}$, we have
\begin{equation}\label{eq: identification}
    \wti{\cU}(r) = \cU(r).
\end{equation}
\eprop
\bpf
We prove it by induction on the width of $r$. If the width is one and the rectangle is thin, then it follows from Step I. Suppose the identification (\ref{eq: identification}) holds for rectangles of width less than $w$. For a rectangle $r$ of width $w$, to construct $\wti{\cU}(r)$ in Step III, we introduce rectangles $r_1,r_2,r_3$ as in the first case of Lemma \ref{lem: 4.12} so that $r_1*r=r_2*r_3$.

Since $r$ does not contain $X$-mark, if $r_1$ does not contain $X$-mark, then neither $r_2$ nor $r_3$ does. Hence the identification (\ref{eq: identification}) follows from the inductive hypothesis, the construction of $\wti{\cU}(r)$ and the (Sq-0) rule of $\cU$.

If $r_1$ contains $X$-mark, then we can take the vertical complements as in the proof of Lemma \ref{lem: 4.12} to pass to the second case in Figure \ref{fig: fourcases}, in which all rectangles do not contain $X$-mark. Hence again (\ref{eq: identification}) follows from the inductive hypothesis, the construction of $\wti{\cU}(r)$ and the (Sq-0) rule of $\cU$.
\epf

\subsection{Step V: the (Hor) rule} We prove the (Hor) rule for $\wti{\cU}$, and hence finish the proof of the first part of Theorem \ref{thm: unit extension Lemma}.

\blem[{\cite[Lemma 4.16]{MOST2007grid}}]\label{lem: 4.16}
Suppose $\wti{\cU}:{\rm Rect}^\ci\to \Ct$ satisfies the (Sq) rule. Then for any two height one rectangles $r_1$ and $r_2$ so that $r_1*r_2$ is a horizontal annulus, the product $\wti{\cU}(r_1)\wti{\cU}(r_2)$ only depends on the position of the annulus, i.e.\  it is independent of the generators associated to $r_1$ and $r_2$.
\elem
\bpf
The proof is identical to that of \cite[Lemma 4.16]{MOST2007grid}, replacing all signs by units. Note that the proof only uses the (Sq) rule, so the assumption about the (Ver) rule in that lemma is not necessary.
\epf

\bcor\label{cor: horizontal}
Let $\cU$ be an $X$-free unit assignment and let $\wti{\cU}:{\rm Rect}^\ci\to \Ct$ be constructed as in Step I and Step III of \S \ref{subsec: sketch of the proof}. Then $\wti{\cU}$ satisfies the (Hor) rule.
\ecor
\bpf
By Step I, we know $\wti{\cU}$ satisfies the (Ver) rule. By Proposition \ref{prop: 4.14}, it also satisfies the (Sq) rule. By Lemma \ref{lem: 4.16}, to verify the (Hor) rule for the $i$-th row, it suffices to consider the product for some specific choices of height one rectangles forming the $i$-th horizontal annulus. 

Note that $\cU$ satisfies the (Cross) rule. By Proposition \ref{prop: step IV}, we know $\wti{\cU}$ also satisfies the (Cross) rule. Then the (Hor) rule follows from the (Cross) rule and the (Ver) rule.
\epf
\subsection{Step VI: the uniqueness}

We prove the second part of Theorem \ref{thm: unit extension Lemma} in this section.

Let $\fS_n$ denote the symmetry group of $n$-elements. Note there is a canonical one-to-one correspondence between $\fS_n$ and $\bfS(\bG)$, the set of generators on the grid diagram. We usually use $\sigma$, $\theta$ to denote permutations and use $\bfx^{\sigma}$, $\bfx^{\theta}$ to denote the corresponding generators of the grid diagram. An \emph{adjacent transposition} is a permutation of the form $(i,i+1)$. We usually write $\tau_i=(i,i+1)$, or use $\tau$ for an arbitrary adjacent transposition.

\bdefn\label{defn: a grading on generators}
We define a grading (usually called the \emph{Maslov grading}) on the set of generators $\bfS(\bG)$ as follows. 
\begin{itemize}
	\item For the generator $\bfx^{{\rm Id}}$, we define ${\rm gr}(\bfx^{{\rm Id}})=0$. 
	\item For a generator $\bfx$, there exists a unique positive domain $D_{\bfx}$ which is supported in the region $[1,n]\times [1,n]\in \R^2$ and is from $\bfx^{{\rm Id}}$ to $\bfx$. Then we define
	$$\gr(\bfx) = \mu(D_{\bfx})-2\cdot\sum_{i=1}^nX_i(D_{\bfx}).$$
	Here $\mu(\cdot)$ is the Maslov index of a domain and $X_i(-)$ counts the multiplicity of $D_{\bfx}$ with respect to the $i$-th $X$-mark.
\end{itemize}
\edefn

We have the following lemma.
\blem\label{lem: existence of thin rectangles}
Suppose $\sigma\in \fS$ is a permutation, $\tau_i=(i,i+1)$ is an adjacent transposition, and $\theta=\sigma\tau_i$. Then we have
$$\gr(\bfx^{\sigma})=\gr(\bfx^{\theta})\pm1.$$
Furthermore, there exists a unique thin rectangle supported in the region $[i,i+1]\times[1,n+1]$ between $\bfx^{\sigma}$ and $\bfx^{\theta}$, from the generator which has smaller grading to the one which has larger grading.
\elem

\brem
This grading is designed to tell us the direction of the differential. Actually, it is independent of the choice of the domain $D_{\sigma}$: the same grading can be defined with any domain from $\bfx^{{\rm Id}}$ to $\bfx^{\sigma}$, not necessarily in the region $[1,n]\times [1,n]$. In particular, if there is a differential from $\bfx^{\sigma}$ to $\bfx^{\theta}$, i.e.\, there exists a rectangle from $\bfx^{\sigma}$ to $\bfx^{\theta}$ that misses all $X$-marks, then by definition, we must have $\gr(\bfx^{\sigma})=\gr(\bfx^{\theta})+1$. Hence the differential always increases the grading by $1$. This is important for our unit assignment. To compare with, for a sign assignment, the scaling function $f$ relating two sign assignments always has value $\pm1$, so $f(\sigma)=(f(\sigma))^{-1}$ for any permutation. However, this is definitely not true for general unit assignments, so the direction matters, and we use this grading to keep track of such data.
\erem

\bpf[Proof of Lemma \ref{lem: existence of thin rectangles}]
Let $D_{\sigma}$ (or $D_{\theta}$) be the unique positive domain supported in $[1,n]\times[1,n]$ which is from $\bfx^{{\rm Id}}$ to $\bfx^{\sigma}$ (or $\bfx^{\theta}$). We can apply \cite[\S 3, principles (P-4), (P-5), (P-6)]{MS2021homotopy} to either
\begin{itemize}
	\item find a thin rectangle $r_i$ supported in $[i,i+1]\times[1,n]$ so that $D_{\sigma}=D_{\theta}*r_i$, or
	\item find a thin rectangle $r_i^\p$ supported in $[i,i+1]\times[1,n]$ so that $D_{\theta}=D_{\sigma}*r_i^\p$.
\end{itemize}
Without loss of generality, we assume the first case happens, i.e.\, $D_{\sigma}=D_{\theta}*r_i$. If $r_i$ does not contain $X$-mark, then by definition we know
$$\gr(\bfx^{\sigma})=\gr(\bfx^{\theta})+1,$$
and $r_i$ is the desired thin rectangle from $\bfx^{\theta}$ to $\mathbb{\sigma}$. If $r_i$ contains $X$-mark, then by definition
$$\gr(\bfx^{\sigma})=\gr(\bfx^{\theta})-1$$
and there exists a unique thin rectangle $r_i^\p$ from $\bfx^{\sigma}$ to $\bfx^{\theta}$ so that $r_i*r_i^\p$ is a vertical rectangle and $r_i^\p$ misses all $X$-marks. 
\epf

\bdefn
The \emph{Cayley graph} $\fG_n$ of $\fS_n$ is a graph whose vertices are elements of $\fS_n$, and there is one edge connecting two vertices if the two corresponding permutations $\sigma$ and $\theta$ satisfy the relation $\theta=\sigma\tau$ for some adjacent transposition $\tau$. Let $\mathfrak{E}_n$ be the set of edges of $\fG_n$. Given the Maslov grading in Definition \ref{defn: a grading on generators} (depending on $X$-marks, and hence the grid diagram $\bG$), we make $\fG_n$ a directed graph $\vec{\fG}_n(\bG)$ by orienting the edges as follows. Suppose $e$ is an edge between $\sigma$ and $\theta$, then we orient $e$ so that it starts from the vertex whose corresponding generator of the grid diagram has smaller grading. (cf.\ Lemma \ref{lem: existence of thin rectangles}). We will always discuss about the directed Cayley graph and edges are by default oriented. For an edge $e$, we denote the same edge with opposite orientation by $e^{-1}$.

A \emph{unit assignment} on the directed Cayley graph $\vec{\fG}_n(\bG)$ is a function
$$\cA: \mathfrak{E}_n\ra \Ct$$
so that the following two conditions hold.
\begin{itemize}
	\item [(Sq-C)] If $e_i^{\varepsilon_i}$ for $i\in[1,4]$ are four edges that form a directed loop of a square, then
	$$\prod_{i=1}^6\cA(e_i)^{\varepsilon_i}=-1.$$
	\item [(Hex-C)] If $e_i^{\varepsilon_i}$ for $i\in[1,6]$ are six edges that form a directed loop of a hexagon, then
	$$\prod_{i=1}^4\cA(e_i)^{\varepsilon_i}=1.$$
\end{itemize}
\edefn

\blem\label{lem: unit assignment on Cayley graph}
Suppose $\cA$ and $\cA^\p$ are two unit assignments on the directed Cayley graph $\vec{\fG}_n(\bG)$. Then there exists a function
$$f:\fS_n\ra \Ct$$
so that if $e$ is a directed edge from $\sigma$ to $\theta$, then 
$$f(\theta)\cA(e)=\cA^\p(e)f(\sigma).$$
\elem

\bpf
The proof is similar to the proof of \cite[Proposition 4.7]{MOST2007grid}. We can construct a $2$-complex $W$ out of the Cayley graph as follows. The $1$-skeleton is just the Cayley graph $\fG_n$. Then we attach $2$-cells along squares connecting the set of vertices $\{\sigma,\sigma\tau_i,\sigma\tau_i\tau_j,\sigma\tau_j\}$ for any $|i-j|>1$ and hexagons connecting $\{\sigma,\sigma\tau_i,\sigma\tau_i\tau_{i+1},\sigma\tau_i\tau_{i+1}\tau_i,\sigma\tau_{i+1}\tau_i,\sigma\tau_{i+1}\}$. Since these squares and hexagons, together with the relations $\tau_i^2=1$, form a complete set of relations for $\fS_n$, the complex $W$ is simply connected. Let $T$ be a co-chain in $C^1(W;\Ct)$, defined as
$$T(e)=\cA^\p(e)(\cA(e))^{-1}.$$
The rules (Sq-C) and (Hex-C) imply that $T$ is a co-cycle. Since $H^1(W;\Ct)=0$, we know that $T$ is a co-boundary, i.e.\, there exists a function
$$f:\fS_n\ra\Ct$$
so that
$$\delta f=T.$$
Then $f$ is the desired function. 
\epf

\bpf[Proof of Theorem \ref{thm: unit extension Lemma}]
The existence of $\wti{\cU}$ is shown in Corollary \ref{cor: horizontal}. We prove the second part using Lemma \ref{lem: unit assignment on Cayley graph}.

If $\wti{\cU},\wti{\cU}^\p:{\rm Rect}^\ci\to \Ct$ are two unit assignments. When restricting to the region $[1,n]\times [1,n]$, they induce two unit assignments on the directed Cayley graph $\vec{\fG}_n(\bG)$. Based on Lemma \ref{lem: unit assignment on Cayley graph}, we obtain a function $f:\fS_n\ra \Ct$ and can construct \[\cB:{\rm Rect}^\ci\to \Ct,~\cB(r)=f(\bfy)\wti{\cU}(r)\big(\wti{\cU}^\p(r)f(\bfx)\big)^{-1}\]satisying the following properties:
\benum
    \item $\cB(r)=1$ for any thin rectangle $r$ supported in $[1,n]\times [1,n]$.
    \item $\cB$ satisfies the commutation rule, i.e.\ $\cB(r_1)\cdot \cB(r_2)=\cB(r_1^\p)\cdot \cB(r_2^\p)$ whenever $r_1,r_2,r_1^\p,r_2^\p$ are distinct rectangles and $r_1*r_2=r_1^\p*r_2^\p$.
    \item $\cB(r_1)\cB(r_2)=1$ if $r_1*r_2$ is a vertical annulus.
    \item $\cB(r_1)\cB(r_2)=1$ if $r_1*r_2$ is a horizontal annulus.
\eenu
Then $\cB$ is identical $1$ by the same argument as in the proof of \cite[Theorem 4.2]{MOST2007grid}.
\epf

\bibliographystyle{alpha}

\end{document}